\documentclass[a4paper,reqno,12pt]{amsart}

\usepackage{mathrsfs}
\usepackage{float}
\usepackage{tikz}
\usepackage{subcaption}
\usepackage{txfonts}
\usepackage{amssymb}
\usepackage{mathtools}
\usepackage{amsfonts,amsmath,esint,amsthm,amssymb,stmaryrd,esint,extarrows,chemarrow,esint,color,xcolor}
\usepackage[numbers,sort&compress]{natbib}
\usepackage{booktabs,tabularx}
\usepackage{hyperref}

\newtheorem{Theorem}{Theorem}[section]
\newtheorem{Lemma}{Lemma}[section]
\newtheorem{Proposition}{Proposition}[section]
\newtheorem{Remark}{Remark}[section]
\newtheorem{Corollary}{Corollary}[section]

\numberwithin{equation}{section}
\usepackage[left=1 in, right=1 in,top=1 in, bottom=1 in]{geometry}

\def\XXint#1#2#3{{\setbox0=\hbox{$#1{#2#3}{\int}$ }
\vcenter{\hbox{$#2#3$ }}\kern-.6\wd0}}

\DeclareMathOperator*{\esssup}{ess\,sup}

\DeclareMathOperator{\diver}{div}

\DeclareMathOperator{\Var}{Var}
\DeclareMathOperator{\Int}{int}
\def\R{\mathbb{R}}
\def\F{\mathbb{F}}
\def\I{\mathbb{I}}
\def\N{\mathbb{N}}
\def\le{\leqslant}
\def\ge{\geqslant}
\def\U{{\rm U}}
\def\loc{\mathrm{loc}}

\newcommand{\na}{\nabla}
\newcommand{\De}{\Delta}
\newcommand{\pa}{\partial}
\newcommand{\de}{\delta}
\newcommand{\al}{\alpha}
\newcommand{\be}{\beta}
\newcommand{\ga}{\gamma}
\newcommand{\om}{\omega}
\newcommand{\Om}{\Omega}
\newcommand{\la}{\lambda}
\newcommand{\vep}{\varepsilon}

\newcommand{\ze}{\zeta}
\newcommand{\vfi}{\varphi}

\newcommand{\si}{\sigma}

\makeatletter
\@namedef{subjclassname@2020}{\textup{2020} Mathematics Subject Classification}
\makeatother

\allowdisplaybreaks

\begin{document}

\title[Global existence of weak solutions]{Global existence of weak solutions for high-dimensional spherically symmetric viscoelastic equations with large initial data}

\author{Yichen Dai$^\ast$}
\address{Yichen Dai \newline School of Science, Jimei University, Xiamen, Fujian 361021, China.}
\email{yichendai0613@163.com}
\author{Yuantao He$^\ast$}
\address{Yuantao He \newline School of Mathematical Sciences, Key Laboratory of Mathematical Foundation and Computation in Nonlinear Sciences of Guangdong Higher Education Institutes, South China Normal University, Guangzhou, Guangdong 510631, China.}
\email{yuantaohescnu@163.com}
\author{Song Jiang}
\address{Song Jiang \newline SInstitute of Applied Physics and Computational Mathematics, Beijing 100088, China.}
\email{jiang@iapcm.ac.cn}
\author{Yong Wang$^{\ast\ast}$}
\address{Yong Wang \newline School of Mathematical Sciences, Key Laboratory of Mathematical Foundation and Computation in Nonlinear Sciences of Guangdong Higher Education Institutes, South China Normal University, Guangzhou, Guangdong 510631, China.}
\email{wangyongxmu@163.com}
\author{Jianquan Yang}
\address{Jianquan Yang \newline School of Mathematical Sciences, Key Laboratory of Mathematical Foundation and Computation in Nonlinear Sciences of Guangdong Higher Education Institutes, South China Normal University, Guangzhou, Guangdong 510631, China.}
\email{yangjianquanscnu@163.com}
\thanks{$^\ast$ Co-first author: Yichen Dai and Yuantao He}
\thanks{$^{\ast\ast}$ Corresponding author: Yong Wang (wangyongxmu@163.com)}

\begin{abstract}
\mathversion{normal}
In this paper, we establish the global-in-time existence of solutions to the Cauchy problem for compressible viscoelastic flow in multiple space dimensions, for initial data that are large, discontinuous, spherically symmetric, and away from vacuum.
Assume that the initial density $\rho_0$ satisfies $\rho_0 - 1 \in L^2 \cap BV$, is bounded above and below by positive constants, has finite initial energy, and satisfies appropriate conditions on $\mathbb{F}_0$. By exploiting the spherically symmetric structure of the viscoelastic system, we obtain the global existence of spherically symmetric weak solutions. In particular, we show that initial discontinuities in the velocity are smoothed out over time, whereas initial discontinuities in the density and the deformation gradient persist. However, the strength of these discontinuities decays exponentially in time, with the decay rate decreasing as the viscosity coefficient increases.
We find the spherically symmetric representation of the deformation gradient tensor $\F$. To our knowledge, these are the first global spherically symmetric weak solutions for the compressible viscoelastic system in the literature.

%
%
%
%
%
%
\end{abstract}

\keywords{Compressible viscoelastic fluids; Weak solutions; Spherically symmetric; Large initial data.}

\makeatletter
\@namedef{subjclassname@2020}{\textup{2020} Mathematics Subject Classification}
\makeatother

\subjclass[2020]{76A10; 35A01; 35Q35}
\maketitle

\setcounter{tocdepth}{3}
\pagenumbering{Roman}
\tableofcontents
\pagenumbering{arabic}

\section{Introduction}
\mathversion{normal}

\indent We establish the existence of global solutions for  the compressible viscoelastic system
\begin{align}\label{equa1_oula}
	\left\{
	\begin{array}{lll}
		\rho_t + \diver (\rho \U)=0,\\
		(\rho \U)_t + \diver (\rho \U \otimes \U) + \na P(\rho)
		-\mu \De \U - (\mu + \la )\na \diver \U =\diver (\rho \F \F^{\top}),\\
		\F_t+{\U \cdot \na } \F =\na \U \F,\\
	\end{array}
	\right.
\end{align}
for viscous, compressible, isentropic flows with prescribed Cauchy data
\begin{align}\label{data1_oula}
	\rho (\cdot,0)=\rho_0,\quad \U(\cdot ,0)=\U_0,\quad \F(\cdot,0)=\F_0,
\end{align}
	where the initial data is large, discontinuous, and radially symmetric. Here $\rho(x,t)$,  $\U(x,t)$, $ \F(x,t)$ and $P(\rho(x,t))$ represent the density,
velocity, deformation tensor, and pressure of the fluid, respectively. $x\in\R^n$ is the space variable, $t\ge 0$ is the time variable; $n\ge 2$ is the spatial dimension. The constants $\mu$ and $\lambda$ represent the shear and bulk viscosities. The symbols $\operatorname{div}$, $\nabla$, and $\Delta$ denote the standard divergence, gradient, and Laplace operators with respect to the spatial variables. The symbol $a \otimes b$ denotes the tensor product of $a$ and $b$. Assuming that solutions to \eqref{equa1_oula}-\eqref{data1_oula} are smooth, it is a classical fact (see \cite{C_Z_2006_icv, L_L_Z_2008_icv, L_L_Z_2005_icv}) that
\begin{align}\label{neiyun1_oula}
	\left\{
	\begin{array}{lll}
		\rho \det \F =1,\\
		\diver (\rho \F^{\top})=0\\
	\end{array}
	\right.
\end{align}
persists for all $t > 0$ whenever it holds initially. This rules out the development of vacuum in time.

The global-in-time well-posedness of the compressible Navier-Stokes(CNS) equations with arbitrarily large initial data remains an open problem. First, smooth solutions may break down: for the compressible Euler equations, Sideris \cite{S_1985_ce} showed that smooth solutions cannot be extended globally in time for initial data of any size; for the Navier-Stokes equations with constant viscosity, smooth spherically symmetric solutions of the three-dimensional isentropic equations can develop singularities in finite time \cite{M_R_R_S_2022_1_ns,M_R_R_S_2022_2_ns}, and smooth solutions with compactly supported or rapidly decreasing density blow up in finite time \cite{X_1998_ns,R_2008_ns}. Hence large-data solutions can only be sought in the framework of weak solutions. Second, it is not known, except in one space dimension, whether solutions starting from data away from vacuum create vacuum in finite time (the cavitation problem). Third, finite total mass in the whole space forces $\inf_x\rho_0(x)=0$, and the resulting degeneracy of the operators $\rho\partial_t u$ and $\rho\partial_t e$ makes the behaviour of the velocity near the vacuum difficult to describe. Finally, large-data weak solutions have very low regularity, and their uniqueness is open.

In one space dimension, Kazhikhov-Shelukhin \cite{K_S_1977_ns} proved the global existence of a unique classical solution with large initial data on a bounded interval, and Kawashima-Nishida \cite{K_N_1981_ns} extended the result to unbounded domains; both rely on pointwise upper and lower bounds of the density. Based on such bounds, Chen-Hoff-Trivisa \cite{C_H_T_2000_ns}, Jiang-Zlotnik \cite{J_Z_2004_ns} and Zlotnik-Amosov \cite{Z_A_1997_ns,Z_A_1998_ns} obtained global weak solutions with large and discontinuous data, and Hoff-Smoller \cite{H_S_2001_ns} showed that no vacuum appears if none is present initially. When the initial data contain vacuum, additional conditions are needed; for instance, Li \cite{L_2019_ns} proved the global existence and uniqueness of strong solutions for $H^2$ data with nonnegative density, allowing vacuum.

In several space dimensions, the one-dimensional method breaks down, since neither pointwise density bounds nor the non-formation of vacuum is available, and smooth solutions may even blow up in finite time \cite{X_1998_ns,R_2008_ns,M_R_R_S_2022_1_ns,M_R_R_S_2022_2_ns}. The local existence of smooth solutions for general compressible fluids goes back to Nash \cite{N_1962_ns}. For small initial data, Matsumura-Nishida \cite{M_N_1980_ns} and Danchin \cite{D_2000_ns,D_2001_ns} proved the global existence of classical and strong solutions respectively, and Hoff \cite{H_1995_ns,H_1997_ns} obtained weak solutions with small discontinuous data; for data containing vacuum, Choe-Kim \cite{C_K_2003_ns} and Cho-Kim \cite{C_K_2006_ns} established the local existence of strong solutions for the isentropic and the full heat-conducting equations, respectively, which Huang-Li \cite{H_L_2018_ns} and Wen-Zhu \cite{W_Z_2017_ns} extended to global solutions with small energy. For arbitrarily large data, Chemin \cite{C_1990_ns} studied the dynamics of gases with finite total mass, and Lions \cite{L_1993_ns,L_1998_book} was the first to prove the global existence of finite-energy weak solutions with vacuum for $\gamma\ge\frac{3n}{n+2}$, using energy estimates, weak convergence arguments and compensated compactness; Feireisl-Novotný-Petzeltová \cite{F_N_P_2001_ns} improved the condition to $\gamma>\frac32$ in three dimensions, Feireisl \cite{F_2004_ns,F_2004_book} extended the theory partly to heat-conducting flows, and Bresch-Jabin \cite{B_J_2018_ns}, Vasseur--Yu \cite{V_Y_2016_ns} and Bresch-Vasseur-Yu \cite{B_V_Y_2022_ns} developed new compactness tools for more general pressure laws and viscosities. However, these weak solutions have low regularity, their uniqueness is open, and they give no description of vacuum regions or discontinuities.

To deal with large data while keeping some structure of the solutions, it is natural to consider spherically symmetric solutions, since the equations then behave largely like one-dimensional ones away from the origin and the far field. Two difficulties arise: the singular factor $\frac1r$ at the origin, and the infinite total mass and energy in the whole space when the data are away from vacuum ($\inf_x\rho_0(x)>0$), which make the standard energy estimates unavailable. A standard way out is to solve initial-boundary value problems on annular domains $a\le|x|\le b$, to derive a priori estimates that are uniform in $a$ and $b$, and then to let $b\to\infty$ and $a\to 0$; since cavitation may occur, one also has to examine whether vacuum appears near the origin. Along these lines, Jiang \cite{J_1996_nnvc} proved the global existence of spherically symmetric smooth solutions with large data in an exterior domain.

Following this approach, Hoff \cite{H_1992_nnvw} constructed global spherically symmetric weak solutions for isothermal flow with large discontinuous data by letting the radius of the removed ball tend to zero, and showed that vacuum may form at the origin with a Hölder continuous boundary, that discontinuities of the velocity are smoothed out, and that discontinuities of the density and pressure persist and decay along particle trajectories. For data with finite mass and energy, Jiang-Zhang \cite{J_Z_2001_nnvw,J_Z_2002_nnvw,J_Z_2003_ns} obtained global spherically symmetric weak solutions for isentropic flow with $\gamma>1$ in two and three dimensions, as well as for two-dimensional isothermal and three-dimensional axisymmetric flows, by exploiting the one-dimensional feature of symmetric solutions together with a new property of the viscous flux. Haspot \cite{H_2019_ns} extended such results to degenerate viscosities, and Xin-Yuan \cite{X_Y_2006_nnvw} analyzed the vacuum formation of these weak solutions. Hoff-Jenssen \cite{H_J_2004_nnvw} proved the global existence of spherically symmetric weak solutions for heat-conducting flow with large data in a bounded ball, but their estimates rely on the boundedness of the domain.

Chen-Huang-Zhu \cite{C_H_Z_2024_nnvw} removed this restriction and solved the Cauchy problem in the whole space for the full compressible heat-conducting Navier-Stokes equations with large, discontinuous, spherically symmetric data away from vacuum. Their method is to approximate the Cauchy problem by initial-boundary value problems on finite annuli and to derive, in Lagrangian coordinates, a priori estimates that are uniform in both the inner and outer radii of the annuli; the resulting weak solutions have finite total relative energy, may develop vacuum balls at the origin with an upper semi-continuous interface, and are Hölder continuous away from the vacuum.

\begin{table}[htbp]
	\centering
	\small
	\caption{Main results on global weak solutions with large spherically symmetric data}
	\begin{tabular}{@{}>{\raggedright\arraybackslash}p{2.6cm}>{\raggedright\arraybackslash}p{2.2cm}>{\raggedright\arraybackslash}p{4.2cm}>{\raggedright\arraybackslash}p{5.4cm}@{}}
		\toprule
		Work & System & Initial data & Main conclusion \\
		\midrule
		Hoff \cite{H_1992_nnvw} & Isothermal ($\gamma=1$) & Large, discontinuous, spherically symmetric, $\inf\rho_0>0$ & Global weak solutions; vacuum may form at the origin with Hölder continuous interface; discontinuities propagate along particle paths and decay \\
		Jiang-Zhang \cite{J_Z_2001_nnvw,J_Z_2002_nnvw,J_Z_2003_ns} & Isentropic ($\gamma>1$) & Finite total mass and energy & Global spherically symmetric weak solutions in $\mathbb R^2$ and $\mathbb R^3$; also the 2-D isothermal and 3-D axisymmetric cases \\
		Hoff-Jenssen \cite{H_J_2004_nnvw} & Non-isentropic (heat-conducting) & In a bounded ball, $\inf\rho_0>0$ & Global spherically symmetric weak solutions of the IBVP; estimates depend on the boundedness of the domain \\
		Chen-Huang-Zhu \cite{C_H_Z_2024_nnvw} & Non-isentropic (heat-conducting) & Large, discontinuous, spherically symmetric, $\inf\rho_0>0$ & Global weak solutions of the Cauchy problem in the whole space; upper semi-continuous vacuum interface; Hölder continuous solutions away from vacuum \\
		\bottomrule
	\end{tabular}
\end{table}

Nevertheless, the problem is still far from being completely solved: all these results rely on symmetry, cavitation is not understood for general multidimensional data, flows with both initial vacuum and infinite energy have not been treated, and the uniqueness and regularity of large-data weak solutions remain open.

Recently, Merle-Raphaël-Rodnianski-Szeftel \cite{M_R_R_S_2022_1_ns,M_R_R_S_2022_2_ns} constructed smooth spherically symmetric solutions of the three-dimensional isentropic equations that implode in finite time, and Gu-Huang \cite{G_H_2026_ns} extended this to the full heat-conducting equations. When the viscosity degenerates with the density, Huang-Su-Yan-Yu \cite{H_S_Y_Y_2024_nnvs} proved the global existence of radially symmetric strong solutions with large data on two-dimensional solid balls. Huang-Meng-Zhang \cite{H_M_Z_2025_nnvc} established global classical and weak solutions under spherical symmetry in two and three dimensions and showed that vacuum disappears in finite time. Lei \cite{L_2026_nnvc} proved the global existence and uniqueness of classical solutions with large spherically symmetric data and showed that no vacuum appears if none is present initially. These results settle the cavitation problem for degenerate viscosities, but their arguments do not apply to constant viscosity. As an extension to more complicated models, Liu-Tan-Wang-Yang \cite{L_T_W_Y_2026_cv} proved the global existence of classical solutions to the compressible viscoelastic system with large spherically symmetric data in annular domains.

Our motivation is to extend to the compressible viscoelastic system. Due to the interaction between viscous stresses and elastic stresses, the mathematical theory on the well-posedness of the large initial data solutions of viscoelastic equations lags far behind that for the CNS and the purely elastic system (the wave equation system). This is mainly reflected as folllows. First, the lack of a physically more meaningful non-isothermal or non-isentropic elastic NS system. Second, the unresolved problem of the global existence of weak solutions with large initial data in three dimensions under finite energy. Third, the unresolved problem of the global existence and uniqueness of classical solutions with large initial data in two dimensions.


To solve \eqref{equa1_oula}-\eqref{data1_oula}, we first consider the corresponding initial-boundary value problem in the exterior of a sphere, and then obtain the desired solution by letting the sphere radius tend to zero. To this end, for the exterior sphere problem, we need to develop a complete existence and regularity theory in both Eulerian and Lagrangian coordinates.

\subsection{Statement of the main result}

First, write $\F = (\F_1, \dots, \F_n)$, with $\F_j$ denoting the $j$-th column of $\F$. The third equation in \eqref{equa1_oula} then takes the form
\begin{equation*}
	\frac{\partial}{\partial t} \F_j + \U \cdot \nabla \F_j
	= \F_j \cdot \nabla \U,
\end{equation*}
for $j = 1, 2,\cdots,n$. Using $\operatorname{div}(\rho \F^\top) = 0$ and the continuity equation $\rho_t + \operatorname{div}(\rho \U) = 0$ (which imply $\operatorname{div}(\rho \F_j) = 0$ and $\rho_t \F_j + \operatorname{div}(\rho \U) \F_j = 0$), we may rewrite the equation for $\F_j$ as
\begin{equation*}
	\frac{\partial}{\partial t}(\rho \F_j) + \operatorname{div}(\rho \F_j \otimes \U - \U \otimes \rho \F_j) = 0,
\end{equation*}
where $(a \otimes b)_{ij} = a_i b_j$.

We define $\U^i$ to be the $i$-th component of $\U$, $\F_j$ the $j$-th column of $\F$, and $\F^{ij} = \F_j^i$ the $(i,j)$-th entry of $\F$. Now we define the triplet $(\rho,\U,\F )$ to be a weak solution of \eqref{equa1_oula}--\eqref{data1_oula} if $\rho \ge 0$ a.e. and the following conditions hold:
\begin{align}
	\rho(\cdot ,t),\, (\rho \U)(\cdot,t),\,(\rho \F)(\cdot ,t)\in C([0,\infty);L^1(K)),
	\label{rho_rhoU_rhoF_C_L_1_loc_estimate_oula}
\end{align}
for all compact sets $K \subseteq \R^n$;
\begin{align}
	\rho(\cdot,0)=\rho_0 ,\quad
	(\rho \U)(\cdot,0)=\rho_0 \U_0 \quad \text{and} \quad
	(\rho \F)(\cdot,0)=\rho_0 \F_0 ;
	\label{rho_rhoU_rhoF_t_0_strongconver_oula}\\
	\rho \U^i \U^j ,\,P(\rho),\,
	(\rho \F \F^\top)^{ij},\,\U^i_{x_j},\,\rho \F^i_j \U^k
	\in L^1_{\text{loc}}([0,\infty)\times \R^n);
	\label{rhoUU_Prho_rhoFF_Ude_rhoFU_L_1_loc_oula}
\end{align}
and for all test functions $\vfi,\psi \in C_0^1 ((-\infty,\infty)\times \R^n)$
and for all times $t_2>t_1\ge 0$,
\begin{align}\label{rho_weak_oula}
	\int_{\mathbb{R}^n} \rho \varphi  \,dx \bigg|_{t_1}^{t_2} - \int_{t_1}^{t_2} \int_{\mathbb{R}^n} \left( \rho \varphi_t + \rho \U \cdot \nabla \varphi \right) \,dxdt = 0,
\end{align}
\begin{align}\label{U_weak_oula}
	&\int_{\mathbb{R}^n} \rho \U \cdot \psi \,dx \bigg|_{t_1}^{t_2}
	- \int_{t_1}^{t_2} \int_{\mathbb{R}^n} \left[ \rho \U \cdot \psi_t + (\rho \U \otimes \U + P(\rho) \I_n - \rho \mathbb{F}\mathbb{F}^{\top}) : \nabla \psi \right] \,dxdt \nonumber\\
	&\quad = - \int_{t_1}^{t_2} \int_{\mathbb{R}^n} \left( \mu \nabla \U + (\mu + \lambda) \diver \U \I_n \right) : \nabla \psi  \,dxdt
\end{align}
and
\begin{align}\label{Fmathbb_weak_oula}
	\int_{\mathbb{R}^n} \rho \F_j \cdot \psi  \,dx \bigg|_{t_1}^{t_2}
	=\int_{t_1}^{t_2} \int_{\mathbb{R}^n} \left[ \rho \F_j \cdot \psi_t + (\rho \F_j \otimes \U - \U \otimes \rho \F_j) : \nabla \psi \right] \,dxdt.
\end{align}

The following is a brief overview of our main result. The complete statements appear in Propositions~\ref{theorem5_1_Qiuduichen} and \ref{theorem5_2_Qiuduichen} below, and in Propositions~\ref{theorem3_1_lagelangri} and \ref{theorem4_1_qiuduichen} for the corresponding exterior sphere problem in both Lagrangian and Eulerian coordinates. These propositions contain considerably more technical and qualitative detail than the summary given here.

In order to reformulate \eqref{equa1_oula}-\eqref{data1_oula} in the spherically symmetric setting, we also need the spherically symmetric version of $\F$, which is shown in Appendix~\ref{appendix3}.

%
%
%

\begin{Theorem}\label{existence_throrem}
	Assume that $P(\rho)=A\rho^{\ga}$, where $A>0,\ga \ge 1$, and that the initial data $\rho_0 =\rho _0(|x|),\U_0=u_0(|x|) \dfrac{x}{|x|},\F_0=f_0(|x|)\dfrac{xx^{\top}}{|x|^2}+g_0(|x|)\I_n$ is given, satisfying
	\begin{align*}
		\int_0^{\infty} \Big[ \frac12 \rho_0 u_0^2+(\rho_0 -1)^2+\frac12 \rho_0 f_0^2
		+\frac{n-1}{2}\rho_0 (g_0-1)^2
		\Big]r^{n-1}\,dr\le C_0
	\end{align*}
	for some constant $C_0$, and
	\begin{align*}
		\rho_0,\,\rho_0^{-1},\,g_0,\,g_0^{-1} \le C_1
		\quad \text{and} \quad \Var \rho_0\le C_1
	\end{align*}
	for some constant $C_1$. (The total variation here is with respect to the scalar $|x|$.) Assume moreover that \eqref{neiyun1_oula} holds. Then the Cauchy problem \eqref{equa1_oula}-\eqref{data1_oula} has a global weak solution in the sense described above, with $\rho =\rho (|x|,t),\U=u(|x|,t) \dfrac{x}{|x|},\F=f(|x|,t)\dfrac{xx^{\top}}{|x|^2}+g(|x|,t)\I_n$.
\end{Theorem}
\begin{Remark}
The condition $\F_0 -\I_n\in L^2$ is equivalent to
	\begin{align*}
	\int_0^\infty \left(  \frac12 \rho_0 (F_0-1)^2 +\frac{m}{2} \rho_0 (g_0-1)^2 \right)  r^m\,dr<\infty.
\end{align*}

Moreover, $\rho_0-\tilde{\rho}\in L^2$ holds if and only if $\rho_0 G(\rho_0)\in L^1$, where $G$ is defined in \eqref{G_rho_int_def_qiuduichen}.
\end{Remark}
\begin{Remark}
Together with \eqref{neiyun1_oula}, the hypotheses of Theorem~\ref{existence_throrem} imply the following additional conclusion:
	\begin{equation*}
		F_0,\, F_0^{-1},\, |f_0|  \le C(C_1,n).
	\end{equation*}
\end{Remark}
%

%

In the spherically symmetric setting, we record the spherically symmetric form of the deformation gradient tensor as follows: $\F=f(|x|,t)\dfrac{xx^{\top}}{|x|^2}+g(|x|,t)\I_n$.

We are concerned with the global weak solutions to the spherically symmetric compressible viscoelastic system. Note that $\rho$ and $\F$ admit similar Sobolev estimates. Our approach requires that the initial density $\rho_0$ be strictly positive, so that no vacuum is present initially. This assumption is necessary since the proof of the $L^\infty$ bounds for $\rho$ in the Lagrangian difference scheme depends on the positive upper and lower bounds of $\rho_0$. The case of initial data with vacuum will be left for future investigation.

We emphasize that the existence and regularity theory for the exterior sphere problem presented here is sufficiently general to accommodate any reasonable pressure function $P(\rho)$. The power-law form $P(\rho)=A\rho^\gamma$ is utilized only in the concluding part of the analysis, where it plays a crucial role in ruling out concentration measures in the limiting Cauchy problem.

The contributions of this paper are summarized as follows:
\begin{enumerate}
\item \textbf{The spherically symmetric form of $\F$.}

We identify the spherically symmetric form of the deformation gradient tensor $\F$: $\F=f(|x|,t)\dfrac{xx^{\top}}{|x|^2}+g(|x|,t)\I_n$. This appears to be the first work establishing the existence of weak solutions for the compressible viscoelastic system under spherical symmetry with large initial data.
\item \textbf{The widening of the admissible range of the adiabatic exponent $\gamma$.}

The admissible range of the exponent $\gamma$ in the pressure law $P(\rho) = A\rho^\gamma$ is extended to $\gamma \ge 1$, which corresponds to the case of a polytropic gas model.
\begin{itemize}
	\item When $\gamma = 1$, the Sobolev regularity of the pressure $P(\rho)$ is of the same order as that of the density $\rho$.
	\item When $\gamma > 1$, the mean value theorem yields
\begin{equation*}
|P(\rho_1)-P(\rho_2)|=P'(\bar{\rho})|\rho_1-\rho_2|,
\end{equation*}
where $\bar{\rho} $ lies between $\rho_1$ and $\rho_2$. It then follows that the equicontinuity of $P(\rho)$ is inherited from that of $\rho$, thereby yielding the required Sobolev estimates.
\end{itemize}
\item \textbf{The successful construction of the required difference system \eqref{equa4_chafen}.}

Motivated by the work of \cite{H_1992_nnvw}, we construct the difference system \eqref{equa4_chafen} and rigorously establish all the necessary estimates.
\begin{itemize}
	
\item In analogy with the approach in \cite{H_1992_nnvw}, we define $g_k$ in the natural way. Nevertheless, the $L^2$ estimate for the first derivative of $g$ cannot be obtained. Moreover, to endow the difference system with a structural property analogous to \eqref{neiyun1_oula}, namely $F_j g_j^m = v_j$, we need to define $g_j$ appropriately. To overcome these difficulties, we introduce $g_j$ with
\begin{equation*}
	\dot{g}_j=\dfrac{n}{m}\dfrac
{\sum\limits_{i=0}^{m-1} r_{j+\frac12}^{m-1-i}\ r_{j-\frac12}^{i}}
{\sum\limits_{i=0}^{m} r_{j+\frac12}^{m-i}\ r_{j-\frac12}^{i}}
\dfrac{u_{j+\frac12}+u_{j-\frac12}}{2} g_j.
\end{equation*}

\item Proceeding as in \cite{H_1992_nnvw}, we define $r_k$ in the usual way. However, the elastic term $\left( \tfrac{F^2 r^m}{v} \right)_x -\tfrac{mg^2}{r}$ requires the evaluation of $r$ at the grid points $x = x_j$. In order to obtain $F_j g_j^m =v_j$ in combination with $g_j$, we also define $r_j$ as
\begin{equation*}
		r_j^m=\dfrac12 \left(r_{j+\frac12}^{\ m} + r_{j-\frac12}^{\ m}\right).
\end{equation*}


%
%
%
\end{itemize}
\item \textbf{The $L^\infty$ estimate for $v_j$.}
In the process of establishing \eqref{v_L_infty_chafen}, we need to estimate the following expression.
	\begin{align}\tag{2.58}
	v_j(t)^{-1}=\dfrac{v_{j_1}(0)+\vep^{-1} v_{j}(0)
		\displaystyle\int_0^t \left[  \left( \frac{F}{v}\right)^2_j
		\left( \dfrac{r_j}{r_{j+\frac12}} \right)^m -\left( \frac{p}{v}\right)_j \right]  B_1^{-1}B_2^{-1}B_3^{-1}B_4^{-1}B_5^{-1}B_6^{-1} \,dt }{v_{j}(0) B_1^{-1}B_2^{-1}B_3^{-1}B_4^{-1}B_5^{-1}B_6^{-1}},
\end{align}
where
\begin{equation*}
		B_5(t)=\exp\left[-\vep^{-1} \int_{0}^t \sum\limits_{[j+1,j_1 -1]} F_j^2	\dfrac{m r_j^m}{\hat{r}_j r_{j+\frac12} ^m r_{j-\frac12} ^m} h \,dt  \right] .
\end{equation*}

\begin{itemize}
	
	\item The first key observation is the need for the a priori estimate
\begin{equation*}\tag{2.50}
	1 \le \dfrac{r_{k+\bar{k}}(t)}{r_k(t)} \le C(C_2,\bar{k}),\quad \forall x_k \ge \mu ,\forall \bar{k} \in \N^+,\forall 0\le t\le T,
\end{equation*}	
which is employed to treat the difficult term $B_5$ involving the elastic part. This differs from the procedure in \cite{H_1992_nnvw}: here we establish \eqref{r_1_r_2_chafen} prior to \eqref{v_L_infty_chafen}, whereas in \cite{H_1992_nnvw} the estimate \eqref{v_L_infty_chafen} is obtained before \eqref{r_1_r_2_chafen}.

\item The second key step is to establish
\begin{equation*}\tag{2.53}
	F_j \le C_2 v_j,\quad  x_j \ge \mu>0,
\end{equation*}
which relies crucially on the two intrinsic structures \eqref{neiyun1_oula}.  Finally, the combination of these results yields the desired $L^\infty$ bound for $v_j$.
\end{itemize}
\item \textbf{A new differentiation rule.} A new differentiation rule is introduced in Section 2. We refer the reader to Appendix~\ref{appendix2} for the notation uesd below. The standard differentiation rule for the difference system is
\begin{equation*}
	\de (ab)_k= a_{k+\frac12}\de b_k +b_{k-\frac12} \de a_k.
\end{equation*}
This does not apply to terms of the form $a_k \delta b_k$. Nevertheless, we may carry out the following computation:
\begin{equation*}
	a_k \de b_k
	=\de(a_{+\frac12} b)_k -\de a_{k+\frac12}b_{k+\frac12},
\end{equation*}
which enables us to treat the elastic term in the following manner:
\begin{align*}
	r_k^{-m}\de \left( \frac{F^2 r^m}{v}\right)_k
	&=\de \left( \frac{F^2 r^m}{v r^m_{+\frac12}}\right)_k
	-\left( \frac{F^2 r^m}{v}\right)_{k+\frac12}
	\de \left( \frac{1}{r^m}\right)_{k+\frac12}.
\end{align*}

\item \textbf{The $L^2$-estimates for the first derivatives of $v$, $F$, and $g$.}
\begin{itemize}
	
\item We introduce a novel approach for establishing the $L^2$ bounds for the first derivatives of $v$, $F$, and $g$. In view of the $\|\delta v_k\|_{L^2}$ estimate in \cite{H_1992_nnvw}, we recognize that the elastic term presents a challenge, namely the need to control $\|\delta F_k\|_{L^2}$. We address this challenge by combining $\|\delta g_k\|_{L^2}$ with the intrinsic structure \eqref{neiyun1_oula}. The estimate for $\|\delta F_k\|_{L^2}$ is then derived from Lemma~\ref{Lemma2_7_v_F_de_L_2_chafen}, which establishes
\begin{align*}
	\sum\limits_{x_k\ge \mu}^{k\neq k_i} \de F_k^2 r_k^{2m} h
	\le C_2\sum\limits_{x_k\ge \mu}^{k\neq k_i} \de v_k^2 r_k^{2m} h
	+C_2\sum\limits_{x_k\ge \mu}^{k\neq k_i} \de g_k^2 r_k^{2m} h.
\end{align*}
The estimate $\|\delta g_k\|_{L^2}$ reduces to the expression below:
	\begin{align}\tag{2.71}
	\de g_k r_k^m =\frac{m}{2}  \frac{r_k^m}{r_{k-\frac12}^m} \frac{g_{k-\frac12}^m}{\sum\limits_{i=0}^{m-1}  g_{k+\frac12}^ {m-1-i} g_{k-\frac12}^{i}} \cdot
	\left( \frac{v_{k+\frac12}-1}{\hat{r}_{k+\frac12}}+\frac{v_{k-\frac12}-1}{\hat{r}_{k-\frac12}} - \frac{2(g_kg_{k+\frac12}^m-1)}{r_k}
	+\dfrac{r_k-\hat{r}_{k+\frac12}}{r_k\hat{r}_{k+\frac12}}
	+\dfrac{r_k-\hat{r}_{k-\frac12}}{r_k\hat{r}_{k-\frac12}}
	\right),
\end{align}
which is obtained through the preliminary estimates \eqref{p_jishu_chafen}-\eqref{v_L_2_chafen}, and Lemma~\ref{LemmaA2_L_2L_infty_chafen}.
%

%
%
%
%
\item We establish an estimate for the $p$-series \eqref{p_jishu_chafen}:
\begin{equation*}
	\sum_{x_k \ge \mu} \dfrac{h}{r_k^d} \le C_2,
	\quad \forall d > n ,\,\forall \mu> 0 ,\,  \forall 0\le t\le T.
\end{equation*}
This is useful for estimating \eqref{g_de_L_2_chafen}.
\item We formulate Lemma~\ref{LemmaA2_L_2L_infty_chafen}:
\begin{equation*}
	\xi^p\ze^q-1\in L^2\cap L^\infty,\quad p,q\in \N,
\end{equation*}
when $\xi-1,\,\ze-1\in L^2\cap L^\infty$. This implies
\begin{equation*}
	g_k g_{k+\frac12}^m -1\in L^2,
\end{equation*}
 whenever $g_k-1,\,g_{k+\frac12}-1\in L^2\cap L^\infty$ holds.
\end{itemize}
\item \textbf{The proof of the weak form of $\F$ \eqref{Fmathbb_weak_oula}.}

The weak identities \eqref{F_weak_lagelangri} and \eqref{g_weak_lagelangri} are proved in Lagrangian coordinates; \eqref{F_weak_qiuduichen} and \eqref{g_weak_qiuduichen} are proved for the spherically symmetric exterior problem in Eulerian coordinates; and \eqref{F_weak_Qiuduichen} and \eqref{g_weak_Qiuduichen} are proved for the spherically symmetric Cauchy problem in Eulerian coordinates. These are the counterparts of \eqref{Fmathbb_weak_oula} for the respective systems under consideration. To establish \eqref{Fmathbb_weak_oula} from \eqref{F_weak_Qiuduichen} and \eqref{g_weak_Qiuduichen}, and in doing so, we design a new spherically symmetric test function
\begin{equation*}
	\ze(r,t)=\int_{|y|=1} y_i y_j \vfi(ry,t)\,dS_y,\quad i,\,j\in \{1,2,\cdots,n\}.
\end{equation*}

%
%

%
%
\item \textbf{The construction of the approximate solution of $g$.}

Compared with the approximate system constructed in \cite{H_1992_nnvw}, we observe a difficulty: whether we define $g^h(x_k,t) = g_k(t)$, or $g^h(x_j,t) = g_j(t)$, or both, the estimates for $g$ in the discrete system cannot be transferred to $g^h$. To circumvent this obstacle, we define two approximate solutions $g^h(x,t)$ and $\tilde{g}^h(x,t)$, which assume the values $g_k(t)$ at $x_k$ and $g_j(t)$ at $x_j$, respectively. We establish the estimate
\begin{equation*}
	|g^h - \tilde{g}^h| \le Ch,
\end{equation*}
and show that both $g^h$ and $\tilde{g}^h$ converge to the same continuous limit $g$ as $h \to 0$, thereby enabling the passage to the continuum estimate for $g$.

%
%

%
%
\item \textbf{The jump discontinuities of the unknown functions}

It is shown that the discontinuities in $v$ and $F$ remain present for all times and propagate along the particle paths. In fact, the estimates
\begin{equation}\tag{3.36}
	[\ln v(y_i,t)] = [\ln v_{0}(y_i)] \exp{\left( -\vep ^{-1} \int_{0}^{t} \al_i (s) \,ds\right) }
\end{equation}
and
\begin{equation}\tag{3.37}
[\ln F(y_i,t)] = [\ln F_{0}(y_i)] \exp{\left( -\vep ^{-1} \int_{0}^{t} \al_i (s) \,ds\right) }
\end{equation}
 allow us to describe the propagation of discontinuities.
\end{enumerate}

\subsection{Simplified models}

We now outline the main ideas of the analysis, focusing on the most significant and instructive aspects. The discussion will be somewhat informal; rigorous proofs can be found in the subsequent sections, where the theorems stated above are established. To begin, set $r = |x|$ and take
\begin{align*}
	\rho =\rho (|x|,t),\quad\U=u(|x|,t) \dfrac{x}{r},\quad
	\F=f(|x|,t)\dfrac{xx^{\top}}{r^2}+g(|x|,t)\I_n
\end{align*}
in \eqref{equa1_oula}, then we derive the corresponding system for radially symmetric solutions
\begin{align}\label{equa2_qiuduichen}
	\begin{dcases}
		\rho_t+(\rho u)_r +\dfrac{m\rho u}{r}=0\\
		(\rho u)_t+\big( \rho u^2 +P(\rho)\big)_r+\dfrac{m\rho u^2}{r}
		-\vep \bigg(u_{rr}+m\Big(\dfrac{u}{r}\Big)_r\bigg)
		=(\rho F^2)_r+\dfrac{m\rho F^2}{r}-\dfrac{m\rho g^2}{r}\\
		F_t+uF_r=u_rF\\
		g_t+ug_r=\dfrac{u}{r}g
	\end{dcases}
\end{align}
with
\begin{align}\label{data2_qiuduichen}
	\rho (\cdot,0)=\rho_0,\quad u(\cdot ,0)=u_0,\quad
	F(\cdot,0)=F_0,\quad g(\cdot,0)=g_0.
\end{align}
Here $F=f+g$, $\vep = \mu +(\mu +\la) $ and $m=n-1$. The continuity of $\U$ at the origin is a consequence of the boundary condition
\begin{align}\label{u_0_t}
	u(0,t)=0.
\end{align}
And it then follows from \eqref{neiyun1_oula} that (See Appendix~\ref{appendix4}.)
\begin{align}\label{neiyun2_qiuduichen}
	\rho Fg^m=1,\quad \big(\rho F r^m\big)_r = m\rho g r^{m-1}.
\end{align}
In view of the singularity at $r = 0$, we formulate the problem \eqref{equa2_qiuduichen}--\eqref{data2_qiuduichen} in the exterior domain $r \ge a$, and impose boundary conditions on the sphere $r = a$
\begin{align}\label{u_a_t}
	u(a,t)=0.
\end{align}
For each $a > 0$, we have a solution $(\rho^a,\,u^a,\,F^a,\,g^a)$. We then attempt to pass to the limit as $a \to 0$ for the Cauchy problem \eqref{equa1_oula}-\eqref{data1_oula}, in order to obtain a limiting solution $(\rho,\,u,\,F,\,g)$.

There are several reasons for introducing $(F,g)$ instead of $(f,g)$: Since the off-diagonal components of the transport equation for $\F$ are identical, we substitute them back into the diagonal components and thereby reduce the transport equation for $\F$ to two scalar equations. Moreover, the following five observations indicate that it is more natural to study the $(f+g, g)$ system rather than the $(f, g)$ system.
\begin{itemize}
\item The $\F$ equation allows us to "separate" $f+g$ and $g$, achieving a certain degree of decoupling.
\item  When the problem is reduced to one dimension, $\F$ reduces to $f(|x|,t)\dfrac{xx^{\top}}{r^2}+g(|x|,t)\I_n=f+g$, and we must therefore analyze $f+g$ as well.
\item The spherically symmetric intrinsic quantities \eqref{neiyun2_qiuduichen} also provide a decoupling between $f+g$ and $g$.		
\item  From the viewpoint of initial data and the equilibrium state, if $\rho_0$ and $g_0$ satisfy $C_1^{-1} \le \rho_0, g_0 \le C_1$ and $\F_0$ tends to $\I_n$ at infinity, then we have that $C_1^{-1}\le f_0+g_0 \le C_1$ and $f_0$ tends to zero at infinity, and consequently we can only expect $|f| \le C$. The quantity $C^{-1}\le f+g \le C$ and $C^{-1}\le g \le C$, however, yield a stronger result.	
\item From $\rho \det \F = 1$, we deduce that $f+g$ is positive; however, the same does not necessarily apply to $f$.
\end{itemize}
%
Therefore we set $F=f+g$ and obtain the corresponding system for radial soluiotns.

We first examine singularities that may arise in solutions of \eqref{equa2_qiuduichen}. The analysis applies regardless of whether $a$ is positive or zero. Suppose $(\rho,u,F,g)$ is a weak solution of \eqref{equa2_qiuduichen} that is smooth off a curve $\{(r(t),t)\}$, and that $\rho$, $u$, $F$, $g$ and $u_r$ have finite limits on both sides of this curve. By applying the Rankine--Hugoniot condition to each equation in \eqref{equa2_qiuduichen}, we deduce that
\begin{align}\label{RH_1_oula}
	\dot{r}[\rho]=[\rho u],\quad
	\dot{r}[\rho u]=[P(\rho) -\vep u_r +\rho u^2 -\rho F^2]\quad
	\text{and} \quad
	\dot{r}\Big[\dfrac{\rho f}{r}\Big]=\Big[-\dfrac{\rho g u}{r}\Big],
\end{align}
where $[\cdot]$ denotes the difference between the right and left limits across the curve $\{(r(t),t)\}$. It is natural to expect, and is well supported by the one-dimensional theory \cite{H_1987_ns} (see also Hoff and Smoller \cite{H_S_1985}, Theorem 4.2), that $[\rho] \neq 0 = [u]$. Under this assumption, \eqref{RH_1_oula} becomes
\begin{align}\label{RH_2_oula}
	\dot{r}=u,\quad
	[P(\rho) - \vep u_r]=[\rho F^2] \quad
	\text{and} \quad
	[\rho F]=0.
\end{align}
The first equation asserts that $\{(r(t),t)\}$ is a particle path, so that discontinuities in $\rho$ and $u_r$ are transported along the flow. The last equation shows that $\rho F$ does not possess any discontinuities in the whole space; equivalently, $g$ is continuous. In fact, it holds that
\begin{align*}
	0=[\rho F g^m]	=(\rho F)^+ [g^m].
\end{align*}
Here $+$ refers to one side of the discontinuity curve. Thus, $[g]=0$ and $[\ln g]=0$ hold. The second equation gives the effective viscous flux required for our estimates. We obtain that
\begin{align*}
	\frac{d}{dt}[\ln\rho(r(t),t)]
	&
	=\left[\frac{\rho_r u+\rho_t}{\rho}\right]
	=-\left[u_r +\frac{mu}{r}\right]\\
	&=-[u_r]
	=\vep^{-1}[\rho F^2-P(\rho)]\\
	&=-\vep^{-1}[P(\rho)]+\vep^{-1}  (\rho F)^+[F]\\
	&=-\vep^{-1}\frac{[P(\rho)]}{[\ln \rho]}[\ln \rho]
	+\vep^{-1}(\rho F)^+ \frac{[F]}{[\ln F]}\Big(-[\ln \rho]-m[\ln g]\Big)\\
	&=-\vep^{-1}\al(t) [\ln \rho(r(t),t)],
\end{align*}
where
\begin{equation*}
	\al (t)= \frac{[P]}{[\ln \rho]} +(\rho F)^+ \frac{[F]}{[\ln F]}.
\end{equation*}
Thus,
\begin{equation}\label{rho_jump_oula}
	[\ln \rho(r(t),t)]=[\ln \rho_0(r(0))]
	\exp\left(-\vep^{-1}\int_0^t \al(s)\,ds\right).
\end{equation}
The jump condition \eqref{rho_jump_oula} gives an explicit formula for both the location and the amplitude of the discontinuity in $\rho$. It reveals that the discontinuity persists for all time and decays exponentially at rate $\varepsilon^{-1}$. An analogous description of $[u_r]$ is obtained from the second relation in \eqref{RH_2_oula}.

We show that, for piecewise smooth initial data $\rho_0$, the jump relation \eqref{rho_jump_oula} holds pointwise in the classical sense. In the general setting where $\rho_0 - \tilde{\rho} \in L^2 \cap BV$, the content of the jump condition \eqref{RH_2_oula} is that $P(\rho)-\varepsilon u_r-\rho F^2$ is H\"{o}lder continuous for every $t > 0$.
%
%

The preceding discussion already illustrates the central role of particle trajectories in the analysis. With this in mind, we now introduce Lagrangian coordinates for the radial system \eqref{equa2_qiuduichen}. To this end, fix $a > 0$ and define
\begin{align*}
	x(r,t)=\int_a^r \rho(r,t) r^m \,dr
	\quad \text{and} \quad s(r,t)=t.
\end{align*}
Here and in what follows, this coordinate is to be distinguished from the Eulerian coordinate $x$. We then define
\begin{align*}
	&v(x,s)=\rho \big(r(x,t),t\big) ^{-1},\,
	&&u(x,s)=u \big(r(x,t),t\big),\\
	&F(x,s)=F \big(r(x,t),t\big),\,
	&&g(x,s)=g \big(r(x,t),t\big).
\end{align*}
The Jacobian of the transformation is therefore
\begin{align*}
	\frac{\partial (x,s)}{\partial (r,t)} =
	\begin{bmatrix}
		\rho r^m & -\rho u r^m \\
		0 & 1
	\end{bmatrix},
\end{align*}
and the system \eqref{equa2_qiuduichen}, \eqref{data2_qiuduichen}, and \eqref{u_a_t} takes the form

\begin{align}
	\begin{dcases}\label{equa3_lagelangri}
		&v_t - (r^m u)_x = 0, \\
		&r^{-m} u_t + p(v)_x - \varepsilon \left( \frac{(r^m u)_x}{v} \right)_x =r^{-m} \left( \dfrac{F^2 r^m}{v} \right)_x -r^{-m}\dfrac{mg^2}{r},  \\
		&F_t=u_x \dfrac{r^m}{v} F,\\
		&g_t=\dfrac{u}{r}g,\quad x > 0,\, t > 0,\\
		&r(x,t)^n = a^n + n \int_0^x v(x,t)\,dx, \\
		&(v, u,F,g)(\cdot, 0) = (v_0, u_0,F_0,g_0), \\
		&u(0, t) = 0,
	\end{dcases}
\end{align}
for the unknowns $v$, $u$, $F$, $g$ and $r$, which depend on $x$ and $t$. It then follows from \eqref{neiyun2_qiuduichen} that
\begin{align}\label{neiyun3_lagelangri}
	\frac{F g^m}{v}=1,\quad
	\left( \frac{F r^m}{v}\right)_x=\frac{m g}{r}.
\end{align}
Proposition~\ref{theorem3_1_lagelangri} below provides a complete existence and regularity theory for \eqref{equa3_lagelangri}. In Proposition~\ref{theorem4_1_qiuduichen}, we transform these results back to Eulerian coordinates, thus obtaining a complete existence and regularity theory for \eqref{equa2_qiuduichen}--\eqref{data2_qiuduichen}--\eqref{u_a_t}.

\subsection{Description of the method}

We now analyze the scheme \eqref{equa4_chafen} in greater detail.
\begin{itemize}

\item Consider the density as an illustration. In defining functions in the difference system, a natural approach would be to set $v_j(t) = v(x_j,t)$. Here, let $h$ be an increment in $x$, and set $x_k=kh$ for $k=0,1,2,\cdots,$ and $x_j=jh$ for $j=\frac12,\frac32,\cdots$. However, in practice, if we also define $v_k(t) = v(x_k,t)$, the $L^\infty$ estimate for $v_j$ does not automatically transfer to $v_k$, because $v_j$ and $v_k$ are independent functions in the difference system. Hence the definition of these functions cannot be made arbitrarily; the fact that we are able to construct the required difference system is therefore quite nontrivial.
\item Although the unknown functions cannot be defined arbitrarily, we made numerous attempts in order to identify the correct form of \eqref{equa4_chafen}. For instance, we initially attempted to decompose the elastic term in the momentum equation into
\begin{equation*}
	\left( \dfrac{F^2 r^m}{v} \right)_x -\dfrac{mg^2}{r}
	=\left( \frac{F^2}{v}\right)_x r^m+\frac{F^2}{v}\frac{mv}{r}-\frac{mg^2}{r}
	=\left( \frac{F^2}{v}\right)_x r^m+\frac{m(F^2-g^2)}{r},
\end{equation*}
and then introduced a difference system; however, this approach introduces the unknown function $F_k$. Alternatively, we may modify the equation governing $F$:
\begin{equation*}
	u_x\frac{r^m}{v}F=\frac{(r^m u)_x F}{v}-\frac{m F u}{r},
\end{equation*}
and then formulate a difference system. This, however, introduces the new unknown $u_j$. The introduction of such additional unknowns is not desirable, because after $u_k$ and $F_j$ are chosen in the difference system, it is impossible to obtain estimates for $F_k$ or $u_j$. Furthermore, the constructed difference system must still accommodate the basic energy estimate.
\item The fundamental difficulty in choosing the unknown functions for the difference system lies in the lack of synchronization between the Sobolev estimates for $v_j$ and $v_k$: an $L^\infty$ bound on one does not transfer to the other. This observation suggests that we should look for functions for which such estimates can be shared between the spatial grid points $x_k$ and $x_j$. This is exactly the reason we introduce both $r_k(t)$ and $r_j(t)$. In the transition from \eqref{equa3_lagelangri} to \eqref{equa4_chafen}, we inevitably need a function defined at both $x_k$ and $x_j$. The choice of $r_j(t)$ is natural because $r$ is monotone in $x$, with $\frac{\partial r}{\partial x} = \frac{r^m}{v} > 0$, which readily yields the ordering $r_{j-\frac12} < r_j < r_{j+\frac12}$. Additional relations are provided in Lemma~\ref{lemma2_3_hat_rj_rk_rj}.
\end{itemize}

While Propositions~\ref{theorem3_1_lagelangri} and \ref{theorem4_1_qiuduichen} are of some interest in their own right, their primary purpose here is to enable the passage to the limit $a \to 0$ in the Cauchy problem \eqref{equa2_qiuduichen}--\eqref{data2_qiuduichen}. To this end, we focus in these propositions on deriving estimates that are uniform with respect to $a$. The basic energy estimate is the first and most important of these:
\begin{equation}\label{U1_eq_energy_balance}
	\int_{a}^{\infty} \left[ \frac{1}{2} \rho u^2 + \rho G(\rho) +\frac12\rho (F-1)^2
	+ \frac{m}{2}\rho (g-1)^2\right] (r,t) r^m \,dr
	+ \varepsilon \int_{0}^{t} \int_{a}^{\infty} \left( u_r^2 + \frac{m u^2}{r^2} \right) r^m \,drdt \le C_0,
\end{equation}
where $G$ is the potential energy density, defined by
\begin{equation*}
	G(\rho) = \int_{\tilde{\rho}}^{\rho} \frac{P(s) - P(\tilde{\rho})}{s^2} \,ds.
\end{equation*}
It follows from \eqref{U1_eq_energy_balance} that the total energy at time $t$, together with the cumulative energy loss due to viscous dissipation up to time $t$, is bounded by the initial total energy. Combining Jensen's inequality with the estimates for $\rho G(\rho)$ above and applying them to the fourth equation in \eqref{equa3_lagelangri}, one can prove that there exist a constant $C$ and a smooth increasing function $f$ (with $f(0)=0$ and $f(\infty)=\infty$) such that
\begin{equation}\label{U1_eq_estimate_r_1}
	a^n + f(x) \le r(x,t)^n \le C(C_0 + x).
\end{equation}
Since $C$ and $f$ are independent of $a$, upon passing to the formal limit $a \to 0$, the solutions of the Cauchy problem satisfy the following estimates:
\begin{equation}\label{U1_eq_estimate_r_2}
	f(x) \le r(x,t)^n \le C(C_0 + x).
\end{equation}
This simple inequality has several important and interesting consequences. First, the entire trajectory of any fixed fluid particle (corresponding to $x > 0$) is contained in a compact set away from the origin, being always confined between two concentric spheres of positive radii. Second, for each fixed $t$, it follows from \eqref{U1_eq_estimate_r_2} that the homeomorphism $x \mapsto r(x,t)$ satisfies $x \to \infty$ if and only if $r \to \infty$, and that $r \to 0$ whenever $x \to 0$. However, the converse implication $r \to 0$ as $x \to 0$ does not follow from \eqref{U1_eq_estimate_r_2}. Consequently, \eqref{U1_eq_estimate_r_2} does not rule out the possibility that a ball of positive radius contains no fluid particle (i.e., $x=0$). This provides the first indication that solutions of \eqref{equa1_oula} may exhibit vacuum formation in the absence of smallness conditions. This issue will be taken up in Section 5, where we use the structure of viscoelastic fluids to rule out the occurrence of vacuum formation.

Even though \eqref{U1_eq_energy_balance} gives an $a$-independent estimate for the solutions $(\rho^a, u^a, F^a)$ to the exterior problem \eqref{equa2_qiuduichen}--\eqref{data2_qiuduichen}--\eqref{u_a_t}, this single estimate is not sufficient to ensure the existence of a subsequence converging in a suitably strong topology. Consequently, we need further bounds on $(\rho^a, u^a, F^a,g^a)$ that do not depend on $a$. To present these bounds, we introduce a new notation for the particle trajectories, which differs from the one used in the Lagrangian system \eqref{equa3_lagelangri}. Accordingly, for any $\mu > 0$, we define the particle trajectory $r_\mu^a(t)$ corresponding to the solution $(\rho^a, u^a, F^a)$ by
\begin{equation}\label{U1_r_mu_a_t_def}
	\int_a^{r_\mu^a(t)} \rho^a(r, t) r^m \,dr = \mu.
\end{equation}
Hence, at any time $t$, the total mass lying between the spheres of radius $a$ and radius $r_\mu^a(t)$ equals $\mu$. By \eqref{U1_r_mu_a_t_def} and the first equation in \eqref{equa2_qiuduichen}, we deduce that
\begin{equation}\label{U1_r_mu_a_t_prop}
	\frac{\partial}{\partial \mu} \left[ r_\mu^a(t) \right]^n = n \rho^a(r_\mu^a(t), t)^{-1}, \quad
	\frac{\partial}{\partial t} r_\mu^a(t) = u^a(r_\mu^a(t), t).
\end{equation}
In Proposition~\ref{theorem4_1_qiuduichen}, we collect various technical properties of the solutions $(\rho^a, u^a, F^a,g^a)$ in terms of the particle trajectories $r_\mu^a$. For the purpose of this introduction, we highlight only a few. Given $\mu > 0$ and $T > 0$, we establish the existence of a constant $C_2 = C_2(\mu, T, C_0, C_1)$, independent of $a$, satisfying
\begin{equation}\label{U1_rho_a_prop_1}
	\rho^a(r, t),\,F^a(r, t),\, g^a(r,t) \le C_2, \quad r \ge r_\mu^a(t),\ 0 \le t \le T,
\end{equation}
\begin{equation}\label{U1_rho_a_prop_2}
	|u^a(r,t)|\le C_2 t^{-\frac14}, \quad r \ge r_\mu^a(t),\ 0 < t \le T,
\end{equation}
and
\begin{align}
	\langle \rho^a \rangle \le C_2,\quad
	\langle F^a \rangle \le C_2,
\label{U1_rho_a_prop_3}\\
	\langle u^a \rangle \le C_2 \tau^{-\frac34},\quad
	\langle g^a \rangle \le C_2
\label{U1_rho_a_prop_4}.
\end{align}
Here $\langle \cdot \rangle$ denotes the H\"{o}lder modulus of continuity on the region enclosed by $t = 0$, $t = T$, the trajectory $r_\mu^a$ on the right, and the trajectories originating from the adjacent jumps of the initial density $\rho_0$. We point out that, in general, \eqref{U1_rho_a_prop_3} fails to hold when $\rho_0 \in BV$. This observation dictates the order of our analysis: we first establish the existence of solutions $(\rho^a, u^a, F^a,g^a)$ and then pass to the limit $a \to 0$. We first treat the case of piecewise smooth initial data with finitely many jumps, and then extend the results to the general case $\rho_0 \in BV$.
%
%
%

At this point, the estimates in \eqref{U1_rho_a_prop_1}--\eqref{U1_rho_a_prop_3} are uniform with respect to $a$; however, the regions on which they hold depend on $a$-dependent. We therefore first need to extract limiting particle paths as $a \to 0$. This is carried out in Lemma~\ref{Lemma5_1_rmut_Qiouduichen}, where we view $\{r_\mu^a(t)\}$ as a family of functions on $[0,\infty)^2$ in the $(\mu,t)$-plane, parameterized by $a$. Then, \eqref{U1_r_mu_a_t_prop}, \eqref{U1_rho_a_prop_3}, and \eqref{U1_rho_a_prop_4} provide the required equicontinuity, while \eqref{U1_rho_a_prop_1} and \eqref{U1_rho_a_prop_2} give uniform boundedness; however, these properties hold only on compact subsets of $(0,\infty)^2$. Thus we obtain limiting curves $r_\mu(t)$ that are locally H\"{o}lder continuous in $(\mu, t) \in (0,\infty)^2$.
A direct argument based on \eqref{U1_r_mu_a_t_prop} and \eqref{U1_eq_energy_balance} allows us to extend these curves continuously to $t = 0$. Moreover, it is only through the use of the fluid properties of the viscoelastic medium, as expressed in \eqref{neiyun1_oula}, that we can show that
\begin{equation*}
	\lim_{\mu \to 0} r_\mu(t)
	= \lim_{\mu \to 0} \lim_{a \to 0} r_\mu^a(t)
	=\lim_{a \to 0} \lim_{\mu \to 0} r_\mu^a(t).
\end{equation*}
Proposition~\ref{theorem5_1_Qiuduichen} below completes the construction of solutions $(\rho, u, F, g)$ to the system \eqref{equa2_qiuduichen}--\eqref{data2_qiuduichen} under the assumption that $\rho_0 - \tilde{\rho}$ is piecewise $H^1$ with finitely many discontinuities. Subsequently, by means of the approximation arguments in Lemma~\ref{Lemma5_4_appeoximate_Qiuduichen} and Proposition~\ref{theorem5_2_Qiuduichen}, we extend the existence and regularity theory to the more general setting where $\rho_0 - \tilde{\rho} \in L^2 \cap BV$. Finally, in Proposition~\ref{theorem5_3_Qiuduichen}, we prove that the functions
\begin{equation*}
	\rho(x, t) = \rho(|x|, t) ,\quad
	\U(x, t) = u(|x|, t) \frac{x}{|x|},\quad
	\F(x,t) =f(|x|,t)\frac{x x^{\top}}{|x|^2}+g(|x|,t)\I_n
\end{equation*}
indeed form a weak solution of the compressible viscoelastic fluid system \eqref{equa1_oula} in the sense in \eqref{rho_rhoU_rhoF_C_L_1_loc_estimate_oula}--\eqref{Fmathbb_weak_oula}.

Indeed, \eqref{neiyun2_qiuduichen} alone already yields a great deal of information. At $t = 0$, we obtain that
\begin{equation*}
	m\rho gr^{m-1}
	=\left( \Big( \frac{r}{g}\Big)^m\right)  _r
	=m\left( \frac{r}{g}\right) ^{m-1}\cdot
	\frac{g-r g_r}{g^2}.
\end{equation*}
Then
\begin{equation*}
	\left( \frac{g}{r}\right)_r
	=\frac{r g_r- g }{r^2}
	=\frac{-\rho g^{n+1}}{r^2}
	=-\rho r^m\left( \frac{g}{r}\right)^{n+1},
\end{equation*}
which is a Bernoulli equation of ${g}{r}^{-1}$. In view of $r g_0^{-1}\big|_{r=0}=0$, we obtain the solution of the above equation as
\begin{equation*}
	g_0(r)=r\left( n\int_0^r \rho_0(r) r^m\,dr \right)^{-\frac{1}{n}},
\end{equation*}
which reveals the relation between $\rho_0$ and $g_0$. Applying L'Hôpital's rule to the above expression and using \eqref{neiyun2_qiuduichen}, we obtain that
\begin{equation*}
f_0(r)\to0\quad(r\to0^+).
\end{equation*}

\subsection{Organization of the paper}

This paper is organized as follows. In Section 2, we employ the method of lines to obtain approximate solutions to the Lagrangian system \eqref{equa3_lagelangri}. This approach is particularly useful for deriving important pointwise estimates and energy bounds without encountering the delicate issue of a priori regularity. In Section 3, we pass to the limit as the discretization parameter tends to zero and prove that the limit is a solution of the Lagrangian system \eqref{equa3_lagelangri}. In Section 4, we transform these results back to Eulerian coordinates, thereby obtaining a complete existence and regularity theory for the exterior problem \eqref{equa2_qiuduichen}--\eqref{data2_qiuduichen}--\eqref{u_a_t}. Finally, Section 5 is devoted to the limit $a \to 0$, which yields solutions of the Cauchy problem \eqref{equa2_qiuduichen}--\eqref{data2_qiuduichen}. We then prove that these are weak solutions of the original system \eqref{equa1_oula}--\eqref{data1_oula} in the sense of \eqref{rho_rhoU_rhoF_C_L_1_loc_estimate_oula}--\eqref{Fmathbb_weak_oula}.
%
%
%
\section{Difference Approximations}
In this section, we construct approximate solutions to the exterior spherical Lagrangian problem \eqref{equa3_lagelangri}. These approximate solutions are generated by a semi-discrete difference scheme and are shown to satisfy a collection of pointwise bounds and energy estimates.

We take $h$ as the spatial increment and introduce the grid points $x_k = kh$ for $k = 0, 1, 2, \dots$, and $x_j = jh$ for $j = \frac12, \frac32, \dots$. Define the difference operator $\de$ by
\begin{equation*}
	\de z_l=\dfrac{z_{l+\frac12}-z_{l-\frac12}}{h},\quad
	\de z_{l\pm i}=\de (z_{\pm i})_l=\dfrac{z_{l+\frac12 \pm i}-z_{l-\frac12 \pm i}}{h},
\end{equation*}
for $i,l=k$ or $j$. Further details on this operator can be found in Appendix~\ref{appendix2}. Approximations $v_j(t), u_k(t),F_j(t), g_k(t)$ and $r_k(t)$ to $v(x_j,t), u(x_k,t), F(x_j,t), g(x_k,t)$ and $r(x_k,t)$ are then generated from the semi-discrete difference equations. To close the system below, we introduce $r_j(t)$; to facilitate the derivation of the desired estimates, we further introduce  $g_j(t)$.

\begin{align}
	\begin{cases}\label{equa4_chafen}
		\dot{v}_j=\de w_j,
		&j=\frac12,\frac32,\dots\\
		\dot{u}_k+r_k^m \de p_k -\vep r_k^m \de \left( \dfrac{\de w}{v}\right)_k
		=\de \left( \dfrac{F^2 r^m}{v}\right)_k-\dfrac{mg_k^2}{r_k},
		&k=1,2,\dots\\
		\dot{F}_j=\de u_j \left(\dfrac{r^m}{v}\right)_j F_j,
		&j=\frac12,\frac32,\dots\\
		\dot{g}_k=\dfrac{u_k}{r_k}g_k,
		&k=1,2,\dots\\
		\dot{r}_k=u_k,
		&k=1,2,\dots\\
		r_k^n=a^n + n \sum\limits_{j<k} v_j h,\\
		r_j^m=\dfrac12 \left(r_{j+\frac12}^{\ m} + r_{j-\frac12}^{\ m}\right),\\
		\dot{g}_j=\dfrac{n}{m}\dfrac
		{\sum\limits_{i=0}^{m-1} r_{j+\frac12}^{m-1-i}\ r_{j-\frac12}^{i}}
		{\sum\limits_{i=0}^{m} r_{j+\frac12}^{m-i}\ r_{j-\frac12}^{i}}
		\dfrac{u_{j+\frac12}+u_{j-\frac12}}{2} g_j,
		&j=\frac12,\frac32,\dots\\
		u_0(t)=0,
	\end{cases}
\end{align}
where $
w_k=r^m_k u_k, \dot{v}_j=\frac{d v_j}{dt},$ etc., and $m=n-1$.
We shall make crucial use of the potential energy density function $\psi$, defined by
\begin{equation}\label{potential_energy_density}
	\psi (v)=\int_{\tilde{v}}^v p(\tilde{v})-p(s) \,ds,
\end{equation}
where $p(v)=P\bigl(\frac{1}{v}\bigr)$ with a positive constant $\tilde{v}$. The requisite properties satisfied by $\psi$ are stated in the lemma below:


\begin{Lemma}\label{lemma2_1_v_p_property}
Assume that $P \in C([0,\infty)) \cap C^2((0,\infty))$, with $P(\rho) > 0$, $P'(\rho) > 0$, and $P''(\rho) \ge 0$ for every $\rho > 0$. Set $p(v) = P\bigl(\frac{1}{v}\bigr)$ and define $\psi(v)$ as in \eqref{potential_energy_density}. Then
	\begin{align}
		& p, p'' > 0 > p' \ \text{ on } (0,\infty), \label{lemma2_1_1}\\
		& p, \psi \to \infty \text{ as } v \to 0,\label{lemma2_1_2}\\
		& \limsup_{v \to \infty} \frac{v}{1+\psi(v)},\ \limsup_{v \to \infty} \frac{vp(v)}{1+\psi(v)} < \infty.\label{lemma2_1_3}
	\end{align}
\end{Lemma}
\begin{proof}
	We know that
	\begin{align*}
		&p(v)=P\Big(\frac{1}{v}\Big)>0,\quad
		p'(v)=\frac{d}{d\rho} P\Big(\frac{1}{v}\Big)\cdot \frac{d\rho}{dv} =-\rho^2 P'(\rho)<0,\\
		&p''(v)=\frac{d}{d\rho} \big(-\rho^2 P'(\rho)\big)\cdot \frac{d\rho}{dv}
		=2\rho^3 P'(\rho) +\rho^2 P''(\rho)>0 ,
	\end{align*}
	which proves \eqref{lemma2_1_1}.
	
	Fix $\rho_0\in(0,\infty)$ and choose $\rho > \rho_0$. Applying the Newton--Leibniz formula yields
	\begin{align*}
		P(\rho)-P(\rho_0)\ge P'(\rho_0)(\rho-\rho_0).
	\end{align*}
	Letting $\rho \to \infty$, we obtain
	\begin{align*}
		\lim_{v\to0} p(v)=\lim_{\rho\to\infty}P(\rho)=\infty.
	\end{align*}
	To establish the remaining part of \eqref{lemma2_1_2}, we have from Lemma~\ref{Lemma_for2_1_chafen} that
	\begin{align*}
		&p(s)-p(\tilde{v}) \text{ is monotone decreasing on } (0, \tilde{v}),\\
		&\lim_{v\to0} p(v)-p(\tilde{v})=\infty,\quad
		\lim_{v\to0^+}v(p(v)-p(\tilde{v}))=\lim_{\rho\to\infty} P'(\rho)\neq0,
	\end{align*}
	from which we deduce that the improper integral $\int_0^{\tilde{v}} p(s)-p(\tilde{v})\,ds$ diverges. This proves \eqref{lemma2_1_2}.
	
To prove \eqref{lemma2_1_3}, when $v>\tilde{v}$, it follows that $\psi'(v)=p(\tilde{v})-p(v)>0,\, \psi''(v)=-p'(v)>0$, then we have
	\begin{equation*}
		\psi(v)-\psi(\tilde{v})=\int_{\tilde{v}}^{v}\psi'(s)\,ds\ge
		\psi'(\tilde{v})(v-\tilde{v}).
	\end{equation*}
Letting $v\to\infty$, we obtain $\psi\to\infty$. Then we compute
	\begin{equation*}
		\lim_{v\to\infty}\frac{v}{1+\psi(v)}
		=\lim_{v\to\infty}\frac{1}{p(\tilde{v})-p(v)}
		=\lim_{\rho\to0}\frac{1}{P(\tilde{\rho})-P(\rho)}
		<\infty,
	\end{equation*}
	which proves the first term of \eqref{lemma2_1_3}. On the other hand, we have
	\begin{align*}
		\limsup_{v\to\infty} \frac{vp(v)}{1+\psi(v)}
		=\lim_{\rho\to0}-\frac{P(\rho)}{P(\rho)-P(\tilde{\rho})}
		+\lim_{\rho\to0} \frac{1}{P(\rho)-P(\tilde{\rho})} \cdot
		\limsup_{\rho\to0}\rho P'(\rho).
	\end{align*}
	Next, it remains to prove $\limsup_{\rho\to0} \rho P'(\rho)<\infty$. It follows from \eqref{lemma2_1_1} that
	\begin{equation*}
		0\le \rho P'(\rho) \le P(2\rho)-P(\rho).
	\end{equation*}
	Taking $\rho\to0$, we obtain
	\begin{equation*}
		\limsup_{\rho\to0} \rho P'(\rho)=\lim_{\rho\to0}\rho P'(\rho)=0,
	\end{equation*}
	which implies
	\begin{equation*}
		\limsup_{v\to\infty} \frac{vp(v)}{1+\psi(v)}=-\frac{P(0)}{P(0)-P(\tilde{v})}<\infty.
	\end{equation*}
	This proves \eqref{lemma2_1_3} and completes  the proof of Lemma~\ref{lemma2_1_v_p_property}.
\end{proof}
Observe that in the special case when $P(\rho)=\rho^\ga,\ga>1$ and $\tilde{v}=1,p(v)=\frac{1}{v}$ and
\begin{equation*}
	\psi(v)
	=v+\frac{v^{-\ga+1}}{\ga-1}-\frac{\ga}{\ga-1}.
\end{equation*}
Consequently, \eqref{lemma2_1_1}-\eqref{lemma2_1_3} follow immediately.

We state the following proposition, which encapsulates the principal results of this section.
\begin{Proposition}\label{theorem2_2_chafen}
	Let $P$, $p$, $\psi$ be as in Lemma~\ref{lemma2_1_v_p_property},
	and let the initial data $\{u_k(0),v_j(0),F_j(0),g_k(0)\}$ for the scheme~\eqref{equa4_chafen} be given. Define
	\begin{gather}
		r_k^n(0) = a^n + n \sum_{j<k} v_j(0) h, \quad
		r_j^m(0) = \dfrac12 \left(r_{j+\frac12}^{ m}(0) + r_{j-\frac12}^{ m}(0)\right),
		\label{rk0rj0_def_chafen}\\
		F_j(0) g_j(0)^m =v_j(0).
		\label{Fj0gj0vj0_chafen}
	\end{gather}
	Assume that there exist constants $C_0$ and $C_1$ such that
	\begin{gather}
		\dfrac{1}{2} \sum_{k=0}^{\infty} u_k^2(0) h
		+ \sum_{j=\frac12}^{\infty} \psi\big(v_j(0)\big) h
		+\dfrac{1}{2} \sum_{j=\frac12}^{\infty} \big(F_j(0)-1\big)^2 h
		+\frac{m}{2}\sum_{k=0}^\infty (g_k(0)-1)^2 h
		\le C_0,
		\label{basic_energy_estimate_t_0_chafen}\\
		C_1^{-1}\le v_j(0),\,g_k(0),\,g_j(0) \le C_1, \quad \forall j\in \N+\frac12,
		\label{vj0gk0gj0_L_infty_chafen}\\
		\de \left( \dfrac{F r^m}{v}\right) _k=\dfrac{m g_k}{r_k},\quad \forall k\in\N,
		\label{neiyun1_chafen}\\
		\sum_{k\neq k_i} \de v_k(0)^2 r_k^{2m}(0) h \le C_1,
		\label{vj0_de_L2_chafen}\\
		\big|r_j^n(0) \de g_j(0)\big|\le C(C_1),
		\label{gj0_de_L_infty_chafen}
	\end{gather}
	where $0 < x_{k_1} < \dots < x_{k_N}$ denote the distinguished grid points where discontinuities are prescribed, and
	\begin{align}
		\sum_{i=1}^N \big| [v_{k_i} (0)]\big| \le C_1,
	\end{align}
	where $[v_{k_i}]$ denotes the jump $v_{k_i + \frac{1}{2}}-v_{k_i - \frac{1}{2}}$. Then the scheme~\eqref{equa4_chafen} admits a global solution $\{u_k,v_j,F_j, g_k, r_k, r_j ,g_j\}$ with components in $C([0,\infty)) \cap C^1((0,\infty))$. The solution satisfies
	\begin{gather}
		\sum_{k=0}^{\infty}
		\left( \dfrac{1}{2} u_k^2(t) +
		\dfrac{m}{2} (g_k(t)-1)^2\right) h
		+ \sum_{j=\frac12}^{\infty}
		\left( \psi\big(v_j(t)\big) + \dfrac{1}{2} \big(F_j(t)-1\big)^2 \right)  h
		+\int_{0}^{t} \sum_{j=\frac12}^{\infty}
		\vep \dfrac{\de w_j ^2}{v_j} h \,dt\le C_0,
		\label{basic_energy_estimate_t_t_chafen}\\
		\dfrac{F_j(t) g_j^m(t)}{v_j(t)}=1,
		\label{neiyun2_chafen}\\
		a^n + n x_k \psi ^{-1} \left( \dfrac{C_0}{x_k}\right)
		\le r_k(t)^n \le a^n + C(C_0 + x_k),
		\label{a_r_a_chafen}
	\end{gather}
	where $C$ is a global constant depending solely on $\varepsilon$, $p$, $\tilde{v}$, and $n$, and $\psi^{-1}$ denotes the inverse of the restriction of $\psi$ to $[0, \tilde{v}]$. The graphs of $\psi(v)$ and $\psi^{-1}$ are shown in the following two figures.
	%
	%
	
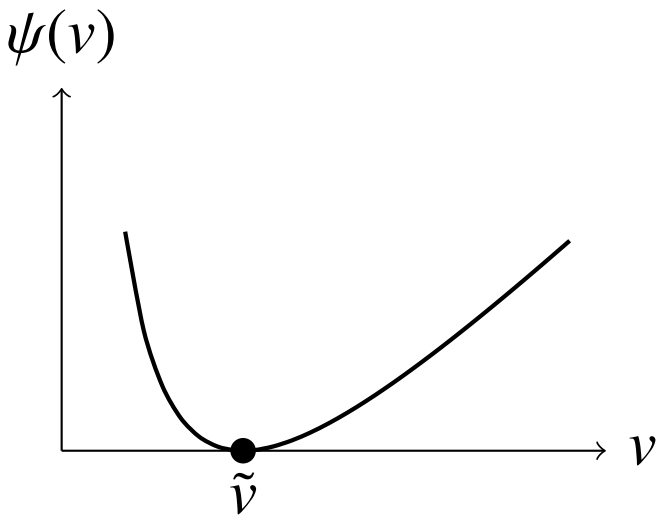
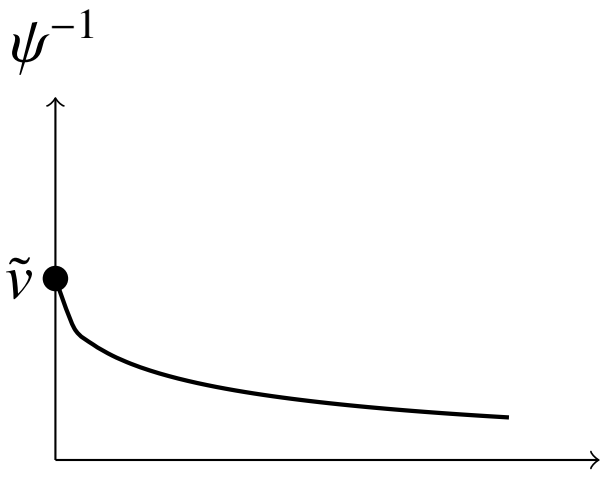
\begin{figure}[H]
		\centering
		\begin{subfigure}[c]{0.45\textwidth}   
			\centering
			\begin{tikzpicture}[scale=1.2]
				\draw[->] (0,0) -- (3,0) node[right] {$v$};
				\draw[->] (0,0) -- (0,2) node[above] {$\psi(v)$};
				\draw[domain=0.35:2.8, smooth, thick] plot (\x, {\x + 1/\x - 2});
				\fill (1,0) circle (2pt);
				\node[below] at (1,0) {$\tilde{v}$};
			\end{tikzpicture}
		\end{subfigure}
		\hfill
		\begin{subfigure}[c]{0.45\textwidth}   
			\centering
			\begin{tikzpicture}[scale=1.2]
				\draw[->] (0,0) -- (3,0) node[right] {};
				\draw[->] (0,0) -- (0,2) node[above] {$\psi^{-1}$};
				\draw[domain=0:2.5, smooth, thick] plot (\x, {(\x + 2 - sqrt(\x^2 + 4*\x))/2});
				\fill (0,1) circle (2pt);
				\node[left] at (0,1) {$\tilde{v}$};
			\end{tikzpicture}
		\end{subfigure}
	\end{figure}

	In addition, given $T>0$ and $\mu>0$, there exists a constant $C_2 = C_2(\mu, T, C_0, C_1)$ that is independent of $a$, $h$, $\{x_{k_i}\}$, and $N$, as well as a constant $C_3 = C_3(a, T, C_0, C_1)$ independent of $\mu$, $h$, $\{x_{k_i}\}$, and $N$, such that:
	\begin{gather}
		C_2^{-1} \le v_j(t) \le C_2 ,\quad \forall x_j \ge \mu ,\forall 0\le t\le T;
		\label{v_L_infty_chafen}\\
		C_2^{-1} \le F_j(t) \le C_2 ,\quad \forall x_j \ge \mu ,\forall 0\le t\le T;
		\label{F_L_infty_chafen}\\
		C_2^{-1} \le g_k(t) \le C_2 ,\quad \forall x_k \ge \mu ,\forall 0\le t\le T;
		\label{gk_L_infty_chafen}\\
		C_2^{-1} \le g_j(t) \le C_2 ,\quad \forall x_j \ge \mu ,\forall 0\le t\le T;
		\label{gj_L_infty_chafen}\\
		\big|\de g_j (t) \big| r_j (t)^n \le C_2,\quad \forall x_j \ge \mu ,\forall 0\le t\le T;
		\label{gj_de_L_infty_chafen}\\
		\big|\de g_k (t)\big| r_k (t)^n \le C_2,\quad \forall x_k \ge \mu ,\forall 0\le t\le T;
		\label{gk_de_L_infty_chafen}\\
		\sum_{x_k \ge \mu} \dfrac{h}{r_k^d} \le C_2,\quad \forall d > n ,\forall 0\le t\le T;
		\label{p_jishu_chafen}\\
		\sum_{x_j \ge \mu} \left(g_j(t)-1 \right)^2 h \le C_2,\quad  \forall 0\le t\le T;
		\label{gj_L_2_chafen}\\
		\sum_{x_j \ge \mu} \left(v_j(t)-1 \right)^2 h \le C_2,\quad \forall 0\le t\le T;
		\label{v_L_2_chafen}\\
		\sum_{x_k \ge \mu}^{k \neq k_i} \de v_k(t)^2 r_k(t)^{2m} h \le C_2,\quad  \forall 0\le t\le T;
		\label{v_de_L_2_chafen}\\
		\sum_{x_k \ge \mu}^{k \neq k_i} \de F_k(t)^2 r_k(t)^{2m} h \le C_2,\quad  \forall 0\le t\le T;
		\label{F_de_L_2_chafen}\\
		\sum_{x_k \ge \mu}^{k \neq k_i} \de g_k(t)^2 r_k(t)^{2m} h \le C_2,\quad  \forall 0\le t\le T;
		\label{g_de_L_2_chafen}\\
		\int_{0}^{t} \sum_{x_k \ge \mu} \dfrac{t \dot{w}_k^2}{r_k^{2m}} h \,dt
		+\sup_{ 0\le t\le T} t \sum_{x_j \ge \mu} \de w_j(t)^2 h \le C_2(1+C_3 h);
		\label{shijiannengliangguji1_chafen}\\
		\int_{0}^{t} \sum_{x_j \ge \mu} \dfrac{t^2 \de \dot{w}_j^2}{v_j} h \,dt
		+\sup_{ 0\le t\le T} t^2 \sum_{x_k \ge \mu} \dfrac{\dot{w}_k(t)^2 h}{r_k(t)^{2m}} \le C_2(1+C_3 h^{\frac12});
		\label{shijiannengliangguji2_chafen}\\
		\big| u_k(t) \big| \le C_2\left( 1+C_3 h^{\frac12} \right) t^{-\frac14},\quad  \forall x_k \ge \mu ,\forall 0< t\le T;
		\label{u_decay_chafen}\\
		\big| \de w_j(t) \big| \le C_2\left( 1+C_3 h^{\frac14} \right) t^{-\frac34},\quad  \forall x_j \ge \mu ,\forall 0< t\le T;
		\label{u_de_decay_chafen}\\
		\left| [\ln v_{k_i}(t)] -[\ln v_{k_i}(0)] e^{-\int_{0}^{t} \vep ^{-1} \al_i (s) \,ds} \right| \le C_2 h^{\frac12},\quad  \forall x_{k_i} \ge \mu ,\forall 0\le t\le T;
		\label{v_jump_chafen}\\
		\left| [\ln F_{k_i}(t)] -[\ln F_{k_i}(0)] e^{-\int_{0}^{t} \vep ^{-1} \al_i (s) \,ds} \right| \le C_2 h^{\frac12},\quad  \forall x_{k_i} \ge \mu ,\forall 0\le t\le T,
		\label{F_jump_chafen}
	\end{gather}	
	where
	\begin{align*}
		\al _i(t)= -\dfrac{[p(v)]_{k_i}}{[\ln v]_{k_i}}
		+r_{k_i}^{-m} \left( \dfrac{Fr^m}{v}\right)_{k_i+\frac12} \cdot \dfrac{[F]_{k_i}}{[\ln F]_{k_i}} \in [C_2^{-1}, C_2].
	\end{align*}
	Finally, the bounds \eqref{v_L_infty_chafen}-\eqref{F_jump_chafen} remain valid for $\mu = 0$, with $C_2$ replaced by $C_3$ throughout.
\end{Proposition}
%
%
\begin{proof}[Proof of Proposition~\ref{theorem2_2_chafen}]
	We first consider the form of equation~\eqref{equa4_chafen} on the finite spatial interval $[0, x_K]$, where the unknowns are $v_{\frac12}^K, \dots, v_{K-\frac12}^K$, $u_0^K, \dots, u_K^K$, $F_{\frac12}^K, \dots, F_{K-\frac12}^K$ and $g_{\frac12}^K, \dots, g_{K-\frac12}^K$, supplemented with the boundary condition $u_K^K(0)=0$. This finite system of ODEs thus admits a local solution, defined up to some positive time which may depend on $K$ and $h$. Define
	\begin{align*}
		E^K(t)&= \sum_{k=0}^{K}
		\left( \dfrac{1}{2} u_k^K(t)^2 +
		\dfrac{m}{2} \big(g_k^K(t)-1\big)^2\right) h
		+ \sum_{0<j<K}
		\left( \psi\big(v_j^K(t)\big) + \dfrac{1}{2} \big(F_j^K(t)-1\big)^2 \right)  h\\
		&\quad +\int_{0}^{t} \sum_{0<j<K}
		\vep \dfrac{ (\de w_j^K) ^2}{v_j^K} h \,dt.
	\end{align*}
	Scheme~\eqref{equa4_chafen} implies that $E^K(t) = E^K(0)$ as long as $v_j^K(t) > 0$ for all $j$. This in turn yields
	\begin{align}\label{C_0_h_jie1}
		\big| u_k^K(t) \big|,\,v_j^K(t)\, \left( v_j^K(t) \right)^{-1},\,
		\big| F_j^K(t) \big|,\,	\big| g_k^K(t) \big|
		\le C(C_0,h),
	\end{align}
	which shows that
	\begin{gather}
		a^n \le \left( r_k^K(t) \right)^n \le a^n+C(C_0,h) x_k,\quad
		a^n \le \left( r_j^K(t) \right)^n \le a^n+C(C_0,h) x_{j+\frac12};
		\label{C_0_h_jie2}\\
		\big| g_j^K(t) \big| \le C(C_0,h),\quad
		r_{k+\frac12}-r_{k} \ge C(C_0,h).
		\label{C_0_h_jie3}
	\end{gather}
	The truncated solution $\{ u_k^K(t),v_j^K(t),F_j^K(t),g_k^K(t),r_k^K(t),r_j^K(t),g_j^K(t)\}$ therefore exists for all time. Moreover, the bounds \eqref{C_0_h_jie1}-\eqref{C_0_h_jie3}, together with the equation \eqref{equa4_chafen}, provide the compactness necessary to extract a convergent subsequence as $K \to \infty$. It then follows readily that the limit functions form a global solution to \eqref{equa4_chafen} in the required sense, and that \eqref{basic_energy_estimate_t_t_chafen} holds.
	
	Proof of \eqref{neiyun2_chafen}. The eighth equation in the system \eqref{equa4_chafen} shows that
	\begin{align*}
		m\dot{\left( \ln g_j\right) }
		=\dfrac{1}{v_j} \left( \de r_j^m 	\dfrac{u_{j+\frac12}+u_{j-\frac12}}{2} \right)
		=\dfrac{\de (r^m u)_j }{v_j} - \dfrac{\de u_j r^m_j F_j}{v_j}\cdot \dfrac{1}{F_j}
		=\dot{\left( \ln v_j\right) }- \dot{\left( \ln F_j\right) }.
	\end{align*}
	Integrating the above identity with respect to time from $0$ to $t$ and using 
	\eqref{Fj0gj0vj0_chafen}, we obtain
	\begin{align*}
		\frac{F_j(t) g_j^m(t)}{v_j(t)}=
		\frac{F_j(0) g_j^m(0)}{v_j(0)}=1.
	\end{align*}
	This proves \eqref{neiyun2_chafen}.

	To prove \eqref{a_r_a_chafen}, by Lemma~\ref{lemma2_1_v_p_property}, we have
	\begin{equation*}
		v \le C\bigl(1+\psi(v)\bigr),
	\end{equation*}
	for every $v > 0$, with $C$ independent of $v$. Applying this in \eqref{equa4_chafen}, and using \eqref{basic_energy_estimate_t_t_chafen}, we get
	\begin{align*}
		& r_k^n \le a^n + C\sum_{j<k} \bigl(1+\psi(v_j)\bigr)h
		\le a^n + C(C_0 + x_k).
	\end{align*}
	For the lower bound in \eqref{a_r_a_chafen}, we use convexity of $\psi$ and Jensen's inequality to obtain
	\begin{equation*}
		\psi\left(\frac{1}{x_k}\sum_{j<k} v_j h\right)
		\le \frac{1}{x_k}\sum_{j<k}\psi(v_j)h
		\le \frac{C_0}{x_k},
	\end{equation*}
	which gives
	\begin{equation}\label{a_r_a_pf1_chafen}
		\psi\left(\frac{r_k^n - a^n}{n x_k}\right) \le \frac{C_0}{x_k}.
	\end{equation}
	If
	\begin{equation*}
		\frac{r_k^n - a^n}{n x_k} \le \tilde{v},
	\end{equation*}
	then \eqref{a_r_a_pf1_chafen} yields, upon applying $\psi^{-1}$,
	\begin{equation}\label{a_r_a_pf2_chafen}
		\frac{r_k^n - a^n}{n x_k} \ge \psi^{-1}\left(\frac{C_0}{x_k}\right).
	\end{equation}
	Otherwise, \eqref{a_r_a_pf2_chafen} is immediate because $\tilde{v} \ge \psi^{-1}(s)$ for all $s$. This completes the proof of \eqref{a_r_a_chafen}.

	Proof of \eqref{v_L_infty_chafen}. We begin with the following localization result.
	\begin{Lemma}\label{vj_hat_vj_chafen}
		There exists a function $j_1: \bigl(j_0,t_0\bigr) \longmapsto j_1\bigl(j_0,t_0\bigr)$ mapping $\bigl\{\tfrac12,\tfrac32,\dots\bigr\} \times [0,\infty)$ into $\bigl\{\tfrac12,\tfrac32,\dots\bigr\}$ such that	
		\begin{align}
			x_{j_0} < x_{j_1} \le x_{j_0}+C,
			\label{lemma2_2_1}\\
			\sum_{j_0 <j < j_1} v_j(t_0) h \ge 1,
			\label{lemma2_2_2}\\
			\dfrac{\tilde{v}}{2} \le v_{j_1}(t_0) \le \dfrac{3\tilde{v}}{2},
			\label{lemma2_2_3}
		\end{align}
		where $C$ is a global constant depending only on $\vep, p ,\tilde{v},n$ and $C_0$.
	\end{Lemma}

	\begin{proof}
		Given $(j_0, t_0)$, select $\bar{j} \ge j_0 + 1$ so that
		\begin{equation}\label{vj_hat_vj_pf1_chafen}
			\sum_{j_0+1 \le j < \bar{j}} v_j h < 1
			\le \sum_{j_0+1 \le j \le \bar{j}} v_j h,
		\end{equation}
		since $v_j$ converges to $\tilde{v}$ as $j \to \infty$. (When the index set is empty, the left sum is zero.) Define
		\begin{equation*}
			j_1 = \min\left\{ j \ge \bar{j} : \frac{\tilde{v}}{2} \le v_j \le \frac{3\tilde{v}}{2} \right\},
		\end{equation*}
		so that \eqref{lemma2_2_2} and \eqref{lemma2_2_3} hold. To prove \eqref{lemma2_2_1}, we decompose
		\begin{equation}\label{vj_hat_vj_pf2_chafen}
			x_{j_1} - x_{j_0} = \sum_{j_0 < j < \bar{j}} h + \sum_{\bar{j} \le j < j_1} h + h,
		\end{equation}
		with the convention that empty sums vanish. If $\bar{j} \le j < j_1$, then $v_j \notin [\frac{\tilde{v}}{2}, \frac{3\tilde{v}}{2}]$, so $\psi(v_j) \ge C^{-1}$. Thus, by \eqref{basic_energy_estimate_t_t_chafen},
		\begin{equation*}
			\sum_{\bar{j} \le j < j_1} h
			\le C \sum_{\bar{j} \le j < j_1} \psi(v_j) h \le C C_0.
		\end{equation*}
		For the first term in \eqref{vj_hat_vj_pf2_chafen}, let $X = x_{\bar{j}} - x_{j_0} - h$ and assume $X > 0$. Jensen's inequality yields
		\begin{equation}\label{vj_hat_vj_pf3_chafen}
			\psi\left(\frac{1}{X}\sum_{j_0 < j < \bar{j}} v_j h\right)
			\le \frac{1}{X}\sum_{j_0 < j < \bar{j}} \psi(v_j) h
			\le \frac{C_0}{X}.
		\end{equation}
		If the argument of $\psi$ on the left-hand side does not exceed $\tilde{v}$, then applying $\psi^{-1}$ gives
		\begin{equation*}
			\sum_{j_0 < j < \bar{j}} v_j h \ge X \psi^{-1}\left(\frac{C_0}{X}\right).
		\end{equation*}
		Since $\psi^{-1}(\frac{C_0}{X}) \to \tilde{v}$ as $X \to \infty$, \eqref{vj_hat_vj_pf1_chafen} shows that $X$ must be bounded. Otherwise, the argument of $\psi$ in \eqref{vj_hat_vj_pf3_chafen} is greater than $\tilde{v}$, and using \eqref{vj_hat_vj_pf1_chafen} again,
		\begin{equation*}
			X \le \frac{1}{\tilde{v}}\sum_{j_0 < j < \bar{j}} v_j h < \frac{1}{\tilde{v}}.
		\end{equation*}
		Hence $X \le C$ in both cases, and \eqref{lemma2_2_1} follows.
	\end{proof}

	The construction of \eqref{equa4_chafen} relies on $\delta (r^n)_j = n v_j$. Since $\delta (r^m)_j$ often appears in the estimates, we introduce the following lemma to handle such terms.
	\begin{Lemma}\label{lemma2_3_hat_rj_rk_rj}
		For convenience in the proof, we define $\hat{r}_j(t)$:
		\begin{align}
			\hat{r}_j(t) =
			\dfrac{m}{n}\dfrac
			{\sum\limits_{i=0}^{m} r_{j+\frac12}^{m-i}(t)\ r_{j-\frac12}^{i}(t)}
			{\sum\limits_{i=0}^{m-1} r_{j+\frac12}^{m-1-i}(t)\ r_{j-\frac12}^{i}(t)},
			\label{lemma2_2_hat_rj_def}
		\end{align}
		which will be used repeatedly throughout this section. Then the quantities $\{r_k, r_j, \hat{r}_j\}$ possess the following properties:
		\begin{gather}
			r_{j-\frac12}(t) \le {r}_j(t),\, \hat{r}_j(t) \le r_{j+\frac12}(t);
			\label{rk_rj_rk_chafen}\\
			\de \left( r^m\right)_j=\dfrac{mv_j}{\hat{r}_j};		\label{rj_m_de_chafen}\\
			r_k^{-1} (t), r_j^{-1} (t) \le C(\mu), \forall x_k, x_j \ge \mu ,\forall 0\le t\le T;
			\label{rkrj_minus1_L_infty_chafen} \\
			1 \le \dfrac{r_{k+\bar{k}}(t)}{r_k(t)} \le C(C_2,\bar{k}),\quad \forall x_k \ge \mu ,\forall \bar{k} \in \N^+,\forall 0\le t\le T.
			\label{r_1_r_2_chafen}
		\end{gather}
	\end{Lemma}
	\begin{proof}
		Due to the third term of \eqref{C_0_h_jie1}, we get
		\begin{align}\label{lemma2_3_pf1}
			r_k^n=a^n+n\sum\limits_{j<k} v_j h >
			a^n+n\sum\limits _{j<k-1} v_j h =r_{k-1}^n.
		\end{align}
		Then using the definition of  $r_j(t)^m$, we obtain
		\begin{align*}
			r_{j-\frac12}^m < r_j^m < r_{j+\frac12}^m,
		\end{align*}
		which proves the first term of \eqref{rk_rj_rk_chafen}. On the other hand, we have that
		\begin{align*}
			\frac{n}{m} r_{j-\frac12}^m \le \frac{1}{m} \left( \sum_{i=0}^{m} r_{j+\frac12}^{m-i}r_{j-\frac12}^i \right).
		\end{align*}
		Thus,
		\begin{align*}
			\sum_{i=0}^{m} r_{j+\frac12}^{m-i}r_{j-\frac12}^i
			&\le  \left( \frac{1}{m} +1 \right)\sum_{i=0}^{m} r_{j+\frac12}^{m-i}r_{j-\frac12}^i -\frac{n}{m} r_{j-\frac12}^m
			= \frac{n}{m} r_{j+\frac12} \sum_{i=0}^{m-1} r_{j+\frac12}^{m-1-i}r_{j-\frac12}^i .
		\end{align*}
		This proves $\hat{r}_j\le r_{j+\frac12}$.
		Similarly, we can obtain the other side of the inequality$\ r_{j-\frac12}\le \hat{r}_j$, which proves \eqref{rk_rj_rk_chafen}. We prove \eqref{rj_m_de_chafen} as follows:
		\begin{align*}
			\de \left(r^m \right)_j
			=\frac{n}{m}\frac{r_{j+\frac12}^m-r_{j-\frac12}^m  }{r_{j+\frac12}^n-r_{j-\frac12}^n }m v_j
			=\frac{n}{m}\frac{\sum\limits_{i=0}^{m-1} r_{j+\frac12}^{m-1-i} r_{j-\frac12}^{i}  }{\sum\limits_{i=0}^{m} r_{j+\frac12}^{m-i} r_{j-\frac12}^{i}}m v_j
			=\frac{m v_j}{\hat{r}_j}.
		\end{align*}
		
		The estimate \eqref{rkrj_minus1_L_infty_chafen} can be established by employing \eqref{a_r_a_chafen} and \eqref{rk_rj_rk_chafen}. In fact, it follows from \eqref{a_r_a_chafen} that
		\begin{equation*}
			r_k^{-n}\le \frac{1}{nx_k \psi^{-1}(\frac{C_0}{x_k})}
			\le \frac{1}{n\mu \psi^{-1}(\frac{C_0}{\mu})}
			\le C_2.
		\end{equation*}
		
		From \eqref{lemma2_3_pf1}, we easily get
		\begin{align*}
			1\le \frac{r_{k+\bar{k}}}{r_k},\quad \forall \bar{k}\in\N.
		\end{align*}
		For the upper bound estimate, we also need to employ $x_{k+\bar{k}} -x_k\le C(C_0,\bar{k})$ and prove it as follows:
		\begin{align*}
			r_{k+\bar{k}}^n
			&\le a_n +C(C_0 +C(\bar{k})+x_k)\\
			&\le C(C_2, \bar{k})\left( a^n + x_k \psi^{-1}\left( \frac{C_0}{\mu}\right)  +1\right) \\
			&\le C(C_2,\bar{k})( r_k^n +1)\\
			&\le C(C_2,\bar{k})r_k^n.
		\end{align*}
		The last inequality in the above expression is obtained by the following estimate:
		\begin{equation*}
			\frac{	r_{k+\bar{k}}^n }{r_k^n}
			\le 	C(C_2,\bar{k}) \frac{ r_k^n +1 }{r_k^n}
			\le  C(C_2,\bar{k}),
		\end{equation*}
		which proves \eqref{r_1_r_2_chafen}. This completes the proof of Lemma~\ref{lemma2_3_hat_rj_rk_rj}.
	\end{proof}
	A simple computation reveals that $\de (r^m)_j \neq \tfrac{m v_j}{r_j}$, which is different from the corresponding expression in the continuum setting. This suggests that differentiation with respect to space in the difference system requires careful treatment.
	
	Next, we need the following lemma to establish the relation between $v_j$ and $F_j$.
	\begin{Lemma}\label{lemma2_4_vF_rela_chafen}
		For all $j_0 \in \frac12 + \mathbb{N}$, there exists $j_1 = j_1(j_0,t)$ such that for all $j$ with $j_0 \le j \le j_1$,
		\begin{align}
			F_{j_1} \le C_2,\quad x_{j_0} \ge \mu;
			\label{Lemma2_4_1} \\
			F_j \le C_2 v_j,\quad  x_j \ge \mu.
			\label{Lemma2_4_2}
		\end{align}
	\end{Lemma}
	\begin{proof}
		From \eqref{neiyun1_chafen}, it follows that
		\begin{align*}
			\sum\limits_{k=j+\frac12}^{j_1 -\frac12} \dfrac{m g_k}{r_k} \dfrac{h}{r_k^m}
			&=-\left( \dfrac{F r^m}{v} \right)_j \dfrac{1}{r_{j+\frac12}^m}
			-	\sum\limits_{j+1}^{j_1 -1} \left( \dfrac{F r^m}{v} \right)_j
			\de \left( \dfrac{1}{r^m} \right) _j h
			+\left( \dfrac{F r^m}{v} \right)_{j_1} \dfrac{1}{r_{{j_1}-\frac12}^m}\\
			&=-\left( \dfrac{F r^m}{v} \right)_j \dfrac{1}{r_{j+\frac12}^m}
			+\sum\limits_{j+1}^{j_1 -1} F_j
			\dfrac{m r_j^m}{\hat{r}_j r_{j+\frac12} ^m r_{j-\frac12} ^m} h
			+\left( \dfrac{F r^m}{v} \right)_{j_1} \dfrac{1}{r_{{j_1}-\frac12}^m}.
		\end{align*}
		Rearranging the terms yields
		\begin{align}\label{lemma2_4_pf1}
			\left( \dfrac{F}{v} \right)_{j_1} \dfrac{r^m_{j_1}}{r_{{j_1}-\frac12}^m}
			-\left( \dfrac{F}{v} \right)_j \dfrac{r^m_j}{r_{j+\frac12}^m}
			=\sum\limits_{k=j+\frac12}^{j_1 -\frac12} \dfrac{m g_k}{r_k^{m+1}} h
			-\sum\limits_{j+1}^{j_1 -1} F_j
			\dfrac{m r_j^m}{\hat{r}_j r_{j+\frac12} ^m r_{j-\frac12} ^m} h.
		\end{align}
		In view of \eqref{neiyun2_chafen} and \eqref{rk_rj_rk_chafen}, together with \eqref{basic_energy_estimate_t_t_chafen} and \eqref{lemma2_2_1}, we get
		\begin{align*}
			\left( \dfrac{F}{v} \right)_{j_1}
			-\left( \dfrac{F}{v} \right)_j
			\le C_2.
		\end{align*}
		Using \eqref{lemma2_1_3} and \eqref{lemma2_2_3}, combining terms and rearranging yields
		\begin{align*}
			v_j F_{j_1}\le
			C_2\left( F_j-1  +\psi(v_j)\right) +C_2.
		\end{align*}
		By virtue of \eqref{lemma2_2_2} and summing over $k$, we obtain
		\begin{align*}
			F_{j_1}(t)\le \sum\limits_{(j,j_1)} v_j F_{j_1} h
			\le C_2.
		\end{align*}
		This proves \eqref{Lemma2_4_1}. A further application of \eqref{lemma2_4_pf1} gives
		\begin{align*}
			&\left( \dfrac{F}{v} \right)_j \dfrac{r^m_j}{r_{j+\frac12}^m}
			=\left( \dfrac{F}{v} \right)_{j_1} \dfrac{r^m_{j_1}}{r_{{j_1}-\frac12}^m}
			-\sum\limits_{k=j+\frac12}^{j_1 -\frac12} \dfrac{m g_k}{r_k^{m+1}} h
			+\sum\limits_{j+1}^{j_1 -1} F_j
			\dfrac{m r_j^m}{\hat{r}_j r_{j+\frac12} ^m r_{j-\frac12} ^m} h
			\le C_2,
		\end{align*}
		which proves \eqref{Lemma2_4_2} and completes the proof of Lemma~\ref{lemma2_4_vF_rela_chafen}.
	\end{proof}
	The preceding lemma reveals the relation between $v_j$ and $F_j$. We now return to the proof of \eqref{v_L_infty_chafen}.
	Let $L=\ln v$, $L_j=\ln v_j$ and $p_j=p(v_j)$. Then, from the scheme \eqref{equa4_chafen}, we obtain
	\begin{align}
		\vep \dot{\de L_k}=r_k^{-m} \dot{u}_k +\de p_k
		+\de \left( \dfrac{F^2 r^m}{v} \right)_k r_k^{-m}
		+\dfrac{m g_k^2}{r_k^{m+1}} .
	\end{align}
	We fix indices $j_0<j_1$. For all $j$ with $j_0\le j\le j_1$, integrating in time and summing over $k$ leads to
	\begin{align*}
		\vep L_{j_1}(t) -\vep L_j(t)
		&=\vep L_{j_1}(0) -\vep L_j(0)
		+\sum_{j<k<j_1} r_k^{-m} u_k h \bigg| _0^t
		+m\int_{0}^{t} \sum_{j<k<j_1} r_k^{-m-1} u_k^2 h \,dt\\
		&\quad +\int_0^t  \left( \dfrac{F^2 r^m}{v} \right)_j \dfrac{1}{r_{j+\frac12}^m}
		-\left( \dfrac{F^2 r^m}{v} \right)_{j_1} \dfrac{1}{r_{{j_1}-\frac12}^m} \,dt
		+\int_{0}^{t} p_{j_1}(t)- p_j(t) \,dt\\
		&\quad -\int_0^t \sum\limits_{j+1}^{j_1 -1} F_j^2
		\dfrac{m r_j^m}{\hat{r}_j r_{j+\frac12} ^m r_{j-\frac12} ^m} h \,dt
		-\int_{0}^t \sum_{j<k<j_1} \dfrac{m g_k^2  h}{r_k^{m+1}} \,dt.
	\end{align*}
	We define
	\begin{align*}
		\sum_{(j,j_1)}=	\sum_{j<k<j_1},\quad
		\sum_{[j,j_1]}=	\sum_{j\le \tilde{j}\le j_1}.
	\end{align*}
	Dividing by $\varepsilon$, exponentiating and rearranging, we obtain
	\begin{align}\label{v_L_infty_pf1_chafen}
		v_j(t)^{-1} \exp \left( \vep^{-1} \int_{0}^t p_j- \frac{F^2_j r^m_j}{v_j r_{j+\frac12}^m}  \,dt \right) =\dfrac{v_{j_1}(0)}{v_j(0)} B_1(t)B_2(t)B_3(t)B_4(t)B_5(t)B_6(t),
	\end{align}
	where
	\begin{align*}
		&B_1(t)=v_{j_1}(t)^{-1} \exp\left(\vep^{-1}\int _0^t p_{j_1}(t) \,dt \right) ,\quad
		&&B_2(t)=\exp\left[  \vep^{-1} \sum_{(j,j_1)} r_k^{-m} u_k h  \bigg|_0^t  \right],\\
		&B_3(t)=\exp\left( \vep^{-1} m \int_0^t r_k^{-m-1} u_k^2 h \,dt \right) ,\quad
		&&B_4(t)=\exp\left[ \int_{0}^t \left( \dfrac{F^2 r^m}{v} \right)_{j_1} \dfrac{1}{r_{{j_1}-\frac12}^m} dt \right] ,\\
		&B_5(t)=\exp\left[-\vep^{-1} \int_{0}^t \sum\limits_{[j+1,j_1 -1]} F_j^2	\dfrac{m r_j^m}{\hat{r}_j r_{j+\frac12} ^m r_{j-\frac12} ^m} h \,dt  \right] ,\quad
		&&B_6(t)=\exp \left[ -\vep^{-1} \int _0^t \sum_{(j,j_1)} \dfrac{m g_k^2  h}{r_k^{m+1}} \,dt \right].
	\end{align*}

	\noindent Multiplying both sides of \eqref{v_L_infty_pf1_chafen} by
	$\vep^{-1} v_j \left(p_j- \dfrac{F^2_j r^m_j}{v_j r_{j+\frac12}^m} \right) $, we then obtain that, for any $j$,
	\begin{align}\label{v_L_infty_pf2_chafen}
		v_j(t)=\frac{v_j(0)+\vep^{-1}v_{j_1}(0) \displaystyle\int_0^t \left[ v_j p_j - F_j^2 \left( \dfrac{r_j}{r_{j+\frac12}} \right)^m  \right]  B_1B_2B_3B_4B_5B_6 \,dt }{v_{j_1}(0) B_1B_2B_3B_4B_5B_6}.
	\end{align}
	On the other hand, taking the reciprocal of \eqref{v_L_infty_pf1_chafen} and multiplying both sides by
	$$\varepsilon^{-1} v_j^{-1}\left(-p_j+\left( \dfrac{F^2 r^m}{v} \right)_j \dfrac{1}{r_{j+\frac12}^m} \right),$$
	we obtain
	\begin{align}\label{v_L_infty_pf3_chafen}
		v_j(t)^{-1}=\dfrac{v_{j_1}(0)+\vep^{-1} v_{j}(0)
			\displaystyle\int_0^t \left[  \left( \frac{F}{v}\right)^2_j
			\left( \dfrac{r_j}{r_{j+\frac12}} \right)^m -\left( \frac{p}{v}\right)_j \right]  B_1^{-1}B_2^{-1}B_3^{-1}B_4^{-1}B_5^{-1}B_6^{-1} \,dt }{v_{j}(0) B_1^{-1}B_2^{-1}B_3^{-1}B_4^{-1}B_5^{-1}B_6^{-1}}.
	\end{align}
	Now suppose that $\mu>0$ is given, as in the statement of Proposition~\ref{theorem2_2_chafen}. Assuming that $x_{j_0}\ge \mu$, we will show that $C_2^{-1}\le B_l(t)\le C_2,\,l=1,\cdots,6$.
	We use \eqref{lemma2_2_3} and lemma~\ref{lemma2_1_v_p_property} to obtain
	\begin{equation*}
		B_1\le \left( \dfrac{\tilde{v}}{2}\right) ^{-1}
		\exp\left[ \vep^{-1} p\Big(\dfrac{\tilde{v}}{2}\Big) \int_0^t 1 \,dt \right]
		\le C_2,\quad
		B_1\ge \left( \dfrac{3\tilde{v}}{2}\right) ^{-1} e^0 \ge C_2^{-1}.
	\end{equation*}
	%
	Then from \eqref{basic_energy_estimate_t_t_chafen}, \eqref{lemma2_2_1} and \eqref{lemma2_2_3},
	\begin{align*}
		C_2^{-1}\le B_2(t),\, B_3(t) \le C_2.
	\end{align*}
	From \eqref{basic_energy_estimate_t_t_chafen}, \eqref{lemma2_2_1}, \eqref{lemma2_2_3}, \eqref{r_1_r_2_chafen} and \eqref{Lemma2_4_1}, we get $C_2^{-1}\le B_4(t),\, B_5(t),\, B_6(t)\le C_2$. For example,
	\begin{align*}
		\left|\ln B_4(t) \right| 	
		&=\int_{0}^t \left( \dfrac{F^2}{v} \right)_{j_1} \dfrac{r^m_{j_1}}{r_{{j_1}-\frac12}^m} dt
		\le C_2 \int _0^t \,dt \le C_2,
	\end{align*}
	which yields $C_2^{-1} \le B_4(t) \le C_2$. In addition,
	\begin{align*}
		\left|\ln B_5(t) \right|
		&\le C_2 \int _0^t  \sum_{[j+1,j_1-1]} (F_j-1)^2 h +2(F_j-1)h +h\,dt\\
		&\le C_2 \int _0^t C_0+ \left( \sum_{[j+1,j_1-1]} (F_j-1)^2 h \right) ^{\frac12}\left( \sum_{[j+1,j_1-1]}  h \right) ^{\frac12}
		+\sum_{[j+1,j_1-1]}  h\,dt,
	\end{align*}
	which implies $C_2^{-1}\le B_5(t)\le C_2$. Similarly,
	\begin{align*}
		\left| \ln B_6(t) \right|
		&\le C_2 \int _0^t \sum_{(j,j_1)} (g_k-1)^2 h +2(g_k-1)h +h\,dt\\
		&\le C_2\int _0^t C_0+ \left( \sum_{(j,j_1)} (g_k-1)^2 h \right) ^{\frac12}\left(\sum_{(j,j_1)}  h \right) ^{\frac12}
		+\sum_{(j,j_1)}  h\,dt,
	\end{align*}
	which shows $C_2^{-1}\le B_6(t)\le C_2$.

	Applying these bounds, \eqref{r_1_r_2_chafen} and \eqref{Lemma2_4_2} in \eqref{v_L_infty_pf3_chafen}, we then obtain that
	\begin{align*}
		v_j(t)^{-1}
		\le C_2+C_2\int_{0}^t  \left( \frac{F}{v}\right)^2_j 	\left( \dfrac{r_j}{r_{j+\frac12}} \right)^m \,dt
		\le C_2,
		\quad j_0\le j\le j_1,0\le t\le T.
	\end{align*}
	Thus $p_j(t)\le C_2$. Then by \eqref{v_L_infty_pf2_chafen},
	\begin{align*}
		v_j(t) \le C_2+C_2 \int_0^t v_j(s) \,ds,
	\end{align*}
	which yields the desired upper bound for $v_j$. This completes the proof of \eqref{v_L_infty_chafen}.
	
	Observe that without the condition $0 < \mu \le x_{j_0}$, the bound $r_k^{-1} \le C(\mu)$ must be replaced by the following alternative estimate:
	\begin{align*}
		r_k^{-1} \le C(a),\quad k=0,1,\cdots,
	\end{align*}
	which is evident from \eqref{equa4_chafen}. All the preceding arguments remain valid, with the only modification being that $C_2$ is replaced by $C_3$ throughout.

	Prior to the proof of
	\eqref{F_L_infty_chafen} and \eqref{gk_L_infty_chafen}, we establish a basic Sobolev-type inequality $\|u_k\|_{L^\infty}$:
	\begin{Lemma}\label{u_L_infty_chafen}
		For any $\mu > 0$ and $T > 0$, there exists a constant $C_2 = C_2(\mu, T, C_0, C_1)$ such that
		\begin{gather}
			u_k(t)^2 \le C_2\left[1 + \left( \sum_{j > k} \frac{\delta w_j(t)^2}{v_j(t)} h \right)^{1/2}\right], \quad x_k \ge \mu , 0 \le t \le T,
			\label{u_L_infty_1_chafen} \\
			\int_0^T \sup_{x_k \ge \mu} |u_k(t)|^2 \,dt \leq C_2.
			\label{u_L_infty_2_chafen}
		\end{gather}
		Moreover, there exists a constant $C_3 = C_3(a, T, C_0, C_1)$ such that \eqref{u_L_infty_1_chafen} and \eqref{u_L_infty_2_chafen} are valid for $\mu = 0$ with $C_2$ replaced by $C_3$.
	\end{Lemma}
	
	\begin{proof}
		A straightforward calculation yields
		\begin{align*}
			\delta(r^m u^2)_j
			&= \delta(r^m u)_j ({u_{j+\frac12}+u_{j-\frac12}})
			-\left[ \de (r^m u)_j u_{j-\frac12} -(r^m u)_{j-\frac12} \de u_j \right]\\
			&= \delta(r^m u)_j ({u_{j+\frac12}+u_{j-\frac12}})
			-u_{j+\frac12}u_{j-\frac12} \de\left( \frac{r^m u}{u}\right)_j\\
			&= \delta(r^m u)_j ({u_{j+\frac12}+u_{j-\frac12}})
			- \frac{m v_j}{\hat{r}_j} u_{j+\frac{1}{2}}u_{j-\frac{1}{2}}.
		\end{align*}
		In the last equality above, we have used \eqref{rj_m_de_chafen}.	Fix $x_{k_0}\ge \mu$, and let $K={h}^{-1}$ and $\beta_k=(k_0+K-k)h$.
		Then
		\begin{equation}\label{u_L_infty_pf1_chafen}
			\begin{aligned}
				(r^m u^2)_{k_0} &= -\sum_{k_0<j<k_0+K} \delta(\beta r^m u^2)_j h \\
				&= \sum_{k_0<j<k_0+K} \Biggl[
				-\frac{{\be_{j+\frac12}+\be_{j-\frac12}}}{2} \de (r^m u)_j ({u_{j+\frac12}+u_{j-\frac12}})
				+\frac{\be_{j+\frac12}+\be_{j-\frac12}}{2} u_{j+\frac{1}{2}}u_{j-\frac{1}{2}}\frac{m v_j}{\hat{r}_j} \Biggr.\\
				&\quad\Biggl.
				+ \frac{{(r^m u^2)_{j+\frac12} +(r^m u^2)_{j-\frac12}}}{2}\Biggr]h.
			\end{aligned}
		\end{equation}
		The first term on the right is bounded by
		\begin{equation*}
			C_2\left(\sum_{k=0}^\infty  u_k^2 h\right)^{\frac{1}{2}}
			\left(\sum_{j=\frac12}^\infty \frac{\delta w_j^2}{v_j} h\right)^{\frac{1}{2}}
			\le C_2\left(\sum_{j=\frac12}^\infty \frac{\delta w_j^2}{v_j} h\right)^{\frac{1}{2}},
		\end{equation*}
		thanks to \eqref{basic_energy_estimate_t_t_chafen} and \eqref{v_L_infty_chafen}. We note that, by virtue of \eqref{basic_energy_estimate_t_t_chafen} and \eqref{v_L_infty_chafen}, the second term on the right-hand side of \eqref{u_L_infty_pf1_chafen} is bounded by $C_2$ in the following way:
		\begin{align*}
			\frac{1}{r_{k_0}^m}\sum _{j=\frac12}^\infty	\frac{\be_{j+\frac12}+\be_{j-\frac12}}{2} u_{j+\frac{1}{2}}u_{j-\frac{1}{2}}\frac{m v_j}{\hat{r}_j}
			&\le C_2 \sum_{j=\frac12}^\infty u_{j+\frac{1}{2}}u_{j-\frac{1}{2}} h
			\le C_2\sum_{k=0}^\infty u_k^2 h\le C_2.
		\end{align*}	
		An application of \eqref{basic_energy_estimate_t_t_chafen} and \eqref{r_1_r_2_chafen} gives the estimate for the third term. Combining these estimates yields \eqref{u_L_infty_1_chafen}. Then \eqref{u_L_infty_2_chafen} follows from \eqref{basic_energy_estimate_t_t_chafen} and \eqref{u_L_infty_1_chafen}. The final assertion of the lemma is proved in a similar manner.
	\end{proof}

	Before establishing the upper and lower bounds for $F_j$, we begin by studying $\frac{d}{d t}\hat{r}_j(t)$, which enhances our understanding of $\hat{r}_j$.
	\begin{Lemma}\label{rj_de_estimate_chafen}
		It holds that
		\begin{align*}
			\frac{n}{m} \dot{\hat{r}}_j(t)
			=\frac{\sum\limits_{i=0}^{m-1} (m-i)r_{j+\frac12}^{m+i-1} r_{j-\frac12}^{m-i-1} }{\left(\sum\limits_{i=0}^{m-1} r_{j+\frac12}^{i} r_{j-\frac12}^{m-i-1}\right)^2} u_{j+\frac12}+
			\frac{\sum\limits_{i=0}^{m-1} (m-i)r_{j+\frac12}^{m-i-1} r_{j-\frac12}^{m+i-1} }{\left(\sum\limits_{i=0}^{m-1} r_{j+\frac12}^{i} r_{j-\frac12}^{m-i-1}\right)^2} u_{j-\frac12}
			\triangleq R_1 u_{j+\frac12} +R_2 u_{j-\frac12}.
		\end{align*}
	
		Hence it follows that $C_2^{-1} \le R_1,\, R_2 \le C_2$ for all $x_j \ge \mu > 0$ and $t \in [0,T]$.
	\end{Lemma}
	\begin{proof}
		From lemma~\ref{lemma2_3_hat_rj_rk_rj} and $\dot{r}_k=u_k$, we get
		\begin{align*}
			\frac{n}{m} \dot{\hat{r}}_j(t)
			&=\frac{1}{\left(\sum\limits_{i=0}^{m-1} r_{j+\frac12}^{i} r_{j-\frac12}^{m-i-1}\right)^2}\cdot \left[
			\sum\limits_{i=0}^{m} \left( i r_{j+\frac12}^{i-1} u_{j+\frac12}r_{j-\frac12} ^{m-1} +r_{j+\frac12}^i (m-i) r_{j-\frac12}^{m-i-1} u_{j-\frac12} \right) \sum\limits  _{l=0}^{m-1}r_{j+\frac12}^{l} r_{j-\frac12}^{m-1-l}\right.\\
			&\quad \left.-\sum\limits  _{i=0}^{m}r_{j+\frac12}^{i} r_{j-\frac12}^{m-i}\cdot
			\sum\limits_{l=0}^{m-1} \left( l r_{j+\frac12}^{l-1} u_{j+\frac12}r_{j-\frac12} ^{m-l-1} +r_{j+\frac12}^l (m-1-l) r_{j-\frac12}^{m-2-l} u_{j-\frac12} \right) \right].
		\end{align*}
		Taking $R_2 u_{j-\frac12}$ as an illustrative example, its numerator can be simplified as follows.
		\begin{align*}
			&\sum_{i=0}^m r_{j+\frac{1}{2}}^i (m-i) r_{j-\frac{1}{2}}^{m-i-1} u_{j-\frac{1}{2}} \cdot \sum_{l=0}^{m-1} r_{j+\frac{1}{2}}^l u_{j-\frac{1}{2}}^{m-1-l} - \sum_{i=0}^m r_{j+\frac{1}{2}}^i r_{j-\frac{1}{2}}^{m-i} \cdot \sum_{l=0}^{m-1} r_{j+\frac{1}{2}}^l (m-1-l) r_{j-\frac{1}{2}}^{m-2-l} u_{j-\frac{1}{2}} \\
			&\quad= u_{j-\frac{1}{2}} \left[ \sum_{i=0}^m (m-i) r_{j+\frac{1}{2}}^i r_{j-\frac{1}{2}}^{m-1-i} \cdot \sum_{l=0}^{m-1} r_{j+\frac{1}{2}}^{m-1-l} r_{j-\frac{1}{2}}^l - \sum_{l=0}^m r_{j+\frac{1}{2}}^{m-l} r_{j-\frac{1}{2}}^l \cdot \sum_{i=1}^m (m-i) r_{j+\frac{1}{2}}^{i-1} r_{j-\frac{1}{2}}^{m-1-i} \right] \\
			&\quad= u_{j-\frac{1}{2}} \left[ \sum_{l=0}^{m-1} r_{j+\frac{1}{2}}^{m-1-l} r_{j-\frac{1}{2}}^l \cdot (m-0) r_{j+\frac{1}{2}}^0 r_{j-\frac{1}{2}}^{m-1} - r_{j+\frac{1}{2}}^0 r_{j-\frac{1}{2}}^m \sum_{i=1}^m (m-i) r_{j+\frac{1}{2}}^{i-1} r_{j-\frac{1}{2}}^{m-1-i} \right] \\
			&\quad= u_{j-\frac{1}{2}} \sum_{i=0}^{m-1} (m-i) r_{j+\frac{1}{2}}^{m-i-1} r_{j-\frac{1}{2}}^{m+i-1}.
		\end{align*}
		Then, an application of \eqref{rk_rj_rk_chafen} and \eqref{r_1_r_2_chafen} yields $C_2^{-1}\le R_2 \le C_2$. A similar argument applied to $R_1$ yields an analogous result. The proof of this lemma is now complete.
	\end{proof}

	Proof of \eqref{F_L_infty_chafen}. We have from the scheme
	\eqref{equa4_chafen} and \eqref{rj_m_de_chafen} that
	\begin{align*}
		\dot{\left( \ln F_j\right) }
		= \frac{1}{v_j}\left( \de w_j -\de (r^m)_j \cdot \frac{u_{j+\frac12}+u_{j-\frac12}}{2}\right)
		=\dot{\left(\ln v_j \right)} - \frac{m(u_{j+\frac12}+u_{j-\frac12})}{2\hat{r}_j}.
	\end{align*}
	Using \eqref{Fj0gj0vj0_chafen} and integrating in time, we obtain
	\begin{align}
		\ln F_j(t)=\ln v_j(t)-\int_0^t \frac{m(u_{j+\frac12}+u_{j-\frac12})}{2\hat{r}_j}\,dt-m\ln g_j(0).
		\label{F_L_infty_pf_chafen}
	\end{align}
	It will be shown that every term on the right-hand side of \eqref{F_L_infty_pf_chafen} admits the bound $C_2$. The first term follows directly from \eqref{v_L_infty_chafen}. The second term on the right-hand side is bounded by \eqref{rkrj_minus1_L_infty_chafen} and
	\begin{align*}
		C_2 \int_0^t \left| u_{j+\frac12}\right| +\left| u_{j-\frac12}\right| \,dt
		\le C_2\left( \int_0^t u_{k}^2\,dt \right)^{\frac12}
		\le C_2.
	\end{align*}
	Using \eqref{vj0gk0gj0_L_infty_chafen}, the last term is bounded by $C_1$. This proves \eqref{F_L_infty_chafen}.
	
	Proof of \eqref{gk_L_infty_chafen}. We have from the scheme
	\eqref{equa4_chafen} that
	\begin{align}\label{g_L_infty_pf1_chafen}
		\dot{(\ln g_k)} =\frac{u_k}{r_k}.
	\end{align}
	Integrating in time and taking the exponential, we obtain
	\begin{align*}
		g_k(t)=g_k(0) \exp\left(  \int_0^t \dfrac{u_k}{r_k}\,dt\right) .
	\end{align*}
	Using \eqref{rkrj_minus1_L_infty_chafen} and \eqref{u_L_infty_2_chafen}, we obtain that
	\begin{align*}
		\left| \ln g_k(t) \right|&\le C_1+ C(\mu) \int_0^t \left|  u_k\right|\ dt\\
		&\le C_1+C_2 \left( \int_0^t u_k^2\ dt\right) ^{\frac12}\left( \int_0^t 1\ dt\right) ^{\frac12} \\
		&\le C_2,
	\end{align*}
	which proves \eqref{gk_L_infty_chafen}.

	\begin{Corollary}
		We obtain from \eqref{g_L_infty_pf1_chafen} and $\dot{r}_k = u_k$ that
		\begin{align}\label{gk_rkt_rk0_chafen}
			g_k(t)=g_k(0)\frac{r_k(t)}{r_k(0)},
		\end{align}
		which shows that
		\begin{align*}
			& C_2^{-1} \le \frac{r_k(t)}{r_k(0)} \le C_2, \qquad x_k \ge \mu,\; 0 \le t \le T.
		\end{align*}
		Moreover, this implies that
		\begin{align}\label{r1_r2_L_infty_chafen}
			& C(C_2, k_1, k_2)^{-1} \le \frac{r_{k_1}(t_1)}{r_{k_2}(t_2)} \le C(C_2, k_1, k_2), \quad x_{k_1}, x_{k_2} \ge \mu,\; 0 \le t_1, t_2 \le T;\\
			& C(C_2, j, k)^{-1} \le \frac{r_{k}(t_1)}{r_{j}(t_2)} \le C(C_2, j, k), \quad x_{k}, x_{j} \ge \mu,\; 0 \le t_1, t_2 \le T.
		\end{align}
	\end{Corollary}

	Proof of \eqref{gj_L_infty_chafen}. From \eqref{neiyun2_chafen}, \eqref{v_L_infty_chafen}, and \eqref{F_L_infty_chafen}, we have
	\begin{align*}
		& C_2^{-1} \le g_j^m = \frac{v_j}{F_j} \le C_2,
	\end{align*}
	which establishes \eqref{gj_L_infty_chafen}.
	
	By applying \eqref{gk_rkt_rk0_chafen} and examining the relationship between $\frac{g_{k+1}(t)}{g_{k+1}(0)}$ and $\frac{g_k(t)}{g_k(0)}$, we obtain that
	\begin{equation}\label{gj_de_L_infty_pf1_chafen}
		\left| \de \left( \frac{g(t)}{g(0)}\right)_{j}\right|
		\le C_2 r_j^{-n} (t),\quad x_j\ge \mu, 0\le t\le T.
	\end{equation}	
	For instance, when $\frac{g_{k+1}(t)}{g_{k+1}(0)}<\frac{g_k(t)}{g_k(0)}$, we estimate
	\begin{align*}
		\frac{g_k(t)}{g_k(0)}
		-\frac{g_{k+1}(t)}{g_{k+1}(0)}
		<\dfrac{r_{k+1}(t)}{r_k(0) r_{k+1}(0)}\dfrac{r_{k+1}^n(0)-r_{k}^n(0)}{\sum\limits_{i=0}^m r_{k+1}^{m-i}(0) r_k^i (0)}
		<\dfrac{g_{k+1}(t)\cdot g_{k}(t)}{r_k(t)}\cdot \dfrac{nv_{k+\frac12}(0)h}{r_k^m(0)}
		\le C_2 r_{k+\frac12}^{-n} h.
	\end{align*}
	Similarly, when $\frac{g_{k+1}(t)}{g_{k+1}(0)}>\frac{g_k(t)}{g_k(0)}$, a comparable result follows. It then follows from \eqref{gj_de_L_infty_pf1_chafen} and $|r^n_j(0) \de g_j(0)|\le C(C_1)$ that
	\begin{align*}
		\de g_{k+\frac12}(t)r_{k+\frac12}^n(t) h
		&=g_k(0)\left( \frac{g_{k+1}(t)}{g_k(0)}
		-\frac{g_{k+1}(t)}{g_{k+1}(0)}
		+\frac{g_{k+1}(t)}{g_{k+1}(0)}
		-\frac{g_{k}(t)}{g_{k}(0)} \right) r_{k+\frac12}^n(t)\\
		&=\frac{ g_{k+1}(t) r_{k+1}^n(t)}{g_{k+1}(0) r_{k+1}^n(0)}
		r_{k+\frac12}^n(0) \de g_{k+\frac12}(0) h
		+g_k(0) r_{k+\frac12}^n(t)
		\de \left( \frac{g(t)}{g(0)}\right)_{k+\frac12} h\\
		&\le C_2  h,
	\end{align*}
	which shows \eqref{gj_de_L_infty_chafen}.

	Proof of \eqref{gk_de_L_infty_chafen}. We have from \eqref{neiyun1_chafen} and \eqref{neiyun2_chafen} that
	\begin{align}\label{gk_de_L_infty_pf1_chafen}
		\dfrac{mg_k}{r_k} = \de \left(\dfrac{r^m}{g^m} \right) _k
		=\dfrac{\de (r^m)_k g_{k-\frac12}^m - r_{k-\frac12}^m \de (g^m)_k}{g_{k+\frac12}^m g_{k-\frac12}^m}.
	\end{align}
	In addition, we have
	\begin{equation}\label{gk_de_L_infty_pf2_chafen}
		\de (r^m)_k =\frac12 \left( \de r_{k+\frac12}^m +\de r_{k-\frac12}^m \right)
		=\frac{m}{2} \left(\frac{v_{k+\frac12}}{\hat{r}_{k+\frac12}}+\frac{v_{k-\frac12}}{\hat{r}_{k-\frac12}} \right) ,\quad
		\de (g^m)_k = \left( \sum\limits _{i=0}^{m-1} g_{k+\frac12}^ {m-1-i} g_{k-\frac12}^{i}\right)  \de g_k.
	\end{equation}
	Substituting \eqref{gk_de_L_infty_pf2_chafen}  into \eqref{gk_de_L_infty_pf1_chafen}, we obtain
	\begin{align}\label{gk_de_L_infty_pf3_chafen}
		\de g_k r_k^m =\frac{m}{2} \left( \frac{r_k}{r_{k-\frac12}}\right) ^m \frac{g_{k-\frac12}^m}{\sum\limits_{i=0}^{m-1}  g_{k+\frac12}^ {m-1-i} g_{k-\frac12}^{i}} \cdot
		\left( \frac{v_{k+\frac12}}{\hat{r}_{k+\frac12}}+\frac{v_{k-\frac12}}{\hat{r}_{k-\frac12}} - \frac{2g_kg_{k+\frac12}^m}{r_k}\right) .
	\end{align}
	Due to \eqref{v_L_infty_chafen}, \eqref{gk_L_infty_chafen}, \eqref{gj_L_infty_chafen}, \eqref{rkrj_minus1_L_infty_chafen} and \eqref{r_1_r_2_chafen}, we obtain \eqref{gk_de_L_infty_chafen}. The proof of \eqref{gk_de_L_infty_chafen} is more involved than that of \eqref{gj_de_L_infty_chafen}, with the additional difficulty stemming from the nature of the difference scheme.

	Prior to the proof of
	\eqref{p_jishu_chafen}, we require the lemma~\ref{LemmaA1_chafen}.
	Then the series $\sum_{x_k\ge \mu} {r_k^{-d}} h $ and the integral $\int_{\mu}^{\infty} {r^{-d}(x,t)}\,dx$ have the same convergence behavior. Consider the convergence of $\int_{\mu}^{\infty} {r^{-d}}\,dx$:
	\begin{align*}
		& \int_{\mu}^{\infty} \frac{1}{r^d}\,dx
		= \int_{r(\mu,t)}^{\infty} \frac{\rho r^m}{r^d}\,dr
		\le C_2 \int_{r(\mu,t)}^{\infty} \frac{1}{r^{d-m}}\,dr.
	\end{align*}
	This is a $p$-series, hence
	\begin{align*}
		& \int_{\mu}^{\infty} \frac{1}{r^d}\,dx \le C_2,\quad \mu>0.
	\end{align*}
	Therefore, when $d>n$, the series $\sum_{x_k\ge \mu} {r_k^{-d}} h$ converges. Moreover, since ${r_k^{-d}}$ is monotonically decreasing in $k$, we have
	\begin{align*}
		& \frac{h}{r_{k+1}^d} \le \int_{x_k}^{x_{k+1}} \frac{1}{r^d}\,dx \le \frac{h}{r_k^d}.
	\end{align*}
	Consequently,
	\begin{align*}
		& \sum_{x_k\ge \mu} \frac{h}{r_k^d} \le \frac{h}{r_k^d} + \int_{\mu}^{\infty} \frac{1}{r^d}\,dx \le C_2.
	\end{align*}
	This proves \eqref{p_jishu_chafen}.
	
	%
	%
	%
	%
	
	Proof of \eqref{gj_L_2_chafen}. We rewrite the equation for $g_j$ in \eqref{equa4_chafen} as
	\begin{align*}
		\dot{g}_j=\frac{u_{j+\frac12}+u_{j-\frac12}}{2\hat{r}_j}g_j.
	\end{align*}
	Multiplying this by $2(g_j(t)-1)$, integrating in time and summing over $j$, we obtain
	\begin{align*}
		\sum_{x_j\ge \mu} \left(g_j-1 \right) ^2 h
		&=2\int_0^t 	\sum_{x_j\ge \mu} \dfrac{u_{j+\frac12}+u_{j-\frac12}}{2\hat{r}_j}g_j(g_j-1) h\,dt\\
		&\le C_2 \int_0^t 	\sum_{x_j\ge \mu} \left(g_j-1 \right) ^2 h\,dt +C_2.
	\end{align*}
	Invoking Gronwall's inequality, we prove \eqref{gj_L_2_chafen}.

	Proof of \eqref{v_L_2_chafen}. Multiplying the first equation in \eqref{equa4_chafen} by $2\left( v_j(t)-v_j(0)\right)$, integrating in time and summing over $j$, we get
	\begin{align*}
		\sum_{x_j\ge\mu} \left( v_j(t)-v_j(0) \right) ^2  h
		&\le C\left( \int_0^t	\sum_{x_j\ge\mu} \left( v_j(t)-v_j(0) h\right)^2\ dt \right) ^{\frac12} \left( \int_0^t	\sum_{x_j\ge\mu}  \de w_j^2 h\,dt \right) ^{\frac12}\\
		&\le C_2 +C_2 \left( \int_0^t	\sum_{x_j\ge\mu} \left( v_j(t)-v_j(0) \right)^2 h\,dt\right).
	\end{align*}
	Invoking Gronwall's inequality, we deduce
	\begin{align*}
		\sum_{x_j\ge\mu} \left( v_j(t)-v_j(0) \right) ^2  h\le C_2.
	\end{align*}
	By Lemma~\ref{LemmaA2_L_2L_infty_chafen}, \eqref{Fj0gj0vj0_chafen} and \eqref{basic_energy_estimate_t_0_chafen}, it follows that
	\begin{equation*}
		\sum_{x_j\ge\mu}\Big(v_j(0)-1\Big)^2
			=\sum_{x_j\ge\mu}\Big(F_j(0) g_j^m(0) -1\Big)^2\le C_2.
	\end{equation*}
	Thus, we obtain \eqref{v_L_2_chafen}.

	Examining \eqref{gk_de_L_infty_pf3_chafen}, we observe that its $L^2$-norm) cannot be estimated at this stage. This compels us to seek a new representation or to obtain further $L^2$-estimates for other functions. This is precisely the motivation behind (\eqref{p_jishu_chafen}-\eqref{v_L_2_chafen}. In view of the $L^2 \cap L^\infty$ estimates already established for some of the unknown functions, it is natural to pursue $L^2$-estimates for the first derivatives of $v$, $F$, and $g$ from this perspective.
	\begin{Corollary}\label{Corollary2_2_chafen}
		By virtue of \eqref{basic_energy_estimate_t_t_chafen}, \eqref{gk_L_infty_chafen}, \eqref{gj_L_infty_chafen}, \eqref{gj_L_2_chafen} and Lemma~\ref{LemmaA2_L_2L_infty_chafen}, we obtain
		\begin{align*}
			& \sum_{x_k \ge \mu} \Big(g_k g_{k+\frac12}^m - 1\Big)^2 (t) h \le C_2,\quad 0\le t\le T,
		\end{align*}
		which yields the desired $L^2$-estimates.
	\end{Corollary}
	
	Proof of \eqref{g_de_L_2_chafen}. We rewrite \eqref{gk_de_L_infty_pf3_chafen} as
	\begin{align}\label{g_de_L_2_pf1_chafen}
		\de g_k r_k^m =\frac{m}{2}  \frac{r_k^m}{r_{k-\frac12}^m} \frac{g_{k-\frac12}^m}{\sum\limits_{i=0}^{m-1}  g_{k+\frac12}^ {m-1-i} g_{k-\frac12}^{i}} \cdot
		\left( \frac{v_{k+\frac12}-1}{\hat{r}_{k+\frac12}}+\frac{v_{k-\frac12}-1}{\hat{r}_{k-\frac12}} - \frac{2(g_kg_{k+\frac12}^m-1)}{r_k}
		+\dfrac{r_k-\hat{r}_{k+\frac12}}{r_k\hat{r}_{k+\frac12}}
		+\dfrac{r_k-\hat{r}_{k-\frac12}}{r_k\hat{r}_{k-\frac12}}
		\right) .
	\end{align}
	Squaring both sides and summing over $k$ yields that every term on the right-hand side of \eqref{g_de_L_2_pf1_chafen} admits the bound $C_2$. For example, the first two terms follow from \eqref{v_L_2_chafen}. The third term is bounded by Corollary~\ref{Corollary2_2_chafen}. For the fourth term, we have
	\begin{align*}
		\left| \dfrac{r_k-\hat{r}_{k+\frac12}}{r_k\hat{r}_{k+\frac12}}\right|
		\le \dfrac{r_{k+1}-r_k}{r_k^2}
		= \dfrac{r_{k+1}^n-r_k^n}{r_k^2 \sum\limits_{i=0}^{m} r_{k+1}^{m-i} r_k^i}
		= \dfrac{nv_{k+\frac12} h}{r_k^2 \sum\limits_{i=0}^{m} r_{k+1}^{m-i} r_k^i}
		\le \dfrac{C_2 h}{r_k^{m+2}}.
	\end{align*}
	Then we have from \eqref{p_jishu_chafen} that
	\begin{align*}
		\sum\limits_{x_k\ge \mu}^{k\neq k_i} \left( \dfrac{r_k-\hat{r}_{k+\frac12}}{r_k\hat{r}_{k+\frac12}}\right) ^2 h
		\le \sum\limits_{x_k\ge \mu} \dfrac{C_2 h^3}{r_k^{2m+4}}
		\le C_2 h^2 \le C_2.
	\end{align*}
	Similarly, the last term in \eqref{g_de_L_2_pf1_chafen} can also be derived. Then we prove \eqref{g_de_L_2_chafen}.
	
	In order to obtain the estimates \eqref{v_de_L_2_chafen} and \eqref{F_de_L_2_chafen}, we begin with the following lemma.
	\begin{Lemma}\label{Lemma2_7_v_F_de_L_2_chafen}
		It holds that
		\begin{align*}
			\sum\limits_{x_k\ge \mu}^{k\neq k_i} \de \left( \dfrac{F}{v}\right) _k^2 r_k^{2m} h \le C_2
		\end{align*}
		and
		\begin{align}\label{v_de_F_de_L_2_chafen}
			\sum\limits_{x_k\ge \mu}^{k\neq k_i} \de v_k^2 r_k^{2m} h
			\le C_2\sum\limits_{x_k\ge \mu}^{k\neq k_i} \de F_k^2 r_k^{2m} h +C_2,\quad
			\sum\limits_{x_k\ge \mu}^{k\neq k_i} \de F_k^2 r_k^{2m} h
			\le C_2\sum\limits_{x_k\ge \mu}^{k\neq k_i} \de v_k^2 r_k^{2m} h +C_2.
		\end{align}
	\end{Lemma}
	\begin{proof}
		We apply \eqref{neiyun2_chafen} to compute
		\begin{align*}
			\de \left( \dfrac{F}{v}\right) _k =\de \left( g^{-m}\right) _k
			=-m \bar{g}^{-n} \de g_k ,
		\end{align*}
		where $\bar{g}$ lies between $g_{k+\frac12}$ and $g_{k-\frac12}$. Applying \eqref{gj_L_infty_chafen} and \eqref{g_de_L_2_chafen}, we obtain
		\begin{align*}
			\sum\limits_{x_k\ge \mu}^{k\neq k_i} \de \left( \dfrac{F}{v}\right) _k^2 r_k^{2m} h
			\le C_2\sum\limits_{x_k\ge \mu}^{k\neq k_i} \de g_k^2 r_k^{2m} h
			\le C_2.
		\end{align*}
		On the other hand, we have
		\begin{align*}
			\de  \left( \dfrac{F}{v}\right) _k r_k^m
			=\de F_k r_k^m \dfrac{1}{v_{k-\frac12} } -\dfrac{F_{k+\frac12}}{v_{k+\frac12} v_{k-\frac12} } \de v_k r_k^m.
		\end{align*}
		Squaring both sides and summing over $k$ yields
		\begin{align*}
			\sum\limits_{x_k\ge \mu}^{k\neq k_i} \de F_k^2 r_k^{2m} h
			\le C_2 \sum\limits_{x_k\ge \mu}^{k\neq k_i}  \de \left( \dfrac{F}{v}\right) _k^2 r_k^{2m} h
			+C_2 \sum\limits_{x_k\ge \mu}^{k\neq k_i} \de v_k^2 r_k^{2m} h
			\le C_2+C_2 \sum\limits_{x_k\ge \mu}^{k\neq k_i} \de v_k^2 r_k^{2m} h .
		\end{align*}
		A similar argument applied to $\delta v_k$, together with the above estimate, yields \eqref{v_de_F_de_L_2_chafen}.
	\end{proof}

	Proof of \eqref{v_de_L_2_chafen} and \eqref{F_de_L_2_chafen}. Again let $L_j =\ln v_j$ and define
	\begin{align*}
		\eta _k = \dfrac{\de p_k}{\de L_k}.
	\end{align*}
	By mean value theorem, we obtain that
	\begin{align*}
		\eta_k = \dfrac{p_{k+\frac12} -p_{k-\frac12}}{L_{k+\frac12}-L_{k-\frac12}}
		=\xi p'(\xi),
	\end{align*}
	where $\xi$ lies between $v_{k+\frac12}$ and $v_{k-\frac12}$. Then we have that $	\left|\eta _k(t)\right|\le C_2$, for $x_k\ge \mu, 0\le t\le T$.
	
	We focus on the handling of the elastic term. Due to \eqref{neiyun1_chafen}, we have
	\begin{align*}
		\de \left(\dfrac{F^2 r^m}{v} \right)_k -\dfrac{m g_k^2}{r_k}
		=\de F_k \left( \dfrac{Fr^m}{v}\right) _{k+\frac12}
		+F_{k-\frac12} \dfrac{mg_k}{r_k}-\dfrac{mg_k^2}{r_k}.
	\end{align*}
	The second equation in \eqref{equa4_chafen} can be rewritten as
	\begin{align*}
		\dfrac{d}{dt} \left( \vep r_k^m \de L_k -u_k \right)
		=\left( \dfrac{\eta_k}{\vep} +m\dfrac{u_k}{r_k}\right) \left( \vep r_k^m \de L_k \right)
		-\de F_k \left( \dfrac{Fr^m}{v}\right) _{k+\frac12}
		+\dfrac{mg_k}{r_k} \left( g_k-F_{k-\frac12} \right) .
	\end{align*}
	The solution of this first-order ODE is
	\begin{align*}
		\vep r_k^m(t) \de L_k(t) -u_k(t)
		&=e^{Q(t)}
		\left[ \vep r_k^m(0) \de L_k(0) -u_k(0) \vphantom{\int_0^t \frac{Fr^m}{v}} \right.\\
		&\quad \left.+ \int_0^t \left( u_k  Q
		-\de F_k \left( \frac{Fr^m}{v}\right) _{k+\frac12}
		+\frac{mg_k}{r_k} \left( g_k-F_{k-\frac12} \right) \right)(s)
		e^{Q(s)}  \,ds\nonumber
		\right],
	\end{align*}
    where
	\begin{equation*}
		Q(t)=\int_0^t \frac{\eta_k(s)}{\vep} +m\frac{u_k(s)}{r_k(s)} \,ds.
	\end{equation*}
	\eqref{rkrj_minus1_L_infty_chafen} and \eqref{u_L_infty_2_chafen} show that $|Q(t)|\le C_2$, so that
	\begin{align*}
		r_k^{2m}(t) \de L_k^2(t)
		&\le C_2\left(  u_k^2(t)  +r_k^{2m}(0) \de L_k^2(0) + u_k^2(0) \vphantom{\int_0^t \left(F_{k-\frac12}(s)-1 \right)^2} \right.\\
		&\quad \left.+\int_0^t  u_k^2(s)  +u_k^4(s) +\de F_k^2(s) r^{2m}(s) +\left(g_k(s)-1 \right)^2 +\left(F_{k-\frac12}(s)-1 \right)^2 \,ds \right) .
	\end{align*}
	Summing over $k \neq k_i$ with $x_k \ge \mu$, we obtain from \eqref{v_de_F_de_L_2_chafen} that
	\begin{align*}
		\sum\limits_{x_k\ge \mu}^{k\neq k_i} \de v_k^2(t) r_k^{2m}(t) h
		\le C_2+C_2 \int_0^t \sum\limits_{x_k\ge \mu}^{k\neq k_i} \de v_k^2(t) r_k^{2m}(t) h\,dt.
	\end{align*}
	\eqref{v_de_L_2_chafen} then follows from Gronwall's inequality. In addition, \eqref{F_de_L_2_chafen} follows from \eqref{v_de_L_2_chafen} and \eqref{v_de_F_de_L_2_chafen}.

	Next we derive a Sobolev-type estimate for $\|\delta w\|_{L^\infty}$.
	Fix $\mu \in (0,1]$ and let $\vfi \in C^1$ be a cutoff function such that
	\begin{align*}
		& \vfi(x) = 1 \quad (x \ge \mu), \qquad
		\vfi(x) = 0 \quad (x \le \frac{\mu}{2})
	\end{align*}
	and $\vfi$ is quadratic on $[\frac{\mu}{2}, \frac{3\mu}{4}]$ and $[\frac{3\mu}{4}, \mu]$.
	Consequently,
	\begin{align*}
		\vfi'(x)\le C(\mu) \vfi (x).
	\end{align*}

	Let
	\begin{align*}
		\vfi_j=\vfi(x_j),\quad
		\vfi_k=\dfrac{\vfi_{k+\frac12}+\vfi_{k-\frac12}}{2},\quad
		\tilde{\vfi}_j =\dfrac{\vfi_{k+\frac12}+\vfi_{k-\frac12}}{2}
	\end{align*}
	and we have that
	\begin{align*}
		\de \vfi_j = \dfrac{\vfi_{j+{\frac12}}-\vfi_{j-\frac12}}{h}
		=\dfrac{\vfi_{j+1}-\vfi_{j-1}}{2h},\quad
		\left| \vfi_j -\tilde{\vfi}_j \right| \le C_2 h,\quad
		\de \vfi_j  \le C_2 \de \tilde{\vfi}_j +C_2 h,
	\end{align*}
	when $x\ge\mu$.

	\begin{Lemma}\label{w_de_L_infty_chafen}
		Let $\varphi$ be as defined above. Then, given $\mu > 0$ and $T > 0$, there exists a constant $C_2 = C_2(\mu, T, C_0, C_1)$ such that
		\begin{align*}
			\vfi_j \delta w_j(t)^2 &\leq C_2 \left[ 1 + \sum_j \frac{\delta w_j^2}{v_j}(t) h  + \left( \sum_k \frac{\vfi_k \dot{w}_k^2}{r_k^{2m}}(t) h \right)^{\frac12} \left( 1 + \left( \sum_j \frac{\delta w_j^2}{v_j}(t) h \right)^{\frac12} \right) \right]
		\end{align*}
		for $0\le t\le T$ and all $j$.
	\end{Lemma}
	\begin{proof}
		The elastic term is handled as follows:
		\begin{align}\label{Fjgk_de_simp_chafen}
			\dfrac{1}{r_k^m}\de\left( \dfrac{F^2r^m}{v}\right)_k
			&=\de \left( \dfrac{F^2}{v}\dfrac{r^m}{r^m_{+\frac12}}\right)_k-\left( \dfrac{F^2r^m}{v}\right)_{k+\frac12} \de \left( \dfrac{1}{r^m_{+\frac12}}\right)_k\nonumber\\
			&=\de \left( \dfrac{F^2}{v}\dfrac{r^m}{r^m_{+\frac12}}\right)_k+\dfrac{m}{2}\dfrac{F_{k+\frac12}^2}{\hat{r}_{k+\frac12}}\left( \dfrac{1}{r_{k+1}^m}+\dfrac{1}{r_{k}^m}\right).
		\end{align}	
		Furthermore, since $w = r^m u$ and $\dot{r} = u$, it follows that
		\begin{align}\label{u_dot_w_dot_chafen}
			\dfrac{\dot{u}_k}{r_k^m} =\dfrac{\dot{w}_k}{r_k^{2m}} -\dfrac{mu_k^2}{r_k^{m+1}}.
		\end{align}
		Applying \eqref{equa4_chafen}, \eqref{Fjgk_de_simp_chafen} and \eqref{u_dot_w_dot_chafen}, we deduce that
		\begin{align}\label{ztilde_de_sim_chafen}
			\de \left( \vep \dfrac{\de w}{v}-\De p + \dfrac{F^2}{v}\dfrac{r^m}{r^m_{+\frac12}} \right)_k (t)
			&=\frac{\dot{w}_k}{r_k^{2m}}-\frac{mu_k^2}{r_k^{m+1}}
			-\frac{m}{2} \left(\frac{F^2}{\hat{r}} \right)_{k+\frac12}
			\left(\frac{1}{r_k^m}+\frac{1}{r_{k+1}^m} \right) +\frac{mg_k^2}{r_k^{m+1}}\\
			&=\dfrac{\dot{w}_k}{r_k^{2m}} -\dfrac{mu_k^2}{r_k^{m+1}}
			+\dfrac{m}{2} \left[ \dfrac{2(g_k^2-1)}{r_k^{m+1}}
			-\dfrac{F_{k+\frac12}^2-1}{\hat{r}_{k+\frac12}}\left( \dfrac{1}{r_{k+1}^m}+\dfrac{1}{r_{k}^m}\right) \right.\nonumber\\
			&\quad\left.+\dfrac{\hat{r}_{k+\frac12}-r_k}{r_k^{m+1} \hat{r}_{k+\frac12}}
			+\dfrac{\hat{r}_{k+\frac12}r_{k+1}^m -r_k^{m+1}}{\hat{r}_{k+\frac12}r_{k+1}^m r_k^{m+1}} \right] .\nonumber
		\end{align}
		Let $\Delta p = p(v) - p(\tilde{v})$. It then follows from the difference scheme \eqref{equa4_chafen} that
		\begin{align*}
			&\vfi_j  \left( \vep \dfrac{\de w}{v}-\De p + \dfrac{F^2}{v}\dfrac{r^m}{r^m_{+\frac12}} \right)_{j}^2\\
			&\quad=-\sum_{k>j} \dfrac{\de \vfi_k}{2} \left[  \left( \vep \dfrac{\de w}{v}-\De p + \dfrac{F^2}{v}\dfrac{r^m}{r^m_{+\frac12}} \right)_{k+\frac12}^2 + \left( \vep \dfrac{\de w}{v}-\De p + \dfrac{F^2}{v}\dfrac{r^m}{r^m_{+\frac12}} \right)_{k-\frac12}^2 \right]h\\
			&\qquad -\sum_{k>j}\vfi_k \left[\left( \vep \dfrac{\de w}{v}-\De p + \dfrac{F^2}{v}\dfrac{r^m}{r^m_{+\frac12}} \right)_{k+\frac12}+\left( \vep \dfrac{\de w}{v}-\De p + \dfrac{F^2}{v}\dfrac{r^m}{r^m_{+\frac12}} \right)_{k-\frac12} \right] \de \left( \vep \dfrac{\de w}{v}-\De p + \dfrac{F^2}{v}\dfrac{r^m}{r^m_{+\frac12}} \right)_{k} h.
		\end{align*}
	A straightforward application of \eqref{basic_energy_estimate_t_t_chafen}, \eqref{v_L_infty_chafen}, \eqref{F_L_infty_chafen}, \eqref{p_jishu_chafen}, \eqref{rkrj_minus1_L_infty_chafen}, \eqref{r_1_r_2_chafen}, \eqref{ztilde_de_sim_chafen} and Lemma~\ref{LemmaA2_L_2L_infty_chafen} yields Lemma~\ref{w_de_L_infty_chafen}. For instance, it holds that
		\begin{align*}
			\sum_{k>j} \vfi_k \left( \dfrac{\vep \de w}{v}\right)_{k+\frac12} \cdot \dfrac{-mu_k^2}{r_k^{m+1}}h
			&\le C_2\left( \sum_j \dfrac{\de w_j^2 }{v_j} h \right) ^{\frac12}
			\left( \sum_k u_k^4  h \right) ^{\frac12}\\
			&\le C_2\left( \sum_j \dfrac{\de w_j^2 }{v_j} h \right) ^{\frac12}
			\left[ 1+ \left( \sum_j \dfrac{\de w_j^2 }{v_j} h \right) ^{\frac12}\right]^\frac12 \left( \sum_{k}u_k^2 h \right) ^{\frac12}\\
			&\le C_2+C_2\sum_j \dfrac{\de w_j^2 }{v_j} h.
		\end{align*}
		And
		\begin{align*}
			\sum_{k>j} \vfi_k \left( -\De P + \dfrac{F^2 r^m}{v r^m_{+\frac12}}\right)_{k+\frac12}
			\dfrac{m}{2}\dfrac{2(g_k^2-1)}{r_k^{m+1}} h
			&\le C_2 \left( \sum_{x_k\ge \mu} (g_k^2-1)^2 h \right) ^{\frac12}
			\left( \sum_{x_k\ge \mu} \dfrac{1}{r_k^{2m+2}} h \right) ^{\frac12}
			\le C_2.
		\end{align*}
		Furthermore,
		\begin{align*}
			\sum_{k>j} \vfi_k \left( -\De P + \dfrac{F^2 r^m}{v r^m_{+\frac12}}\right)_{k+\frac12}
			\dfrac{m}{2}\dfrac{\hat{r}_{k+\frac12}r_{k+1}^m -r_k^{m+1}}{\hat{r}_{k+\frac12}r_{k+1}^m r_k^{m+1}} h
			&\le C_2  \sum_{x_k\ge \mu} \dfrac{r_{k+1}^n-r_k^n}{r_{k}^{m+2}} h
			= C_2  \sum_{x_k\ge \mu} \dfrac{nv_{k+\frac12} h}{r_{k}^{2m+2}} h
			\le C_2.
		\end{align*}
		This finishes the proof of Lemma~\ref{w_de_L_infty_chafen}.
	\end{proof}

	Proof of \eqref{shijiannengliangguji1_chafen} and \eqref{u_decay_chafen}. We need to establish two results here: that \eqref{shijiannengliangguji1_chafen} holds as stated for $\mu > 0$, and that it also holds for $\mu = 0$ but with $C_2$ replaced by $C_3$. The proofs of these two results are nearly identical, though the latter is somewhat easier. We shall therefore assume that \eqref{shijiannengliangguji1_chafen} has been proved for $\mu = 0$ with $C_2$ replaced by $C_3$, and then prove \eqref{shijiannengliangguji1_chafen} as stated for $\mu > 0$.
	
	Taking $\varphi$ as in Lemma~\ref{w_de_L_infty_chafen} and applying \eqref{Fjgk_de_simp_chafen} together with \eqref{u_dot_w_dot_chafen}, the second equation in \eqref{equa4_chafen} can be rewritten as
	\begin{align}\label{shijiannengliang1_pf2_chafen}
		\dfrac{\dot{w}_k}{r_k^{2m}} =
		-\de p_k
		+ \vep \de \left( \dfrac{\de w}{v}\right)_k
		+\dfrac{mu_k^2}{r_k^{m+1}}
		+\de\left( \dfrac{F^2 r^m}{vr^m_{+\frac12}} -1\right)_k
		+\dfrac{m}{2} \left[ \left( \dfrac{F^2}{\hat{r}}\right)_{k+\frac12} \left(\dfrac{1}{r_k^m}+\dfrac{1}{r_k^{m+1}} \right) -\dfrac{2g_k^2}{r_k^{m+1}} \right].
	\end{align}
	Multiplying this by $t \varphi_k \dot{w}_k$, integrating in time and summing over $k$, we obtain
	\begin{align*}
		\int_0^t \sum_{x_k\ge \mu} \dfrac{t\vfi_k \dot{w}_k^2}{r_k^{2m}} h\,dt
		&=-\int_0^t t\sum_{x_j\ge \mu} \de\left( \vfi \dot{w}\right)_j \De P_j h\,dt
		-\int_0^t \sum_{x_j\ge \mu} \vep t \left( \dfrac{\de w}{v}\right)_j \de\left( \vfi \dot{w}\right) _j h\,dt\\
		&\quad +\int_0^t \sum_{x_k\ge \mu} t\vfi_k \dot{w}_k \dfrac{mu_k^2}{r_k^{m+1}} h \,dt
		-\int_0^t \sum_{x_j\ge \mu} t\de\left( \vfi \dot{w}\right)_j \left( \dfrac{F^2 r^m}{vr^m_{+\frac12}} -1 \right)_j h\,dt\\
		&\quad +\int_0^t \sum_{x_k \ge \mu} t\vfi_k \dot{w}_k \dfrac{m}{2} \left[ \left( \dfrac{F^2}{\hat{r}}\right)_{k+\frac12} \left(\dfrac{1}{r_k^m}+\dfrac{1}{r_k^{m+1}} \right) -\dfrac{2g_k^2}{r_k^{m+1}} \right]\,dt.
	\end{align*}
	Recall $\tilde{\vfi}_j = \frac{\vfi_{j+\frac12}+\vfi_{j-\frac12}}{2}$, so that
	\begin{align*}
		\de \left( \vfi \dot{w}\right) _j
		=\tilde{\vfi}_j \de \dot{w}_j +\de \vfi_j \dfrac{\dot{w}_{j+\frac12}+\dot{w}_{j-\frac12}}{2}.
	\end{align*}
	After integrating by parts and rearranging, we obtain
	\begin{align}\label{shijiannengliang1_pf1_chafen}
		&\int_0^t \sum_{x_k\ge \mu} \dfrac{t\vfi_k \dot{w}_k^2}{r_k^{2m}}h\,dt
		+\vep t \sum_{x_j\ge \mu} \tilde{\vfi}_j \dfrac{\de w_j^2}{2v_j}h\\
		&\quad =-t\sum_{x_j \ge \mu}\tilde{\vfi}_j\de w_j \De p_j h
		-t\sum_{x_j \ge \mu}\tilde{\vfi}_j\de w_j \left( \dfrac{F^2 r^m}{vr^m_{+\frac12}} -1\right)_j h\nonumber\\
		&\qquad + \int_0^t \sum_{x_j \ge \mu}\tilde{\vfi}_j
		\left[ \de w_j\left( \De p_j-p'(v_j)\de w_j\right)
		+\dfrac{\vep}{2} \de w_j^2\left( \dfrac{1}{v_j} -\dfrac{t\de w_j}{v_j^2}\right) +
		\de w_j \dfrac{d}{dt}\left( t(\dfrac{F^2 r^m}{v r^m_{+\frac12}}-1)_j\right)    \right] h \,dt \nonumber\\
		&\qquad + \int_0^t \sum_{x_j \ge \mu} \de \vfi_j \dfrac{\dot{w}_{j+\frac12}+\dot{w}_{j-\frac12}}{2}
		\left[ -t\De p_j -\dfrac{\vep t \de w_j}{v_j}
		-t\left(\dfrac{F^2 r^m}{v r^m_{+\frac12}}-1 \right)_j
		\right] h\,dt\nonumber\\
		&\qquad + \int_0^t \sum_{x_k \ge \mu} t\vfi_k \dot{w}_k \dfrac{mu_k^2}{r_k^{m+1}}h \,dt
		+ \int_0^t \sum_{x_k \ge \mu} t\vfi_k \dot{w}_k \dfrac{m}{2}
		\left[\left( \dfrac{F^2}{\hat{r}}\right)_{k+\frac12} \left(\dfrac{1}{r_k^m}+\dfrac{1}{r_k^{m+1}} \right) -\dfrac{2g_k^2}{r_k^{m+1}}
		\right] h \,dt.\nonumber
	\end{align}
	Fix $T>0$ and define
	\begin{align*}
		B=\int_0^t \sum_{x_k \ge \mu} \dfrac{t\vfi_k \dot{w}_k^2}{r_k^{2m}} h\,dt + \sup_{t\in [0,T]} \left( t\sum_{x_j \ge \mu} \tilde{\vfi}_j \dfrac{\de w_j^2}{v_j} h \right).
	\end{align*}
	It will be shown that each term on the right-hand side of \eqref{shijiannengliang1_pf1_chafen} can be estimated by $C_2(1+B^{\frac12} + B^{\frac34}) + C_2 C_3 h$. For example, by \eqref{v_L_2_chafen}, the first term on the right-hand side is bounded by $C_2 B^{\frac12}$. The second term requires the following estimate:
	\begin{align}\label{F2rm_vrm_L2_chafen}
		\sum_{x_j \ge \mu} \left(\dfrac{F^2 r^m}{vr^m_{+\frac12}} -1\right)_j^2 h
		\le C_2\left[
		\sum_{x_j \ge \mu} (F_j^2-1)^2 h
		+\sum_{x_j \ge \mu} \dfrac{(r^m_{j+\frac12}-r^m_{j-\frac12})^2}{r_{j+\frac12}^{2m}} h
		+\sum_{x_j \ge \mu} (v_j-1)^2 h
		\right]
		\le C_2.
	\end{align}
	An application of Lemma~\ref{w_de_L_infty_chafen} to the second term in the first integral on the right-hand side of \eqref{shijiannengliang1_pf1_chafen} gives a sum of terms, the most important among which is
	\begin{align*}
		&C_2 \int_0^t
		\left( \sum_{x_j \ge \mu} t \vfi_j^{\frac12} \de w_j^2 h\right)
		\left( \sum_k \dfrac{\vfi_k \dot{w}_k^2}{r_k^{2m}} h \right) ^{\frac14}
		\left( \sum_{j} \dfrac{ \de w_j^2}{v_j} h\right)^{\frac14} \,dt\\
		&\quad\le C_2 \int_0^t t^{\frac14}
		\left( \sum_k \dfrac{t \vfi_k \dot{w}_k^2}{r_k^{2m}} h \right) ^{\frac14}
		\left( \sum_{x_j \ge \mu} \dfrac{ \de w_j^2}{v_j} \right)^{\frac14}
		\left( \sum_{x_j \ge \mu} t \tilde{\vfi}_j \de w_j^2 h\right)^{\frac12}
		\left( \sum_{x_j \ge \mu} \de w_j^2 h\right)^{\frac12} \,dt\\
		&\quad\le C_2 \left( \int_0^t t^1 \,dt\right) ^{\frac14}
		\left(\int_0^t \sum_k \dfrac{t \vfi_k \dot{w}_k^2}{r_k^{2m}} h\,dt \right) ^{\frac14}
		\left(\sup_{ 0\le t\le T} t\sum_{x_j \ge \mu} \tilde{\vfi}_j \de w_j^2 h\right)^{\frac12}
		\left(\int_0^t \sum_{x_j \ge \mu} \de w_j^2 h\ dt\right)^{\frac12} \\
		&\quad\le C_2 B^{\frac34}.
	\end{align*}
	To handle the third term in the first integral on the right-hand side of \eqref{shijiannengliang1_pf1_chafen}, we need the following derivative:
	\begin{align*}
		\left|\frac{d}{dt} \left( t\Big(\frac{F^2 r^m}{v r^m_{+\frac12}} - 1\Big)_j \right)\right|
		\le \left|\left( \dfrac{F^2_j r^m_j}{v_j r^m_{j+\frac12}} -1 \right)\right|
		+C_2 \left(|\de w_j| +|u_{j+\frac12}|+|u_{j-\frac12}| \right).
	\end{align*}
	Together with \eqref{basic_energy_estimate_t_t_chafen}, \eqref{v_L_infty_chafen} and \eqref{F2rm_vrm_L2_chafen}, we bound this term by $C_2$.
	In order to treat the third term appearing in the second integral on the right-hand side of \eqref{shijiannengliang1_pf1_chafen}, we estimate it by
	\begin{align*}
		\left( \int_0^t \sum_{x_k \ge \mu} \dfrac{t\dot{w}_k^2}{r_k^{2m}}h\ dt  \right) ^{\frac12}
		\left( \int_0^t \sum_{x_j \ge \mu} \left( \dfrac{F^2_j r^m_j}{v_j r^m_{j+\frac12}} -1 \right)^2 h\ dt  \right) ^{\frac12}
		\sup_{(x,t)\in [\frac{\mu}{2},\mu]\times [0,T] } t^{\frac12} r_k^{2m}
		\le C_2B^{\frac12}.
	\end{align*}
	Applying \eqref{basic_energy_estimate_t_t_chafen}, \eqref{p_jishu_chafen}, \eqref{rkrj_minus1_L_infty_chafen} and Lemma~\ref{LemmaA2_L_2L_infty_chafen}, we obtain
	\begin{align}\label{F2g2_L_2_chafen}
		\sum_{x_k\ge \mu} \left[ \left( \dfrac{F^2}{\hat{r}}\right)_{k+\frac12} \left(\dfrac{1}{r_k^m}+\dfrac{1}{r_k^{m+1}} \right) -\dfrac{2g_k^2}{r_k^{m+1}} \right] ^2 r_{k}^{2m} h \le C_2,
	\end{align}
	which estimates the last term in \eqref{shijiannengliang1_pf1_chafen} by $C_2 B^{\frac12}$. In fact, we rewrite this term as
	\begin{align*}
		\left( \dfrac{F^2}{\hat{r}}\right)_{k+\frac12} \left(1+\dfrac{r_k^m}{r_k^{m+1}} \right) -\dfrac{2g_k^2}{r_k}
		&=\left( \dfrac{F^2-1}{\hat{r}}\right)_{k+\frac12} \left(1+\dfrac{r_k^m}{r_k^{m+1}} \right) -\dfrac{2(g_k^2-1)}{r_k}
		+\dfrac{r_k r_{k+1}^m + r_k^{m+1} -2 r_{k+1}^m \hat{r}_{k+\frac12}}{\hat{r}_{k+\frac12} r_{k+1}^m r_k}.
	\end{align*}
	It then follows that
	\begin{align*}
		&\sum_{x_k\ge \mu} \left[ \left( \dfrac{F^2}{\hat{r}}\right)_{k+\frac12} \left(\dfrac{1}{r_k^m}+\dfrac{1}{r_k^{m+1}} \right) -\dfrac{2g_k^2}{r_k^{m+1}} \right] ^2 r_{k}^{2m} h \\
		&\quad \le C\sum_{x_k \ge \mu}
		\left( \dfrac{(F^2_{k+\frac12}-1)^2}{\hat{r}_{k+\frac12}^2}\right)
		\left(1+\dfrac{r_k^m}{r_k^{m+1}} \right)^2 h
		+\sum_{x_k \ge \mu} \dfrac{2(g_k^2-1)^2}{r_k^2} h
		+\sum_{x_k \ge \mu} \dfrac{2^2 (r_{k+1}^{m+1} - r_k^{m+1})^2}{r_{k}^{2m+2}} h\\
		&\quad \le C_2 +C_2 +C_2 \sum_{x_k \ge \mu} \dfrac{h^3}{r_k^{2m+2}} \le C_2.
	\end{align*}	
	The remaining terms in \eqref{shijiannengliang1_pf1_chafen} can be treated similarly. This completes the proof of \eqref{shijiannengliangguji1_chafen}. Then, by virtue of Lemma~\ref{u_L_infty_chafen} together with the preceding estimates, we obtain \eqref{u_decay_chafen} as follows,
	\begin{align*}
		t^{\frac12} u_k^2(t)
		&\le C_2\left[t^{\frac12} +\left( t\sum_{j<k} \dfrac{\de w_j^2}{v_j} h \right) ^{\frac12} \right]
		\le C_2\left[ T^{\frac12} + \left( \sup_{t\in[0,T]} t\sum_{x_j\ge \mu} \de w_j^2 h \right) ^{\frac12}\right] \le C_2(1+C_3 h ).
	\end{align*}

	Proof of \eqref{shijiannengliangguji2_chafen} and \eqref{u_de_decay_chafen}. As in the previous proof, we assume that the easier case of \eqref{shijiannengliangguji2_chafen} (with $\mu = 0$ and $C_2$ replaced by $C_3$) has already been proved. We now proceed to establish \eqref{shijiannengliangguji2_chafen} for $\mu > 0$ as stated. The cutoff function $\varphi(x)$ defined in Lemma~\ref{w_de_L_infty_chafen} will be used again. To this end, we introduce the following terms:
	\begin{align}\label{b_beta_k_def_chafen}
		b_j=\left( \dfrac{F^2 r^m}{v r_{+\frac12}^m} -1 \right) _j,\quad
		\be_k =	\dfrac{m}{2}
		\left[\left( \dfrac{F^2}{\hat{r}}\right)_{k+\frac12} \left(\dfrac{1}{r_k^m}+\dfrac{1}{r_k^{m+1}} \right) -\dfrac{2g_k^2}{r_k^{m+1}}
		\right].
	\end{align}
	It follows from the proof of \eqref{shijiannengliangguji1_chafen} that
	\begin{align*}
		\sum_{x_j \ge \mu} b_j^2 h\le C_2,\quad
		\int_0^t \sum_{x_j \ge \mu} \dot{b}_j^2 h \ dt \le C_2,\quad
		\sum_{x_k \ge \mu} \be_k^2 r_k^{2m} h \le C_2.
	\end{align*}
	We differentiate \eqref{shijiannengliang1_pf2_chafen} to obtain
	\begin{align*}
		\dfrac{\ddot{w}_k}{r_k^{2m}}=\dfrac{2m\dot{w}_k u_k}{r_k^{2m+1}}+\dfrac{d}{dt}
		\left[ -\de p_k +\vep \de\left( \dfrac{\de w}{v}\right)_k
		+\dfrac{mw_k^2}{r_k^{3m+1}} +\de b_k +\be_k \right] .
	\end{align*}
	Multiplying this by $t^2 \varphi_k \dot{w}_k$, integrating in time and summing over $k$, we obtain
	\begin{align}\label{shijiannengliang2_pf1_chafen}
		&\dfrac{t^2}{2} \sum_{x_k \ge \mu} \dfrac{\vfi_k \dot{w}_k^2}{r_k^{2m}} h
		+\vep \int_0^t \sum_{x_j \ge \mu} \dfrac{t^2 \tilde{\vfi}_j \de \dot{w}_j^2}{v_j}h\,dt\\
		&\quad=\int_0^t \sum_{x_k \ge \mu} \dfrac{t\vfi_k \dot{w}_k^2}{r_k^{2m}}h\,dt
		+5m\int_0^t \sum_{x_k\ge \mu} \dfrac{t^2 \vfi_k \dot{w}_k^2 u_k}{r_k^{2m+1}}h\,dt
		-m(3m+1) \int_0^t \sum_{x_k\ge \mu} \dfrac{t^2 \vfi_k \dot{w}_k u_k^3}{r_k^{m+2}}h\,dt\nonumber\\
		&\qquad +\int_0^t \sum_{x_j \ge \mu} t^2 \tilde{\vfi}_j \de \dot{w}_j
		\left( p'_j \de w_j +\dfrac{\vep \de w_j^2}{v_j^2} +\dot{b}_j \right) h\,dt\nonumber\\
		&\qquad +\int_0^t \sum_{x_j \ge \mu} t^2 \de \vfi_j \dot{w}_j
		\left( p'_j \de w_j +\dfrac{\de \dot{w}_j}{v_j}+\dfrac{\vep \de w_j^2}{v_j^2} +\dot{b}_j \right) h\,dt
		+\int_0^t \sum_{x_k \ge \mu} t^2 \vfi_k \dot{w}_k \dot{\be}_k h\,dt.\nonumber
	\end{align}
	Define
	\begin{align*}
		D=\int_0^t \sum_{x_j \ge \mu} \dfrac{t^2 \tilde{\vfi}_j \de \dot{w}_j^2}{v_j} h\,dt
		+\sup_{t\in[0,T]} t^2 \sum_{x_k \ge \mu} \dfrac{\vfi_k \dot{w}_k^2}{r_k^{2m}} h.
	\end{align*}
	The proof amounts to demonstrating that every term on the right-hand side of \eqref{shijiannengliang2_pf1_chafen} admits the bound $C_2(1 + C_3 h) + C_2 (1 + C_3 h^{\frac12}) D^{\frac12}$. For example, it holds that
	\begin{align*}
		m(3m+1) \int_0^t \sum_{x_k\ge \mu} \dfrac{t^2 \vfi_k \dot{w}_k u_k^3}{r_k^{m+2}}h\,dt
		&\le C\left( \int_0^t \sum_{k} \dfrac{t^2 \vfi_k  \dot{w}_k^2 u_k^2}{r_k^{2m+1}}h\,dt\right) ^{\frac12}
		\left( \int_0^t \sum_{k} \dfrac{t^2 \vfi_k u_k^4}{r_k^{3}}h\,dt\right) ^{\frac12}\\
		&\le  C_2(1+C_3 h)^{\frac12} D^{\frac12}
		\left( \int_0^t \sup_k \dfrac{u_k^4}{r_k^2}\,dt\right) ^{\frac12}
		\left( \int_0^t \left(\sup_k u_k^2\right) \left(\sum_k u_k^2 h\right)\,dt\right) ^{\frac12}\\
		&\le  C_2(1+C_3 h)^{\frac12} D^{\frac12}
		\left( \int_0^t C_2\left( 1+\sum_k \dfrac{\de w_j^2}{v_j}h\right) \,dt\right) ^{\frac12}\\
		&\le  C_2(1+C_3 h)^{\frac12} D^{\frac12} .
	\end{align*}	
	To estimate the third term in the fourth integral on the right-hand side of \eqref{shijiannengliang2_pf1_chafen}, we have
	\begin{align*}
		\int_0^t \sum_{x_j \ge \mu} t^2 \tilde{\vfi}_j \de \dot{w}_j \dot{b}_j  h\,dt
		\le C_2\left( \int_0^t \sum_j \dfrac{t^2 \tilde{\vfi}_j \de \dot{w}_j^2}{v_j}h\,dt\right) ^{\frac12}
		\left( \int_0^t \sum_{x_j \ge \frac{\mu}{2}} \dot{b}_j^2 h\,dt\right) ^{\frac12}
		\le C_2 D^{\frac12}.
	\end{align*}	
	To handle the fourth term in the fifth integral on the right-hand side of \eqref{shijiannengliang1_pf1_chafen}, we
	estimate as follows:
	\begin{align*}
		& C_2\int_0^t \sum_j t^2 \vfi_j \dot{w}_j \dot{b}_j  h\,dt
		+C_3 h\int_0^t \sum_j t^2 \dot{w}_j \dot{b}_j  h\,dt\\
		&\quad\le C_2
		\left(\int_0^t \sum_k \dfrac{t\vfi_k \dot{w}_k^2}{r_k^{2m}}h \ dt \right)^{\frac12}
		\left(\int_0^t \sum_j \dot{b}_j^2 h \,dt \right)^{\frac12}
		+ C_3 h
		\left(\int_0^t \sum_k \dfrac{t \dot{w}_k^2}{r_k^{2m}}h \ dt \right)^{\frac12}
		\left(\int_0^t \sum_j \dot{b}_j^2 h \,dt \right)^{\frac12}\\
		&\quad\le C_2\Big(1+C_3 h^{\frac12}\Big).
	\end{align*}	
	To bound the last term of \eqref{shijiannengliang2_pf1_chafen}, we differentiate $\be_k(t)$ to obtain
	\begin{align*}
		\left| \dot{\be}_k \right|r_k^m
		&=\left|\left(1+\dfrac{r_k^m}{r_{k+1}^m} \right)
		\dfrac{mF_{k+\frac12}^2}{2\hat{r}_{k+\frac12}}
		\left[\dfrac{2\de w_{k+\frac12}}{v_{k+\frac12}}\hat{r}_{k+\frac12}
		-m(u_{k+1} +u_k) -(R_1 u_{k+1} +R_2 u_k) \right] \right.\\
		&\quad \left.-\dfrac{m^2}{2} \left( \dfrac{F^2}{\hat{r}}\right)_{k+\frac12}
		\left( \dfrac{u_k}{r_k}+u_{k+1} \dfrac{r_k^m}{r_{k+1}^{m+1}} \right)
		-\dfrac{m(1-m) g_k^2 u_k}{r_k^2}\right|\\		
		&\le C_2\left( \left| \de w_{k+\frac12}\right| + \left| u_k\right| + \left| u_{k+1}\right|\right).
	\end{align*}
	Then we have
	\begin{align*}
		\int_0^t \sum_{x_k\ge \mu} \dot{\be}_k^2 r_{k}^{2m} h \,dt
		\le C_2,
	\end{align*}
	which yields that the last term in \eqref{shijiannengliang2_pf1_chafen} is bounded by $C_2$.
	The remaining terms in \eqref{shijiannengliang2_pf1_chafen} are treated similarly. Thus, we obtain that
	\begin{align*}
		D\le C_2 (1+C_3 h ) +C_2 \Big(1+C_3 h^{\frac12}\Big) D^{\frac12},
	\end{align*}
	which proves \eqref{shijiannengliangguji2_chafen}. Combining this with Lemma~\ref{w_de_L_infty_chafen} yields \eqref{u_de_decay_chafen} as follows:
	\begin{align*}
		t^{\frac32} \de w_j^2
		&\le C_2\left[t^{\frac34}
		+t^{\frac12} \cdot t\sum_j \dfrac{\de w_j^2}{v_j} h
		+t^{\frac12} \left( t^2 \sum_k \dfrac{\vfi_k \dot{w}_k^2}{r_k^{2m}}h \right)^{\frac12}
		+\left( t^2 \sum_k \dfrac{\vfi_k \dot{w}_k^2}{r_k^{2m}}h \right) ^{\frac12}
		\left( t\sum_j \dfrac{\de w_j^2}{v_j} h \right) ^{\frac12} \right] \\
		&\le C_2\left[1+ 1+C_3 h +\left( 1+C_3 h^{\frac12}\right)^{\frac12}
		\left( 1+C_3 h^{\frac12}\right)^{\frac12}\left( 1+C_3 h\right)^{\frac12}\right] \\
		&\le C_2 \Big(1+C_3 h^{\frac14}\Big)^2.
	\end{align*}

	Proof of \eqref{v_jump_chafen} and \eqref{F_jump_chafen}. By mean value theorem, it follows from \eqref{v_L_infty_chafen}, \eqref{F_L_infty_chafen} and \eqref{r_1_r_2_chafen} that $C_2^{-1} \le \alpha_i \le C_2$. Recalling \eqref{neiyun2_chafen}, we obtain
	\begin{align}\label{v_jump_pf1_chafen}
		\de (\ln F_k) =\de (L_k) -m\de (\ln g_k).
	\end{align}
	Again let $L=\ln v$ and
	\begin{align*}
		[L_{k_i}]=\ln v_{k_i+\frac12} -\ln v_{k_i-\frac12}.
	\end{align*}
	Temporarily omitting subscripts, it follows from the difference equations \eqref{equa4_chafen} that, at $k = k_i$,
	\begin{align*}
		\dot{[L]}=-\vep^{-1} \al_i [L] +\vep^{-1} h r^{-m} \dot{u}
		+\vep^{-1} h r^{-m} \left( F_{+\frac12} -g \right) m \de \ln g
		+\vep^{-1} h\dfrac{mg}{r^{m+1}}\left( F_{+\frac12} -g \right),
	\end{align*}
	where
	\begin{align*}
		\al_i =-\dfrac{[p]_{k_i}}{[L]_{k_i}} + r_{k_i}^{-m} \left( \dfrac{F r^m}{v}\right)_{k_i+\frac12} \dfrac{[F]_{k_i}}{[\ln F]_{k_i}}.
	\end{align*}
	The solution of this first-order ODE is
	\begin{align*}
		&[L]-[L(0)]\exp{\int_0^t -\al_i(s) \vep^{-1}\,ds}\\
		&\quad=\dfrac{h}{\vep}\dfrac{u}{r^m}(t)
		-\dfrac{h}{\vep}\dfrac{u}{r^m}(0) \exp{\int_0^t -\al_i(s) \vep^{-1}\,ds}\\
		&\qquad +\dfrac{h}{\vep}\int_0^t \exp\left( {\int_s^t -\al_i(\tilde{s}) \vep^{-1}\,d\tilde{s}}\right)
		\left[ \dfrac{mu^2}{r^{m+1}} -\dfrac{\al}{\vep} \dfrac{u}{r^m}
		+ r^{-m} \left(\dfrac{F r^m}{v} \right) _{+\frac12} m \de \ln g
		+\dfrac{mg}{r^{m+1}} \left( F_{+\frac12} -g \right) \right](s)\,ds.
	\end{align*}
	By \eqref{gk_de_L_infty_chafen} and \eqref{r_1_r_2_chafen}, we obtain
	\begin{align*}
		\dfrac{h}{\vep}\int_0^t \exp\left( {\int_s^t -\al_i(\tilde{s}) \vep^{-1}\ d\tilde{s}}\right)
		r^{-m} \left(\dfrac{F r^m}{v} \right) _{+\frac12} m \de \ln g \,ds
		\le C_2 h^{\frac12}.
	\end{align*}
	Similarly, from \eqref{F_L_infty_chafen} and \eqref{gk_L_infty_chafen} we obtain that
	\begin{align*}
		\dfrac{h}{\vep}\int_0^t \exp\left( {\int_s^t -\al_i(\tilde{s}) \vep^{-1}\ d\tilde{s}}\right)
		\dfrac{mg}{r^{m+1}} \left( F_{+\frac12} -g \right)  \,ds
		\le C_2 h
		\le C_2 h^{\frac12}.
	\end{align*}
	The remaining terms are obtained analogously. This proves \eqref{v_jump_chafen}. Then \eqref{F_jump_chafen} follows from \eqref{v_jump_chafen} together with \eqref{v_jump_pf1_chafen}. We have that
	\begin{align*}
		&\left| [\ln F_{k_i}]-[\ln F_{k_i}(0)]\exp{\int_0^t -\al_i(s) \vep^{-1}\ ds} \right|\\
		&\quad\le \left| [\ln v_{k_i}]-[\ln v_{k_i}(0)]\exp{\int_0^t -\al_i(s) \vep^{-1}\ ds}
		\right| +m \left| \de  g_{k_i}(t) h\right|
		+C_2 \left| \de  g_{k_i}(0) h\right|\\
		&\quad\le C_2 h^{\frac12},
	\end{align*}
	which proves \eqref{F_jump_chafen}. Then we complete the proof of Proposition~\ref{theorem2_2_chafen}.
\end{proof}

\section{Exterior Lagrangian Solutions}
This section is devoted to the application of the difference scheme introduced in Section 2 to prove the existence of solutions to the Lagrangian system \eqref{equa3_lagelangri} in the exterior of a ball of positive radius $a$. The notation for H\"{o}lder norms used below is standard.
\begin{align*}
	\langle z \rangle_{[a,b] \times [\tau,T]}^{p,q}
	= \sup\left\{ \frac{|z(x_2,t_2) - z(x_1,t_1)|}{|x_2 - x_1|^p + |t_2 - t_1|^q},\ (x_1,t_1) \neq (x_2,t_2) \in [a,b] \times [\tau,T] \right\},
\end{align*}
etc. Define $B([0,\infty); X)$ as the set of functions $\varphi = \varphi(t)$ mapping $[0,\infty)$ into a Banach space $X$ for which $\sup_{t \ge 0} \|\varphi(t)\|_X < \infty$. Here $n$ is the dimension of the Euclidean space where the problem is considered, and $m = n-1$.
%
%
\begin{Proposition}\label{theorem3_1_lagelangri}
	Let $P$, $p$, and $\psi$ be as in Lemma~\ref{lemma2_1_v_p_property}, and assume that the initial data $(v_0, u_0, F_0, g_0)$ for system \eqref{equa3_lagelangri} is prescribed and satisfies
	\begin{gather}
		\int_0^{\infty} \left[ \dfrac{1}{2} u_0^2 +\psi(v_0) +\dfrac{1}{2} \left( F_0 -1 \right)^2
		+\dfrac{m}{2} \left( g_0 -1 \right)^2 \right] \,dx \le C_0,
		\label{basic_energy_estimate_t_0_lagelangri}\\
		C_1^{-1} \le v_0(x),\,g_0(x) \le C_1,
		\label{v0g0_L_infty_lagelangri}\\
		\sum_{i=0}^N \int_{y_i}^{y_{i+1}} v_0'(x)^2 r_0(x)^{2m} \,dx
		+\sum_{i=0}^N \left| [ v_0(y_i) ] \right| \le C_1,
		\label{v_0_H_1_qiuduichen}\\
		\left( \dfrac{F r^m}{v}\right)_x =\dfrac{mg}{r},\quad \dfrac{F g^m}{v} (x,t)=1,
		\label{neiyun1_lagelangri}\\
		|r_0(x)^n g_0'(x) |\le C(C_1),
		\label{g0_de_L_infty_lagelangri}
	\end{gather}
	for some constants $C_0$ and $C_1$. Here $r_0$ is given by
	\begin{align}\label{r_0_n_intx_lagerangri}
		r_0(x)^n = a^n +n\int_0^x v_0(y) \,dy,
	\end{align}
	where $[v_0(y_i)]$ denotes the jump $v_0(y_0+0) - v_0(y_0 -0)$, and $0=y_0<y_1<\cdots<y_N<y_{N+1}=\infty$. Then there exists a global solution $(v, u, F, g, r)$ to the system \eqref{equa3_lagelangri} with initial data $(v_0, u_0, F_0, g_0, r_0)$, satisfying:
	\begin{gather}
		v_t=(r^m u)_x \in C\big((0,\infty); L^2[0,\infty)\big);
		\label{v_t_Sobolev_lagelangri}\\
		tu_t=tr^m\left(\dfrac{\vep (r^m u)_x}{v} -p(v) +\dfrac{F^2}{v} \right)_x
		+t\dfrac{m(F^2-g^2)}{r} \in L^{\infty}\big((0,T);L^2[0,\infty)\big) ;
		\label{tu_t_Sobolev_lagelangri}\\
		F_t= u_x \dfrac{F r^m}{v}  \in C\big((0,\infty); L^2[0,\infty)\big);
		\label{F_t_Sobolev_lagelangri}\\
		g_t =\dfrac{u}{r}g \in C\big((0,\infty); L^2[0,\infty)\big);
		\label{g_t_Sobolev_lagelangri}
	\end{gather}
	
	\begin{align}
		\begin{cases}\label{v_1_C_L_2_Sobolev_lagelangri}
			v - 1 \in C\big([0,\infty); L^2[0,\infty)\big) \cap B\big([0,\infty); H^1(y_i,y_{i+1})\big),\quad i = 0,\dots,N, \\
			v(\cdot,0) = v_{0};
		\end{cases}\\
		\begin{cases}\label{u_0_C_L_2_Sobolev_lagelangri}
			u \in C\big([0,\infty); L^2[0,\infty)\big) \cap C\big((0,\infty); H^1_0[0,\infty)\big), \\
			u(\cdot,0) = u_{0};
		\end{cases}\\
		\begin{cases}\label{F_1_C_L_2_Sobolev_lagelangri}
			F - 1 \in C\big([0,\infty); L^2[0,\infty)\big) \cap B\big([0,\infty); H^1(y_i,y_{i+1})\big),\quad i = 0,\dots,N, \\
			F(\cdot,0) = F_{0};
		\end{cases}\\
		\begin{cases}\label{g_1_C_L_2_Sobolev_lagelangri}
			g - 1 \in C\big([0,\infty); L^2[0,\infty)\big) \cap B\big([0,\infty); H^1(y_i,y_{i+1})\big),\quad i = 0,\dots,N, \\
			g(\cdot,0) = g_{0};
		\end{cases}\\
		\begin{cases}\label{r_C_L_2_Sobolev_lagelangri}
			r \in C\big([0,\infty)^2\big) \cap C^1\big([0,\infty)\times (y_i,y_{i+1})\big)\quad i = 0,\dots,N, \\
			r(\cdot,0) = r_{0}.
		\end{cases}
	\end{align}
	$(v, u, F, g, r)$ constitutes a weak solution of the system \eqref{equa3_lagelangri}, both in the distributional sense on $(0,\infty)^2$ and in the sense that
	\begin{align}\label{v_weak_lagelangri}
		\int_0^\infty v\varphi \bigg|_{t_1}^{t_2}\,dx + \int_{t_1}^{t_2} \int_0^\infty \left( -v\varphi_t + r^m u\varphi_x \right)\,dxdt = 0,
	\end{align}
	for any $0 \le t_1 < t_2$ and $\varphi \in C^1(\mathbb{R}^2)$ with $\operatorname{supp} \varphi \cap ([0,\infty) \times [t_1, t_2])$ compact;
	\begin{align}\label{u_weak_lagelangri}
		&\int_0^\infty u\varphi \bigg|_{t_1}^{t_2}\,dx
		+ \int_{t_1}^{t_2} \int_0^\infty \left[-u\varphi_t - p(v)(r^m\vfi)_x \right]\,dxdt
		+ \vep\int_{t_1}^{t_2} \int_0^\infty \dfrac{(r^m u)_x (r^m \vfi)_x}{v} \,dxdt\\
		&\quad= \int_{t_1}^{t_2} \int_0^\infty -\dfrac{F^2}{v} (r^m\vfi)_x
		+\dfrac{m(F^2-g^2)}{r}\vfi\,dxdt,\nonumber
	\end{align}
	for any $0 \le t_1 < t_2$ and $\varphi$ satisfying \eqref{v_weak_lagelangri} with $\varphi(0,t) = 0$ for $t_1 \le t \le t_2$;
	\begin{align}\label{F_weak_lagelangri}
		\int_0^\infty F\varphi \bigg|_{t_1}^{t_2}\,dx
		-\int_{t_1}^{t_2} \int_0^\infty  F\varphi_t  \,dx dt
		+\int_{t_1}^{t_2} \int_0^\infty \dfrac{mgu}{r}\vfi +\dfrac{Fr^m}{v}u\vfi_x\,dxdt = 0,
	\end{align}
	for $0\le t_1<t_2$ and $\vfi$ as in \eqref{v_weak_lagelangri};
	\begin{align}\label{g_weak_lagelangri}
		\int_0^\infty g\varphi \bigg|_{t_1}^{t_2}\,dx
		-\int_{t_1}^{t_2} \int_0^\infty  g\varphi_t  \,dx dt
		=\int_{t_1}^{t_2} \int_0^\infty \dfrac{gu}{r}\vfi \,dxdt,
	\end{align}
	for $0\le t_1<t_2$ and $\vfi$ as in \eqref{v_weak_lagelangri}; and
	\begin{gather}
		r(x,t)^n = a^n + n \int_0^x v(y,t) \,dy,
		\label{r_n_intx_lagerangri}\\
		r(x,t) = r_0(x) +\int_0^t u(x,s) \,ds.
		\label{r_intt_lagerangri}
	\end{gather}
	The following energy and regularity estimates hold for the solution $(v, u, F, g, r)$:
	\begin{gather}
		\int_0^{\infty} \left[ \frac{1}{2} u(x,t) ^2 +\psi (v(x,t))
		+\frac12 (F-1)^2 +\frac{m}{2}(g-1)^2 \right]\,dx
		+\int_0^{\infty} \int_0^t \dfrac{\vep (r^m u)_x^2}{v} \,dsdx\le C_0,
		\label{basic_energy_estimate_t_t_lagelangri} \\
		a^n + n x \psi^{-1} \left( \dfrac{C_0}{x}\right) \le r(x,t)^n \le a^n + C(C_0+x),
		\label{a_r_a_lagelangri}
	\end{gather}
	with $\psi^{-1}$ and $C$ given in \eqref{a_r_a_chafen}. Furthermore, for each $\mu > 0$ and $T > 0$, there exists a constant $C_2 = C_2(\mu, T, C_0, C_1)$, independent of $a$, $\{y_i\}$, and $N$, such that
	\begin{gather}
		C_2^{-1} \le v(x,t) \le C_2 ,\quad x \ge \mu , 0\le t\le T;
		\label{v_L_infty_lagelangri}\\
		C_2^{-1} \le F(x,t) \le C_2 ,\quad x \ge \mu , 0\le t\le T;
		\label{F_L_infty_lagelangri}\\
		C_2^{-1} \le g(x,t) \le C_2 ,\quad x \ge \mu , 0\le t\le T;
		\label{g_L_infty_lagelangri}\\
		\int_{\mu}^{\infty} \left( v(x,t)-1\right) ^2 \,dx \le C_2,\quad 0\le t\le T;
		\label{v_L_2_lagelangri}\\
		\left| g_x(x,t)\right| \le C_2 , \quad x \ge \mu , 0\le t\le T;
		\label{g_de_L_infty_lagelangri}\\
		\sum_{i=0}^{N} \int_{y_i}^{y_{i+1}} \chi(x) v_x(x,t)^2 r(x,t)^{2m}\,dx \le C_2, \quad 0\le t\le T;
		\label{v_de_L_2_lagelangri}\\
		\sum_{i=0}^{N} \int_{y_i}^{y_{i+1}} \chi(x) F_x(x,t)^2 r(x,t)^{2m}\,dx \le C_2, \quad 0\le t\le T;
		\label{F_de_L_2_lagelangri}\\
		\sum_{i=0}^{N} \int_{y_i}^{y_{i+1}} \chi(x) g_x(x,t)^2 r(x,t)^{2m}\,dx \le C_2, \quad 0\le t\le T,
		\label{g_de_L_2_lagelangri}
	\end{gather}
	with $\chi$ being the characteristic function of $[\mu, \infty)$;
	\begin{gather}
		\int_{0}^{t} \int_{\mu}^{\infty} t u_t^2\,dxdt
		+\sup_{ 0\le t\le T} t \int_{\mu}^{\infty} (r^m u)_x^2\,dx \le C_2;
		\label{shijiannengliangguji1_lagelangri}\\
		\int_{0}^{t} \int_{\mu}^{\infty} \dfrac{t^2 (r^m u)_{xt}^2}{v} \,dxdt
		+\esssup_{ 0\le t\le T} t^2 \int_{\mu}^{\infty} u_t^2\,dx \le C_2;
		\label{shijiannengliangguji2_lagelangri}\\
		\big| u(x,t) \big| \le C_2 t^{-\frac14}, \quad x \ge \mu , 0< t\le T;
		\label{u_decay_lagelangri}\\
		\big| (r^m u)_x(x,t) \big| \le C_2 t^{-\frac34}, \quad x \ge \mu , 0< t\le T;
		\label{u_de_decay_lagelangri}\\
		[\ln v(y_i,t)] = [\ln v_{0}(y_i)] \exp{\left( -\vep ^{-1} \int_{0}^{t} \al_i (s) \,ds\right) };
		\label{v_jump_lagelangri}\\
		[\ln F(y_i,t)] = [\ln F_{0}(y_i)] \exp{\left( -\vep ^{-1} \int_{0}^{t} \al_i (s) \,ds\right) },
		\label{F_jump_lagelangri}
	\end{gather}
	where
	\begin{align*}
		\al_i(t)= -\dfrac{[p(v(y_i,t))]}{[\ln v(y_i,t)]}
		+\dfrac{F(y_i,t)}{v(y_i,t)}\cdot \dfrac{[F(y_i,t)]}{[\ln F(y_i,t)]}
		\in [C_2^{-1},C_2]
	\end{align*}
	for $ y_i \ge \mu $ and $ 0\le t\le T$;
	\begin{gather}
		\left| v(x_2,t_2) -v(x_1,t_1 )\right| \le C_2\left[ \left| x_2-x_1\right|^{\frac12} + \be_i^{-\frac12}\left| t_2-t_1\right|^{\frac14} \right],
		\label{v_holder_estimate_lagelangri}
	\end{gather}
	for all $0 \le t_1, t_2 \le T$ and for any $x_1, x_2 \in (y_i, y_{i+1})$ with $y_i \ge \mu$. Here
	\begin{equation*}
		\be_i =
		\begin{cases}
			y_{i+1} - y_i,\quad &0 \leq i \leq N-1, \\
			1,\quad &i = N;
		\end{cases}
	\end{equation*}
	\begin{gather}
		\left| F(x_2,t_2) -F(x_1,t_1 )\right| \le C_2\left[ \left| x_2-x_1\right|^{\frac12} + \be_i^{-\frac12}\left| t_2-t_1\right|^{\frac14} \right],
		\label{F_holder_estimate_lagelangri}
	\end{gather}
	for any $0 \le t_1, t_2 \le T$, for every $x_1, x_2 \in (y_i, y_{i+1})$, and for $\beta_i$ given by \eqref{v_holder_estimate_lagelangri} with $y_i \ge \mu$;
	\begin{gather}
		\left| g(x_2,t_2) -g(x_1,t_1 )\right| \le C_2\left[ \left| x_2-x_1\right| +\left| t_2-t_1\right|^{\frac13} \right],
		\quad x_1,x_2\ge \mu,0\le t_1,t_2\le T;
		\label{g_holder_estimate_lagelangri}\\
		\left\langle u \right\rangle _{[\mu,\infty) \times [\tau ,T]}^{1,\frac13} \le C_2 \tau^{-\frac34};
		\label{u_holder_estimate_lagelangri}\\	
		\left\langle \dfrac{\vep (r^m u)_x}{v} -p(v)+\dfrac{F^2}{v} \right\rangle _{[\mu,\infty) \times [\tau ,T]}^{\frac12,\frac14} \le C_2 \tau^{-1};
		\label{u_de_holder_estimate_lagelangri}\\
		\| v(\cdot , t_2) -v(\cdot , t_1) \|_{L^2[\mu,\infty)}
		\le C_2 \left| t_2 -t_1 \right|^{\frac12},
		\quad 0\le t_1,t_2\le T;
		\label{v_C_L_2_estimate_lagelangri}\\	
		\| F(\cdot , t_2) -F(\cdot , t_1) \|_{L^2[\mu,\infty)}
		\le C_2 \left| t_2 -t_1 \right|^{\frac12},
		\quad 0\le t_1,t_2\le T;
		\label{F_C_L_2_estimate_lagelangri}\\
		\| g(\cdot , t_2) -g(\cdot , t_1) \|_{L^2[\mu,\infty)}
		\le C_2 \left| t_2 -t_1 \right|^{\frac12},
		\quad 0\le t_1,t_2\le T;
		\label{g_C_L_2_estimate_lagelangri}\\
		\| u(\cdot , t_2) -u(\cdot , t_1) \|_{L^2[\mu,\infty)}
		\le C_2 \tau^{-\frac12} \left| t_2 -t_1 \right|^{\frac12},
		\quad 0<\tau \le t_1,t_2\le T;
		\label{u_C_L_2_estimate_lagelangri}\\
		\| (r^m u)_x(\cdot , t_2) -(r^m u)_x(\cdot , t_1)
		\|_{L^2[\mu,\infty)}
		\le C_2 \tau^{-1} \left| t_2 -t_1 \right|^{\frac12},
		\quad 0<\tau \le t_1,t_2\le T.
		\label{u_de_C_L_2_estimate_lagelangri}
	\end{gather}
	Finally, there exists a constant $C_3 = C_3(a, T, C_0, C_1)$, independent of $\{y_i\}$ and $N$, such that \eqref{v_L_infty_lagelangri}-\eqref{u_de_C_L_2_estimate_lagelangri} are valid for $\mu = 0$, provided that $C_2$ is replaced by $C_3$ everywhere.
\end{Proposition}
\begin{proof}[	Proof of Proposition~\ref{theorem3_1_lagelangri}]
	First, we may assume without loss of generality that $v_0(x) = \tilde{v}$ for $x \ge b$ with some $b > 0$: once the proposition is proved under this assumption, we can truncate $v_0$ to obtain a solution $(v^b, u^b, F^b, g^b, r^b)$ that satisfies the assertions of the proposition with constants $C_0, \dots, C_3$ independent of $b$. A simple limiting argument then yields a convergent subsequence as $b \to \infty$.

	Let $h^{-1}$ be a sufficiently large positive integer. As in Section 2, we introduce the grid points $x_k = kh$ for $k = 0, 1, 2, \dots$ and $x_j = jh$ for $j = \frac12, \frac32, \dots$. We take
	\begin{align*}
		&v_j(0)=v_0(x_{j-}),\,
		F_j(0)=F_0(x_{j-}),\,
		g_j(0)=g_0(x_{j-}),\quad j=\frac12,\frac32,\cdots\\
		&u_k(0)=h^{-1} \int_{x_{k-\frac12}}^{x_{k+\frac12}} u_0(x)\,dx,\,
		g_k(0)=h^{-1} \int_{x_{k-\frac12}}^{x_{k+\frac12}} g_0(x)\,dx
		,\quad k=1,2,\cdots\\
		&r_k(0)^n =a^n +n\sum_{j<k} v_j(0) h ,\,
		r_j^m(0)=\frac12 \left( r_{j+\frac12}^m(0)+r_{j-\frac12}^m(0)\right) .
	\end{align*}
	The points $x_{k_i}$ are defined by
	\begin{equation*}
		x_{k_i}-\frac{h}{2}\le y_i < x_{k_i}+\frac{h}{2}.
	\end{equation*}
	We then have:
	\begin{Lemma}\label{Lemma3_1}
		The mesh functions $\{v_j(0), u_k(0), r_k(0), F_j(0), g_k(0), r_j(0), g_j(0)\}$ constructed above satisfy the hypotheses \eqref{basic_energy_estimate_t_0_chafen}-\eqref{gj0_de_L_infty_chafen} of Proposition~\ref{theorem2_2_chafen} with $C_0$ and $C_1$ replaced respectively by $C_0 + C_4 h$ and $C_1 + C_4 h^{1/2}$, where the constant $C_4$ depends on $C_0, C_1, N, \{y_i\}, a$, and $b$, but is independent of $h$.
	\end{Lemma}


	\begin{proof}
		It holds that
		\begin{align*}
			\frac{m}{2} \sum_{k=0}^\infty (g_k(0)-1)^2 h
			&\le \frac{m}{2}  \sum_{k=1}^\infty h^{-1}\int_{x_{k-\frac12}}^{x_{k+\frac12}} (g_0(x)-1)^2 \,dx \int_{x_{k-\frac12}}^{x_{k+\frac12}} 1^2 \,dx
			+\frac{m}{2} (g_0(0)-1)h\\
			&\le \frac{m}{2}
			\int_{0}^{\infty} (g_0(x)-1)^2 \,dx
			+C_1 h.
		\end{align*}
		Together with the remaining terms, this proves \eqref{basic_energy_estimate_t_0_chafen}.
		We start the proof of \eqref{gj0_de_L_infty_chafen} with the following observation:
		\begin{align*}
			|\de g_j(0) h|
			=\left| h^{-1}\int_{x_j}^{x_{j+1}} g_0(x)\,dx
			-h^{-1}\int_{x_{j-1}}^{x_{j}} g_0(x)\,dx \right|
			\le |g_0'(\ze)|2h,\quad \exists \ze\in (x_{j-1},x_{j+1}).
		\end{align*}
		In addition, it holds that
		\begin{align*}
			r_j^n(0)
			&\le C_3|r_{j+\frac12}^n(0)-r_0^n(x_{j+\frac12})|
			+C_3|r_0^n(x_{j+\frac12})-r_0^n(\ze)|+C_3|r_0^n(\ze)|\\
			&\le C_3(h+r_0^n(\ze)).
		\end{align*}
		Thus
		\begin{equation*}
			|r^n_j(0)\de g_j(0)|
			\le C_3 (|g_0'(\ze)|h + |r_0^n(\ze) g_0'(\ze)|)
			\le C_3h +C(C_1),
		\end{equation*}
		which proves \eqref{gj0_de_L_infty_chafen}. The rest of the terms are treated analogously, and this completes the proof of Lemma~\ref{Lemma3_1}.
	\end{proof}
	
	
	Proposition~\ref{theorem2_2_chafen} therefore guarantees that the scheme~\eqref{equa4_chafen} with the above initial data possesses a global solution $\{v_j, u_k, F_j, g_k, r_k, g_j, r_j\}$ satisfying \eqref{basic_energy_estimate_t_t_chafen}-\eqref{F_jump_chafen}, albeit with $C_0$ and $C_1$ replaced respectively by $C_0 + C_4 h$ and $C_1 + C_4 h^{\frac12}$. By taking $h$ sufficiently small (depending on $C_4$), we may ensure that $C_0 + C_4 h \le 2C_0$ and $C_1 + C_4 h^{\frac12} \le 2C_1$. For such $h$, the estimates \eqref{v_L_infty_chafen}-\eqref{F_jump_chafen} hold exactly as originally stated.
	
	We construct approximate solutions $(v^h, u^h, F^h, r^h, g^h, \tilde{g}^h)$ as follows. For $j = \frac12, \frac32, \dots$, set $v^h(x_j, t) = v_j(t)$ and let $v^h(\cdot, t)$ be piecewise linear in $x$ on each interval $[x_j, x_{j+1}]$, except that it is constant in $x$ on $[0, x_{\frac12}]$ and on $[x_j, x_{k_i})$ and on $(x_{k_i}, x_{j+1}]$)  when $k_i = j + \frac12$. Define $F^h$ analogously: $F^h(x_j, t) = F_j(t)$ and $F^h(\cdot, t)$ is linear on each $[x_j, x_{j+1}]$, constant on the same exceptional intervals. Next, set $u^h(x_k, t) = u_k(t)$ and $w^h(x_k, t) = w_k(t) = r_k(t)^m u_k(t)$, and let $u^h(\cdot, t)$ and $w^h(\cdot, t)$ be linear in $x$ on each $[x_k, x_{k+1}]$. Furthermore, we define
	\begin{equation}\label{r_h_n_intx_lagerangri}
		r^h(x,t)^n = a^n + n \int_0^x v^h(y,t)\,dy.
	\end{equation}
	
	The approximate solution for $g$ is somewhat more complex. We define $g^h(x_k, t) =g_k(t)$, and take $g^h(\cdot, t)$ to be a linear function of $x$ on each interval $[x_k, x_{k+1}]$. Finally, we define $\tilde{g}^h(x_j,t)=g_j(t)$ and take $\tilde{g}^h(\cdot, t)$ to be a linear function of $x$ on each interval $[x_j, x_{j+1}]$, with the exception that $\tilde{g}^h(\cdot, t)$ is constant in $x$ on $[0, x_{\frac12}]$. It follows from Lemma~\ref{Lemma3_5_limitsolution_h0_lagelangri} that $g^h$ and $\tilde{g}^h$ converge to one and the same limit function.
	We start the proof of Lemma~\ref{Lemma3_3_point_estimate_lagelangri} with the following two auxiliary lemmas.
	\begin{Lemma}\label{Lemma3_2}
		If $r,s\ge C_2^{-1}$ and $|r^n-s^n|\le C_2 h$, it then follows that
		\begin{equation*}
			|r^m-s^m|\le C_2 h,\quad |r^{-2m}-s^{-2m}| \le C_2 r^{-2m} h.
		\end{equation*}
	\end{Lemma}
	\begin{proof}
		We only prove the case $r > s$, the case $r\le s$ is similar.
		\begin{align*}
			|r^m-s^m|< \dfrac{r^n-s^n}{s} \le  C_2 h,
		\end{align*}
		which proves the first equality. Additionally, we have
		\begin{align*}
			r^{2m}|r^{-2m}-s^{-2m}|
			=|s^m-r^m|  \left| \dfrac{1}{s^m} +\dfrac{1}{r^m} \right|
			\le C_2 h,
		\end{align*}
		which proves Lemma~\ref{Lemma3_2}.
	\end{proof}

	Taking $r=r_k(t)$ and $s=r^h(x_k,t)$, we have
	\begin{equation}\label{r_h_r_x_k_relationship_lagelangri}
		r^h(x_k , t)^{-2m}\le (1+C_3 h) r_k(t)^{-2m},\quad
		r_k(t)^{-2m} \le (1+C_3 h) r^h(x_k , t)^{-2m},
	\end{equation}
	which establishes that $r_k(t)$ and $r^h(x_k,t)$ are comparable.	
	\begin{Lemma}
		It holds that
		\begin{gather}
			|g_{k+1}(t)-g_k(t)|r_k^n(t)\le C_2 h,\quad x_k\ge \mu, 0\le t\le T;
			\label{De_gk_L_infty_jinsijie}\\
			|g_{j+1}(t)-g_j(t)|r_j^n(t)\le C_2 h,\quad x_j\ge \mu, 0\le t\le T;
			\label{De_gj_L_infty_jinsijie}\\
			|r_{k+1}(t)-r_k(t)|r_k^m(t)\le C_2 h,\quad x_k\ge \mu, 0\le t\le T;
			\label{De_rk_L_infty_jinsijie}\\
			|\hat{r}_{k+\frac12}(t)-r_k(t)|r_k^m(t)\le C_2 h,\quad x_k\ge \mu, 0\le t\le T;
			\label{De_rkrj_L_infty_jinsijie}\\
			|u_{k+1}(t)-u_k(t)|r_k^m(t)\le C_2(1+C_3 h^{\frac12})t^{-\frac34} h,\quad x_k\ge \mu, 0< t\le T;
			\label{De_uk_L_infty_jinsijie}\\
			|w_{k+1}(t)-w_k(t)|\le C_2(1+C_3 h^{\frac14})t^{-\frac34} h,\quad x_k\ge \mu, 0< t\le T;
			\label{De_wk_L_infty_jinsijie}\\
			(r^h)^n |g^h - \tilde{g}^h|(x,t) \le C_2(1+C_3 h) h,\quad x\ge \mu ,0\le t\le T;
			\label{De_gg_L_infty_jinsijie}\\
			(r^h)^n|g^h_x -\tilde{g}^h_x|(x,t) \le C_2(1+C_3h)h^{\frac12},\quad x\ge \mu,0\le t\le T.
			\label{De_gg_de_L_infty_jinsijie}
		\end{gather}
		Finally, there exists a constant $C_3 = C_3(a, T, C_0, C_1)$, independent of $\{y_i\}$ and $N$, such that \eqref{De_gk_L_infty_jinsijie}-\eqref{De_gg_de_L_infty_jinsijie} hold for $\mu = 0$, but with $C_2$ replaced by $C_3$ throughout.
	\end{Lemma}
	\begin{proof}
		\eqref{De_gk_L_infty_jinsijie}, \eqref{De_gj_L_infty_jinsijie}, \eqref{De_uk_L_infty_jinsijie} and \eqref{De_wk_L_infty_jinsijie} are obtained directly from \eqref{gj_de_L_infty_chafen}, \eqref{gk_de_L_infty_chafen}, \eqref{u_decay_chafen} and \eqref{u_de_decay_chafen}, respectively. \eqref{De_rk_L_infty_jinsijie} and \eqref{De_rkrj_L_infty_jinsijie} follow from the sixth equation in \eqref{equa4_chafen} and Lemma
		~\ref{lemma2_3_hat_rj_rk_rj}. For example,
		\begin{equation*}
			|\hat{r}_{k+\frac12} -r_k|
			<r_{k+1}-r_k
			=\frac{r_{k+1}^n -r_k^n }{\sum_{i=0}^m r_{k+1}^{m-i} r_k^i}
			<\frac{n v_{k+\frac12} h}{nr_k^m}
			\le C_2 r_k^{-m} h.
		\end{equation*}
		
		We concentrate on establishing \eqref{De_gg_L_infty_jinsijie} and \eqref{De_gg_de_L_infty_jinsijie}, which are instrumental in guaranteeing that the two approximate functions $g^h$ and $\tilde{g}^h$ converge to the same limit function.
		We have from \eqref{equa4_chafen} that
		\begin{align*}
			g_k=g_k(0)+\int_0^t \dfrac{u_k}{r_k} g_k\,dt,\quad
			g_j=g_j(0)+\int_0^t \dfrac{u_j}{\hat{r}_j} g_j\,dt.
		\end{align*}
		Recall the definitions of $\hat{r}_j$, $g^h$ and $\tilde{g}^h$ and let $u_j=\frac{u_{j+\frac12}+u_{j-\frac12}}{2}$ to obtain
		\begin{align*}
			2(g^h(x_j, t)-\tilde{g}^h(x_j,t))
			&=\int_0^t 2\left( \dfrac{u}{r}\right)_{j-\frac12}
			(g^h(x_j, t)-\tilde{g}^h(x_j,t))
			+\left( \dfrac{u_{j+\frac12}}{r_{j+\frac12}}-\dfrac{u_{j+\frac12}}{r_{j+\frac12}}\right) (g_{j+\frac12}-g_j)\,dt\\
			&\quad +\int_0^t \left( \dfrac{g}{\hat{r}}\right)_{j}
			\left[\left( \dfrac{u}{r}\right)_{j-\frac12}(\hat{r}_j-r_{j-\frac12})
			+\left(\dfrac{u}{r}\right)_{j+\frac12}(\hat{r}_j-r_{j+\frac12}) \right] \,dt\\
			&\quad+g_{j+\frac12}(0)+g_{j-\frac12}(0)-2g_j(0).
		\end{align*}
		The first term on the right-hand side of the above equation can be bounded by
		\begin{equation*}
			C_2\left( \int_0^t u_k^2\,dt\right) ^\frac12
			\left( \int_0^t  |g^h(x_j, t)-\tilde{g}^h(x_j,t)|^2 \,dt\right) ^\frac12
			\le C_2 \left( \int_0^t  |g^h(x_j, t)-\tilde{g}^h(x_j,t)|^2 \,dt\right) ^\frac12.
		\end{equation*}
		We shall prove that all the remaining terms are bounded by $C_2(1+C_3 h^{\frac12})r_j^{-n} h$. The second term can be bounded by
		\begin{align*}
			h	\int_0^t \left|\de\left( \frac{u}{r} \right)_j \right| \,dt
			\le C_2 h\int_0^t
			\left|\frac{\de u_j}{r_{j+\frac12}}
			-\frac{u_{j-\frac12} \de r_j}{r_{j+\frac12} r_{j-\frac12}} \right|\,dt
			\le C_2(1+C_3 h^{\frac12})r_j^{-n} h.
		\end{align*}
		In addition, it holds that
		\begin{align*}
			\int_0^t \left( \dfrac{g}{\hat{r}}\right)_{j}
			\left[
			\left( \dfrac{u}{r}\right)_{j-\frac12}
			(\hat{r}_j-r_{j-\frac12})
			+\left(\dfrac{u}{r}\right)_{j+\frac12}
			(\hat{r}_j-r_{j+\frac12}) \right] \,dt
			\le C_2 r_j^{-n-1}h\int_0^t \big|u_{j-\frac12}\big|+\big|u_{j+\frac12}\big|\,dt
			\le C_2 r_j^{-n-1}h
		\end{align*}
		and
		\begin{align*}
			g_{j+\frac12}(0)+g_{j-\frac12}(0)-2g_j(0)
			&=g_0(\xi_1)+g_0(\xi_2)-2g_0(x_j)\\
			&=g_0'(\eta_1)(\xi_1-x_j) +g_0'(\eta_2)(\xi_2-x_j)\\
			&\le C_2(1+C_3 h )(r^h)^{-n}h.
		\end{align*}	
		The estimate
		\begin{align*}
			& \left| g^h(x_j, t) - \tilde{g}^h(x_j, t) \right| \le C_2 (1 + C_3 h^{\frac12}) r_j^{-n} h
		\end{align*}
		follows from Gronwall's inequality. By examining the two cases $x \in [x_j, x_{j+\frac12}]$ and $x \in [x_{j-\frac12}, x_j]$ separately, together with \eqref{r_h_r_x_k_relationship_lagelangri}, we can prove \eqref{De_gg_L_infty_jinsijie}. For instance,
		let $p$ be a positive integer. Whenever $x \in \bigcup_{p=0}^{\infty} [ph, (p+\tfrac12)h]$, there exist points $x_{j_0}$ and $x_{j_0-\frac12}$ with $x_{j_0-\frac12} \le x \le x_{j_0}$; then we have		
		\begin{align*}
			\left|g^h(x,t)-\tilde{g}^h(x,t) \right|
			&\le \left|g^h(x,t)-g^h(x_{j_0},t) \right|
			+ \left|g^h(x_{j_0},t)-\tilde{g}^h(x_{j_0},t) \right|
			+ \left|\tilde{g}^h(x_{j_0},t)-\tilde{g}^h(x,t) \right|\\
			&\le |g_{j_0+\frac12}-g_{j_0-\frac12}|
			+ \left|g^h(x_{j_0},t)-\tilde{g}^h(x_{j_0},t) \right|
			+|g_{j_0}-g_{j_0-1}|\\
			&\le C_2 (1+C_3 h^{\frac12}) r_j^{-n} h.
		\end{align*}
		The case $x \in \bigcup_{p=0}^{\infty} [(p+\tfrac12)h, (p+1)h]$ is handled analogously. \eqref{De_gg_de_L_infty_jinsijie} then follows from this and the definition of the limit.
	\end{proof}

	Proposition~\ref{theorem2_2_chafen} can therefore be restated for the approximate solutions $(v^h, u^h, F^h, g^h, r^h, \tilde{g}^h)$ as follows.
	\begin{Lemma}\label{Lemma3_3_point_estimate_lagelangri}
		The following properties hold for the approximate solutions $(v^h, u^h, F^h, g^h, r^h, \tilde{g}^h)$ constructed above:
		\begin{gather}\label{basic_energy_estimate_t_t_jinsijie}
			\int_0^\infty \left[ \frac{1}{2}(u^h)^2 + \psi(v^h) +\frac{1}{2}(F^h-1)^2 +\frac{m}{2}(g^h-1)^2\right](x,t) \,dx
			+ \int_0^t \int_0^\infty \frac{\varepsilon (w^h_x)^2}{v^h} \,dxds \le K, \quad t \ge 0,
		\end{gather}
		where $K=C_0+ (C_3+C_4)h^{\frac12}$;
		\begin{gather}\label{a_rh_a_jinsijie}
			a^n + n x \psi^{-1}\left( \frac{K}{x} \right) \le r^h(x,t)^n \le a^n + C(K + x),
		\end{gather}
		where $\psi^{-1}$ and $C$ are as defined in \eqref{a_r_a_chafen}. Given $T > 0$ and $\mu \ge 2h$, there exist constants $C_2 = C_2(\mu, T, C_0, C_1)$, independent of $a, b, h, \{y_i\}$, and $N$, and $C_3 = C_3(a, T, C_0, C_1)$, independent of $\mu, b, h, \{y_i\}$, and $N$, such that
		\begin{gather}
			C_2^{-1} \le v^h(x,t) ,\, F^h(x,t),\, g^h(x,t),\, \tilde{g}^h(x,t)\le C_2, \quad x \ge \mu, 0 \le t \le T;
			\label{vhFhgh_L_infty_jinsijie} \\
			\left\| g^h_x (r^h)^n\right\|_{L^{\infty}[\mu,\infty)}
			+ \left\| \tilde{g}^h_x (r^h)^n\right\|_{L^{\infty}[\mu,\infty)}\le C_2(1+C_3h),\quad 0\le t\le T;
			\label{gg_de_L_infty_jinsijie}\\
			\int_{\mu}^{\infty} (v^h(x,t)-1)^2 +(\tilde{g}^h(x,t)-1)^2 \,dx\le C_2,\quad 0\le t\le T;
			\label{vhgh_L_2_jinsijie} \\
			\sum_{i=0}^N \int_{y_i}^{y_{i+1}} \chi(x)\left[  (v^h_x)^2+(F^h_x)^2+(\tilde{g}^h_x)^2 \right] (r^h)^{2m}(x,t)\,dx \le C_2(1 + C_3 h), \quad 0 \le t \le T,
			\label{vhFhgh_de_L_2_jinsijie}
		\end{gather}
		where $\chi$ denotes the characteristic function of the interval $[\mu, \infty)$;
		\begin{gather}
			\int_0^T \int_\mu^\infty \frac{t (w^h_t)^2}{(r^h)^{2m}}\,dxdt
			+ \sup_{0 \le t \le T} t\int_\mu^\infty w_x^h(x,t)^2 \,dx \le C_2(1 + C_3 h);
			\label{shijiannengliangguji1_jinsijie} \\
			\int_0^T \int_\mu^\infty \frac{t^2 (w^h_{xt})^2}{v^h}\,dxdt + \sup_{0 \le t \le T} t^2 \int_\mu^\infty \left[ \frac{w_t^h}{(r^h)^m}(x,t) \right]^2\,dx \le C_2(1 + C_3 h^{\frac12});
			\label{shijiannengliangguji2_jinsijie} \\
			|u^h(x,t)| \le (C_2 + C_3 h^{\frac12}) t^{-\frac14}, \quad x \ge \mu, 0 < t \le T;
			\label{uh_decay_jinsijie}\\
			|w^h_x(x,t)| \le C_2(1 + C_3 h^{\frac14}) t^{-\frac34}, \quad x \ge \mu, 0 < t \le T;
			\label{uh_de_decay_jinsijie}\\
			\left| [\ln v^h(x_{k_i},t)] - [\ln v^h(x_{k_i},0)]\exp\left( -\varepsilon^{-1} \int_0^t \alpha_i^h(s) ds \right) \right| \le C_2 h^{\frac12};
			\label{vh_jump_jinsijie} \\
			\left| [\ln F^h(x_{k_i},t)] - [\ln F^h(x_{k_i},0)]\exp\left( -\varepsilon^{-1} \int_0^t \alpha_i^h(s) ds \right) \right| \le C_2 h^{\frac12},
			\label{Fh_jump_jinsijie}
		\end{gather}
		where
		\begin{align*}
			\alpha_i^h(t) = -\dfrac{[ p(v^h(x_{k_i},t)) ]}{[\ln v^h(x_{k_i},t)]} +\dfrac{F^h}{v^h}(x_{k_i+\frac12} , t)\cdot
			\dfrac{[F^h(x_{k_i},t)]}{[\ln F^h(x_{k_i},t)]} \in [C_2^{-1},C_2],
		\end{align*}
		for $x_{k_i}\ge \mu$ and $0\le t\le T$. Finally, for $\mu = 0$, the estimates \eqref{vhFhgh_L_infty_jinsijie}-\eqref{Fh_jump_jinsijie} hold with $C_2$ replaced by $C_3$ throughout.
	\end{Lemma}
	\begin{proof}
		The estimates \eqref{basic_energy_estimate_t_t_jinsijie}-\eqref{Fh_jump_jinsijie} follow readily from Proposition~\ref{theorem2_2_chafen}. For example, it holds that
		\begin{align*}
			C_2^{-1}
			\le \min\left\lbrace F_{j_0+1}(t),F_{j_0}(t)\right\rbrace
			\le F^h(x,t) \le
			\max\left\lbrace F_{j_0+1}(t),F_{j_0}(t)\right\rbrace
			\le C_2.
		\end{align*}		
		By the same argument, we obtain $C_2^{-1}\le v^h,g^h ,\tilde{g}^h\le C_2$ and complete the proof of \eqref{vhFhgh_L_infty_jinsijie}. Using \eqref{r_h_r_x_k_relationship_lagelangri}, we have that
		\begin{align*}
			&\sum_{i=1}^N \int_{y_i}^{y_{i+1}} \chi (F_x^h)^2 (r^h)^{2m}\,dx
			\le C(1+C_3 h ) \sum_{x_k\ge \frac{\mu}{2}}^{k\neq k_i} \de F_k^2 r_k^{2m} h
			\le C_2(1+C_3 h);\\
			&\sum_{i=1}^N \int_{y_i}^{y_{i+1}} \chi (\tilde{g}_x^h)^2 (r^h)^{2m}\,dx
			\le C(1+C_3 h ) \sum_{x_k\ge \frac{\mu}{2}}^{k\neq k_i} \de g_k^2 r_k^{2m} h
			\le C_2(1+C_3 h),
		\end{align*}	
		which proves \eqref{vhFhgh_de_L_2_jinsijie}.

		Now, we turn to the proof of \eqref{shijiannengliangguji2_jinsijie}, \eqref{vh_jump_jinsijie} and \eqref{Fh_jump_jinsijie}, which are somewhat more involved. From \eqref{r_h_r_x_k_relationship_lagelangri} and the definition of $w^h$, we choose $j_0$ so that $\mu-h<x_{j_0}\le\mu$. Then
		\begin{align*}
			\int_0^T \int_{\mu}^\infty \frac{t^2 (w_{xt}^h)^2}{v^h}\,dxdt
			\le C\int_0^T \sum_{j\ge j_0} \frac{t^2 \de \dot{w}_j^2}{v_j}h\,dt
			\le C\int_0^T \sum_{x_j\ge \frac{\mu}{2}} \frac{t^2 \de \dot{w}_j^2}{v_j}h\,dt,
		\end{align*}
		which is bounded by $C_2(1+C_3h^{\frac12})$, by \eqref{shijiannengliangguji1_chafen}.
		Similarly, we get
		\begin{align*}
			t^2 \int_{\mu}^{\infty} \dfrac{(w_t^h)^2}{(r^h)^{2m}}\ dx
			\le Ct^2\sum_{x_k \ge \frac{\mu}{2}} \dfrac{\dot{w}_k^2}{r^h(x_k,t)^{2m}} h
			\le Ct^2(1+C_3 h) \sum_{x_k \ge \frac{\mu}{2}}\dfrac{t^2 \dot{w}_k^2}{r_k^{2m}}h
			\le C_2(1+C_3h^{\frac12}).
		\end{align*}
	Taking the supremum over $t\in[0,T]$, we obtain \eqref{shijiannengliangguji2_jinsijie}.
		
		For \eqref{vh_jump_jinsijie}, the mean value theorem gives $C_2^{-1} \le \al_i^h(t)\le C_2$. Combined with \eqref{r_1_r_2_chafen}, this yields $| \al_i^h(t) - \al_i(t) |\le C_2 h$. \eqref{vh_jump_jinsijie} then follows from
		\begin{align*}
			&\left|[\ln v_{k_i}(0)]\exp\left( -\varepsilon^{-1} \int_0^t \alpha_i(s) \,ds \right)-[\ln v_{k_i}(0)]\exp\left( -\varepsilon^{-1} \int_0^t \alpha_i^h(s) \,ds \right) \right|\\
			&\quad \le \left| [\ln v_{k_i}(0)]\right|
			\exp\left( -\varepsilon^{-1} \int_0^\xi \alpha_i(s)-\alpha_i^h(s) \,ds \right) \vep^{-1} \left| \alpha_i(\xi)-\alpha_i^h(\xi) \right| \\
			&\quad \le C_2 h^{\frac12}.
		\end{align*}
		To prove \eqref{Fh_jump_jinsijie}, we have that
		\begin{align*}
			&\left| [\ln F^h(x_{k_i},t)] - [\ln F^h(x_{k_i},0)]\exp\left( -\varepsilon^{-1} \int_0^t \alpha_i^h(s) ds \right) \right| \\
			&\quad \le C_2 h^{\frac12}
			+\left| [\ln F_{k_i}(0)]\right|
			\left| \exp\left( -\varepsilon^{-1} \int_0^t \alpha_i(s)-\alpha_i^h(s) ds \right) -1 \right| \\
			&\quad =C_2 h^{\frac12} +\left| [\ln v_{k_i}(0)]\right|
			\exp\left( -\varepsilon^{-1} \int_0^\xi \alpha_i(s)-\alpha_i^h(s) ds \right) \vep^{-1} \left| \alpha_i(\xi)-\alpha_i^h(\xi) \right|
			+m|[\ln g_{k_i}(0)]|\\
			&\quad \le C_2 h^{\frac12}.
		\end{align*}
		The remaining estimates in Lemma~\ref{Lemma3_3_point_estimate_lagelangri} are established analogously.
	\end{proof}
	
	The following lemma collects various properties of the approximate solution $(v^h$, $u^h$, $F^h$, $g^h$, $\tilde{g}^h$, $r^h)$, all of which follow from the estimates \eqref{basic_energy_estimate_t_t_jinsijie}-\eqref{Fh_jump_jinsijie}:
	\begin{Lemma}\label{Lemma3_4_holder_estimate_lagelangri}
		With $\mu,\, T,\, C_2$, and $C_3$ in Lemma~\ref{Lemma3_3_point_estimate_lagelangri}, let $\tau \in (0,1]$. Then,
		\begin{gather}
			|v^h(x_2,t_2) - v^h(x_1,t_1)| \le C_2 \left[ |x_2 - x_1|^{\frac12} + (\beta_i^h)^{-\frac12} |t_2 - t_1|^{\frac14} +h^{\frac12} \right],
			\label{vh_equicontinuity_jinsijie}
		\end{gather}
		for $t_1, t_2 \in [0,T]$ and $x_1, x_2 \in (x_{k_i}, x_{k_{i+1}})$ whenever $x_{k_i} \ge \mu $. Here,
		\begin{align*}
			\beta_i^h = \begin{cases}
				|x_{k_{i+1}} - x_{k_i}|, & 0 \le i \le N-1 \\
				1, & i = N;
			\end{cases}
		\end{align*}
		\begin{gather}
			|F^h(x_2,t_2) - F^h(x_1,t_1)| \le C_2 \left[ |x_2 - x_1|^{\frac12} + (\beta_i^h)^{-\frac12} |t_2 - t_1|^{\frac14} +h^{\frac12} \right],
			\label{Fh_equicontinuity_jinsijie}
		\end{gather}
		where $\beta_i$ is described as in \eqref{vh_equicontinuity_jinsijie};
		\begin{gather}
			|g^h(x_2,t_2) - g^h(x_1,t_1)| \le C_2 \left[ |x_2 - x_1| +  |t_2 - t_1|^{\frac13} +h^{\frac12}  \right];
			\label{gh_equicontinuity_jinsijie}\\
			|\tilde{g}^h(x_2,t_2) - \tilde{g}^h(x_1,t_1)| \le C_2 \left[ |x_2 - x_1| +  |t_2 - t_1|^{\frac13} +h^{\frac12}  \right];
			\label{gtildeh_equicontinuity_jinsijie}\\
			\langle u^h \rangle_{[\mu,\infty) \times [\tau,T]}^{1,\frac13}
			\le C_2(1 + C_3 h^{\frac12}) \tau^{-\frac34};
			\label{uh_equicontinuity_jinsijie} \\
			\langle w^h \rangle_{[\mu,\bar{x}) \times [\tau,T]}^{1,\frac13} \le C(C_2, \bar{x})(1 + C_3 h^{\frac12}) \tau^{-\frac34},
			\label{wh_equicontinuity_jinsijie}
		\end{gather}
		for $\bar{x} >\mu$;
		\begin{gather}
			\left| \left( \frac{\varepsilon w^h}{v^h} - p(v^h) +\frac{(F^h)^2}{v^h} \right)\right|_{(x_2,t_2)}^{(x_1,t_1)}
			\le C_2(1 + C_3 h^{\frac14}) \tau^{-1} \left[ |x_2 - x_1|^{\frac12} + |t_2 - t_1|^{\frac14} + h^{\frac12} \right],
			\label{uh_de_equicontinuity_jinsijie}
		\end{gather}
		for $t_1,t_2\in[\tau,T]$ and $x_1,x_2 \ge \mu$;
		\begin{gather}
			\|v^h(\cdot, t_2) - v^h(\cdot, t_1)\|_{L^2([\mu,\infty])} \le C_2 |t_2 - t_1|^{\frac12}, \quad 0 \le t_1, t_2 \le T;
			\label{vh_C_L_2_estimate_jinsijie} \\
			\|F^h(\cdot, t_2) - F^h(\cdot, t_1)\|_{L^2([\mu,\infty])} \le C_2 |t_2 - t_1|^{\frac12}, \quad 0 \le t_1, t_2 \le T;
			\label{Fh_C_L_2_estimate_jinsijie} \\
			\|g^h(\cdot, t_2) - g^h(\cdot, t_1)\|_{L^2([\mu,\infty])} \le C_2 |t_2 - t_1|^{\frac12}, \quad 0 \le t_1, t_2 \le T;
			\label{gh_C_L_2_estimate_jinsijie} \\
			\|u^h(\cdot, t_2) - u^h(\cdot, t_1)\|_{L^2([\mu,\infty])} \le C_2(1 + C_3 h^{\frac12}) \tau^{-\frac12} |t_2 - t_1|^{\frac12}, \quad \tau \le t_1, t_2 \le T;
			\label{uh_C_L_2_estimate_jinsijie} \\
			\|w_x^h(\cdot, t_2) - w_x^h(\cdot, t_1)\|_{L^2([\mu,\infty])} \le C_2(1 + C_3 h^{\frac12}) \tau^{-1} |t_2 - t_1|^{\frac12}, \quad \tau \le t_1, t_2 \le T;
			\label{uh_de_C_L_2_estimate_jinsijie} \\
			\left\| \frac{\partial}{\partial t}(r^h)^n - n w^h \right\|_{L^\infty([0,\infty) \times [\tau,T])} \le C_3 \tau^{-\frac34} h.
			\label{rh_n_par_nw_L_infty_jinsijie}
		\end{gather}
		In addition, the bounds \eqref{vh_equicontinuity_jinsijie}-\eqref{uh_de_C_L_2_estimate_jinsijie} remain valid for $\mu = 0$, provided that $C_2$ is replaced by $C_3$ everywhere.
	\end{Lemma}
	\begin{proof}
		Since the proofs of the H\"{o}lder estimates \eqref{vh_equicontinuity_jinsijie}-\eqref{rh_n_par_nw_L_infty_jinsijie} are analogous, we turn to the proof of the most difficult cases, namely \eqref{Fh_equicontinuity_jinsijie} and \eqref{uh_de_equicontinuity_jinsijie}. We shall show first that
		\begin{equation}\label{Fh_equicontinuity_pf1_jinsijie}
			|F_{j'}(t_2)-F_{j}(t_1)|\le C_2\left[ |x_{j'}-x_j|^{\frac12}
			+(\be_i^h)^{-\frac12}|t_1-t_2|^{\frac14} \right],
		\end{equation}
		for $t_1,t_2\in[0,T]$ and $x_{j'},x_j\in(x_{k_i},x_{k_{i+1}})$ when $x_{k_i}\ge\mu$. We first observe from \eqref{F_de_L_2_chafen} that
		\begin{align}\label{Fh_equicontinuity_pf2_jinsijie}
			|F_j(t)-F_{j'}(t)|
			=\left| \sum_{j<k<j'} \de F_k h\right|
			\le C_2\left| x_j-x_{j'}\right| ^{\frac12}.
		\end{align}
		To derive a time-regularity bound for $\{F_j\}$, we apply  \eqref{v_L_infty_chafen}, \eqref{F_L_infty_chafen}, \eqref{rkrj_minus1_L_infty_chafen} and \eqref{r1_r2_L_infty_chafen} to obtain the estimate
		\begin{align*}
			|\dot{F}_j|
			=\dfrac{F_j}{v_j} \dfrac{r_j^m}{r_{j+\frac12}^m}
			\left(\de w_j -\dfrac{mv_j}{\hat{r}_j}u_{j-\frac12} \right)
			\le C_2\left( |\de w_j|+|u_{j-\frac12}|\right),
		\end{align*}
		which shows that
		\begin{align*}
			\int_{t_1}^{t_2} \sum_{k_i<j<k_{i+1}} \dot{F}_j^2 h \,dt,
			\le C_2
		\end{align*}
		by virtue of \eqref{basic_energy_estimate_t_t_chafen}. Using the above estimate together with \eqref{Fh_equicontinuity_pf2_jinsijie} and summing over $j = k_i + \frac12, \dots, k_{i+1} - \frac12$ yields
		\begin{align*}
			\left| F_{j_0}(t_2)-F_{j_0}(t_1)\right|
			&\le \frac{1}{x_{k_{i+1}}-x_{k_i}} \sum_{k_i<j<k_{i+1}} \left| F_j(t_2)-F_j(t_1)\right| h +C_2 (k_{i+1}-k_i)^{\frac12} h^{\frac12}\\
			&\le \left( \be_i^h\right)^{-1}
			\left( \int_{t_1}^{t_2} \sum_j \dot{F}_j^2 h \,dt \right)^{\frac12}
			\left( \int_{t_1}^{t_2} \sum_j  h \,dt \right)^{\frac12}
			+C_2 \left( \be_i^h\right)^{\frac12}\\
			&\le C_2\left( \be_i^h\right)^{-\frac12} \left| t_2-t_1\right| ^{\frac12} +C_2\left( \be_i^h\right)^{\frac12}.
		\end{align*}
		Choose a large positive integer $J \ge 2$ so that
		$ (J-1)h < \bigl( \beta_i^h \bigr)^{-\frac12} |t_2 - t_1|^{\frac12} \le Jh$ to obtain \eqref{Fh_equicontinuity_pf1_jinsijie} for $j=j'=j_0$. Combining this with \eqref{Fh_equicontinuity_pf2_jinsijie} then completes the derivation of \eqref{Fh_equicontinuity_pf1_jinsijie}.
		
		For any $x\in (x_{k_i},x_{k_{i+1}})$, there exist $x_j$ and $x_{j+1}$ with $x\in [x_j,x_{j+1})$. Without loss of generality, we assume $x_1 < x_2$ and then distinguish seven cases. For example, it holds that
		\begin{align*}
			\left| F^h(x_1,t_1)-F^h(x_2,t_2)\right|
			&\le \left|F^h(x_1,t_1)-F_{j_1}(t_1)\right|+
			\left|F_{j_1}(t_1) -F_{j_1+1}(t_2)\right|+
			\left|F_{j_1+1}(t_2)-F^h(x_2,t_2)\right|\\
			&\le \left|F_{j_1+1}(t_1)-F_{j_1}(t_1)\right|+
			\left|F_{j_1}(t_1) -F_{j_1+1}(t_2)\right|+
			\left|F_{j_1+1}(t_2)-F_{j_1}(t_2)\right|\\
			&\le C_2\left[(\be_i^h)^{-\frac12}|t_1-t_2|^{\frac14}
			+h^{\frac12} \right],
		\end{align*}
		when $x_{k_i}<x_{j_1}\le x_1<x_2\le x_{j_1+1}<x_{k_{i+1}}$. The remaining cases can be proved similarly. This proves \eqref{Fh_equicontinuity_jinsijie}.
		
		Proof of \eqref{uh_de_equicontinuity_jinsijie}. Define
		\begin{gather*}
			z_j(t) =\left( \dfrac{\vep \de w_j}{v_j}-p(v_j)+\dfrac{F^2_j}{v_j}\right)(t),\quad
			\tilde{z}_j(t)=\left( \dfrac{\vep \de w_j}{v_j}-p(v_j)+\dfrac{F_j^2}{v_j}\cdot \dfrac{r_j^m}{r_{j+\frac12}^m} \right) (t).
		\end{gather*}
		We shall show first that
		\begin{equation}\label{uh_de_equicontinuity_pf1_jinsijie}
			|z_{j'}(t_2)-z_{j}(t_1)|\le C_2(1+C_3 h^{\frac12})\tau^{-1} \left[ |x_{j'}-x_j|^{\frac12} +|t_1-t_2|^{\frac14}+h^{\frac12} \right],
		\end{equation}
		for $x_j,x_{j'}\ge\mu$ and $t_1,t_2\in[\tau,T]$. Observe that $|z_j(t)-\tilde{z}_j(t)|\le C_2 h,x_j\ge\mu,t\in[0,T]$. In fact, it follows from \eqref{F_L_infty_chafen}, \eqref{rj_m_de_chafen} and \eqref{rkrj_minus1_L_infty_chafen} that
		\begin{align*}
			|z_j(t)-\tilde{z}_j(t)|
			\le  \frac{F^2_j}{v_j}
			\bigg| 1- \frac{r_j^m}{r_{j+\frac12}^m}\bigg|
			\le C_2 |r_{j+\frac12}^m-r_{j-\frac12}^m|
			\le C_2 h.
		\end{align*}
		By \eqref{basic_energy_estimate_t_t_chafen}, \eqref{shijiannengliangguji2_chafen}, \eqref{u_decay_chafen},  \eqref{ztilde_de_sim_chafen} and \eqref{F2g2_L_2_chafen}, we have
		\begin{align*}
			\sum_{j<k<j'} \de \tilde{z}_k^2 h
			&\le C_2t^{-2}\left(t^2\sum_{x_k \ge \mu}\frac{\dot{w}_k^2}{r_k^{2m}}h \right)
			+C_2t^{-\frac12}\sup_{k}\big(t^{\frac12} u_k^2\big)\sum_k u_k^2 h
			+C_2 \sum_{x_k \ge \mu} \be_k^2 h\\
			&\le C_2(1+C_3h^{\frac12})\tau^{-2},
		\end{align*}
		where the term $\be_k$ is defined in \eqref{b_beta_k_def_chafen}. Then
		\begin{align*}
			|\tilde{z}_j(t)-\tilde{z}_{j'}(t)|
			=\left| \sum_{j<k<j'}\de \tilde{z}_k h \right|
			\le  C_2(1+C_3h^{\frac12})\tau^{-1}|x_j-x_{j'}|^{\frac12}.
		\end{align*}
		Consequently,
		\begin{align}\label{uh_de_equicontinuity_pf2_jinsijie}
			|z_j(t)-z_{j'}(t)|&\le |z_j(t)-\tilde{z}_j(t)|+|\tilde{z}_j(t)-\tilde{z}_{j'}(t)|+|\tilde{z}_{j'}(t)-{z}_{j'}(t)|\nonumber\\
			&\le C_2(1+C_3h^{\frac12})\tau^{-1}|x_j-x_{j'}|^{\frac12}+C_2 h^{\frac12}.
		\end{align}
		We compute
		\begin{align*}
			\dot{z}_j
			=\vep\left(\dfrac{\de \dot{w}_j}{v_j}-\dfrac{\de w_j^2}{v_j^2} \right)
			-p'(v_j)\de w_j +\dfrac{2F_j}{v_j^2}\cdot
			\dfrac{r_j^m}{r_{j+\frac12}^m}\left( \de w_j-\dfrac{mv_ju_{j-\frac12}}{\hat{r}_j}\right)
			-\dfrac{F_j^2}{v_j^2}\de w_j.
		\end{align*}
		Then by the results of Proposition~\ref{theorem2_2_chafen},
		\begin{align*}
			\int_{\tau}^{T} \sum_{x_j \ge \mu} \dot{z}_j^2 h\,dt
			\le C_2(1+C_3 h^{\frac12})\tau^{-2}.
		\end{align*}
		Following the same argument as in the proof of \eqref{Fh_equicontinuity_jinsijie}, we fix $x_{j_0} \ge \mu$ and $t_1, t_2 \in [\tau, T]$, and choose $J$ so that $(J-1)h < |t_1 - t_2|^{\frac12} \le Jh$, which gives \eqref{uh_de_equicontinuity_pf1_jinsijie}.
		
		Now define
		\begin{equation*}
			z^h(x,t)=\left( \dfrac{\vep w_x^h}{v^h}-p(v^h)+\dfrac{(F^h)^2}{v^h}\right) (x,t).
		\end{equation*}
		Observe that $z^h(x_j,t)=z_j(t)$. Without loss of generality, we assume $x_1 < x_2$ and consider seven cases. For instance, it holds that
		\begin{align*}
			\left| z^h(x_1,t_1)-z^h(x_2,t_2)\right|
			&\le \left|z^h(x_1,t_1)-z_{j_1+1}(t_1)\right|+
			\left|z_{j_1+1}(t_1) -z_{j_2}(t_2)\right|+
			\left|z_{j_2}(t_2)-z^h(x_2,t_2)\right|\\
			&\le \left|z_{j_1}(t_1)-z_{j_1+1}(t_1)\right|+
			\left|z_{j_1+1}(t_1) -z_{j_2}(t_2)\right|+
			\left|z_{j_2}(t_2)-z_{j_2+1}(t_2)\right|\\
			&\le C_2\left[\left| x_{1}-x_{2}\right|^{\frac12}
			+(\be_i^h)^{-\frac12}|t_1-t_2|^{\frac14} +h^{\frac12} \right],
		\end{align*}
		when $x_{k_i}<x_{j_1}\le x_1\le x_{j_1+1}\le x_{j_2}\le x_2\le x_{j_2+1}<x_{k_{i+1}}$.  The remaining cases can be proved similarly. This proves \eqref{uh_de_equicontinuity_jinsijie}.
		
		In order to establish \eqref{vh_C_L_2_estimate_jinsijie}, we note that for any $t_1, t_2 \in [0,T]$,
		\begin{align*}
			\|v^h(\cdot, t_1)-v^h(\cdot, t_2)\|_{L^2([\mu,\infty))}^2
			&=\int_{\mu}^{\infty} \left(\int_{t_1}^{t_2} v^h_t(x,t)\ dt \right)^2\,dx\\
			&\le|t_1-t_2|\int_{t_1}^{t_2} \int_{\mu}^{\infty} v^h_t(x,t)^2\,dxdt\\
			&\le C|t_1-t_2|\int_{t_1}^{t_2} \sum_{x_j\ge\frac{\mu}{2}} \de w_j^2h\,dt\\
			&\le C_2|t_1-t_2|.
		\end{align*}
		To prove \eqref{Fh_C_L_2_estimate_jinsijie}, for $t_1,t_2\in[0,T]$, we have
		\begin{align*}
			\|F^h(\cdot, t_1)-F^h(\cdot, t_2)\|_{L^2([\mu,\infty))}^2
			&=\int_{\mu}^{\infty} \left(\int_{t_1}^{t_2} F^h_t(x,t)\ dt \right)^2\,dx\\
			&\le \int_{\mu}^{\infty} \int_{t_1}^{t_2} F^h_t(x,t)^2\ dt\ |t_1-t_2|\,dx\\
			&\le |t_1-t_2|\int_{t_1}^{t_2} C\sum_{x_j\ge\mu-h}\dot{F}_j^2 h\,dt\\
			&\le C|t_1-t_2|\int_{t_1}^{t_2} \sum_{x_j\ge\frac{\mu}{2}}
			( \de w_j^2 +u_{j+\frac12}^2 +u_{j-\frac12}^2 )h\,dt\\
			&\le C_2|t_1-t_2|,
		\end{align*}
		which proves \eqref{Fh_C_L_2_estimate_jinsijie}.
		
		It follows that
		\begin{align*}
			\|g^h(\cdot, t_1)-g^h(\cdot, t_2)\|_{L^2([\mu,\infty))}^2
			&=\int_{\mu}^{\infty} \left(\int_{t_1}^{t_2} g^h_t(x,t)\ dt \right)^2\ dx\\
			&\le \int_{\mu}^{\infty} \int_{t_1}^{t_2} g^h_t(x,t)^2\ dt\ |t_1-t_2|\,dx\\
			&\le |t_1-t_2|\int_{t_1}^{t_2} C\sum_{x_k\ge\mu-h}\dot{g}_k^2 h\,dt\\
			&\le C_2|t_1-t_2|\int_{t_1}^{t_2} \sum_{x_k\ge\frac{\mu}{2}} u_k^2h\,dt\\
			&\le C_2|t_1-t_2|,
		\end{align*}
		which proves \eqref{gh_C_L_2_estimate_jinsijie}. Finally, we conclude the proof by verifying \eqref{uh_equicontinuity_jinsijie}:
		\begin{align*}
			\|u^h(\cdot, t_1)-u^h(\cdot, t_2)\|_{L^2([\mu,\infty))}^2
			&\le |t_1-t_2|\int_{t_1}^{t_2} C\sum_{x_k\ge\mu-h}\dot{u}_k^2 h\,dt\\
			&\le C|t_1-t_2|\int_{t_1}^{t_2} \sum_{x_k\ge\frac{\mu}{2}} \left( \dfrac{\dot{w}_k^2}{r_k^{2m}} +\dfrac{m^2u_k^4}{r_k^2}\right) h\,dt\\
			&\le C_2|t_1-t_2|\int_{t_1}^{t_2}
			\sum_{x_k\ge\frac{\mu}{2}}\tau^{-1}\dfrac{t\dot{w}_k^2}{r_k^{2m}}h \,dt
			+C_2|t_1-t_2|\int_{t_1}^{t_2} \left( \sup_{x_k\ge\frac{\mu}{2}} u_k^2\right) \left( \sum_k u_k^2 h\right) \,dt\\
			&\le C_2(1+C_3 h)\tau^{-1}|t_1-t_2|.
		\end{align*}
		This completes the proof of Lemma~\ref{Lemma3_4_holder_estimate_lagelangri}.
	\end{proof}

	We are now ready to extract limiting solutions as $h \to 0$.
	\begin{Lemma}\label{Lemma3_5_limitsolution_h0_lagelangri}
		There exists a sequence $h = h_l \to 0$ such that
		\begin{align}
			&v^h\to v ,\, F^h\to F\text{ uniformly on compact sets in } \{(x,t):x\ge0,x\neq y_i\};
			\label{vhFh_vF_uniform_convergence_lagelangri}\\
			&g^h\to g ,\, \tilde{g}^h\to \tilde{g}\text{ uniformly on compact sets in } \{(x,t):x\ge0,t\ge0\};
			\label{ghgtildeh_ggtilde_uniform_convergence_lagelangri}\\
			&u^h\to u ,\, w^h\to w,\,r^h\to r\text{ uniformly on compact sets in } \{(x,t):x\ge0,t>0\};
			\label{uhwhrh_uwr_uniform_convergence_lagelangri}\\
			&w^h_x\to w_x \text{ uniformly on compact sets in } \{(x,t):x\ge0,t>0,x\neq y_i\}.
			\label{w_xh_w_x_uniform_convergence_lagelangri}
		\end{align}
		The limiting functions satisfy
		\begin{gather}
			g=\tilde{g},\quad (x,t)\in [0,\infty)^2;
			\label{g_gtilde_relationship_lagelangri}\\
			u=r^{-m}w, \quad t>0;
			\label{u_r_w_relationship_lagelangri}\\
			u(0,t)=0, \quad t>0;
			\label{u_0_t_0_lagelangri}\\
			r(x,t)^n = a^n + n\int_0^x v(y,t)\,dy,\quad x\ge0, t\ge 0;
			\label{r_n_intx_limitconver_lagerangri}\\
			r(x,t) = r_0(x) +\int_0^t u(x,s) \,ds, \quad x\ge0, t\ge0.
			\label{r_intt_limitconver_lagerangri}
		\end{gather}
	\end{Lemma}

	\begin{proof}
		The convergences \eqref{vhFh_vF_uniform_convergence_lagelangri}-\eqref{w_xh_w_x_uniform_convergence_lagelangri} are immediate consequences of the Arzel\`{a}-Ascoli theorem together with Lemma~\ref{Lemma3_3_point_estimate_lagelangri} and Lemma~\ref{Lemma3_4_holder_estimate_lagelangri}.
		As an illustration, for the compact set $M$ defined in \eqref{uhwhrh_uwr_uniform_convergence_lagelangri}, it holds that
		\begin{equation*}
			r^h(x,t)^n=a^n +n\int_0^x v^h(y,t)\,dy\le 1+C_3x\le C(C_3,M),
		\end{equation*}
		which gives the uniform boundedness of $r^h$. On the other hand,  we have
		$$|r^h(x_1,t_1)^n - r^h(x_2,t_1)^n|  \le C_3|x_1-x_2|$$ and
		\begin{align*}
			r^h(x_2,t_1)^n - r^h(x_2,t_2)^n
			&= n \int_{0}^{x_2} v^h(y,t_1)-v^h(y,t_2)\,dy\\
			&\le n x_2^{\frac12}\|v^h(\cdot, t_1)-v^h(\cdot, t_2)\|_{L^2[0,x_2]}\\
			&\le C(C_3,M)|t_1-t_2|^{\frac{1}{2}},
		\end{align*}
		which yield the equicontinuity of $r^h$,
		\begin{align*}
			\left| r^h(x_1,t_1)^n - r^h(x_2,t_2)^n \right|
			&\le \left| r^h(x_1,t_1)^n - r^h(x_2,t_1)^n \right| + \left| r^h(x_2,t_1)^n - r^h(x_2,t_2)^n \right| \\
			&\le C(C_3,M)\left[ |x_1-x_2| + |t_1-t_2|^{\frac{1}{2}} \right] .
		\end{align*}
		Thus, the Arzel\`{a}--Ascoli theorem now implies $r^h\to r$.
		
		Similarly, \eqref{vhFhgh_L_infty_jinsijie} and \eqref{gh_equicontinuity_jinsijie} together yield that $g^h \to g$ uniformly on compact subsets of $[0,\infty)^2$. In addition, $\tilde{g}^h\to \tilde{g}$ can be derived from \eqref{vhFhgh_L_infty_jinsijie} and \eqref{gtildeh_equicontinuity_jinsijie}.
		
		To prove \eqref{g_gtilde_relationship_lagelangri}. The \eqref{De_gg_L_infty_jinsijie} and  \eqref{ghgtildeh_ggtilde_uniform_convergence_lagelangri} show that
		\begin{align*}
			|g(x,t)-\tilde{g}(x,t)|\le \|g(x,t)-g^h(x,t)\|_C +C_3 h +\|\tilde{g}^h(x,t)-g^h(x,t)\|_C,
		\end{align*}
		which yields \eqref{g_gtilde_relationship_lagelangri} in the limit $h =h_l \to 0$.

		To prove \eqref{u_r_w_relationship_lagelangri}, we obtain that
		\begin{equation*}
			w^h(x,t) - C_3(1+C_3 h^{\frac{1}{2}}) \tau^{-\frac{3}{4}} h \le  \left( C_3 h + r^h(x,t)^m \right) \left( u^h(x,t) + C_3(1+C_3 h^{\frac{1}{2}}) \tau^{-\frac{3}{4}} h \right)
		\end{equation*}
		from \eqref{uh_equicontinuity_jinsijie}, \eqref{wh_equicontinuity_jinsijie}, Lemma~\ref{Lemma3_2} and $w_k=r^m_k u_k$. In the limit $h \to 0$, we have $w(x,t) \le r(x,t)^m u(x,t)$. The inequality $w(x,t) \ge r(x,t)^m u(x,t)$ follows from an analogous argument. Then we prove  \eqref{u_r_w_relationship_lagelangri}. The rest of the identities are obtained by a similar limiting argument. For example, by the dominated convergence theorem, we have that
		\begin{equation*}
			r(x,t)^n=\lim_{h_l\to 0} r^h(x,t)^n
			=a^n+n\int_0^x \lim_{h_l\to0}v^h(y,t)\ dy
			=a^n+n\int_0^x v(y,t)\ dy.
		\end{equation*}
		Then we obtain \eqref{r_n_intx_limitconver_lagerangri}.

		In order to establish \eqref{r_intt_limitconver_lagerangri}, we use  \eqref{shijiannengliangguji1_chafen} and \eqref{r_h_n_intx_lagerangri} to get
		\begin{align*}
			\left|\dfrac{\pa(r^h)^n}{\pa t}\right|
			\le C(x)\left( t\sum_{x_j\le x}\de w_j^2 h\right) ^{\frac12} t^{-\frac12}
			\le C(x,C_3)t^{-\frac12}\in L^1[0,T].
		\end{align*}
		Thus, applying the dominated convergence theorem for $t > 0$, we have
		\begin{equation*}
			[r^h(x,t)]^n=[r^h(x,0)]^n +\int_0^t\dfrac{\pa (r^h)^n}{\pa t}(x,s)\,ds.
		\end{equation*}
		We now pass to the limit $h \to 0$ and use \eqref{rh_n_par_nw_L_infty_jinsijie} to arrive at
		\begin{equation*}
			r(x,t)^n =r_0(x)^n +n\int_0^t w(x,s)\,ds.
		\end{equation*}
		Differentiating both sides of the above equation with respect to $t$ , we have 
		\begin{equation*}
			nr(x,t)^m \dfrac{\pa r}{\pa t}(x,t)=nw(x,t)=nr^m(x,t) u(x,t),
		\end{equation*}
		then, we obtain \eqref{r_intt_limitconver_lagerangri}.
	\end{proof}

	It remains to verify that the limiting functions $(v,u,F,g,r)$ satisfy the conclusions of Proposition~\ref{theorem3_1_lagelangri}. Most of these are immediate consequences of the analogous estimates established in Lemma~\ref{Lemma3_3_point_estimate_lagelangri} and Lemma~\ref{Lemma3_4_holder_estimate_lagelangri}. \eqref{r_n_intx_lagerangri} and \eqref{r_intt_lagerangri} have already been proved in \eqref{r_n_intx_limitconver_lagerangri} and \eqref{r_intt_limitconver_lagerangri} of Lemma~\ref{Lemma3_5_limitsolution_h0_lagelangri}. Specifically, the pointwise and H\"{o}lder bounds in \eqref{a_r_a_lagelangri}-\eqref{g_L_infty_lagelangri}, \eqref{g_de_L_infty_lagelangri},\eqref{u_decay_lagelangri}-\eqref{u_de_holder_estimate_lagelangri} are immediate consequences of \eqref{a_rh_a_jinsijie}-\eqref{vhFhgh_L_infty_jinsijie}, \eqref{gg_de_L_infty_jinsijie}, \eqref{uh_decay_jinsijie}-\eqref{Fh_jump_jinsijie}, \eqref{vh_equicontinuity_jinsijie}-\eqref{gh_equicontinuity_jinsijie}, \eqref{uh_equicontinuity_jinsijie} and \eqref{uh_de_equicontinuity_jinsijie}. In addition, a simple weak convergence argument shows that \eqref{v_L_2_lagelangri}, \eqref{v_C_L_2_estimate_lagelangri}-\eqref{u_de_C_L_2_estimate_lagelangri} follow from \eqref{vhgh_L_2_jinsijie} and \eqref{vh_C_L_2_estimate_jinsijie}-\eqref{uh_de_C_L_2_estimate_jinsijie}.

	%
	
	To prove \eqref{g_de_L_infty_lagelangri} we have from \eqref{neiyun1_lagelangri} that
	\begin{equation*}
		\dfrac{mg}{r}=\left(\dfrac{F r^m}{v} \right)_x
		=\left(\dfrac{r^m}{g^m} \right)_x
		=m \left(\dfrac{r}{g} \right)^{m-1}
		\dfrac{vgr^{-m}-r\cdot g_x}{g^2}.
	\end{equation*}
	Thus,
	\begin{equation*}
		g_x=\dfrac{vg-g^{m+2}}{r^{m+1}}.
	\end{equation*}
	Combining \eqref{v_L_infty_lagelangri}, \eqref{g_L_infty_lagelangri}, and $r^{-1}\le C(\mu)$, we complete the proof of \eqref{g_de_L_infty_lagelangri}.

	The proofs of the energy estimates \eqref{basic_energy_estimate_t_t_lagelangri} and \eqref{v_de_L_2_lagelangri}-\eqref{shijiannengliangguji2_lagelangri} are all essentially the same. %
	To prove \eqref{F_de_L_2_lagelangri}, we observe that
	\begin{align}\label{F_de_L_2_pf1_lagelangri}
		\int_{y_i}^{y_{i+1}} \left( F_x^h(r^h)^m-F_xr^m\right)\vfi\,dx
		&=\int_{y_i}^{y_{i+1}}\left((r^h)^m-r^m \right)F_x\vfi +\left(F_x^h (r^h)^m-F_x(r^h)^m \right)\vfi  \,dx.
	\end{align}
	We shall prove that the above term vanishes in the limit $h = h_l \to 0$. To handle the first term on the right-hand side of \eqref{F_de_L_2_pf1_lagelangri}, we note that taking $h = h_l$ in Lemma~\ref{Lemma3_5_limitsolution_h0_lagelangri}, for each $(y_i, y_{i+1})$ and for every $\varphi \in C_0^{\infty}(y_i, y_{i+1})$, we obtain
	\begin{equation*}
		\int_{y_i}^{y_{i+1}} \left| \frac{v^h}{r^h} - \frac{v}{r} \right| |\varphi| \,dx
		\le C(C_3,\vfi)\int_{y_i}^{y_{i+1}} |v^h-v|+|r^h-r| \,dx
		\to 0\quad (h_l\to0).
	\end{equation*}
	Then, using the above estimate together with \eqref{r_n_intx_lagerangri} and \eqref{r_h_n_intx_lagerangri}, we obtain
	\begin{align*}
		\left|	\int_{y_i}^{y_{i+1}}\left((r^h)^m-r^m \right)F_x\vfi\,dx \right|
		&\le C(C_3,\vfi) \max_{(x,t)\in \text{supp}\ \vfi_x} |(r^h)^m-r^m|
		+C_3 \int_{y_i}^{y_{i+1}}  \left| \frac{v^h}{r^h} - \frac{v}{r} \right| |\varphi| \,dx,
	\end{align*}
	which vanishes as $h = h_l \to 0$. The remaining term on the right-hand side of \eqref{F_de_L_2_pf1_lagelangri} vanishes in the limit by an analogous argument. Hence, $F_x^h (r^h)^m \to F_x r^m$ in $\mathcal{D}'(y_i, y_{i+1})$. It then follows that $\chi^{\frac12} F_x^h (r^h)^m \to \chi^{\frac12} F_x r^m$ in $\mathcal{D}'(y_i, y_{i+1})$. By virtue of weak lower semicontinuity, we have 
	\begin{equation*}
		\sum_{i=1}^N \int_{y_i}^{y_{i+1}} \chi(x) F_x^2 r^{2m}(x,t) \ dx
		\le \liminf_{h_l\to0} \sum_{i=1}^N \int_{y_i}^{y_{i+1}} \chi(x) (F_x^h)^2 (r^h)^{2m}(x,t) \ dx
		\le C_2,
	\end{equation*}
	which proves \eqref{F_de_L_2_lagelangri}.

	We begin the proof of \eqref{shijiannengliangguji1_lagelangri}. From the definition of $u^h$, it follows that $u_t^h$ is continuous and integrable in $x$. It then follows that
	\begin{align*}
		\int_0^T\int_{\mu}^{\infty}t(u_t^h)^2\,dxdt
		&\le C\int_0^T\sum_{x_k \ge \frac{\mu}{2}} t\dot{u}_k^2h\,dt\\
		&\le C\int_0^T\sum_{x_k \ge \frac{\mu}{2}}\frac{t\dot{w}_k^2}{r_k^{2m}} h\,dt +C\int_0^T\sum_{x_k \ge \frac{\mu}{2}}tu_k^4 h\,dt\\
		&\le C_2(1+C_3),
	\end{align*}
	which implies that $t^{\frac12} u_t^h$ is uniformly bounded in $L^2$ with respect to $h$. Then for $\varphi \in \mathcal{D}$, we have
	\begin{align*}
		\left| \int_{\mu}^{\infty}\int_0^T (t^{\frac12}u_t^h-t^{\frac12}u_t)\vfi\ dtdx \right|
		&= \left| \iint (u^h-u)\left(\frac{\vfi}{2\sqrt{t}}+\sqrt{t}\vfi_t\right)  \right|\\
		&\le C(\vfi,T)\max_{(x,t)\in supp \vfi}|u^h-u| \to0, \quad(h\to0).
	\end{align*}
	Thus, $\sqrt{t} u_t^h\to \sqrt{t}u_t$ in $\mathcal{D}'$. Then one can extract a subsequence $h = h_k \to 0$ such that
	\begin{equation*}
		\sqrt{t} u_t^h \rightharpoonup \sqrt{t}u_t\  \text{ weakly in $L^2$}.
	\end{equation*}
	Thanks to weak lower semicontinuity, it follows that
	\begin{equation*}
		\int_0^T\int_{\mu}^{\infty} tu_t^2\ dxdt
		\le \liminf_{h\to0} \int_0^T\int_{\mu}^{\infty} t(u_t^h)^2\ dxdt
		\le \liminf_{h\to0} C_2(1+C_3 h )=C_2.
	\end{equation*}
	For the remaining term in \eqref{shijiannengliangguji1_lagelangri}, by virtue of \eqref{shijiannengliangguji1_jinsijie} and  \eqref{w_xh_w_x_uniform_convergence_lagelangri} along with Fatou's lemma, we obtain
	\begin{equation*}
		\int_{\mu}^{\infty} tw_x^2\ dx \le \liminf_{h\to0} \int_{\mu}^{\infty} t(w_x^h)^2\ dx
		\le \liminf_{h\to0} C_2(1+C_3h)=C_2,
	\end{equation*}
	which completes the proof of \eqref{shijiannengliangguji1_lagelangri}.

	We now establish \eqref{shijiannengliangguji2_lagelangri}, which is the most involved among these estimates. The same argument as used above for $t^{\frac12} u_t^h$ in the proof of \eqref{shijiannengliangguji1_lagelangri} now yields that
	$w^h_{xt} \rightharpoonup w_{xt}$ weakly in $L^2([0,\infty)\times[\tau, T])$ for all $T>\tau>0$. Next, we turn to the proof of $\frac{w^h_{xt}}{v^h} \xrightarrow{\mathcal{D}'} \frac{w_{xt}}{v}$. For any $\varphi \in \mathcal{D}$, it holds that
	\begin{equation*}
		\left|\int_{\mu}^{\infty}\int_{\tau}^{T} \left( \frac{w^h_{xt}}{v^h} - \frac{w_{xt}}{v}\right)\vfi\,dxdt\right|
		=\left|\iint (w_{xt}^h-w_{xt})\frac{\vfi}{v} - w_{xt}^h\left(\frac{1}{v^h}-\frac{1}{v}\right) \vfi \right|.
	\end{equation*}
	This shows that $\int \cdot \frac{\varphi}{v}$ defines a bounded linear functional on $L^2$. Consequently, the first term vanishes by the weak convergence of $w^h_{xt}$. The second term can be bounded by the following estimate:
	\begin{align*}
		\int w^h_{xt}\frac{v-v^h}{vv^h}\vfi
		&\le \left(\iint \frac{t^2(w^h_{xt})^2}{v^h}\right)^{\frac12}
		\left(\iint \frac{(v-v^h)^2}{t^2v^2v^h}\right)^{\frac12}\\
		&\le C_2 (1+C_3h^{\frac12})^{\frac12}\tau^{-1} \|\vfi\|_{L^{\infty}}
		\left(\iint (v^h-v)^2\chi_{supp\vfi} \right)^{\frac12},
	\end{align*}
	which tends to zero by the uniform convergence $v^h\to v$ on supp$\vfi$. From \eqref{vhFhgh_L_infty_jinsijie} and \eqref{shijiannengliangguji2_jinsijie}, we obtain that the family $\left\{ \frac{w^h_{xt}}{v^h} \right\}$ is uniformly bounded in $L^2([\mu,\infty) \times [\tau,T])$.
	Consequently, following the same reasoning as above, for the sequence $h = h_l$,
	\begin{equation*}
		\frac{w_{xt}}{v} \rightharpoonup \frac{w_{xt}}{v}
		\text{  weakly in $L^2([0,\infty)\times[\tau, T]),$ }
	\end{equation*}
	for all $T>\tau>0$. Proceeding as in the proof above, we derive $t\frac{w^h_{xt}}{v^h} \rightharpoonup t\frac{w_{xt}}{v}$ weakly in $L^2([\mu,\infty) \times [\tau,T])$ and consequently conclude that
	\begin{align*}
		\int_{\tau}^T\int_{\mu}^{\infty} \frac{t^2w_{xt}^2}{v}\,dxdt
		\le \liminf_{h\to0} \int_0^T\int_{\mu}^{\infty} \frac{t^2(w_{xt}^h)^2}{v^h}\,dxdt
		\le C_2	,\quad \forall\tau>0.
	\end{align*}
	In view of the monotone convergence theorem and the definition of the improper integral, it then follows that
	\begin{equation}\label{shijiannengliangguji2_pf1_lagelangri}
		\int_{0}^T\int_{\mu}^{\infty} \frac{t^2w_{xt}^2}{v}\,dxdt
		=\lim_{\tau\to0}\int_{\tau}^T\int_{\mu}^{\infty} \frac{t^2w_{xt}^2}{v}\,dxdt
		\le C_2.
	\end{equation}
	To prove the other term in \eqref{shijiannengliangguji2_lagelangri}, we have from \eqref{shijiannengliangguji1_chafen} and \eqref{u_decay_chafen} that
	\begin{equation*}
		\int_{\mu}^{\infty}(tu_t^h)^2\,dx
		\le C\sum_{x_k \ge \frac{\mu}{2}} \dot{u}_k^2
		\le \sup_{ 0\le t\le T} t^2 \sum_{x_k \ge \frac{\mu}{2}} \frac{\dot{w}_k^2}{r_k^{2m}}h
		+C_2t^2\sum_{x_k \ge \frac{\mu}{2}} u_k^4 h
		\le C_2(1+C_3h^{\frac12}).
	\end{equation*}
	In addition,
	\begin{align*}
		&\left|\int_{t_1}^{t_2} \int_{\mu}^{\infty} (tu_t^h-tu_t)\vfi\,dxdt \right|
		\le T\iint|u_h-u||\vfi_t|\to0,\quad(h\to0),
	\end{align*}
	which shows that $tu_t^h \rightharpoonup tu_t$ weakly in $L^2([\mu,\infty)\times(t_1,t_2))$ for every $t_2>t_1>0$. Weak lower semicontinuity then implies that
	\begin{equation*}
		\int_{t_1}^{t_2}\int_{\mu}^{\infty}(tu_t)^2\,dxdt
		\le \liminf_{h_l\to0}\int_{t_1}^{t_2}\int_{\mu}^{\infty}(tu_t^h)^2\,dx\,dt
		\le  C_2(t_2-t_1).
	\end{equation*}
	Thus for simple functions $\chi(t)$,
	\begin{equation*}
		\int_0^T \chi(t)\cdot \int_{\mu}^{\infty}(tu_t)^2\,dxdt
		=\int_{t_1}^{t_2}\int_{\mu}^{\infty}(tu_t)^2\,dxdt
		\le C_2\|\chi\|_{L^1}.
	\end{equation*}
	The same then holds for all $\chi\in L^1[0,T]$, so that by the Riesz representation theorem,
	\begin{equation*}
		\esssup_{t\in[0,T]} t^2\int_{\mu}^{\infty}u_t^2\,dx \le C_2.
	\end{equation*}
	Together with \eqref{shijiannengliangguji2_pf1_lagelangri}, this yields \eqref{shijiannengliangguji2_lagelangri} whenever $\mu>0$. An essentially identical argument establishes \eqref{shijiannengliangguji2_lagelangri} in the case $\mu = 0$, with $C_3$ in place of $C_2$.

	To prove \eqref{g_C_L_2_estimate_lagelangri}, we can establish the $L^2$-uniform boundedness of $g^h(\cdot, t_2)-g^h(\cdot,t_1)$ by \eqref{gh_C_L_2_estimate_jinsijie}. An application of the dominated convergence theorem, combined with \eqref{g_L_infty_lagelangri}, then yields
	\begin{equation*}
		g^h(\cdot, t_2)-g^h(\cdot,t_1)\xrightarrow{D'} g(\cdot, t_2)-g(\cdot,t_1).
	\end{equation*}
	It then follows from Lemma~\ref{Lemma_weakcon_low_lagelangri} that
	\begin{equation*}
		g^h(\cdot, t_2)-g^h(\cdot,t_1)\xrightarrow{w} g(\cdot, t_2)-g(\cdot,t_1)
		\in L^2[\mu,\infty)
	\end{equation*}
	and 
	\begin{equation*}
		\| g(\cdot , t_2) -g(\cdot , t_1) \|_{L^2[\mu,\infty)}
		\le \lim_{h_l\to0} \| g^h(\cdot , t_2) -g^h(\cdot , t_1) \|_{L^2[\mu,\infty)}
		\le C_2|t_2-t_1|^{\frac12},
	\end{equation*}
	which proves \eqref{g_C_L_2_estimate_lagelangri}.

	To prove \eqref{v_weak_lagelangri}-\eqref{g_weak_lagelangri}, we begin with Lemma~\ref{Lemma3_8_pfweak_lagelangri}.
	It remains to prove that $(v,u,F,g,r)$ is a weak solution in the sense of \eqref{v_weak_lagelangri}-\eqref{g_weak_lagelangri}, for which the proofs of the four equations are similar. In order to establish \eqref{u_weak_lagelangri}, we take a smooth test function $\varphi$ as in \eqref{u_weak_lagelangri} and define $\varphi_k(t) = \varphi(x_k, t)$. Then, multiplying the second equation in \eqref{equa4_chafen} by $\varphi_k h$, summing over $k$, and integrating in time, we obtain
	\begin{align}\label{u_weak_pf1_lagelangri}
		&\sum_{k=1}^{\infty} u_k \varphi_k h \bigg|_{t_1}^{t_2}
		- \int_{t_1}^{t_2}\sum_{k=1}^{\infty} u_k \dot{\varphi}_k h\,dt
		-\int_{t_1}^{t_2}\sum_{j=\frac12}^{\infty} p_j \delta(r^m \varphi)_{j} h\,dt
		+\varepsilon \int_{t_1}^{t_2} \sum_{j=\frac12}^{\infty}\frac{\delta w_j}{v_j} \delta(r^m \varphi)_{j} h\,dt\\
		&\quad =-\int_{t_1}^{t_2}\sum_{j=\frac12}^{\infty} \left( \frac{F^2r^m}{v}\right)_j \de\vfi_jh\,dt
		-\int_{t_1}^{t_2}\sum_{k=1}^{\infty} \frac{mg_k^2}{r_k}\vfi_k h\,dt.\nonumber
	\end{align}
	To prove the convergence, we show that each term in \eqref{u_weak_pf1_lagelangri} tends to the corresponding term in \eqref{u_weak_lagelangri} as $h \to 0$. We focus on the elastic term, namely the one on the right-hand side. It follows from Lemma~\ref{Lemma3_8_pfweak_lagelangri} that
	\begin{equation}\label{u_weak_pf2_lagelangri}
		\frac{(F^h)^2 (r^h)^m}{v^h}\vfi_x (x_j,t) h
		=\int_{x_{j-\frac12}}^{x_{j+\frac12}}  \frac{(F^h)^2 (r^h)^m}{v^h}\vfi_x (x,t) \,dx
		+O(h) \int_{x_{j-\frac12}}^{x_{j+\frac12}} \left|\left(\frac{(F^h)^2 (r^h)^m}{v^h}\vfi_x \right)_x  \right| \,dx.
	\end{equation}
	We compute
	\begin{align*}
		\left| \frac{(F^h)^2 (r^h)^m}{v^h}\vfi_x (x_j,t)
		-\frac{F_j^2 r_j^m}{v_j}\de \vfi_j (t) \right|
		&=\frac{F^2_j}{v_j} \left|\big((r^h)^m \vfi_x \big)(x_j,t)
		-r_j^m\de\vfi_j(t) \right|\\
		& = \frac{F^2_j}{v_j} \left|\big((r^h)^m \vfi_x \big)(x_j,t)
		-\left( (r^h)^m(x_j,t)+O(h)\right)\left( \vfi_x(x_j,t)+O(h)\right)  \right|.
	\end{align*}
	Thus
	\begin{equation*}
		\frac{(F^h)^2 (r^h)^m}{v^h}\vfi_x (x_j,t)
		=\frac{F_j^2 r_j^m}{v_j}\de \vfi_j(t) +O(h)\chi_{\text{supp} \varphi}.
	\end{equation*}
	Since the summation and integration are only required over $\operatorname{supp} \varphi$, the preceding equality yields
	\begin{equation}\label{u_weak_pf3_lagelangri}
		\lim_{h\to0}  \int_{t_1}^{t_2}\sum_{j=\frac12}^{\infty} \left( \frac{F^2 r^m}{v}\right)_j \de\vfi_jh\,dt
		-\int_{t_1}^{t_2}\sum_{j=\frac12}^{\infty}\frac{(F^h)^2 (r^h)^m}{v^h}\vfi_x (x_j,t) h \,dt=0.
	\end{equation}
	Moreover, applying the dominated convergence theorem together with \eqref{a_rh_a_jinsijie}, \eqref{vhFh_vF_uniform_convergence_lagelangri}, \eqref{uhwhrh_uwr_uniform_convergence_lagelangri} and \eqref{vhFhgh_L_infty_jinsijie} yields
	\begin{equation}\label{u_weak_pf4_lagelangri}
		\lim_{h\to0} \int_{t_1}^{t_2}\int_{0}^{\infty} \frac{(F^h)^2 (r^h)^m}{v^h}\vfi_x \,dxdt
		=\int_{t_1}^{t_2}\int_{0}^{\infty} \frac{F^2 r^m}{v}\vfi_x \,dxdt.
	\end{equation}
	In order to get the last term in \eqref{u_weak_pf2_lagelangri} vanish, we compute
	\begin{equation*}
		\left|\left(\frac{(F^h)^2 (r^h)^m}{v^h}\vfi_x \right)_x  \right|
		\le C(C_3,\vfi)\chi_{\text{supp} \vfi}\left[1+|v^h_x(x,t)|+|F^h_x(x,t)| \right].
	\end{equation*}
	Here $\chi$ is the characteristic function of $\operatorname{supp} \varphi$. Noting that no jump points $x_{k_i}$ belong to $(x_{j-\frac12}, x_{j+\frac12})$, we get
	\begin{equation}\label{u_weak_pf5_lagelangri}
		\lim_{h\to0}O(h) \int_{t_1}^{t_2}\sum_{j=\frac12}^{\infty}\int_{x_{j-\frac12}}^{x_{j+\frac12}} \left|\left(\frac{(F^h)^2 (r^h)^m}{v^h}\vfi_x \right)_x  \right| \,dxdt=0.
	\end{equation}
	By \eqref{u_weak_pf3_lagelangri}-\eqref{u_weak_pf5_lagelangri}, we obtain
	\begin{equation*}
		\lim_{h\to0} -\int_{t_1}^{t_2}\sum_{j=\frac12}^{\infty} \left( \frac{F^2r^m}{v}\right)_j \de\vfi_j h\,dt
		=-\int_{t_1}^{t_2}\int_{0}^{\infty}\frac{F^2 r^m}{v}\vfi_x \,dxdt.
	\end{equation*}
	Similarly, it holds that
	\begin{equation*}
		\lim_{h\to0} -\int_{t_1}^{t_2}\sum_{k=0}^{\infty} \frac{mg_k^2}{r_k}\vfi_k h\,dt
		=-\int_{t_1}^{t_2}\int_{0}^{\infty}\frac{mg^2}{r}\vfi\,dxdt.
	\end{equation*}
	The remaining terms in \eqref{u_weak_pf1_lagelangri} are treated analogously. The dominated convergence theorem then allows us to extend $t_1$ to all $t_1 \ge 0$. Finally, it follows that
	\begin{equation*}
		\frac{F^2 r^m}{v}\vfi_x +\frac{mg^2}{r}\vfi
		=\frac{F^2}{v}\left( (r^m\vfi)_x -\frac{mv}{r}\vfi \right) +\frac{mg^2}{r}\vfi
		=\frac{F^2}{v}(r^m\vfi)_x -\frac{m(F^2-g^2)}{r}\vfi,
	\end{equation*}
	which proves \eqref{u_weak_lagelangri}.
	
	To prove \eqref{g_weak_lagelangri}, we multiply the fourth equation in \eqref{equa4_chafen} by $\varphi_k h$ to obtain
	\begin{equation*}
		\sum_{k=0}^{\infty} g_k\vfi_k h\bigg|_{t_1}^{t_2}
		-\int_{t_1}^{t_2} \sum_{k=0}^{\infty} g_k\dot{\vfi}_k h\,dt
		=\int_{t_1}^{t_2}\sum_{k=0}^{\infty} \frac{u_k g_k \vfi_k}{r_k} h\,dt.
	\end{equation*}
	In analogy with the proof of \eqref{u_weak_lagelangri}, we prove \eqref{g_weak_lagelangri} by showing that each term in the above expression converges to its corresponding limit.
	
	For \eqref{v_weak_lagelangri}, we define $\varphi_j(t) = \varphi(x_j, t)$ and multiply the first equation in \eqref{equa4_chafen} by $\varphi_j h$ to obtain
	\begin{equation*}
		\sum_{j=\frac12}^{\infty} v_j\vfi_j h\bigg|_{t_1}^{t_2}
		=\int_{t_1}^{t_2} \sum_{j=\frac12}^{\infty} v_j\dot{\vfi}_j h\,dt
		-\int_{t_1}^{t_2}\sum_{k=0}^{\infty} r_k^m u_k \de \vfi_k h\,dt.
	\end{equation*}	
	Following the proof of \eqref{u_weak_lagelangri}, by showing that each term in the above expression converges to its corresponding term, we obtain \eqref{v_weak_lagelangri}.
	
	To prove \eqref{F_weak_lagelangri}, let
	$\varphi$ be a smooth test function as described in \eqref{F_weak_lagelangri} and set $\varphi_j(t) = \varphi(x_j,t)$. We multiply the third equation in \eqref{equa4_chafen} by $\varphi_j h$ and sum and integrate to obtain
	\begin{equation*}
		\sum_{j=\frac12}^{\infty} F_j\vfi_jh\bigg|_{t_1}^{t_2}
		-\int_{t_1}^{t_2} \sum_{j=\frac12}^{\infty} F_j\dot{\vfi}_j h\,dt
		+\int_{t_1}^{t_2}\sum_{k=1}^{\infty} \frac{mg_k}{r_k}u_k\vfi_{k-\frac12} h\,dt
		+\int_{t_1}^{t_2}\sum_{k=1}^{\infty} u_k\left(\frac{Fr^m}{v}\right)_{k+\frac12} \de \vfi_k  h\,dt=0.
	\end{equation*}
	In this step, we have employed a simple algebraic manipulation.
	\begin{equation*}
		u_k\de\left(\frac{Fr^m\vfi}{v}\right)_k
		=u_k\left[ \de\left( \frac{Fr^m}{v}\right)_k \vfi_{k-\frac12}
		+\left( \frac{Fr^m}{v}\right)_{k+\frac12} \de \vfi_k \right]
		=u_k\left[ \frac{mg_k}{r_k}\vfi_{k-\frac12} +\left( \frac{Fr^m}{v}\right) _{k+\frac12} \de \vfi_k  \right].
	\end{equation*}
	Proceeding as in the proof of \eqref{u_weak_lagelangri}, we obtain \eqref{F_weak_lagelangri} by taking the limit term by term.

	In particular, \eqref{F_weak_lagelangri} implies that
	\begin{equation*}
		F_t= u_x \frac{F r^m}{v}
	\end{equation*}
	in $ \mathcal{D}'(0,\infty)^2 $. It follows from \eqref{basic_energy_estimate_t_t_lagelangri} and \eqref{shijiannengliangguji1_lagelangri} that
	\begin{equation*}
		F_t(\cdot,t)=F\Big(\frac{(r^m u)_x}{v} -\frac{m u}{r}\Big)(\cdot,t)
		\in L^2[0,\infty).
	\end{equation*}
	Next, given any $t_2 > t_1 > 0$, we obtain
	\begin{align*}
		\|F_t(\cdot,t_1)-F_t(\cdot,t_2)\|_{L^2[0,\infty)}
		&\le \left\|\frac{F}{v}(\cdot,t_1) \right\|_{L^\infty}
		\left\|w_x(\cdot,t_2)-w_x(\cdot,t_1) \right\|_{L^2}\\
		&\quad +\|w_x(\cdot,t_2)\|_{L^\infty}
		\left\|\frac{F}{v}(\cdot,t_1)-\frac{F}{v}(\cdot,t_2)\right\|_{L^2} \\
		&\quad + \left\| \frac{mF}{r}(\cdot,t_1)\right\|_{L^\infty}
		\|u(\cdot,t_1)-u(\cdot,t_2)\|_{L^2}\\
		&\quad +\|mu(\cdot,t_2)\|_{L^\infty}
		\left\|\frac{F}{r}(\cdot,t_1)-\frac{F}{r}(\cdot,t_2) \right\|_{L^2}.
	\end{align*}
	The first term on the right-hand side as above tends to zero by \eqref{v_L_infty_lagelangri}, \eqref{F_L_infty_lagelangri}, and \eqref{u_de_C_L_2_estimate_lagelangri}. The second term vanishes by \eqref{u_de_decay_lagelangri} and the following estimate
	\begin{align*}
		&\|F(\cdot,t_1)v(\cdot,t_1)^{-1}v(\cdot,t_2)^{-1}\|_{L^\infty}
		\|v(\cdot,t_1)-v(\cdot,t_2)\|_{L^2}+
		\|v(\cdot,t_2)^{-1}\|_{L^\infty}
		\|F(\cdot,t_1)-F(\cdot,t_2)\|_{L^2}\\
		&\quad \le C_3|t_1-t_2|\to0\quad (t_2\to t_1).
	\end{align*}
	Thus we obtain \eqref{F_t_Sobolev_lagelangri}.
	
	Similarly, \eqref{g_weak_lagelangri} shows that
	\begin{equation*}
		g_t =\frac{u}{r}g
	\end{equation*}
	in $ \mathcal{D}'(0,\infty)^2$. We have from \eqref{g_L_infty_lagelangri}, \eqref{basic_energy_estimate_t_t_lagelangri} and $r^{-1}\le a^{-1}$ that
	\begin{equation*}
		g_t(\cdot,t) =\frac{u}{r}g (\cdot,t)\in L^2[0,\infty).
	\end{equation*}
	Next, for all $t_2>t_1>0$, it holds that
	\begin{align*}
		&\|g_t(\cdot,t_1)-g_t(\cdot,t_2)\|_{L^2[0,\infty)}\\
		&\quad\le \left\|\frac{u}{r}(\cdot,t_1) \right\|_{L^\infty}
		\left\|g(\cdot,t_2)-g(\cdot,t_1) \right\|_{L^2}
		+\|u(\cdot,t_1)g(\cdot,t_2)\|_{L^\infty}
		\left\|\frac{1}{r}(\cdot,t_1)-\frac{1}{r}(\cdot,t_2)\right\|_{L^2} \\
		&\qquad + \left\| \frac{g}{r}(\cdot,t_2)\right\|_{L^\infty}
		\|u(\cdot,t_1)-u(\cdot,t_2)\|_{L^2}\\
		&\quad\le C_3t_1^{-\frac14}|t_2-t_1|^{\frac12}
		+C_3t_1^{-\frac14}|t_2-t_1|^{\frac12}
		+C_3t_1^{-\frac12}|t_2-t_1|^{\frac12} \to0\quad(t_2\to t_1).
	\end{align*}
	Therefore, we complete the proof of \eqref{g_t_Sobolev_lagelangri}.
	%
	In a similar way,
	\eqref{v_t_Sobolev_lagelangri} follows from \eqref{v_weak_lagelangri} and  \eqref{u_de_C_L_2_estimate_lagelangri};
	\eqref{tu_t_Sobolev_lagelangri} from \eqref{u_weak_lagelangri} and \eqref{shijiannengliangguji2_lagelangri};
	%
	%
	\eqref{v_1_C_L_2_Sobolev_lagelangri} from \eqref{v_de_L_2_lagelangri} and \eqref{v_C_L_2_estimate_lagelangri};
	\eqref{u_0_C_L_2_Sobolev_lagelangri} from
	\eqref{shijiannengliangguji1_lagelangri},  \eqref{u_C_L_2_estimate_lagelangri} and \eqref{u_de_C_L_2_estimate_lagelangri};
	\eqref{F_1_C_L_2_Sobolev_lagelangri} from \eqref{F_de_L_2_lagelangri} and \eqref{F_C_L_2_estimate_lagelangri};
	\eqref{g_1_C_L_2_Sobolev_lagelangri} from \eqref{g_de_L_2_lagelangri} and \eqref{g_C_L_2_estimate_lagelangri};
	and \eqref{r_C_L_2_Sobolev_lagelangri} from  \eqref{r_n_intx_lagerangri}, \eqref{r_intt_lagerangri}, \eqref{v_holder_estimate_lagelangri} and \eqref{u_holder_estimate_lagelangri}.

	Now	\eqref{u_C_L_2_estimate_lagelangri} implies that $u \in C\big((0,\infty); L^2[0,\infty)\big)$. Moreover, from $u(0,t)=0$ and
	\begin{equation*}
		u_x=\left( \frac{w}{r^m}\right)_x=\frac{w_x r^m-w mvr^{-1}}{r^{2m}}
		=\frac{w_x}{r^m}-\frac{muv}{r^{m+1}},
	\end{equation*}
	we readily obtain $u \in C\big((0,\infty); H_0^1 [0,\infty)\big)$. In fact,  for $t_1,\ t_2>\tau>0$,
	\begin{align*}
		&\|u_x(\cdot,t_1)-u_x(\cdot,t_2)\|_{L^2}\\
		&\quad \le \|w_x(\cdot,t_1)\|_{L^\infty}
		\left\| \frac{1}{r^m}(\cdot,t_1)- \frac{1}{r^m}(\cdot,t_2)\right\|_{L^2}
		+ \|w_x(\cdot,t_1)-w_x(\cdot,t_2)\|_{L^2}
		\left\| r^{-m}(\cdot,t_2) \right\|_{L^\infty}\\
		&\qquad +m \|uv(\cdot,t_1)\|_{L^\infty}
		\left\| {r^{-n}}(\cdot,t_1)- {r^{-n}}(\cdot,t_2)\right\|_{L^2}
		+m\|u(\cdot,t_1)r^{-n}(\cdot,t_2)\|_{L^\infty}
		\left\| v(\cdot,t_1)- v(\cdot,t_2)\right\|_{L^2}\\
		&\qquad +m\|u(\cdot,t_1)-u(\cdot,t_2)\|_{L^2}
		\left\| vr^{-n}(\cdot,t_2)\right\|_{L^\infty}.
	\end{align*}
	The first term on the right-hand side here tends to zero as $t_2 \to t_1$, by \eqref{u_de_decay_lagelangri} and the following boundedness estimate:
	\begin{align*}
		\frac{\sum_{k=0}^{m-1} r(\cdot,t_1)^{k}  r(\cdot,t_2)^{m-1-k}}{r^m(\cdot,t_1)r^m(\cdot,t_2)}|r(\cdot,t_1)-r(\cdot,t_2)|
		\le C_2\left|\int_{t_1}^{t_2} u(\cdot,s)\,ds\right|
		\le C_2 \tau^{-\frac14} |t_1-t_2|.
	\end{align*}
	The second term vanishes by \eqref{u_de_C_L_2_estimate_lagelangri} and \eqref{a_r_a_lagelangri}, and the other term converges to zero analogously.
	
	It therefore remains to prove the assertion in \eqref{u_0_C_L_2_Sobolev_lagelangri} that $u(\cdot, t) \to u_0$ in $L^2[0,\infty)$ as $t \to 0$. For convergence in the distributional sense, we fix $t$ and take an arbitrary test function $\varphi \in C_0^{\infty}(0,\infty)$. Then \eqref{u_weak_lagelangri} implies that $u(\cdot,t)\to u_0$ in $\mathcal{D}'(0,\infty)$. A straightforward argument using the uniform $L^2$ bound \eqref{basic_energy_estimate_t_t_lagelangri} yields
	\begin{equation}\label{u_0_C_L_2_Sobolev_pf1_lagelangri}
		u(\cdot, t)  \rightharpoonup u_0(\cdot)  \quad \text{ in } L^2[0,\infty) \text{ as } t \to 0.
	\end{equation}
	To establish the strong convergence claimed in \eqref{u_0_C_L_2_Sobolev_pf1_lagelangri}, we fix $t_1 > 0$ and let $\varphi$ tend to $u(\cdot, t_1) $ in \eqref{F_weak_lagelangri}, which yields, by the dominated convergence theorem, that
	\begin{align}\label{u_0_C_L_2_Sobolev_pf2_lagelangri}
		\|u(\cdot,t_1)\|_{L^2[0,\infty)}^2
		&=\int_0^{\infty} u_0(\cdot) u(\cdot,t_1)\,dx
		+\int_0^{t_1}\int_0^{\infty} \frac{m(F^2-g^2)}{r}u(\cdot,t_1)\\
		&\quad +\int_0^{t_1}\int_0^{\infty} \Big(p(v)-p(\tilde{v}) -\frac{\vep w_x}{v} -\frac{F^2}{v}+1\Big)\big(r^m(\cdot,t) u(\cdot,t_1)\big)_x \,dxdt.\nonumber
	\end{align}
	The weak convergence \eqref{u_0_C_L_2_Sobolev_pf1_lagelangri} implies that the first term on the right-hand side of \eqref{u_0_C_L_2_Sobolev_pf2_lagelangri} approaches $\|u_0 \|_{L^2}^2$, as $\int_0^\infty \cdot\, u_0 \,dx$ is a bounded linear functional on $L^2$. For the remaining terms, we will show that the double integral tends to zero in the limit $t_1 \to 0$. For example, we have
	\begin{align*}
		\left| \left(r^m(\cdot,t)u(\cdot,t_1)\right)_x \right|
		&=\left| \left( \frac{r(\cdot,t)}{r(\cdot,t_1)}\right)^m  w_x(\cdot,t_1) + \left( \frac{r(\cdot,t)}{r(\cdot,t_1)} \right)_x^m w(\cdot,t_1)  \right| \\
		&\le C_3 |w_x(\cdot,t_1)| + C_3 |u(\cdot,t_1)|
	\end{align*}
	by \eqref{r1_r2_L_infty_chafen}, \eqref{a_r_a_lagelangri} and \eqref{v_L_infty_lagelangri}. It then follows that
	\begin{align*}
		\int_0^{t_1}\int_0^\infty \left| \bigl(p(v)-p(\tilde{v})\bigr)\bigl(r^m(\cdot,t)u(\cdot,t_1)\bigr)_x \right|
		& \le C_3\iint \left| p'(\xi)(v-\tilde{v}) \right| \bigl( |w_x(\cdot,t_1)| + |u(\cdot,t_1)| \bigr) \\
		& \le C_3\int_0^{t_1} \left( \int_0^\infty (v-\tilde{v})^2 \right)^{\frac{1}{2}}
		\left[ \left( \int_0^\infty w_x^2(\cdot,t_1)\right)^{\frac{1}{2}} + \left( \int_0^\infty u^2(\cdot,t_1)\right)^{\frac{1}{2}} \right] \\
		& \le C_3\int_0^{t_1} \cdot \bigl(t_1^{-\frac{1}{2}} + 1\bigr) \,dt,
	\end{align*}
	which tends to zero as $t_1\to0$. And we have
	\begin{align*}
		\int_0^{t_1} \int_0^{\infty} \left| \Big(\frac{F^2}{v}-1\Big)\big(r^m u(\cdot,t_1)\big)_x\right|
		&\le C_3 \int_0^{t_1} \int_0^{\infty}\left| \frac{F^2}{v}-1\right| \bigl(|w_x(\cdot,t_1)| + |u(\cdot,t_1)|\bigr)\,dxdt\\
		&\le C_3 \int_0^{t_1}  \left( \int \Big(\frac{F^2}{v}-1\Big)^2 \right)^{\frac{1}{2}}
		\left[ \left( \int_0^\infty w_x^2(\cdot,t_1)\right)^{\frac{1}{2}} + \left( \int_0^\infty u^2(\cdot,t_1)\right)^{\frac{1}{2}} \right] \\
		& \le C_3\int_0^{t_1} \cdot \bigl(t_1^{-\frac{1}{2}} + 1\bigr) \,dt\to 0 \quad (t_1\to0).
	\end{align*}
	The remaining term vanishes by an analogous argument. We thus obtain from \eqref{u_0_C_L_2_Sobolev_pf2_lagelangri} that
	\begin{equation*}
		\lim_{t_1\to0} \|u(\cdot,t_1)\|_{L^2[0,\infty)}=\|u_0(\cdot)\|_{L^2[0,\infty)}.
	\end{equation*}
	Together with \eqref{u_0_C_L_2_Sobolev_pf1_lagelangri}, this shows that $u(\cdot, t) \to u_0$ in $L^2[0,\infty)$ as $t \to 0$, thereby completing the proof of \eqref{u_0_C_L_2_Sobolev_lagelangri}.

	To prove \eqref{F_1_C_L_2_Sobolev_lagelangri}, we have from \eqref{F_C_L_2_estimate_lagelangri} that
	\begin{align*}
		\|F(\cdot,t)-F_0(\cdot)\|_{L^2}^2
		&=\int_0^\infty \lim_{s\to0}|F(\cdot,t)-F(\cdot,s)|^2 \,dx\\
		&=\lim_{s\to0} \int_0^\infty |F(\cdot,t)-F(\cdot,s)|^2 \,dx\\
		&\le\lim_{s\to0} C_3 |t-s|^1\\
		&= C_3 |t|^1,
	\end{align*}
	which proves the assertion in \eqref{F_1_C_L_2_Sobolev_lagelangri} that $F(\cdot,t)\to F_0$ in $L^2[0,\infty)$ as $t\to0$. This completes the proof of Proposition~\ref{theorem3_1_lagelangri}.
\end{proof}

\section{Exterior Eulerian Solutions}
In this section, we transform the Lagrangian solutions from Section 3 into Eulerian coordinates, thus obtaining solutions to the system \eqref{equa2_qiuduichen}-\eqref{data2_qiuduichen} in the exterior of a sphere of radius $a > 0$. The potential-energy density function $G$, defined by
\begin{equation}\label{G_rho_int_def_qiuduichen}
		G(\rho)=\int_{\tilde{\rho}}^{\rho}\frac{P(s)-P(\tilde{\rho})}{s^2}\,ds,
\end{equation}
will be used repeatedly. Observe that
\begin{equation*}
	G(\rho)=\psi\bigg(\frac{1}{\rho}\bigg),
\end{equation*}
where $\psi$ is defined in \eqref{potential_energy_density}. Recall that $n$ is the dimension of the ambient Euclidean space and $m = n-1$.

%
{\color{blue}{
		
}}

\begin{Proposition}\label{theorem4_1_qiuduichen}
	Suppose $P$ satisfies the hypotheses of Lemma~\ref{lemma2_1_v_p_property}, and let the initial data $(\rho_0, u_0, F_0, g_0)$ for system \eqref{equa2_qiuduichen}-\eqref{data2_qiuduichen} be given such that
	\begin{gather}
		\int_a^{\infty} \left[ \frac{1}{2} \rho_0 u_0^2 +\rho_0 G(\rho_0) +\frac{1}{2} \rho_0 \left( F_0 -1 \right)^2
		+\frac{m}{2} \rho_0 \left( g_0 -1 \right)^2 \right] r^m \,dr \le C_0,
		\label{basic_energy_estimate_t_0_qiuduichen}\\
		C_1^{-1} \le \rho_0(r),\,g_0(r) \le C_1,
		\label{rho_0_L_infty_qiuduichen}\\
		\sum_{i=0}^N \int_{r_i(0)}^{r_{i+1}(0)} \rho_0'(r)^2 r^{m} \,dr
		+\sum_{i=1}^N \left| [ \rho_0(r_i(0)) ] \right| \le C_1,
		\label{rho_0_H_1_qiuduichen}\\
		\left( \rho_0 F_0 r^m\right)_r =m\rho_0 g_0 r^{m-1},\quad
			\rho_0 F_0 g_0^m (r,t)=1,
			\label{neiyun1_qiuduichen}\\
		|r g_0'(r) |\le C(C_1),
		\label{g0_de_L_infty_qiuduichen}
	\end{gather}
	where $0=r_0(0)<r_1(0)<\cdots<r_N(0)<r_{N+1}(0)=\infty$, and
	$[\rho_0(r_i)]$ denotes the jump $\rho_0(r_i+0) - \rho_0(r_i -0)$. Then there exists a global solution $(\rho, u, F, g)$ to \eqref{equa2_qiuduichen}-\eqref{data2_qiuduichen} such that $\rho > 0$, and the following properties hold:
\begin{align}
			\rho - 1 \in C\big([0,\infty); L^2\big),\quad
			\rho(\cdot,0) = \rho_{0};
			\label{rho_1_C_L_2_Sobolev_qiuduichen}\\
			u \in C\big([0,\infty); L^2[0,\infty)\big) \cap C\big((0,\infty); H^1_0[0,\infty)\big),\quad
			u(\cdot,0) = u_{0};
			\label{u_0_C_L_2_Sobolev_qiuduichen}\\
			F - 1 \in C\big([0,\infty); L^2[0,\infty)\big),\quad
			F(\cdot,0) = F_{0};
			\label{F_1_C_L_2_Sobolev_qiuduichen}\\
			g - 1 \in C\big([0,\infty); L^2[0,\infty)\big),\quad
			g(\cdot,0) = g_{0};
			\label{g_1_C_L_2_Sobolev_qiuduichen}\\
			(\rho u)_t+(\rho u^2)_r,\,
			\big(\vep u_r -P(\rho) +\rho F^2\big)_r
			\in L^{\infty}_{\textup{loc}} \big((0,\infty);L^2\big).
			\label{rho_u_t_L_infty_L_2_Sobolev_qiuduichen}
		\end{align}
		(Here the function spaces $L^2$ and $H_0^1$ are taken over the domain $\{x: |x| \ge a\}$ with the usual $n$-dimensional Lebesgue measure.)

	Then $(\rho, u, F, g)$ is a solution of \eqref{equa2_qiuduichen}-\eqref{data2_qiuduichen} in the following sense:
	\begin{equation}\label{rho_distributionsense_qiuduichen}
		\rho_t +(\rho u)_r +\frac{m\rho u}{r} =0
		\quad \text{ in } \mathcal{D}'\big((a,\infty)\times(0,\infty)\big),
	\end{equation}
	\begin{equation}\label{rho_weak_qiuduichen}
		\int_a^\infty \rho\varphi r^m \,dr \bigg|_{t_1}^{t_2}
		-\int_{t_1}^{t_2} \int_a^\infty \left( \rho\varphi_t + \rho u\varphi_r \right) r^m\,drdt = 0
	\end{equation}
	for any $0 \le t_1 \le t_2$ and for any test function $\varphi \in C^1$ with the property that there exists $\bar{r} > 0$ such that $\varphi(r,t) = 0$ for all $r \ge \bar{r}$ and $t_1 \le t \le t_2$;
	\begin{align}\label{u_distributionsense_qiuduichen}
		&(\rho u)_t + \big(\rho u^2 +P(\rho)\big)_r +\frac{m\rho u^2}{r}\\
		&\quad=\vep \Big(u_r +\frac{mu}{r}\Big)_r +(\rho F^2)_r
		+\frac{m\rho (F^2-g^2)}{r}\nonumber
		\quad \text{ in } \mathcal{D}'\big((a,\infty)\times(0,\infty)\big),
	\end{align}
	\begin{align}\label{u_weak_qiuduichen}
		&\int_a^\infty \rho u\varphi r^m \,dr \bigg|_{t_1}^{t_2}
		-\int_{t_1}^{t_2} \int_a^\infty \left[\rho u\varphi_t +\rho u^2\vfi_r +P(\rho)\Big(\vfi_r+ \frac{m\vfi}{r}\Big) \right] r^m\,drdt \\
		&\quad=	-\vep\int_{t_1}^{t_2} \int_a^\infty \Big(u_r\vfi_r + \frac{mu\vfi}{r^2}\Big) r^m \,drdt
		-\int_{t_1}^{t_2} \int_a^\infty \Big(\rho F^2\vfi_r
		+\frac{m\rho g^2\vfi}{r}\Big) r^m\,drdt\nonumber
	\end{align}
	for any $0 \le t_1 \le t_2$ and for every $\varphi$ as in \eqref{rho_weak_qiuduichen} such that $\varphi(a,t) = 0$ for all $t \in [t_1, t_2]$;
	\begin{equation}\label{F_distributionsense_qiuduichen}
		(\rho F)_t +u(\rho F)_r +\frac{m\rho Fu}{r}=0
		\quad \text{ in } \mathcal{D}'\big((a,\infty)\times(0,\infty)\big),
	\end{equation}
	\begin{align}\label{F_weak_qiuduichen}
		\int_a^\infty \rho F\varphi r^m\,dr \bigg|_{t_1}^{t_2}
		+\int_{t_1}^{t_2} \int_a^\infty \left( -\rho F\varphi_t + \frac{m\rho u g \vfi}{r}\right) r^m\,drdt= 0
	\end{align}
	for $0\le t_1\le t_2$ and for all $\vfi$ as in \eqref{rho_weak_qiuduichen};
	\begin{equation}\label{g_distributionsense_qiuduichen}
		(\rho g)_t +(\rho gu)_r +\frac{(m-1)\rho u g}{r}=0
		\quad \text{ in } \mathcal{D}'\big((a,\infty)\times(0,\infty)\big),
	\end{equation}
	\begin{align}\label{g_weak_qiuduichen}
		\int_a^\infty \rho g\varphi r^m \,dr \bigg|_{t_1}^{t_2}
		+\int_{t_1}^{t_2} \int_a^\infty  \left[ -\rho g\varphi_t -\rho gu\vfi_r -\frac{\rho g u\vfi}{r}\right] r^m \,drdt =0
	\end{align}
	for $0\le t_1\le t_2$ and for all $\vfi$ as in \eqref{rho_weak_qiuduichen}.
	(The derivation of the general multidimensional weak formulations \eqref{equa1_oula}--\eqref{data1_oula} from \eqref{rho_weak_qiuduichen}, \eqref{u_weak_qiuduichen}, \eqref{F_weak_qiuduichen}, and \eqref{g_weak_qiuduichen} is given in Proposition~\ref{theorem5_3_Qiuduichen} below.)
   The solution $(\rho, u, F, g)$ satisfies
	\begin{gather}
		\int_a^{\infty} \left[ \frac{1}{2}\rho u^2 + \rho G(\rho)
		+\frac12 \rho (F-1)^2 +\frac{m}{2}\rho (g-1)^2 \right](r,t)r^m\,dr
		+\int_0^t \int_a^{\infty}\vep\left( u_r^2 +\frac{mu^2}{r^2}\right)r^m \,drdt\le C_0
		\label{basic_energy_estimate_t_t_qiuduichen}
	\end{gather}
	for any $t\ge0$. For $\mu \ge 0$, define $r_\mu(t)$ by
	\begin{equation}
		\int_a^{r_\mu(t)} \rho(r,t)r^m \,dr=\mu,
		\label{r_mu_t_def_qiuduichen}
	\end{equation}
	then
	\begin{gather}
		r_\mu\in C\big([0,\infty)\big) \cap C^1\big((0,\infty)\big),
		\label{r_mu_t_CC1_property_qiuduichen}\\
		r_\mu(t)=r_\mu(0) +\int_0^t u\big(r_\mu(s),s\big)\,ds,
		\label{r_mu_t_intt_u_qiuduichen}\\
		a^n +n \mu \psi^{-1} \left( \frac{C_0}{\mu}\right) \le r_\mu(t)^n \le a^n+ C(C_0+\mu),
		\label{a_r_mu_t_a_qiuduichen}
	\end{gather}
	where $\psi^{-1}$ and $C$ are as defined in \eqref{a_r_a_chafen}. Let $r_i(t)$ denote the position at time $t$ of the particle initially located at the discontinuity point $r_i(0)$. Thus $r_i(t) = r_{\mu_i}(t)$ with $r_{\mu_i}(0) = r_i(0)$. Consequently, we have the following additional estimates: for any $\mu > 0$ and $T > 0$, there exists a constant $C_2 = C_2(\mu, T, C_0, C_1)$, independent of $a$, such that
	\begin{gather}
		C_2^{-1} \le \rho(r,t) \le C_2 ,\quad  0\le t\le T, r\ge r_\mu(t);
		\label{rho_L_infty_qiuduichen}\\
		C_2^{-1} \le F(r,t) \le C_2 ,\quad  0\le t\le T, r\ge r_\mu(t);
		\label{F_L_infty_qiuduichen}\\
		C_2^{-1} \le g(r,t) \le C_2 ,\quad  0\le t\le T, r\ge r_\mu(t);
		\label{g_L_infty_qiuduichen}\\
		\big\| g_r(\cdot,t) \big\|_{L^{\infty}([r_{\mu}(t),\infty))} \le C_2 ,\quad  0\le t\le T, r\ge r_\mu(t) ;
		\label{g_de_L_infty_qiuduichen}\\
		\sum_{i=0}^{N} \int_{r_i(t)}^{r_{i+1}(t)} \chi(r,t) \rho_r(r,t)^2 r^m\,dr \le C_2, \quad 0\le t\le T;
		\label{rho_de_L_2_qiuduichen}\\
		\sum_{i=0}^{N} \int_{r_i(t)}^{r_{i+1}(t)} \chi(r,t) F_r(r,t)^2 r^m\,dr \le C_2, \quad 0\le t\le T;
		\label{F_de_L_2_qiuduichen}\\
		\sum_{i=0}^{N} \int_{r_i(t)}^{r_{i+1}(t)} \chi(r,t) g_r(r,t)^2 r^m\,dr \le C_2, \quad 0\le t\le T,
		\label{g_de_L_2_qiuduichen}
	\end{gather}
	where $\chi(r,t)$ equals $1$ for $r \ge r_\mu(t)$ and $0$ elsewhere;
	\begin{gather}
		\sup_{ 0< t\le T} t \int_{r_\mu(t)}^{\infty} u_r^2(r,t) r^m\,dr \le C_2;
		\label{shijiannengliangguji1_qiuduichen}\\
		\esssup_{ 0< t\le T} t^2 \int_{r_\mu(t)}^{\infty}
		\left[ \big((\rho u)_t +(\rho u^2)_r\big)^2
		+\big((\vep u_r -P(\rho) +\rho F^2)_r\big)^2\right]r^m\,dr 	
		\le C_2;
		\label{shijiannengliangguji2_qiuduichen}\\
		\big\| u(\cdot,t) \big\|_{L^{\infty}([r_{\mu}(t),\infty))} \le C_2 t^{-\frac14}, \quad  0< t\le T;
		\label{u_decay_qiuduichen}\\
		\big\| u_r(\cdot,t) \big\|_{L^{\infty}([r_{\mu}(t),\infty))} \le C_2 t^{-\frac34}, \quad  0< t\le T;
		\label{u_de_decay_qiuduichen}\\
		[\ln \rho(r_i(t),t)] = [\ln \rho_{0}(r_i(0))] \exp{\left( -\vep ^{-1} \int_{0}^{t} \al_i (s) \,ds\right) };
		\label{rho_jump_qiuduichen}\\
		[\ln F(r_i(t),t)] = [\ln F_{0}(r_i(0))] \exp{\left( -\vep ^{-1} \int_{0}^{t} \al_i (s) \,ds\right) },
		\label{F_jump_qiuduichen}
	\end{gather}
	where
	\begin{align*}
		\al_i(t)= -\dfrac{[P(\rho(r_i(t),t))]}{[\ln \rho(r_i(t),t)]}
		+(\rho F)(r_i(t),t)\cdot \frac{[F(r_i(t),t)]}{[\ln F(r_i(t),t)]}
		\in [C_2^{-1},C_2]
	\end{align*}
	for $ 0\le t\le T$ and $ r_i(t) \ge r_\mu(t) $;
	\begin{gather}
		\left| \rho(r,t) -\rho(s,\tau)\right| \le C_2\left[ \left| r-s\right|^{\frac12} +
		(1+\be^{-\frac12})\left| t-\tau\right|^{\frac14} \right]
		\label{rho_holder_estimate_qiuduichen}
	\end{gather}
	for all $0 \le \tau, t \le T$, with $r_j(\tau) < s < r_{j+1}(\tau)$ and $r_j(t) < r < r_{j+1}(t)$ for some $j$ such that $r_j(\tau) \ge r_\mu(\tau)$; here
	\begin{equation*}
		\be =
		\begin{cases}
			|r_{j+1}(0) - r_j(0)|,\quad &j =0,\cdots, N-1, \\
			1,\quad &j = N;
		\end{cases}
	\end{equation*}
	\begin{gather}
		\left| F(r,t) -F(s,\tau)\right| \le C_2\left[ \left| r-s\right|^{\frac12} +
		(1+\be^{-\frac12}) \left| t-\tau\right|^{\frac14} \right]
		\label{F_holder_estimate_qiuduichen}
	\end{gather}
	for all $0 \le \tau, t \le T$, with $r_j(\tau) < s < r_{j+1}(\tau)$ and $r_j(t) < r < r_{j+1}(t)$ for some $j$ such that $r_j(\tau) \ge r_\mu(\tau)$ and for $\be$ as in \eqref{rho_holder_estimate_qiuduichen};
	\begin{gather}
		\left| g(r,t) -g(s,\tau)\right| \le C_2\left[ \left| r-s\right| +\left| t-\tau\right|^{\frac13} \right],
		\quad 0\le t_1,t_2\le T,r\ge r_\mu(t),s\ge r_\mu(\tau);
		\label{g_holder_estimate_qiuduichen}\\
		\left\langle u \right\rangle _Q^{1,\frac13} \le C_2 \tau^{-\frac34};
		\label{u_holder_estimate_qiuduichen}\\	
		\left\langle \vep u_r -P(\rho)+\rho F^2 \right\rangle _Q^{\frac12,\frac14} \le C_2 \tau^{-1};
		\label{u_de_holder_estimate_qiuduichen}
	\end{gather}
	where we define $Q = \{(r,t) : 0 < \tau \le t \le T,\ r \ge r_\mu(t)\}$. Now suppose $b$ is such that $r_\mu(t) \le b$ for all $t \in [t_1, t_2]$, and assume $R > b$. Then
	\begin{gather}
		\| \rho(\cdot , t_2) -\rho(\cdot , t_1) \|_{L^2[b,\infty)}
		\le C(C_2,N,r_N(0)) \left| t_2 -t_1 \right|^{\frac38},
		\quad 0\le t_1,t_2\le T;
		\label{rho_C_L_2_estimate_qiuduichen}\\	
		\| \rho(\cdot , t_2) -\rho(\cdot , t_1) \|_{L^1[b,R]}
		\le C(C_2,R) \left| t_2 -t_1 \right|^{\frac12},
		\quad 0\le t_1,t_2\le T;
		\label{rho_C_L_1_estimate_qiuduichen}\\	
		\| F(\cdot , t_2) -F(\cdot , t_1) \|_{L^2[b,\infty)}
		\le C(C_2,N,r_N(0)) \left| t_2 -t_1 \right|^{\frac38},
		\quad 0\le t_1,t_2\le T;
		\label{F_C_L_2_estimate_qiuduichen}\\
		\| F(\cdot , t_2) -F(\cdot , t_1) \|_{L^1[b,R]}
		\le C(C_2,R) \left| t_2 -t_1 \right|^{\frac12},
		\quad 0\le t_1,t_2\le T;
		\label{F_C_L_1_estimate_qiuduichen}\\
		\| g(\cdot , t_2) -g(\cdot , t_1) \|_{L^2[b,\infty)}
		\le C_2 \left| t_2 -t_1 \right|^{\frac12},
		\quad 0\le t_1,t_2\le T;
		\label{g_C_L_2_estimate_qiuduichen}\\
		\| u(\cdot , t_2) -u(\cdot , t_1) \|_{L^2[b,\infty)}
		\le C_2 \tau^{-\frac12} \left| t_2 -t_1 \right|^{\frac12},
		\quad 0<\tau \le t_1,t_2\le T;
		\label{u_C_L_2_estimate_qiuduichen}\\
		\|\big(\vep u_r-P(\rho)+\rho F^2\big)(\cdot , t_2) -\big(\vep u_r-P(\rho)+\rho F^2\big)(\cdot , t_1)
		\|_{L^2[b,\infty)}
		\le C_2 \tau^{-1} \left| t_2 -t_1 \right|^{\frac12}
		\label{u_de_C_L_2_estimate_qiuduichen}
	\end{gather}
	for $ 0<\tau \le t_1,t_2\le T$. Here the norms in \eqref{rho_C_L_2_estimate_qiuduichen}-\eqref{u_de_C_L_2_estimate_qiuduichen} are taken with respect to the measure $r^m\,dr$. Finally, there exists a constant $C_3 = C_3(a, T, C_0, C_1)$ for which the estimates \eqref{rho_L_infty_qiuduichen}--\eqref{u_de_C_L_2_estimate_qiuduichen} are valid with $\mu = 0$ and $r_\mu = a$, provided that $C_2$ is replaced by $C_3$ everywhere.
\end{Proposition}

\begin{proof}[	Proof of Proposition~\ref{theorem4_1_qiuduichen}]
	The initial data are transformed to Lagrangian coordinates in the following manner. Set
	\begin{equation*}
		x(r,a)=\int_a^r \rho_0(r) r^m\,dr.
	\end{equation*}
	Consequently, the mapping $r \mapsto x(r,a)$ is a homeomorphism of $[a,\infty)$ onto $[0,\infty)$, whose inverse is denoted by $r_0(x)$. We define
	\begin{equation}\label{Transf_0_qiuduichen}
		\begin{aligned}
			& v_0(x) = \rho_0(r_0(x))^{-1}, \quad
			U_0(x) = u_0(r_0(x)), \\
			& F_0(x)=F_0(r_0(x)),\quad
			g_0(x)=g_0(r_0(x)),
		\end{aligned}
	\end{equation}
	and
	\begin{equation*}
		y_i = x(r_i(0)).
	\end{equation*}
	We thus obtain:
	\begin{Lemma}\label{Lemma4_1}
		$(v_0, U_0, F_0, g_0, r_0)$ satisfies the hypotheses \eqref{basic_energy_estimate_t_0_lagelangri}-\eqref{v_0_H_1_qiuduichen} of Proposition~\ref{theorem3_1_lagelangri}, together with the definition \eqref{r_0_n_intx_lagerangri} and the constraints \eqref{neiyun1_lagelangri}.
	\end{Lemma}
	
	\begin{proof}
		Since $\frac{d x}{d r} = \rho_0(r) r^m$, it follows that
		\begin{align*}
			& \int_a^{\infty} \left[ \frac{1}{2} \rho_0 u_0^2 +\rho_0 G(\rho_0) +\frac{1}{2} \rho_0 \left( F_0 -1 \right)^2 +\frac{m}{2} \rho_0 \left( g_0 -1 \right)^2\right] r^m \,dr\\
			&\quad=\int_0^\infty \left[\frac12 U_0(x)^2 +\psi(v_0)+\frac12(F_0-1)^2 + \frac{m}{2}(g_0-1)^2\right]\,dx,
		\end{align*}
		which proves \eqref{basic_energy_estimate_t_0_lagelangri}. Combining \eqref{Transf_0_qiuduichen} with \eqref{rho_0_L_infty_qiuduichen} gives \eqref{v0g0_L_infty_lagelangri} immediately. Next,
		\begin{align*}
			\int_{y_i}^{y_{i+1}} v_0'(x)^2 r_0(x)^{2m}\,dx
			&=\int_{x(r_i(0))}^{x(r_{i+1}(0))} v_0'(x)^2 r_0(x)^{2m}\,dx\\
			&=\int_{r_i(0)}^{r_{i+1}(0)} \left[ \frac{\pa}{\pa r} \left(\frac{1}{\rho_0(r)} \right) \frac{\pa r}{\pa x} \right] ^2
			\rho_0(r) r^{3m}\,dr\\
			&=\int_{r_i(0)}^{r_{i+1}(0)} \rho_0(r)^{-5}\big(\rho_0'(r)\big)^2 r^m\,dr
			\le C_1 .
		\end{align*}
		In addition,
		\begin{align*}
			\sum_{i=1}^N \left| [v_0(y_i)]\right|
			&=\sum_{i=1}^N \left| \frac{1}{\rho_0(r_i+0)}-\frac{1}{\rho_0(r_i-0)} \right|\\
			&\le C_1\sum_{i=1}^N \left| {\rho_0(r_i+0)}-{\rho_0(r_i-0)} \right|\\
			&=C_1\sum_{i=1}^N \left|[\rho_0(r_i)] \right|\le C_1,
		\end{align*}
		which proves \eqref{v_0_H_1_qiuduichen}. Similarly to \eqref{basic_energy_estimate_t_0_qiuduichen},
		\begin{equation*}
			a^n +n\int_0^x v_0(x)\,dx =a^n +n\int_a^{r_0(x)} r^m\,dr =r_0(x)^n.
		\end{equation*}
		This proves \eqref{r_0_n_intx_lagerangri}. Lastly, we have
		\begin{align*}
			|rg_0'(r)|
			=\left|r\frac{\pa}{\pa x}g_0(x)\cdot \frac{\pa x}{\pa r}\right|
			=\left|\frac{r^n}{v_0}g_0'(x)\right|,
		\end{align*}
		which proves \eqref{g0_de_L_infty_lagelangri}. This completes the proof of Lemma~\ref{Lemma4_1}.
	\end{proof}	

	Applying Proposition~\ref{theorem3_1_lagelangri} yields the existence of a global solution $(v, U, F, g, r)$ to the exterior Lagrangian system \eqref{equa3_lagelangri} with initial data $(v_0, U_0, F_0, g_0, r_0)$. This solution satisfies all of the estimates \eqref{v_t_Sobolev_lagelangri}-\eqref{u_de_C_L_2_estimate_lagelangri}. We return this Lagrangian solution to Eulerian coordinates as follows. Denote by $s$ the time variable in the Lagrangian system, so that $v$, $U$, $F$, $g$, and $r$ depend on $x$ and $s$. The mapping $(x, s) \mapsto (r, t)$ is then defined by
	\begin{equation}\label{Prop4_1_pf1_qiuduichen}
		\begin{aligned}
			& r = r(x,s) = \left[ a^n + n\int_0^x v(x,s) \,dx \right]^{\frac{1}{n}}, \\
			& t = s
		\end{aligned}
	\end{equation}
	is a homeomorphism of $[0,\infty) \times [0,\infty)$ onto $[a,\infty) \times [0,\infty)$, and is $C^1$ except on the lines $\{(y_i, s) : 0 \le s < \infty\}$. By \eqref{r_n_intx_lagerangri} and \eqref{r_intt_lagerangri},
	\begin{align}\label{Prop4_1_pf2_qiuduichen}
		\frac{\partial(r,t)}{\partial(x,s)}
		= \begin{bmatrix}
			vr^{-m} & U \\
			0 & 1
		\end{bmatrix}, \quad x \neq y_i.
	\end{align}
	Let $x(r,t)$ and $s(r,t)$ be the inverse of the mapping \eqref{Prop4_1_pf1_qiuduichen}. Then we define
	\begin{equation}\label{Prop4_1_pf3_qiuduichen}
		\begin{aligned}
			&\rho(r,t)=v\big(x(r,t),s(r,t)\big)^{-1},\\
			&u(r,t)=U\big(x(r,t),s(r,t)\big),\\
			&F(r,t)=F\big(x(r,t),s(r,t)\big),\\
			&g(r,t)=g\big(x(r,t),s(r,t)\big),\\
			&r_i(t)=r(y_i,t).
		\end{aligned}
	\end{equation}
	Observe that
	\begin{align}\label{Prop4_1_pf4_qiuduichen}
		\frac{\partial(x,s)}{\partial(r,t)} =
		\begin{bmatrix} \rho r^m & -\rho U r^m \\ 0 & 1 \end{bmatrix},\quad
		(r,t) \neq (r_i(t),t).
	\end{align}
	Next, we transform differentials and integrals as follows: given $\Phi = \Phi(x,s)$, define $\vfi(r,t) = {\Phi}\big(x(r,t),s(r,t)\big)$. Then,
	\begin{align}\label{Prop4_1_pf5_qiuduichen}
		\int_a^R (\rho \varphi)(r,t) r^m \,dr
		= \int_0^{x(R,t)} {\Phi}(x,t) \,dx.
	\end{align}
	Moreover,
	\begin{align}\label{Prop4_1_pf6_qiuduichen}
		\vfi_r  = \rho r^m {\Phi}_x,
	\end{align}
	when these quantities are defined. From \eqref{Prop4_1_pf5_qiuduichen} and the definition of $r_\mu$ in \eqref{r_mu_t_def_qiuduichen}, we then obtain
	\begin{equation*}
		\mu=\int_a^{r_\mu(t)}\rho(r,t)r^m\,dr
		=\int_0^{x(r_\mu(t),t)}\,dx=x\big(r_\mu(t),t\big),
	\end{equation*}
	so that $r(\mu,t)=r_\mu(t)$. Henceforth, we will no longer use the notation $r(\mu,t)$. It follows that
	\begin{equation*}
		r\ge r_\mu(t) \quad \text{iff}\quad x(r,t)\ge\mu.
	\end{equation*}
	%
	%
	
	%
	%
	It remains to show that $\rho$, $u$, $F$, $g$, and $r_i$ fulfill the conclusions \eqref{rho_1_C_L_2_Sobolev_qiuduichen}-\eqref{u_de_C_L_2_estimate_qiuduichen} of Proposition~\ref{theorem4_1_qiuduichen}. Now, \eqref{a_r_mu_t_a_qiuduichen}-\eqref{g_L_infty_qiuduichen}, \eqref{u_decay_qiuduichen}-\eqref{F_jump_qiuduichen} follow from \eqref{a_r_a_lagelangri}-\eqref{g_L_infty_lagelangri}, \eqref{u_decay_lagelangri}-\eqref{F_jump_lagelangri}. \eqref{r_mu_t_intt_u_qiuduichen} is obvious from \eqref{r_intt_lagerangri}. And \eqref{r_mu_t_CC1_property_qiuduichen} follows from \eqref{u_holder_estimate_lagelangri}.
	To prove \eqref{basic_energy_estimate_t_t_qiuduichen}, we apply \eqref{Prop4_1_pf5_qiuduichen} to get:
	\begin{align*}
		&\int_a^{\infty} \left[ \frac{1}{2}\rho u^2 + \rho G(\rho)
		+\frac12 \rho (F-1)^2 +\frac{m}{2} \rho (g-1)^2  \right](r,t)r^m\,dr\\
		&\quad=\int_0^\infty  \left[\frac12 U^2+\psi(v)+ \frac12 (F-1)^2+\frac{m}{2} (g-1)^2\right]\,dx;
	\end{align*}
	Next, we compute by \eqref{Prop4_1_pf2_qiuduichen} and \eqref{Prop4_1_pf5_qiuduichen},
	\begin{align*}
		\left( u_r^2+\frac{m u^2}{r^2}\right) r^m
		&=\left( u_r+\frac{mu}{r}\right)^2 r^m
		-\left(\frac{m(m-1)u^2}{r^2} +\frac{2muu_r}{r} \right)r^m \\
		&=\rho (r^m u)_r^2 \cdot\frac{1}{\rho r^m}
		-m\left(r^{m-1} u^2 \right)_r.
	\end{align*}
	Integrating the above expression over space and time, we find that the first term on the right-hand side can be rewritten as
	\begin{equation*}
		\int_a^{\infty}\rho (r^m u)_r^2 \cdot\frac{1}{\rho r^m}\,dr
		=\int_0^\infty \frac{(r^m U)^2_x}{v} \,dx.
	\end{equation*}
	The remaining term vanishes due to \eqref{u_a_t}. Combining these estimates with \eqref{basic_energy_estimate_t_t_lagelangri} yields \eqref{basic_energy_estimate_t_t_qiuduichen}.
	
	To prove \eqref{g_de_L_infty_qiuduichen}, we have from \eqref{neiyun1_qiuduichen} that
	\begin{equation*}
		m\rho g r^{m-1}
		=(g^{-m} r^m)_r=m\Big(\frac{r}{g}\Big)^{m-1}\frac{g-rg_r}{g^2}.
	\end{equation*}
	Thus we have
	\begin{equation*}
		g_r=\frac{g- \rho g^{m+2}}{r},
	\end{equation*}
	which proves \eqref{g_de_L_infty_qiuduichen} by \eqref{rho_L_infty_qiuduichen} and \eqref{g_L_infty_qiuduichen}.
	
	The estimates \eqref{rho_de_L_2_qiuduichen}-\eqref{shijiannengliangguji1_qiuduichen} are all proved in a similar manner. As an illustration, it follows from \eqref{Prop4_1_pf2_qiuduichen} that
	\begin{equation*}
		g_x^2=\frac{g_r^2}{\rho^2 r^{2m}}.
	\end{equation*}
	Then we obtain
	\begin{align*}
		\sum_{i=0}^{N} \int_{r_i(t)}^{r_{i+1}(t)} \chi g_r^2 r^m\,dr
		\le C_2 \sum_{i=0}^N \int_{y_i}^{y_{i+1}} \chi g_x^2 r^{2m}\,dx,
	\end{align*}
	which proves \eqref{g_de_L_2_qiuduichen} by \eqref{g_de_L_2_lagelangri}.

	In order to establish \eqref{shijiannengliangguji1_qiuduichen}, it follows from $(r^m)_x= m v r^{-1}$ that
	\begin{align*}
		\int_\mu^\infty \frac{(r^m U)_x^2}{v} \,dx
		& = \int_\mu^\infty \frac{r^{2m}(U_x)^2}{v} + m r^{m-1}(U^2)_x + \frac{m^2 v U^2}{r^2} \,dx \\
		& = \int_\mu^\infty \frac{r^{2m}(U_x)^2}{v} + m r^{m-1}(U^2)_x \,dx + \left. \frac{m U^2}{r} r^m \right|_\mu^\infty - \int_\mu^\infty r^m \cdot m \frac{(U^2)_x r - U^2 {v}{r^{-m}}}{r^2} \,dx \\
		& = \int_\mu^\infty \frac{r^{2m}(U_x)^2}{v} + \frac{mv U^2}{r^2} \,dx - m U(\mu,t)^2 r^{m-1}(\mu,t) \\
		& = \int_{r_\mu(t)}^\infty \left( u_r^2 + \frac{m u^2}{r^2} \right) r^m \,dr - m U(\mu,t)^2 r^{m-1}(\mu,t).
	\end{align*}
	Thus we have from \eqref{shijiannengliangguji1_lagelangri} that
	\begin{align*}
		t \int_{r(\mu,t)}^\infty u_r^2 r^m \,dr
		& \le C_2 - t \int_{r(\mu,t)}^\infty  m u^2 r^{m-2} \,dr + t m U(\mu,t)^2 r^{m-1}(\mu,t)  \le C_2,
	\end{align*}
	which proves \eqref{shijiannengliangguji1_qiuduichen}.

	The proof of \eqref{shijiannengliangguji2_qiuduichen} is slightly more complicated. From \eqref{shijiannengliangguji2_lagelangri}, we obtain a set $E$ of measure zero with the property that for all $\mu > 0$ and $T > 0$,
	\begin{equation}\label{shijiannengliangguji2_pf1_qiuduichen}
		t^2\int_\mu^\infty U_s^2\,dx\le C_2,
		\quad t\le T,t\notin E.
	\end{equation}
	Now choose $t \notin E$ such that $0 < t \le T$ and fix $\mu > 0$. We define a distribution $S(t) \in \mathcal{D}'\big(r_\mu(t), \infty\big)$ by the following prescription: for every $\varphi \in \mathcal{D}\big(r_\mu(t), \infty\big)$, set $\zeta\big(x(r,t)\big) = \varphi(r)$, and
	\begin{equation*}
		S(t)\cdot \vfi =\int_\mu^\infty U_s(x,t)\ze(x)\,dx.
	\end{equation*}
	Then it follows from \eqref{shijiannengliangguji2_pf1_qiuduichen} that
	\begin{align*}
		|S(t)\cdot\vfi|&\le \left( \int_\mu^\infty U_s^2\,dx\right)^{\frac12}
		\left( \int_\mu^\infty \ze(x)^2\,dx\right)^{\frac12} \\
		&\le C_2 t^{-1} \|\vfi\|_{L^2}.
	\end{align*}
	By the Riesz representation theorem, there exists $q(\cdot,t)$ such that
	\begin{equation}\label{shijiannengliangguji2_pf2_qiuduichen}
		S(t) \cdot \varphi = \int_{r_\mu(t)}^\infty q(r,t) \varphi(r) r^m \,dr
	\end{equation}
	and
	\begin{equation*}
		\int_{r_\mu(t)}^\infty q(r,t)^2 r^m \,dr  \le C_2 t^{-2}.
	\end{equation*}
	Define the open set
	\begin{equation*}
		\Omega_{\mu,T} = \{ (r,t) : 0 < t < T,\ r > r_\mu(t) \}.
	\end{equation*}
	For any $\varphi(r,t) \in D(\Omega_{\mu,T})$, define $\ze(x,s)$ by
	\begin{equation*}
		\varphi(r,t) = \ze(\chi(r,t),s(r,t)) =\ze(x,s).
	\end{equation*}
	By virtue of \eqref{Prop4_1_pf4_qiuduichen} and \eqref{shijiannengliangguji2_pf2_qiuduichen}, it follows that
	\begin{align*}
		\iint_{\Omega_{\mu,T}} \left[ (\rho u)_t + (\rho u^2)_r + \frac{m \rho u^2}{r} \right] \varphi r^m \,drdt
		&  = \iint_{\Omega_{\mu,T}} -\rho u r^m \varphi_t - \rho u^2 (\varphi r^m)_r + \frac{m \rho u^2}{r} \varphi r^m \,drdt \\
		&  = -\int_0^T \int_\mu^\infty U \left( \ze_s - \frac{r^m U}{v} \ze_x \right) + U^2 \left( \ze_x \cdot \frac{r^m}{v} \right) \,dx ds \\
		&  = \int_0^T \int_\mu^\infty U_s \ze \,dxds \\
		&  = \int_0^T S(t) \cdot \varphi(\cdot,t) \,dt \\
		&  = \int_0^T \int_{r_\mu(t)}^\infty q(r,t) \varphi(r,t) r^m \,drdt.
	\end{align*}
	Hence, in $\mathcal{D}'(\Omega_{\mu,T})$, we may identify $q$ with $(\rho u)_t + (\rho u^2)_r + \frac{m \rho u^2}{r}$. It follows from \eqref{v_L_infty_lagelangri}, \eqref{u_decay_lagelangri} and \eqref{basic_energy_estimate_t_t_lagelangri} that
		\begin{align}\label{shijiannengliangguji2_pf4_qiuduichen}
			\int_{r_\mu(t)}^\infty \left( (\rho u)_t + (\rho u^2)_r \right)^2 r^m \,dr
			& = \int_{r_\mu(t)}^\infty \left( q(r,t) - \frac{m \rho u^2}{r} \right)^2 r^m \,dr \notag\\
			& \le C_2 t^{-2} + C \int_\mu^\infty \frac{U^4}{v r^2} \,dx \\
			& \le C_2 t^{-2},\notag
		\end{align}
		for all $\mu>0$ and all $t \in (0,T] \setminus E$. The same estimate for the remaining term in \eqref{shijiannengliangguji2_qiuduichen} is then an immediate consequence of \eqref{shijiannengliangguji2_pf4_qiuduichen}, provided that the differential equation \eqref{u_distributionsense_qiuduichen} is established. In fact, if \eqref{u_distributionsense_qiuduichen} holds, we have
	\begin{align*}
		\int_{r_\mu(t)}^\infty \big(\vep u_r -P(\rho)+\rho F^2\big)_r^2 r^m\,dr
		&=\int_{r_\mu(t)}^\infty \left( q(r,t)-\vep m\Big(\frac{u}{r}\Big)_r -\frac{m\rho (F^2-g^2)}{r}\right)^2  r^m\,dr\\
		&\le C_2 t^{-2} +C_2\int_{r_\mu(t)}^{\infty} \left[ u_r^2 +u^2 +(F-1)^2 +(g-1)^2\right] r^m\,dr\\
		&\le C_2 t^{-2}.
	\end{align*}
	This, together with \eqref{shijiannengliangguji2_pf4_qiuduichen}, establishes \eqref{shijiannengliangguji2_qiuduichen}.

	The Lemma~\ref{Lemma4_2_a_b_qiuduichen} is required for the proof of the H\"{o}lder estimate.
	It holds  that
	\begin{align*}
		&|t_1^{\frac34}-t_2^{\frac34}|\le |t_1-t_2|^{\frac34},\quad
		|t_1^{-1}-t_2^{-1}|\le |t_1-t_2|^{-1},\quad
		|t_1^{2}-t_2^{2}|\le C(T) |t_1-t_2|,\\
		&|t_1^{\frac74}-t_2^{\frac74}|\le C(T)|t_1-t_2|^{\frac14},\quad
		(t_1-t_2)^{\frac14}+(t_2-t_3)^{\frac14}\le 2^{\frac34}(t_1-t_3)^{\frac14}
	\end{align*}
	for $0<t_1,t_2\le T$.
	
	The H\"{o}lder continuity estimates \eqref{rho_holder_estimate_qiuduichen}-\eqref{u_de_holder_estimate_qiuduichen} are all proved in a similar manner. The proofs of \eqref{F_holder_estimate_qiuduichen} and \eqref{u_de_holder_estimate_qiuduichen} will be presented. To prove \eqref{F_holder_estimate_qiuduichen}, we begin by proving $\beta_i^{-\frac{1}{2}} \le C_2 \beta^{-\frac{1}{2}}$. Applying \eqref{rkrj_minus1_L_infty_chafen} and \eqref{rho_0_L_infty_qiuduichen}, we obtain the following estimate:
	\begin{align*}
		\be=
		|r_{i+1}(0) - r_i(0)| = \frac{|r_{i+1}^n(0) - r_i^n(0)|}{\sum_{j=0}^{n-1} r_{i+1}^j(0) r_i^{n-1-j}(0)}
		\le C_2 \left| \int_{r_i(0)}^{r_{i+1}(0)} \rho_0(r) r^m dr \right|
		\le C_2 \beta_i,
	\end{align*}
	where $\be_i$ is defined in \eqref{v_holder_estimate_lagelangri}. Next, let $(r',t')$ and $(r'',t'')$ be arbitrary fixed points satisfying $0 \le t',t'' \le T$, $r' \ge r_\mu(t')$, and $r'' \ge r_\mu(t'')$. Define $r(t)$ as the particle path passing through $(r',t')$, i.e., $x(r(t),t) = x(r',t')$. Define
	\begin{equation*}
		r^* = r(t'') = r' + \int_{t'}^{t''} u(r(t),t) \,dt.
	\end{equation*}
	Note that $x(r',t') = x(r^*,t'')$. Then we deduce from \eqref{u_decay_lagelangri} and Lemma~\ref{Lemma4_2_a_b_qiuduichen} that
	\begin{equation}\label{F_holder_estimate_pf1_qiuduichen}
		|r^* - r'|
		\le \left| C_2 \int_{t'}^{t''} t^{-\frac{1}{4}} \,dt \right|
		= C_2 \left| (t'')^{\frac{3}{4}} - (t')^{\frac{3}{4}} \right|
		\le C_2 |t'' - t'|^{\frac{3}{4}}.
	\end{equation}
	It follows from \eqref{F_holder_estimate_lagelangri} that
	\begin{align}\label{F_holder_estimate_pf2_qiuduichen}
		|F(r',t') - F(r^*,t'')|
		= \left| {F(x(r',t'),t')} - {F(x(r^*,t''),t'')} \right|
		\le C_2 \beta^{-\frac{1}{2}} |t' - t''|^{\frac{1}{4}}.
	\end{align}
	Moreover, one gets from \eqref{F_de_L_2_lagelangri} that
	\begin{align}\label{F_holder_estimate_pf3_qiuduichen}
		|F(r^*,t'') - F(r'',t'')|
		& \le \left( \sum_{i=0}^{N} \int_{r_i(t'')}^{r_{i+1}(t'')} \chi(r,t'') F_r(r,t'')^2 r^m \,dr \right)^{\frac{1}{2}}
		\left( \int_{r^*}^{r''} r^{-m} \,dr \right)^{\frac{1}{2}} \\
		& \le C_2 \left( |r'' - r'|^{\frac{1}{2}} + |r' - r^*|^{\frac{1}{2}} \right) \nonumber\\
		& \le C_2 \left( |r'' - r'|^{\frac{1}{2}} + |t' - t''|^{\frac{3}{8}} \right).\nonumber
	\end{align}
	Combining \eqref{F_holder_estimate_pf2_qiuduichen} and \eqref{F_holder_estimate_pf3_qiuduichen}, we thus obtain that
	\begin{align*}
		|F(r',t')-F(r'',t'')|
		&\le C_2\left[ |r'-r''|^{\frac12} +(1+\be^{-\frac12}) |t'-t''|^{\frac14}\right].
	\end{align*}

	For the	proof of \eqref{g_holder_estimate_qiuduichen}, we take $r^*$ to be the same as in the proof of \eqref{F_holder_estimate_qiuduichen}. Using \eqref{g_holder_estimate_lagelangri}, we derive
	\begin{align}\label{g_holder_estimate_pf1_qiuduichen}
		|g(r',t') - g(r^*,t'')|
		\le C_2 \left[ |x(r',t') - x(r^*,t'')|+ |t' - t''|^{\frac{1}{3}} \right]
		\le C_2 |t' - t''|^{\frac{1}{3}}.
	\end{align}
	In addition, \eqref{g_de_L_2_lagelangri} implies that
	\begin{align}\label{g_holder_estimate_pf2_qiuduichen}
		|g(r^*,t'') - g(r'',t'')|
		& \le \left( \sum_{i=0}^{N} \int_{r_i(t'')}^{r_{i+1}(t'')} \chi(r,t'') g_r(r,t'')^2 r^m \,dr \right)^{\frac{1}{2}}
		\left( \int_{r^*}^{r''} r^{-m} \,dr \right)^{\frac{1}{2}} \\
		& \le C_2 \left( |r'' - r'|^{\frac{1}{2}} + |r' - r^*|^{\frac{1}{2}} \right) \nonumber\\
		& \le C_2 \left( |r'' - r'|^{\frac{1}{2}} + |t' - t''|^{\frac{3}{8}} \right).\nonumber
	\end{align}
	From \eqref{g_holder_estimate_pf1_qiuduichen} and \eqref{g_holder_estimate_pf2_qiuduichen}, we conclude \eqref{g_holder_estimate_qiuduichen}.

	To establish \eqref{u_de_holder_estimate_qiuduichen}, we define $r^*$ in the same way as in the proof of \eqref{F_holder_estimate_qiuduichen}. We temporarily assume that $t''$ lies outside $E$, where $E$ is a null set on which the estimate \eqref{shijiannengliangguji2_qiuduichen} is not valid. Let
	$z(r,t)=\big(\vep u_r -P(\rho) +\rho F^2\big)(r,t)$. Then, the arguments analogous to those used in \eqref{F_holder_estimate_pf3_qiuduichen}, \eqref{shijiannengliangguji2_qiuduichen} implies that
	\begin{align*}
		|z(r'',t'') - z(r^*,t'')|
		\le C_2 \tau^{-1} \left( |r'' - r'|^{\frac12} + |t_2 - t_1|^{\frac38} \right).
	\end{align*}
	Moreover, by \eqref{Prop4_1_pf4_qiuduichen}, one has
	\begin{align*}
		z &= \vep U_x \frac{r^m}{v} -p(v)+\frac{F^2}{v}
		= \varepsilon \frac{(r^m U)_x}{v} - p(v) +\frac{F^2}{v}
		- \frac{\varepsilon m U}{r}.
	\end{align*}
	Then,
	\begin{align*}
		|z(r^*,t'') - z(r',t')|
		&\le \left| \left( \frac{\varepsilon (r^m U)_x}{v} - p(v) +\frac{F^2}{v}
		\right) \right|_{x(r^*,t'')}^{x(r',t')}
		+C_2\left| U  \right|_{x(r^*,t'')}^{x(r',t')}\\
		&\le C_2\tau^{-1}|t'-t''|^{\frac14} +C_2\tau^{-\frac34}|t'-t''|^{\frac13}
	\end{align*}
	by \eqref{u_de_holder_estimate_lagelangri} and \eqref{u_holder_estimate_lagelangri}.
	As above, we obtain
	\begin{align*}
		|z(r',t')-z(r'',t'')|
		\le C_2\tau^{-1}\left[ |r'-r''|^{\frac12} + |t'-t''|^{\frac14}\right],
	\end{align*}
	which proves \eqref{u_de_holder_estimate_qiuduichen} for the case where $t_2\notin E$. When $t',t'' \in E$, since $m^*E = 0$, there necessarily exists some $\tilde{t} \notin E$ that lies between $t'$ and $t''$.
	Define the curve
	\begin{equation*}
		\tilde{r} = r_1(\tilde{t})
		= r' + \int_{t'}^{\tilde{t}} u(r_1(t),t) \,dt,\quad
		\tilde{r}^* =r_2(\tilde{t}) =r'' + \int_{\tilde{t}}^{t''} u(r_2(t),t) \,dt,
	\end{equation*}
	which satisfies
	\begin{equation*}
		x(r_1(t),t) = x(r',t') = x(\tilde{r},\tilde{t}),\quad
		x(r_2(t),t) = x(\tilde{r}^*,\tilde{t})= x(r'',t'').
	\end{equation*}
	It follows that
	\begin{align*}
		|z(r',t')-z(r'',t'')|
		& \le |z(r',t')-z(\tilde{r},\tilde{t})|
		+|z(\tilde{r},\tilde{t})-z(\tilde{r}^*,\tilde{t})|
		+|z(\tilde{r}^*,\tilde{t})-z(r'',t'')|\\
		& \le C_2\tau^{-1} \left[ 2|r'-\tilde{r}|^{\frac12}
		+2|\tilde{r}^*-r''|^{\frac12} +|r'-r''|^{\frac12}
		+|t'-\tilde{t}|^{\frac14} +|\tilde{t}-t''|^{\frac14}\right]\\
		& \le C_2\tau^{-1} \left[ |t'-\tilde{t}|^{\frac38}
		+|\tilde{t}-t''|^{\frac38} +|r'-r''|^{\frac12}
		+|t'-\tilde{t}|^{\frac14} +|\tilde{t}-t''|^{\frac14}\right]\\
		& \le C_2\tau^{-1} \left[ |r'-r''|^{\frac12}+|t'-t''|^{\frac14} \right],
	\end{align*}
	which proves \eqref{u_de_holder_estimate_qiuduichen}.

	%
	%
	{\color{blue}{

	}}

	The proofs of \eqref{rho_C_L_2_estimate_qiuduichen}-\eqref{u_de_C_L_2_estimate_qiuduichen} are analogous. The proof of \eqref{F_C_L_2_estimate_qiuduichen} proceeds as follows: fix $\mu,\,b,\,t_1,\,t_2,\,T$ as in the statement of \eqref{F_C_L_2_estimate_qiuduichen} and define $r^*(r)$ such that $x(r^*(r),t_2) = x(r,t_1)$. Then for $r \in [b,\infty)$,
	\begin{equation*}
		r^*(r) = r + \int_{t_1}^{t_2} u(r(t),t) \,dt.
	\end{equation*}
	We estimate the difference as follows,
	\begin{equation}\label{F_C_L_2_estimate_pf1_qiuduichen}
		|r^*(r) - r|
		\le C_2 \left| \int_{t_1}^{t_2} t^{-\frac{1}{4}} \,dt \right|
		\le C_2 |t_1 - t_2|^{\frac{3}{4}} \triangleq \eta.
	\end{equation}
	Thus, we have
	\begin{align*}
		\|F(\cdot,t_2) - F(\cdot,t_1)\|_{L^2}^2
		\le \int_b^\infty |F(r,t_1) - F(r^*,t_2)|^2 r^m \,dr + \int_b^\infty |F(r^*,t_2) - F(r,t_2)|^2 r^m \,dr.
	\end{align*}
	The first term of the above inequality can be estimated within the Lagrangian system
	\begin{equation*}
		\int_b^\infty |F(r,t_1) - F(r^*,t_2)|^2 r^m \,dr
		\le C_2\int_{x(b,t_1)}^\infty |F(x,t_2)-F(x,t_1)|^2 \,dx
		\le C_2 |t_2-t_1|
	\end{equation*}
	by \eqref{F_C_L_2_estimate_lagelangri}. The other term, however, is far more complicated. Set
	\begin{equation*}
		Q=\big(b\vee \max\{r_i(t_2)\}_{i=0}^{N}\big)+\eta,
	\end{equation*}
	where
	\begin{equation*}
		p \vee q = \max\{p,q\},\quad p\wedge q=\min\{p,q\}.
	\end{equation*}
	Then we obtain
	\begin{align}\label{F_C_L_2_estimate_pf2_qiuduichen}
		&\int_b^\infty \left( F(r^*,t_2) - F(r,t_2) \right)^2 r^m \,dr\\
		& \le \int_b^Q \left( \sum|[F (r_j(t_2),t_2)]| \right)^2 r^m\,dr
		+\int_b^Q \left| \fint_{r^*}^r F_r(s,t_2) \,ds \right|^2 r^m  \,dr
		+\int_Q^\infty \left( F(r^*,t_2) - F(r,t_2) \right)^2 r^m \,dr.\nonumber
	\end{align}
	Here $\fint$ represents a sum of integrals taken over the intervals $[r, r^*(r)] \cap (r_j(t_2), r_{j+1}(t_2))$, while the sum appearing in the first term on the right-hand side extends over those jump points $r_j(t_2)$ situated between $r$ and $r^*(r)$. Again letting $\eta=C_2|t_2-t_1|^{\frac34}$ and applying \eqref{F_jump_qiuduichen}, we may bound the first term on the right-hand side of \eqref{F_C_L_2_estimate_pf2_qiuduichen} as follows,
	\begin{align*}
		\int_b^Q \left( \sum|[F (r_j(t_2),t_2)]| \right)^2 r^m\,dr
		&\le C(N)\sum_{r_\mu\le r_j\le Q+\eta} |[F (r_j(t_2),t_2)]|^2
		\int_{(r_j-\eta)\vee b}^{r_j+\eta} r^m\,dr\\
		&\le C(N)\sum_{r_\mu\le r_j\le Q+\eta} |[F (r_j(t_2),t_2)]|^2
		C r_j^m(t_2)\eta\\
		&\le C(C_2,N, \{r_i(0)\}_{i=0}^{N}) |t_1-t_2|^{\frac34}.
	\end{align*}
	The following simple estimate has been used here:
	\begin{equation*}
		|(s+\eta)^n-[(s-\eta)\vee b]^n|\le Cs^m\eta.
	\end{equation*}
	For the second term, we deduces
	\begin{align*}
		\int_b^Q \left| \fint_{r^*}^r F_r(s,t_2) \,ds \right|^2 r^m  \,dr
		&\le \eta \int_b^Q \left| \fint_r^{r^*} F_s(s,t_2)^2\,ds\right|r^m\,dr\\
		&\le \eta \int_b^Q \left| \fint_{(r-\eta)\vee r_\mu(t_2)}^{r+\eta} F_s(s,t_2)^2\,ds\right|r^m\,dr\\
		&\le \eta \fint_{(b-\eta)\vee r_\mu(t_2)}^{Q+\eta} \left(\int_{(s-\eta)\vee b}^{(s+\eta)\wedge Q}r^m\,dr \right) F_r^2(s,t_2)\,ds\\
		&\le C\eta^2 \fint_{r_\mu(t_2)}^{Q+\eta} F_r^2(s,t_2)s^m \,ds\\
		&\le C_2 |t_2-t_1|^{\frac32}.
	\end{align*}
	The last term can be estimated similarly to the one just treated:
	\begin{align*}
		\int_Q^{\infty} \big(F(r^*,t_2)-F(r,t_2)\big)^2 r^m\,dr
		&\le \eta \int_Q^\infty \left| \fint_r^{r^*}
		F_s(s,t_2)^2\,ds\right|r^m\,dr\\
		&\le \eta \int_Q^\infty \left| \fint_{(r-\eta)\vee r_\mu(t_2)}^{r+\eta} F_s(s,t_2)^2\,ds\right|r^m\,dr\\
		&\le \eta \int_{ r_\mu(t_2)}^{\infty} \left(\int_{(s-\eta)\vee b}^{(s+\eta)\wedge Q}r^m\,dr \right) F_r^2(s,t_2)\,ds\\
		&\le C\eta^2 \int_{r_\mu(t_2)}^{\infty} F_r^2(s,t_2)s^m \,ds\\
		&=C_2 |t_2-t_1|^{\frac32}.
	\end{align*}
	This proves \eqref{F_C_L_2_estimate_qiuduichen}.

	To establish \eqref{u_de_C_L_2_estimate_qiuduichen}, we use the same $r^*$ defined by
	\begin{equation*}
		r^*(r) = r + \int_{t_1}^{t_2} u(r(t),t) \,dt.
	\end{equation*}
	Then \eqref{F_C_L_2_estimate_pf1_qiuduichen} is obviously satisfied. Let again
	\begin{equation*}
		z(r,t)=\big(\vep u_r-P(\rho)+\rho F^2\big)(r,t)
		=\left[\frac{\vep(r^m U)_x}{v} -p(v)+\frac{F^2}{v}-\frac{m\vep U}{r} \right](x,s).
	\end{equation*}
	Fix $\mu,b,\tau,t_1,t_2,T$ as in the statement of \eqref{u_de_C_L_2_estimate_qiuduichen}, and assume temporarily that $t_2\notin E$.
	Then we have
	\begin{align*}
		\|z(\cdot,t_1)-z(\cdot,t_2)\|_{L^2[b,\infty)}^2
		&\le 2\int_b^\infty |z(r,t_1)-z(r^*,t_2)|^2 r^m\,dr
		+2\int_b^\infty |z(r^*,t_2)-z(r,t_1)|^2 r^m\,dr.
	\end{align*}
	The first term on the right-hand side above can be bounded by the following estimate:
	\begin{align*}
		& C_2\int_{x(\b,t_1)}^{\infty} \left( \left|\frac{\vep(r^m U)_x}{v} -p(v)+\frac{F^2}{v}-\frac{m\vep U}{r} \right|_{(x,t_1)}^{(x,t_2)} \right)^2\,dx\\
		&\quad\le C_2\left(
		\|(r^m U)_x\|_{L^{\infty}}^2 \|v(\cdot,t_2)-v(\cdot,t_1)\|_{L^{2}}^2
		+\|v\|_{L^{\infty}}^2 \|(r^m U)_x(\cdot,t_2)-(r^m U)_x(\cdot,t_1)\|_{L^{2}}^2
		\right) \\
		&\qquad  +C_2\|p'\|_{L^{\infty}}^2 \|v(\cdot,t_2)-v(\cdot,t_1)\|_{L^{2}}^2
		+C_2\left(
		\|F\|_{L^{\infty}}^2 \|v(\cdot,t_2)-v(\cdot,t_1)\|_{L^{2}}^2
		+\|v\|_{L^{\infty}}^2 \|F(\cdot,t_2)-F(\cdot,t_1)\|_{L^{2}}^2\right) \\
		&\qquad+C_2\left(
		\|r^{-1}\|_{L^{\infty}}^2 \|U(\cdot,t_2)-U(\cdot,t_1)\|_{L^{2}}^2
		+\|U\|_{L^{\infty}}^2 \|r(\cdot,t_2)-r(\cdot,t_1)\|_{L^{2}}^2
		\right) \\
		&\quad\le C_2\tau^{-\frac32}|t_1-t_2|+ C_2\tau^{-2}|t_1-t_2|
		+ 3C_2|t_1-t_2|+ C_2\tau^{-1}|t_1-t_2|+C_2\tau^{-\frac12}|t_1-t_2|\le C_2\tau^{-2}|t_1-t_2|.
	\end{align*}
	We bound the remaining term by
	\begin{align*}
		\int_b^\infty |r - r^*|
		\left| \int_{r^*}^r z_r(s,t_2)^2 \,ds \right| r^m \,dr
		& \le \eta \int_{b}^{\infty}  \int_{(r-\eta) \vee r_\mu(t_2)}^{(r+\eta)} z_r^2(s,t_2) r^m \,dsdr  \\
		& \le \int_{r_\mu(t_2)}^{\infty} \left( \int_{(s-\eta)\vee r_\mu(t_2)}^{s+\eta} r^m\,dr\right) z_r(s,t_2)^2\,ds\\
		& \le \eta^2  \int_{r_\mu(t_2)}^{\infty} z_r(s,t_2)^2 s^m \,ds  \\
		& \le  C_2\tau^{-2}|t_1 - t_2|^{\frac32}.
	\end{align*}
	Thus, we obtain \eqref{u_C_L_2_estimate_qiuduichen} for the case where $t_1,\,t_2\notin E$. Next we assume $t_2\in E$, where $E$ is the set of measure zero for which the estimate in \eqref{shijiannengliangguji2_qiuduichen} fails. Then there must exist $\tilde{t} \notin E$ such that $\tilde{t}$ lies between $t_1$ and $t_2$. It thus follows that
	\begin{equation*}
		\int_{b}^{\infty} \big(z(r,t_1)-z(r,\tilde{t})\big)^2 r^m\,dr\le C_2\tau^{-2} |t_1-\tilde{t}|,\quad
		\int_{b}^{\infty} \big(z(r,\tilde{t})-z(r,t_2)\big)^2 r^m\,dr\le C_2\tau^{-2} |\tilde{t}-t_2|.
	\end{equation*}
	Thus we have
	\begin{equation*}
		\int_{b}^{\infty} \big(z(r,t_1)-z(r,t_2)\big)^2 r^m\,dr\le
		C_2\tau^{-2}\left(|t_1-\tilde{t}|+|\tilde{t}-t_2| \right)
		=C_2\tau^{-2}|t_1-t_2|,
	\end{equation*}
	which proves \eqref{u_de_C_L_2_estimate_qiuduichen}.

	The proof of \eqref{rho_C_L_2_estimate_qiuduichen} is analogous to that of \eqref{F_C_L_2_estimate_qiuduichen}, taking due account of the discontinuities. The proofs of \eqref{rho_C_L_1_estimate_qiuduichen} and \eqref{F_C_L_1_estimate_qiuduichen} are analogous, with the only difference being that the third term on the right-hand side of \eqref{F_C_L_2_estimate_pf2_qiuduichen} is absent; for \eqref{u_C_L_2_estimate_qiuduichen} and \eqref{u_de_C_L_2_estimate_qiuduichen}, the first term of \eqref{F_C_L_2_estimate_pf2_qiuduichen} is irrelevant.

	%
	%

	We now demonstrate that $(\rho, u, F, g)$ is a weak solution in the sense of \eqref{rho_distributionsense_qiuduichen}-\eqref{g_weak_qiuduichen}. To this end, let $\varphi$ be a test function as described in \eqref{rho_weak_qiuduichen}, fix $t_2 \ge t_1 \ge 0$, and define $\zeta$ by $\zeta(x(r,t), s(r,t)) = \varphi(r,t)$. Then
	\begin{align*}
		\left. \int_0^\infty \zeta(x,\cdot) \,dx \right|_{t_1}^{t_2}
		= \int_{t_1}^{t_2} \int_a^\infty \zeta_s \,dx ds.
	\end{align*}
	It follows from \eqref{Prop4_1_pf2_qiuduichen} and \eqref{Prop4_1_pf5_qiuduichen} that
	\begin{align*}
		\zeta_x = \frac{\varphi_r}{\rho r^m} ,\quad
		\zeta_s = u \varphi_r + \varphi_t.
	\end{align*}
	We then obtain
	\begin{equation*}
		\left.\int_a^{\infty} (\rho\vfi) r^m\,dr\right|_{t_1}^{t_2}
		=\int_{t_1}^{t_2} \int_a^{\infty} \rho(u\vfi_r+\vfi_t)r^m\,drdt
	\end{equation*}
	as required. By applying $\varphi r^{-m} \in \mathcal{D} = C_0^{\infty}(a,\infty) \times (0,\infty)$ to \eqref{rho_weak_qiuduichen}, one gets
	\begin{align*}
		0& = \int_a^\infty \int_{t_1}^{t_2} (\rho \varphi)_t \,dt dr
		- \int_{t_1}^{t_2} \int_a^\infty \rho \varphi_t \,dr dt
		- \left. \int_{t_1}^{t_2} \rho u r^m \varphi r^{-m} \right|_a^\infty dt
		+ \int_{t_1}^{t_2} \int_a^\infty (\rho u r^m)_r \varphi r^{-m} \,dr dt \\
		& = \iint \left( \rho_t + (\rho u)_r + \frac{m \rho u}{r} \right) \varphi,
	\end{align*}
	which proves \eqref{rho_distributionsense_qiuduichen}. The proof of \eqref{u_weak_qiuduichen} proceeds by choosing $\varphi$ and $\zeta$ as above, with the additional condition $\varphi(a,t) = 0$ for $t_1 \le t \le t_2$.
	Then $\zeta(0,t) = 0$, and applying \eqref{u_weak_lagelangri} yields
	\begin{align*}
		&\int_0^\infty U\ze \bigg|_{t_1}^{t_2}\,dx
		+ \int_{t_1}^{t_2} \int_0^\infty \left[-U\ze_s - p(v)(r^m\ze)_x\right] \,dx ds
		+ \vep\int_{t_1}^{t_2} \int_0^\infty \frac{(r^m U)_x (r^m \ze)_x}{v} \,dxds\\
		&\quad= \int_{t_1}^{t_2} \int_0^\infty \left[-\frac{F^2}{v} (r^m\ze)_x
		+\frac{m(F^2-g^2)}{r}\ze\right]\,dxds.\nonumber
	\end{align*}
	Applying \eqref{Prop4_1_pf2_qiuduichen} and \eqref{Prop4_1_pf5_qiuduichen} again, we have
	\begin{align*}
		&\int_a^\infty \rho u\varphi r^m \,dr \bigg|_{t_1}^{t_2}
		-\int_{t_1}^{t_2} \int_a^\infty \left[\rho u\varphi_t +\rho u^2\vfi_r +P(\rho)\Big(\vfi_r+ \frac{m\vfi}{r}\Big) \right] r^m\,drdt \\
		&\quad=-\varepsilon \int_{t_1}^{t_2} \int_a^\infty (r^m u)_r (r^m \varphi)_r r^{-m} \,dr dt
		+\int_{t_1}^{t_2}\int_a^\infty \left(-\rho F^2 (r^m\vfi)_r\frac{1}{\rho r^m} +\frac{m(F^2-g^2)}{r}\vfi \right)\cdot \rho r^m\,drdt\\
		&\quad=	-\vep\int_{t_1}^{t_2} \int_a^\infty \Big(u_r\vfi_r + \frac{mu\vfi}{r^2}\Big) r^m \,drdt
		-\int_{t_1}^{t_2} \int_a^\infty \Big(\rho F^2\vfi_r
		+\frac{m\rho g^2\vfi}{r}\Big) r^m\,drdt,\nonumber
	\end{align*}
	which gives \eqref{u_weak_qiuduichen}. The proof of \eqref{u_distributionsense_qiuduichen} then reduces to a straightforward computation, applying \eqref{u_weak_qiuduichen} to functions of the form $\varphi r^{-m}$ with $\varphi \in \mathcal{D}\big((a,\infty) \times (0,\infty)\big)$. In fact,
	\begin{align*}
		&\int_a^\infty \rho u(\varphi r^{-m})r^m \,dr \bigg|_{t_1}^{t_2}
		-\int_{t_1}^{t_2} \int_a^\infty \left[\rho u(\varphi r^{-m})_t +\rho u^2(\varphi r^{-m})_r +P(\rho)\Big((\varphi r^{-m})_r+ \frac{m(\varphi r^{-m})}{r}\Big) \right] r^m\,drdt \\
		&\quad=\int_{t_1}^{t_2}\int_a^\infty \left[\big(\rho u (\vfi r^{-m})r^m\big)_t
		-\rho u \vfi_t +(\rho u^2 r^m)_r\vfi r^{-m} +P(\rho)_r \vfi\right]\,drdt\\
		&\quad=\iint \left[ (\rho u)_t +(\rho u^2)_r +P(\rho)_r +\frac{m\rho u^2}{r}\right]\vfi .
	\end{align*}
    Moreover,
	\begin{align*}
		&-\vep\int_{t_1}^{t_2} \int_a^\infty \Big(u_r\vfi_r + \frac{mu\vfi}{r^2}\Big) r^m \,drdt
		-\int_{t_1}^{t_2} \int_a^\infty \Big(\rho F^2\vfi_r
		+\frac{m\rho g^2\vfi}{r}\Big) r^m\,drdt\\
		&\quad=
		+\vep\iint (r^m u_r)_r(r^m\vfi)-\frac{mur^{-m}\vfi}{r^2}r^m
		+\iint (\rho F^2 r^m)_r \vfi r^{-m} -\frac{m\rho g^2\vfi}{r}\\
		&\quad=\iint\left[ \vep \Big(u_r+\frac{mu}{r}\Big)_r +(\rho F^2)_r +\frac{m(F^2-g^2)}{r}\right]\vfi.
	\end{align*}
	Thus we obtain \eqref{u_distributionsense_qiuduichen}.

	To establish \eqref{F_weak_qiuduichen}, we take $\varphi$ and $\zeta$ as before. Then, by \eqref{F_weak_lagelangri},
	\begin{align*}
		\int_0^\infty F\ze \bigg|_{t_1}^{t_2}\,dx
		-\int_{t_1}^{t_2} \int_0^\infty  F\ze_t  \,dx ds
		+\int_{t_1}^{t_2} \int_0^\infty \left(\frac{mgU}{r}\ze +\frac{Fr^m}{v}U\ze_x\right)\,dxdt = 0.
	\end{align*}
	Using \eqref{Prop4_1_pf2_qiuduichen} and \eqref{Prop4_1_pf5_qiuduichen} once more, we obtain
	\begin{align*}
		\int_a^{\infty}\rho F\vfi r^m\bigg|_{t_1}^{t_2}\,dr
		-\int_{t_1}^{t_2}\int_a^{\infty}\rho F (u\vfi_r+\vfi_t)r^m\,drdt
		&=-\iint\left( \frac{mgu}{r}\vfi +\frac{Fr^m}{\rho^{-1}}u\frac{\vfi_r}{\rho r^m}\right)\rho r^m\\
		&=-\int_{t_1}^{t_2} \int_a^\infty  \left(\frac{m\rho gu}{r}\vfi r^m +\rho F r^m u\vfi_r\right)\,drdt
	\end{align*}
	as required. \eqref{F_distributionsense_qiuduichen} is a natural consequence of \eqref{F_weak_qiuduichen}. For any $\vfi\in\mathcal{D}\big((a,\infty)\times(0,\infty)\big)$, we have
	\begin{align*}
		0&=\int_a^{\infty} \rho F\vfi\bigg|_{t_1}^{t_2}\,dr
		+\int_{t_1}^{t_2}\int_a^{\infty}\left(-\rho F\vfi_t+\frac{(\rho Fr^m)_r}{r^m}u\vfi\right)\,drdt\\
		&=\iint \left( (\rho F)_t +u(\rho F)_r +\frac{m\rho F u}{r}\right)\vfi,
	\end{align*}
	which proves \eqref{F_distributionsense_qiuduichen}.
	%
	%
	In addition, we have from \eqref{neiyun1_qiuduichen} that
	\begin{equation*}
		u(\rho F)_r +\frac{m\rho F u}{r}
		=\frac{u}{r^m}\left[ (\rho F)_r r^m +m\rho F r^{m-1}\right]
		=\frac{u}{r^m}(\rho F r^m)_r
		=\frac{u}{r^m}m\rho gr^{m-1}=\frac{m\rho gu}{r}.
	\end{equation*}

	The proof of \eqref{g_weak_qiuduichen} proceeds by letting $\varphi$ and $\zeta$ be as before. Applying \eqref{g_weak_lagelangri} then gives
	\begin{align*}
		\int_0^\infty g\ze \bigg|_{t_1}^{t_2}\,dx
		-\int_{t_1}^{t_2} \int_0^\infty  g\ze_t  \,dx ds
		=\int_{t_1}^{t_2} \int_0^\infty \frac{gU}{r}\ze \,dxdt.
	\end{align*}
	Applying \eqref{Prop4_1_pf2_qiuduichen} and \eqref{Prop4_1_pf5_qiuduichen} again, we have
	\begin{align*}
		\int_a^\infty \rho g\varphi r^m \,dr \bigg|_{t_1}^{t_2}
		+\int_{t_1}^{t_2} \int_a^\infty  \left[ -\rho g\varphi_t -\rho gu\vfi_r -\frac{\rho g u\vfi}{r}\right] r^m \,drdt =0
	\end{align*}
	which completes the requirement. \eqref{g_distributionsense_qiuduichen} then follows easily. Given any $\varphi \in \mathcal{D}\big((a,\infty) \times (0,\infty)\big)$, it holds that
	\begin{align*}
		0&=\iint \left[(\rho g\vfi)_t-\rho g\vfi_t -\frac{\rho gu\vfi}{r}\right]
		-\int_{t_1}^{t_2}\rho gur^m \vfi r^{-m}\bigg|_{a}^{\infty}
		+\iint (\rho gur^m)_r \vfi r^{-m}\\
		&=\iint \left[ (\rho g)_t +(\rho gu)_r +\frac{(m-1)\rho gu}{r}\right]\vfi,
	\end{align*}
	which proves \eqref{g_distributionsense_qiuduichen}.
			%
			%
	%
	%
	
	Finally, except for \eqref{u_0_C_L_2_Sobolev_qiuduichen}, the continuity assertions \eqref{rho_1_C_L_2_Sobolev_qiuduichen}-\eqref{rho_u_t_L_infty_L_2_Sobolev_qiuduichen} all follow from \eqref{rho_C_L_2_estimate_qiuduichen},
	\eqref{F_C_L_2_estimate_qiuduichen},
	\eqref{g_C_L_2_estimate_qiuduichen} and \eqref{shijiannengliangguji2_qiuduichen}.
	%
	Indeed, \eqref{basic_energy_estimate_t_t_qiuduichen}, \eqref{rho_L_infty_qiuduichen} and \eqref{u_C_L_2_estimate_qiuduichen} imply that $u \in C((0,\infty); L^2)$. And it holds that
	\begin{align*}
		\|u_r(\cdot,t_2)-u_r(\cdot,t_1)\|_{L^2[a,\infty)}
		& \le C\|(\vep u_r -P(\rho)+\rho F^2)(\cdot,t_1)-(\vep u_r -P(\rho)+\rho F^2)(\cdot,t_2)\|_{L^2} \\
		&\quad
		+C_3\|F^2(\cdot,t_1)-F^2(\cdot,t_2)\|_{L^2}
		+C_3\|\rho(\cdot,t_1)-\rho(\cdot,t_2)\|_{L^2},
	\end{align*}
	which tends to zero by \eqref{rho_C_L_2_estimate_qiuduichen}, \eqref{F_C_L_2_estimate_qiuduichen} and \eqref{u_de_C_L_2_estimate_qiuduichen}. Thus, what remains to be proved is
	\begin{equation*}
		\int_a^\infty [u(r,t)-u_0(r)]^2 r^m\,dr \to0 \quad as\ t\to0.
	\end{equation*}
	Now, the weak form \eqref{u_weak_qiuduichen} combined with the established integrability properties yields $(\rho u)(\cdot,t)\to \rho_0 u_0$ in $\mathcal{D}'$ as $t\to0$. Consequently,
	\begin{equation*}
		\|(\rho u)(\cdot,t)\|\le C_3,
	\end{equation*}
	which is derived from \eqref{basic_energy_estimate_t_t_qiuduichen} and \eqref{rho_L_infty_qiuduichen}, together with the previous conclusion, implies that $(\rho u)(\cdot,t) \rightharpoonup \rho_0 u_0$ weakly in $L^2$ as $t\to0$. We shall demonstrate the weak convergence $u(\cdot,t) \rightharpoonup u_0$ in $L^2$. To this end, take any $\varphi \in \mathcal{D}$. Then
	\begin{equation*}
		\int_a^\infty u \varphi r^m \,dr
		= \int_a^\infty \rho^{-1} (\rho u - \rho_0 u_0) \varphi r^m \,dr
		+ \int_a^\infty (\rho^{-1} \rho_0 - 1) u_0 \varphi r^m \,dr
		+ \int_a^\infty u_0 \varphi r^m \,dr.
	\end{equation*}
	The first term on the right-hand side tends to zero due to the facts  that $\rho^{-1}\varphi \in L^2$. As for the second term, \eqref{rho_1_C_L_2_Sobolev_qiuduichen} gives the strong $L^2$ convergence of $\rho^{-1} \rho_0 -1$ to $0$; therefore, this term also approaches zero, because $u_0 \in L^2$. Thus, $ u(\cdot,t)\to  u_0$ in $\mathcal{D}'$ as $t\to0$. Then, a straightforward argument using the uniform bound \eqref{basic_energy_estimate_t_t_qiuduichen} and \eqref{rho_L_infty_qiuduichen} for $\|u(\cdot,t)\|_{L^2}$ yields that
	\begin{equation}\label{u_0_C_L_2_Sobolev_pf1_qiuduichen}
		u(\cdot,t) \rightharpoonup u_0
	\end{equation}
	weakly in $L^2$ as $t\to0$. By an argument almost the same as before, we obtain
	\begin{equation}\label{u_0_C_L_2_Sobolev_pf2_qiuduichen}
		\rho^{\frac12} u \rightharpoonup \rho_0^{\frac12} u_0
	\end{equation}
	as well. We shall now prove that the convergence in \eqref{u_0_C_L_2_Sobolev_pf2_qiuduichen} is strong. We now fix $t_1 > 0$ and take $\varphi=u(\cdot, t_1)$ in \eqref{u_weak_qiuduichen}. This yields
	\begin{align}\label{u_0_C_L_2_Sobolev_pf3_qiuduichen}
		&\|(\rho^{\frac12} u)(\cdot,t_1)\|_{L^2(\si)}^2
		=\int_a^{\infty} u(\cdot,t_1) \rho_0 u_0 r^m\,dr\\
		&\quad +\int_0^{t_1}\int_a^{\infty} \left[\rho u^2 u_r(\cdot,t_1)
		+\left( P(\rho)-P(1)\right)
		\left( u_r(\cdot,t_1) +\frac{mu(\cdot,t_1)}{r}\right) \right]r^m\,drdt
		\nonumber\\
		&\quad -\vep\int_0^{t_1}\int_a^\infty \left[u_r u_r(\cdot,t_1)
		+\frac{muu(\cdot,t_1)}{r^2} \right] r^m\,drdt
		-\int_0^{t_1}\int_a^\infty \left[ \rho F^2 u_r(\cdot,t_1) +\frac{m\rho g^2u(\cdot,t_1)}{r}\right] r^m\,drdt. \nonumber
	\end{align}
	In the limit $t_1 \to 0$, all double integrals on the right-hand side tend to zero. For example, we simplify the elastic term as
	\begin{align*}
		&\int_0^{t_1}\int_a^\infty \left[ \rho F^2 u_r(\cdot,t_1) +\frac{m\rho g^2u(\cdot,t_1)}{r}\right] r^m\,drdt\\
		&\quad=\iint (\rho F^2-1)u_r(\cdot,t_1)r^m
		+\iint \frac{m (\rho g^2-1)}{r}u(\cdot,t_1)r^m
		+\int_{0}^{t_1}\int_a^\infty (r^m u(\cdot,t_1))_r \,drdt.
	\end{align*}
	Then we have
	\begin{align*}
		\left|\int_{0}^{t_1} \int_a^{\infty} (\rho F^2-1)u_r(\cdot,t_1)r^m\,drdt  \right|
		&\le \int_0^{t_1}
		\left( \int_a^\infty (\rho F^2-1)^2 r^m\,dr\right)^{\frac12}
		\left( \int_a^\infty u_r(\cdot,t_1)^2 r^m\,dr\right)^{\frac12} \,dt\\
		&\le \int_{0}^{t_1} C_3 t_1^{-\frac12}\,dt
		=C_3 t_1^{\frac12} \to0 \quad (t_1\to0).
	\end{align*}
	An application of \eqref{u_0_C_L_2_Sobolev_pf1_qiuduichen} to the first term on the right-hand side of \eqref{u_0_C_L_2_Sobolev_pf3_qiuduichen} therefore gives
	\begin{equation*}
		\int (\rho u^2)(\cdot,t_1)\to \int \rho_0 u_0^2
	\end{equation*}
	as $t_1\to0$. Combined with \eqref{u_0_C_L_2_Sobolev_pf2_qiuduichen}, this yields $(\rho^{\frac12} u)(\cdot,t)\to \rho_0^{\frac12} u_0$ strongly in $L^2$ as $t\to0$. Finally, it follows that
	\begin{align*}
		\|u - u_0\|_{L^2}&=
		\big\| \rho^{-\frac12} (\rho^{\frac12} u-\rho_0^{\frac12} u_0)
		+\rho^{-\frac12}(\rho_0^{\frac12}-\rho^{\frac12} )u_0 \big\|_{L^2}\\
		&\le C_3\big\|\rho^{\frac12} u-\rho_0^{\frac12} u_0\big\|_{L^2}
		+C_3 \big\|(\rho-\rho_0)^\frac12 u_0\big\|_{L^2}.
	\end{align*}
	The first term tends to zero by virtue of the strong convergence associated with \eqref{u_0_C_L_2_Sobolev_pf2_qiuduichen}. Since $u_0^2 \in L^2$, by the dominated convergence theorem, the second term vanishes as well.

	To prove \eqref{F_1_C_L_2_Sobolev_qiuduichen}, we have from \eqref{F_C_L_2_estimate_qiuduichen} that
	\begin{align*}
		\|F(\cdot,t)-F_0(\cdot)\|_{L^2}^2
		&=\int_a^\infty \lim_{s\to0}|F(\cdot,t)-F(\cdot,s)|^2 r^m\,dr\\
		&=\lim_{s\to0} \int_a^\infty |F(\cdot,t)-F(\cdot,s)|^2 r^m \,dr\\
		&\le\lim_{s\to0} C |t-s|\\
		&= C |t|,
	\end{align*}
	which proves the assertion in \eqref{F_1_C_L_2_Sobolev_lagelangri} that $F(\cdot,t)\to F_0$ in $L^2[0,\infty)$ as $t\to0$. Thus we complete the proof of Proposition~\ref{theorem4_1_qiuduichen}.
\end{proof}

\section{Eulerian solutions in $\R^n$.}
This section is devoted to obtaining global solutions of the Cauchy problem \eqref{equa2_qiuduichen}-\eqref{data2_qiuduichen} by letting $a \to 0$ in the solutions to the exterior sphere problem from Section 4. In Proposition~\ref{theorem5_1_Qiuduichen} we consider the special case where the initial density is piecewise $H^1$ modulo a constant; Proposition~\ref{theorem5_2_Qiuduichen} then extends the result to the more general setting where $\rho_0 - \text{const.} \in L^2 \cap BV$. Finally, in Proposition~\ref{theorem5_3_Qiuduichen} we prove that these solutions are indeed weak solutions of the general multidimensional system \eqref{equa1_oula}--\eqref{data1_oula} in the sense described in Section 1, \eqref{rho_rhoU_rhoF_C_L_1_loc_estimate_oula}-\eqref{Fmathbb_weak_oula}.

%
%
%
%
%
%

\begin{Proposition}\label{theorem5_1_Qiuduichen}
	Assume that
	\begin{equation}\label{P_rho_gamma_def_Qiuduichen}
		P(\rho) = A \rho^\gamma,\quad A > 0,\ \gamma \ge 1,
	\end{equation}
	Suppose that the Cauchy data $(\rho_0, u_0, F_0, g_0)$ for system \eqref{equa2_qiuduichen}-\eqref{data2_qiuduichen} are given and satisfy
	\begin{gather}
		\int_0^{\infty} \left[ \frac{1}{2} \rho_0 u_0^2 +\rho_0 G(\rho_0) +\frac{1}{2} \rho_0 \left( F_0 -1 \right)^2
		+\frac{m}{2} \rho_0 \left( g_0 -1 \right)^2 \right] r^m \,dr \le C_0,
		\label{basic_energy_estimate_t_0_Qiuduichen}\\
		C_1^{-1} \le \rho_0(r) ,\,g_0(r)\le C_1,
		\label{rho_0_L_infty_Qiuduichen}\\
		\sum_{i=0}^N \int_{r_i(0)}^{r_{i+1}(0)} \rho_0'(r)^2 r^{m} \,dr
		+\sum_{i=1}^N \left| [ \rho_0(r_i(0)) ] \right| \le C_1,
		\label{rho_0_H_1_Qiuduichen}\\
		\left( \rho F r^m\right)_r =m\rho g r^{m-1},\quad \rho F g^m (r,t)=1,
		\label{neiyun1_Qiuduichen}
	\end{gather}
	where $0=r_0(0)<r_1(0)<\cdots<r_N(0)<r_{N+1}(0)=\infty$, and
	$[\rho_0(r_i)]$ denotes the jump
	\begin{equation*}
		\rho_0(r_i+0) - \rho_0(r_i -0).
	\end{equation*}
	Then there exists a global solution $(\rho, u, F, g)$ of \eqref{equa2_qiuduichen}-\eqref{data2_qiuduichen} with $\rho \ge 0$, satisfying:
	\begin{align}
		\rho \in C\big([0,\infty); L^1_{\mathrm{loc}}\big),\quad
		\rho(\cdot,0) = \rho_{0};
		\label{rho_C_L_1_loc_Sobolev_Qiuduichen}\\
		\rho F  \in C\big([0,\infty); L^1_{\loc}\big),\quad
		(\rho F)(\cdot,0) = \rho_0 F_{0};
		\label{rho_F_C_L_1_loc_Sobolev_Qiuduichen}\\
		\rho g  \in C\big([0,\infty); L^1_{\loc}\big),\quad
		(\rho g)(\cdot,0) = \rho_0 g_{0};
		\label{rho_g_C_L_1_loc_Sobolev_Qiuduichen}\\
		\rho u \in  C\big([0,\infty); L^1_{\loc}\big),\quad
		(\rho u)(\cdot,0) = \rho_0 u_{0};
		\label{rho_u_C_L_1_loc_Sobolev_Qiuduichen}\\
		u_r,\ \frac{u}{r} \in L^2\big([0,\infty); L^2\big);
		\label{u_r_fracru_L_2_L_2_Sobolev_Qiuduichen}\\
		P(\rho) ,\ \rho F^2,\ \rho g^2,\ \rho gu
		\in L^1_{\loc}[0,\infty)^2.
		\label{P_rho_rhoF2_rhog2_rhogu_L_1_loc_Sobolev_Qiuduichen}
	\end{align}
	Here and in what follows, the $L^1_{\mathrm{loc}}$ and $L^2$ norms in \eqref{rho_C_L_1_loc_Sobolev_Qiuduichen}--\eqref{P_rho_rhoF2_rhog2_rhogu_L_1_loc_Sobolev_Qiuduichen} are understood with respect to the weighted measure $r^m\,dr$. $(\rho,u,F,g)$ is a solution in the sense that
	\begin{equation}\label{rho_distributionsense_Qiuduichen}
		\rho_t +(\rho u)_r +\frac{m\rho u}{r} =0
		\quad \text{in}\quad \mathcal{D}'\big((0,\infty)^2\big),
	\end{equation}
	\begin{equation}\label{rho_weak_Qiuduichen}
		\int_0^\infty \rho\varphi r^m \,dr \bigg|_{t_1}^{t_2}
		=\int_{t_1}^{t_2} \int_0^\infty \left( \rho\varphi_t + \rho u\varphi_r \right) r^m  \,drdt,
	\end{equation}
	for $0 \le t_1 \le t_2$ and for all $\vfi \in C^1$ satisfying $\vfi(r,t)=0$ for some $\bar{r}$ and for all $r \ge \bar{r}$, $t \in [t_1, t_2]$;
	\begin{align}\label{u_distributionsense_Qiuduichen}
		&(\rho u)_t + \big(\rho u^2 +P(\rho)\big)_r +\frac{m\rho u^2}{r}\\
		&\quad=\vep \Big(u_r +\frac{mu}{r}\Big)_r +(\rho F^2)_r
		+\frac{m\rho (F^2-g^2)}{r}\nonumber
		\quad \text{in} \quad \mathcal{D}'\big((0,\infty)^2\big),
	\end{align}
	\begin{align}\label{u_weak_Qiuduichen}
		&\int_0^\infty \rho u\varphi r^m \,dr \bigg|_{t_1}^{t_2}
		-\int_{t_1}^{t_2} \int_0^\infty \left[\rho u\varphi_t +\rho u^2\vfi_r +P(\rho)\Big(\vfi_r+ \frac{m\vfi}{r}\Big) \right] r^m \,drdt \\
		&\quad=	-\vep\int_{t_1}^{t_2} \int_0^\infty \Big(u_r\vfi_r + \frac{mu\vfi}{r^2}\Big) r^m \,drdt
		-\int_{t_1}^{t_2} \int_0^\infty \Big(\rho F^2\vfi_r
		+\frac{m\rho g^2\vfi}{r}\Big) r^m \,drdt,\nonumber
	\end{align}
	for $0\le t_1\le t_2$ and for $\vfi$ as in \eqref{rho_weak_Qiuduichen} satisfying $\vfi(0,t)=0$ for $t_1\le t\le t_2$;
	%
	%
	\begin{equation}\label{F_distributionsense_2_Qiuduichen}
		(\rho F)_t + \frac{m\rho ug}{r}=0
		\quad \text{in}\quad \mathcal{D}'\big((0,\infty)^2\big),
	\end{equation}
	\begin{align}\label{F_weak_Qiuduichen}
		\int_0^\infty \rho F\varphi r^m\,dr \bigg|_{t_1}^{t_2}
		+\int_{t_1}^{t_2} \int_0^\infty \left( -\rho F\varphi_t + \frac{m\rho u g \vfi}{r}\right) r^m\,drdt= 0,
	\end{align}
	for $0\le t_1\le t_2$ and for all $\vfi$ as in \eqref{u_weak_Qiuduichen};
	\begin{equation}\label{g_distributionsense_Qiuduichen}
		(\rho g)_t +(\rho gu)_r +\frac{(m-1)\rho u g}{r}=0
		\quad \text{in} \quad  \mathcal{D}'\big((0,\infty)^2\big),
	\end{equation}
	\begin{align}\label{g_weak_Qiuduichen}
		\int_0^\infty \rho g\varphi r^m \,dr \bigg|_{t_1}^{t_2}
		+\int_{t_1}^{t_2} \int_0^\infty  \left[ -\rho g\varphi_t -\rho gu\vfi_r -\frac{\rho g u\vfi}{r}\right] r^m \,drdt =0,
	\end{align}
	for $0\le t_1\le t_2$ and for all $\vfi$ as in \eqref{u_weak_Qiuduichen}.
	(For the derivation of the general multidimensional forms \eqref{equa1_oula}-\eqref{data1_oula} from \eqref{rho_weak_Qiuduichen}, \eqref{u_weak_Qiuduichen}, \eqref{F_weak_Qiuduichen} and \eqref{g_weak_Qiuduichen}, see Proposition~\ref{theorem5_3_Qiuduichen} below.)
	The solution $(\rho, u, F, g)$ satisfies
	\begin{gather}
		\int_0^{\infty} \left[ \frac{1}{2}\rho u^2 + \rho G(\rho)
		+\frac12 \rho (F-1)^2 +\frac{m}{2}\rho (g-1)^2 \right](r,t)r^m\,dr
		+\int_0^t \int_0^{\infty}\vep\left( u_r^2 +\frac{mu^2}{r^2}\right) \,drdt \le C_0,
		\label{basic_energy_estimate_t_t_Qiuduichen}
	\end{gather}
	for each $t\ge0$. For the purpose of describing further properties of $(\rho,u, F,g)$, we introduce the particle paths $r_\mu(t)$ defined by
	\begin{equation}\label{r_mu_t_def_Qiuduichen}
		\int_0^{r_\mu(t)} \rho(r,t)r^m\,dr=\mu,
	\end{equation}
	for $t\ge 0$ and $\mu\ge0$. Then $r_\mu$ is well-defined, and
	\begin{gather}
		r_\mu(t_2)-r_\mu(t_1) = \int_{t_1}^{t_2} u\big(r_\mu(s),s\big)\,ds
		\quad \mu>0,\ 0\le t_1\le t_2;
		\label{r_mu_t2t1_intt_u_Qiuduichen}\\
		n \mu \psi^{-1} \left( \frac{C_0}{\mu}\right) \le r_\mu(t)^n \le  C(C_0+\mu),
		\label{a_r_mu_t_a_Qiuduichen}
	\end{gather}
	with $\psi^{-1}$ and $C$ as defined in \eqref{a_r_a_chafen}. The following regularity estimates hold for the curves $r_\mu(t)$: given $\mu > 0$ and $T > 0$, one can find a constant $C_2 = C_2(\mu, T, C_0, C_1)$ satisfying
	\begin{equation}
		|r_{\mu_2}(t)-r_{\mu_1}(t)|\le C_2 |\mu_2-\mu_1|^{\frac{1}{n}},
		\quad \mu\le \mu_1,\,\mu_2,\ 0\le t\le T;
		\label{r_mu2mu1_t_le_De_mu_Qiuduichen}
	\end{equation}
	given $\bar{\mu} > 0$, one can find a constant $C = C(\bar{\mu}, C_0)$ satisfying
	\begin{equation}
		|r_\mu(t_2)-r_\mu(t_1)|\le C|t_2-t_1|^{\frac{1}{2n}},
		\quad 0\le \mu\le \bar{\mu},\ 0<t_1,t_2;
		\label{r_mu_t2t1_le_De_t_Qiuduichen}
	\end{equation}
	\begin{equation}
		\text{\ for\ } t\ge0 \text{\ the map\ } \mu\mapsto r_\mu(t) \text{\ is strictly increasing and one-to-one},\, (0,\infty) \text{\ onto\ } (\underline{r}(t),\infty);
		\label{r_mu_t_onetoone_Qiuduichen}
	\end{equation}
	\begin{equation}
		\lim_{\mu\to 0^+} r_\mu(t)=\underline{r}(t)=0,\quad t\ge0.
		\label{runderline_t_def_Qiuduichen}
	\end{equation}
	Let $r_i(t)$ be the particle path starting from $r_i(0)$; thus $r_i(t) = r_{\mu_i}(t)$ with $r_{\mu_i}(0) = r_i(0)$. Moreover, we define $r_0(t) = 0$ and $r_{N+1}(t) = \infty$ for all $t$.
	
	We then have the following additional estimates: given $\mu>0$ and $T>0$ , there is a constant $C_2=C_2(\mu,T, C_0,C_1)$ such that
	\begin{gather}
		C_2^{-1} \le \rho(r,t) \le C_2 ,\quad  r\ge r_\mu(t),0\le t\le T;
		\label{rho_L_infty_Qiuduichen}\\
		C_2^{-1} \le F(r,t) \le C_2 ,\quad  r\ge r_\mu(t),0\le t\le T;
		\label{F_L_infty_Qiuduichen}\\
		C_2^{-1} \le g(r,t) \le C_2 ,\quad  r\ge r_\mu(t),0\le t\le T;
		\label{g_L_infty_Qiuduichen}\\
		\big\| g_r(\cdot,t) \big\|_{L^{\infty}([r_{\mu}(t),\infty))} \le C_2 ,\quad  r\ge r_\mu(t),0\le t\le T,  ;
		\label{g_de_L_infty_Qiuduichen}\\
		\sum_{i=0}^{N} \int_{r_i(t)}^{r_{i+1}(t)} \chi(r,t) \rho_r(r,t)^2 r^m\,dr \le C_2, \quad 0\le t\le T;
		\label{rho_de_L_2_Qiuduichen}\\
		\sum_{i=0}^{N} \int_{r_i(t)}^{r_{i+1}(t)} \chi(r,t) F_r(r,t)^2 r^m\,dr \le C_2, \quad 0\le t\le T;
		\label{F_de_L_2_Qiuduichen}\\
		\sum_{i=0}^{N} \int_{r_i(t)}^{r_{i+1}(t)} \chi(r,t) g_r(r,t)^2 r^m\,dr \le C_2, \quad 0\le t\le T,
		\label{g_de_L_2_Qiuduichen}
	\end{gather}
	where $\chi(r,t)$ equals $1$ whenever $r \ge r_\mu(t)$ and vanishes elsewhere;
	\begin{gather}
		\sup_{ 0< t\le T} t \int_{r_\mu(t)}^{\infty} u_r^2(r,t) r^m\,dr \le C_2;
		\label{shijiannengliangguji1_Qiuduichen}\\
		\esssup_{ 0< t\le T} t^2 \int_{r_\mu(t)}^{\infty}
		\left[ \big((\rho u)_t +(\rho u^2)_r\big)^2
		+\big((\vep u_r -P(\rho) +\rho F^2)_r\big)^2\right]r^m\,dr 	
		\le C_2;
		\label{shijiannengliangguji2_Qiuduichen}\\
		\big\| u(\cdot,t) \big\|_{L^{\infty}([r_{\mu}(t),\infty))} \le C_2 t^{-\frac14}, \quad  0< t\le T;
		\label{u_decay_Qiuduichen}\\
		\big\| u_r(\cdot,t) \big\|_{L^{\infty}([r_{\mu}(t),\infty))} \le C_2 t^{-\frac34}, \quad  0< t\le T;
		\label{u_de_decay_Qiuduichen}\\
		[\ln \rho(r_i(t),t)] = [\ln \rho_{0}(r_i(0))] \exp{\left( -\vep ^{-1} \int_{0}^{t} \al_i (s) \,ds\right) };
		\label{rho_jump_Qiuduichen}\\
		[\ln F(r_i(t),t)] = [\ln F_{0}(r_i(0))] \exp{\left( -\vep ^{-1} \int_{0}^{t} \al_i (s) \,ds\right) },
		\label{F_jump_Qiuduichen}
	\end{gather}
	where
	\begin{align*}
		\al_i(t)= -\dfrac{[P(\rho(r_i(t),t))]}{[\ln \rho(r_i(t),t)]}
		+(\rho F)(r_i(t),t)\cdot \frac{[F(r_i(t),t)]}{[\ln F(r_i(t),t)]}
		\in [C_2^{-1},C_2],
	\end{align*}
	for $ 0\le t\le T$ and $ r_i(t) \ge r_\mu(t) $;
	\begin{gather}
		\left| \rho(r,t) -\rho(s,\tau)\right| \le C_2\left[ \left| r-s\right|^{\frac12} +
		(1+\be^{-\frac12})\left| t-\tau\right|^{\frac14} \right],
		\label{rho_holder_estimate_Qiuduichen}
	\end{gather}
	for all $0 \le t,\tau \le T$, for some $i$ satisfying $r_i(\tau) \ge r_\mu(\tau)$, with $r_i(\tau) < s < r_{i+1}(\tau)$ and $r_i(t) < r < r_{i+1}(t)$; here
	\begin{equation*}
		\be =
		\begin{cases}
			|r_{i+1}(0) - r_i(0)|,\quad &i =0,\cdots, N-1, \\
			1,\quad &i = N;
		\end{cases}
	\end{equation*}
	
	\begin{gather}
		\left| F(r,t) -F(s,\tau)\right| \le C_2\left[ \left| r-s\right|^{\frac12} +
		(1+ \be^{-\frac12})\left| t-\tau\right|^{\frac14} \right],
		\label{F_holder_estimate_Qiuduichen}
	\end{gather}
	for all $0 \le t,\tau \le T$, for some $i$ satisfying $r_i(\tau) \ge r_\mu(\tau)$, with $r_i(\tau) < s < r_{i+1}(\tau)$ and $r_i(t) < r < r_{i+1}(t)$ and for $\be$ as in \eqref{rho_holder_estimate_Qiuduichen};
	\begin{gather}
		\left| g(r,t) -g(s,\tau)\right| \le C_2\left[ \left| r-s\right| +\left| t-\tau\right|^{\frac13} \right],
		\quad 0\le t_1,t_2\le T,r\ge r_\mu(t),s\ge r_\mu(\tau);
		\label{g_holder_estimate_Qiuduichen}\\
		\left\langle u \right\rangle _Q^{1,\frac13} \le C_2 \tau^{-\frac34};
		\label{u_holder_estimate_Qiuduichen}\\	
		\left\langle \vep u_r -P(\rho)+\rho F^2 \right\rangle _Q^{\frac12,\frac14} \le C_2 \tau^{-1},
		\label{u_de_holder_estimate_Qiuduichen}
	\end{gather}
	where $Q=\{(r,t):0<\tau\le t\le T, r\ge r_\mu(t)\}$. Suppose further that for the given $\mu > 0$, $r_\mu(t) \le b$ holds for all $t \in [t_1, t_2]$, and that $b < R$. Then
	\begin{gather}
		\| \rho(\cdot , t_2) -\rho(\cdot , t_1) \|_{L^2[b,\infty)}
		\le C(C_2,N,r_N(0)) \left| t_2 -t_1 \right|^{\frac38},
		\quad 0\le t_1,t_2\le T;
		\label{rho_C_L_2_estimate_Qiuduichen}\\	
		\| \rho(\cdot , t_2) -\rho(\cdot , t_1) \|_{L^1[b,R]}
		\le C(C_2,R) \left| t_2 -t_1 \right|^{\frac12},
		\quad 0\le t_1,t_2\le T;
		\label{rho_C_L_1_estimate_Qiuduichen}\\	
		\| F(\cdot , t_2) -F(\cdot , t_1) \|_{L^2[b,\infty)}
		\	\le C(C_2,N,r_N(0)) \left| t_2 -t_1 \right|^{\frac38},
		\quad 0\le t_1,t_2\le T;
		\label{F_C_L_2_estimate_Qiuduichen}\\
		\| F(\cdot , t_2) -F(\cdot , t_1) \|_{L^1[b,R]}
		\le C(C_2,R) \left| t_2 -t_1 \right|^{\frac12},
		\quad 0\le t_1,t_2\le T;
		\label{F_C_L_1_estimate_Qiuduichen}\\
		\| g(\cdot , t_2) -g(\cdot , t_1) \|_{L^2[b,\infty)}
		\le C_2 \left| t_2 -t_1 \right|^{\frac12},
		\quad 0\le t_1,t_2\le T;
		\label{g_C_L_2_estimate_Qiuduichen}\\
		\| u(\cdot , t_2) -u(\cdot , t_1) \|_{L^2[b,\infty)}
		\le C_2 \tau^{-\frac12} \left| t_2 -t_1 \right|^{\frac12},
		\quad 0<\tau \le t_1,t_2\le T;
		\label{u_C_L_2_estimate_Qiuduichen}\\
		\|\big(\vep u_r-P(\rho)+\rho F^2\big)(\cdot , t_2) -\big(\vep u_r-P(\rho)+\rho F^2\big)(\cdot , t_1)
		\|_{L^2[b,\infty)}
		\le C_2 \tau^{-1} \left| t_2 -t_1 \right|^{\frac12}
		\label{u_de_C_L_2_estimate_Qiuduichen}
	\end{gather}
	for $0<\tau \le t_1,t_2\le T$. Finally, if there exists a fixed $t_0 \ge 0$ such that $\underline{r}(t_0) < b$, then
	\begin{equation}
		(\rho^\frac12 u)(\cdot,t)\to  (\rho^\frac12 u)(\cdot,t_0)
		\ in\  L^2([b,\infty)),\ as\ t\to t_0.
		\label{rhofrac12_u_strong_converg_Qiuduichen}
	\end{equation}
	(Here again, the $L^1$ and $L^2$ norms are understood with respect to the weighted measure $r^m\,dr$.)
\end{Proposition}

\begin{proof}[	Proof of Proposition~\ref{theorem5_1_Qiuduichen}]
	With $a > 0$ fixed, we define $(\rho_0^a, F_0^a, g_0^a)$ as the restriction of $(\rho_0,F_0,g_0)$ to the interval $[a,\infty)$. Moreover, we set $u_0^a = \chi^a u_0|_{[a,\infty)}$, where $\chi^a$ is a smooth, increasing function of $r$ with $\chi^a(r) = 0$ for $r \le a$ and $\chi^a(r) = 1$ for $r \ge 2a$.
	For $(\rho_0^a, u_0^a,F_0^a,g_0^a)$, one easily checks that the hypotheses \eqref{basic_energy_estimate_t_0_qiuduichen}-\eqref{g0_de_L_infty_qiuduichen} of Proposition~\ref{theorem4_1_qiuduichen} are fulfilled.
	%
	%
	
	Consequently, there exists a global solution $(\rho^a, u^a, F^a, g^a)$ to the exterior problem \eqref{equa2_qiuduichen}, \eqref{data2_qiuduichen}, \eqref{u_a_t}) with initial data $(\rho_0^a, u_0^a, F_0^a, g_0^a)$, satisfying the estimates \eqref{rho_1_C_L_2_Sobolev_qiuduichen}--\eqref{u_de_C_L_2_estimate_qiuduichen} of Proposition~4.1, where the constants $C_0$ and $C_1$ are the same as those appearing in \eqref{basic_energy_estimate_t_0_Qiuduichen}-\eqref{neiyun1_Qiuduichen}. We recall the definition of the associated particle paths $r_\mu^a(t)$ given in \eqref{r_mu_t_def_qiuduichen}:
	\begin{equation*}
		\mu = \int_a^{r_\mu^a(t)} \rho^a(r,t) r^m \,dr,
		\quad \mu \ge 0, t \ge 0.
	\end{equation*}
	The following lemma demonstrates that these particle paths converge as $a \to 0$:
	\begin{Lemma}\label{Lemma5_1_rmut_Qiouduichen}
		There exists a sequence $a = a_k \to 0$ for which $r_\mu^a(t) \to r_\mu(t)$ uniformly on compact sets in $(0,\infty) \times [0,\infty)$ (in the $\mu$-$t$ plane). It holds that
		\begin{equation}
			\lim_{\mu\to 0^+} r_\mu(t)=\underline{r}(t),\quad t\ge0;
			\label{runderline_t_def_lemma_Qiuduichen}
		\end{equation}
		\begin{equation}
			0\le \underline{r}(t)\le C(C_0),\quad
			|\underline{r}(t_2)-\underline{r}(t_1)|\le C(C_0)|t_2-t_1|^{\frac{1}{2n}},0\le t_1\le t_2;
			\label{runderline_t_property_lemma_Qiuduichen}
		\end{equation}
		\begin{equation}
			\int_0^{r_\mu(0)} \rho_0 r^m\,dr=\mu,\quad \mu\ge0.
			\label{r_mu_0_rho_0_lemma_Qiuduichen}
		\end{equation}
		In addition, \eqref{a_r_mu_t_a_Qiuduichen}-\eqref{r_mu_t_onetoone_Qiuduichen} hold as well.
	\end{Lemma}
	\begin{proof}	
		We begin by proving equicontinuity in $\mu$: by \eqref{r_mu_t_def_qiuduichen} and \eqref{rho_L_infty_qiuduichen}, for $0 \le t \le T$ and $0 < \mu \le \mu_1 \le \mu_2$,
		\begin{align*}
			|\mu_2 - \mu_1|
			= \int_{r_{\mu_1}^a(t)}^{r_{\mu_2}^a(t)} \rho^a(r,t) r^m \,dr
			\ge C_2^{-1}\left[(r_{\mu_2}^a)^n - (r_{\mu_1}^a)^n\right],
		\end{align*}
		which implies
		\begin{equation}\label{Lemma5_1_rmut_pf1_Qiouduichen}
			|r_{\mu_2}^a(t) - r_{\mu_1}^a(t)| \le C_2 |\mu_2 - \mu_1|^{\frac{1}{n}}
		\end{equation}
		for all $0 \le t \le T$ and $0 < \mu \le \mu_1,\, \mu_2$, with $C_2 = C_2(\mu, T, C_0, C_1)$. Now, in view of \eqref{r_mu_t_intt_u_qiuduichen}, for any $0 \le t_1 \le t_2$ and $0 \le \mu \le \bar{\mu}$, we can estimate equicontinuity with respect to $t$ by \eqref{basic_energy_estimate_t_t_qiuduichen} and \eqref{a_r_mu_t_a_qiuduichen}:
		\begin{align*}
			|r_\mu^a(t_2)^n - r_\mu^a(t_1)^n|
			&= n\left| \int_{t_1}^{t_2} \int_a^{r_\mu^a(t)} \left[\left(r_\mu^a(t)\right)^m u^a\left(r_\mu^a(t),t\right)\right]_r \,dt \right| \\
			&\le C \int_{t_1}^{t_2} \int_a^{r_\mu^a(t)} \left| u_r^a + \frac{m u^a}{r} \right| r^m \,dr dt \\
			&\le C \left( \int_{t_1}^{t_2} \int_a^{r_\mu^a(t)} \left[ (u_r^a)^2 + \left( \frac{u^a}{r} \right)^2 \right] r^m \,drdt \right)^{\frac12}
			\left( \int_{t_1}^{t_2} \left[ r_\mu^a(t)^n - a^n \right] \,dt \right)^{\frac12} \\
			&\le C(C_0) \left( \int_{t_1}^{t_2}  C(C_0,\bar{\mu})  \,dt \right)^{\frac12} \\
			&\le C(C_0,\bar{\mu}) |t_2 - t_1|^{\frac12}.
		\end{align*}
		Thus we obtain
		\begin{equation}\label{Lemma5_1_rmut_pf2_Qiouduichen}
			|r_\mu^a(t_2)-r_\mu^a(t_1)|\le C(C_0,\bar{\mu}) |t_2-t_1|^{\frac{1}{2n}},
			\quad 0\le \mu \le \bar{\mu},\,0\le t_1,\,t_2.
		\end{equation}
		From \eqref{Lemma5_1_rmut_pf1_Qiouduichen} and \eqref{Lemma5_1_rmut_pf2_Qiouduichen} together, we show that $r_\mu(t)$ is equicontinuous with respect to $a$:
		\begin{align*}
			|r_{\mu_1}^a(t_1) - r_{\mu_2}^a(t_2)| &\le |r_{\mu_1}^a(t_1)-r_{\mu_1}^a(t_2)| + |r_{\mu_1}^a(t_2) - r_{\mu_2}^a(t_2)| \\
			& \le C(C_0,\bar{\mu})|t_1-t_2|^{\frac{1}{2n}} +  C_2|\mu_1-\mu_2|^{\frac{1}{n}}.
		\end{align*}
		Furthermore, \eqref{a_r_mu_t_a_qiuduichen} gives the uniform boundedness of $r_\mu^a(t)$ with respect to $a$. An application of the Arzelà--Ascoli theorem yields a sequence $a = a_k \to 0$ for which
		\begin{equation*}
			\| r_\mu^a(t)-r_\mu(t)\|_{C(M)}\to0 \quad(a\to0),
		\end{equation*}
		where $M$ is any compact set as in $(0,\infty)\times [0,\infty)$. Passing to the limit $a = a_k \to 0$, the limiting curves $r_\mu(t)$ satisfy \eqref{a_r_mu_t_a_Qiuduichen}-\eqref{r_mu_t2t1_le_De_t_Qiuduichen}. Given $0 < \mu \le \mu_1,\, \mu_2$ and $0 \le t \le T$, one can find $C_2 = C_2(\mu, T, C_0, C_1)$ such that
		\begin{align*}
			& \mu_2-\mu_1 = \int_{r_{\mu_1}^a(t)}^{r_{\mu_2}^a(t)} \rho^a(r,t) r^m \,dr \le C_2 \left[ r_{\mu_2}^a(t)^n - r_{\mu_1}^a(t)^n \right].
		\end{align*}
		Let $a=a_k \to 0$, then we have
		\begin{align*}
			& \mu_2-\mu_1 \le C_2 \left( r_{\mu_2}(t)^n - r_{\mu_1}(t)^n \right).
		\end{align*}
		That is, for fixed $t \in [0,T]$, if $\mu_2 > \mu_1$, then $r_{\mu_2}(t) > r_{\mu_1}(t)$. In other words, for fixed $t \in [0,T]$, the mapping $\mu \mapsto r_\mu(t)$ is strictly monotonically increasing on $\mu \in (0,\infty)$. As $\mu \to 0^+$, $r_\mu(t)$ is strictly monotonically decreasing, and $r_\mu(t) \ge 0$. Then $\lim\limits_{\mu \to 0^+} r_\mu(t)$ exists for all $t \ge 0$. We denote
		\begin{equation*}
			\lim_{\mu\to0^+} r_\mu(t)=\underline{r}(t),\quad \forall t\in [0,\infty),
		\end{equation*}
		which proves \eqref{r_mu_t_onetoone_Qiuduichen} and \eqref{runderline_t_def_lemma_Qiuduichen}. We now pass to the limit $\mu \to 0^+$ in \eqref{a_r_mu_t_a_Qiuduichen} and \eqref{r_mu_t2t1_le_De_t_Qiuduichen}, which yields \eqref{runderline_t_property_lemma_Qiuduichen}.

		Finally, it follows from \eqref{r_mu_t_def_qiuduichen} that
		\begin{equation*}
			\mu = \int_{a}^{r_\mu^a(0)} \rho_0(r) r^m \,dr,
		\end{equation*}
		which gives \eqref{r_mu_0_rho_0_lemma_Qiuduichen} after letting $a \to 0$.
	\end{proof}
	%
	%
	{\color{blue}{

	}}

	Note that $r_0^a(t) = a$ for every $t$; consequently $r_0^a(t) \to r_0(t) = 0$ is immediate. However, relying solely on \eqref{r_mu_t_def_qiuduichen}, the equicontinuity of $r_\mu^a$ in $\mu$ cannot be established on any set that includes $\mu = 0$. Therefore, we cannot assert that the limiting curves $r_\mu$ are continuous in $\mu$ at $\mu = 0$ in this case. Thus
	\begin{equation*}
		0 = r_0(t) \le \underline{r}(t) = \lim_{\mu \to 0^+} r_\mu(t).
	\end{equation*}
	If the strict inequality is satisfied at a particular time $t$, then the H\"older continuity of $\underline{r}$ ensures that it remains valid in a neighborhood of $t$. This, as will be shown, is precisely the situation where a vacuum appears in the limiting solution. But we aim to modify this phenomenon by leveraging the properties of viscoelastic fluids.
	
	An important observation regarding the uniform absolute continuity of mass measures with densities satisfying the potential-energy estimate \eqref{basic_energy_estimate_t_t_qiuduichen} is provided in the next lemma. This lemma will play a key role in demonstrating that the sequence $\{\rho^a\}$ cannot produce a concentration measure on the curve $\underline{r}(t)$ when $a \to 0$.

	
	\begin{Lemma}\label{Lemma5_2_intrho_Qiuduichen}
		Let $P(\rho)$ satisfy the hypotheses of Lemma~\ref{lemma2_1_v_p_property} (rather than the more restrictive \eqref{P_rho_gamma_def_Qiuduichen}), and let $G(\rho)$ be as in \eqref{G_rho_int_def_qiuduichen}. Suppose that $\rho$ is any nonnegative function of $r$ for which
		\begin{equation*}
			\int_{0}^{\infty} \rho(r)G(\rho(r)) r^m \,dr \le M
		\end{equation*}
		for some $M$. Then for all $b > a \ge 0$,
		\begin{equation}
			\int_{a}^{b} \rho(r) r^m \,dr \le \omega(b^n - a^n),
			\label{rho_L_1_estimate_lemma_Qiuduichen}
		\end{equation}
		where
		\begin{equation*}
			\omega(z) = \frac{z}{n}H\left(\frac{n M}{z}\right),
		\end{equation*}
		and $H$ denotes the inverse of the function $\rho G(\rho)$ on the interval $[\tilde{\rho}, \infty)$. Moreover, for any $M$,
		\begin{equation}
			\omega(z) \to 0 \quad \text{as}\ z \to 0.
			\label{omega_to_0_lemma_Qiuduichen}
		\end{equation}
	\end{Lemma}
	\begin{proof}
		It is straightforward to verify that, under the stated assumptions, $\tilde{G}(\rho) > 0$ and $\tilde{G}''(\rho) > 0$ for all $\rho \in (\tilde{\rho}, \infty)$. Here, $\tilde{G}(\rho)=\rho G(\rho)$. Hence, $\rho G(\rho)$ is convex on $(\tilde{\rho}, \infty)$, while $H$ is concave on $(0, \infty)$.
		
		With $\rho(r)$ as in the lemma, we set $\bar{\rho}(r) = \rho(r) \vee \tilde{\rho}$. Applying Jensen's inequality gives
		\begin{align*}
			\frac{n}{b^n - a^n} \int_{a}^{b} \rho(r) r^m \,dr
			&\le \frac{n}{b^n - a^n} \int_{a}^{b} \bar{\rho}(r) r^m \,dr \\
			&=\frac{n}{b^n - a^n}\int_a^b H(\bar{\rho} G(\bar{\rho})) r^m\,dr\\
			&= H\left( \frac{n}{b^n - a^n} \int_{a}^{b} \bar{\rho}(r)G(\bar{\rho}(r)) r^m \,dr \right)\\
			&\le H\left( \frac{n}{b^n - a^n} \int_{a}^{b} \rho(r)G(\rho(r)) r^m \,dr \right)\\
			&\le H\left( \frac{n M }{b^n - a^n} \right).
		\end{align*}
		In this step we used the monotonicity of $\rho G(\rho)$ on $(0, \tilde{\rho})$ (decreasing) and that of $H$ (increasing). Thus
		\begin{equation*}
			\int_a^b \rho(r) r^m\,dr \le \frac{b^n-a^n}{n}H\left( \frac{nM}{b^n-a^n}\right) =\om (b^n-a^n);\quad
			w(z) =\frac{z}{n} H \left( \frac{nM}{z}\right).
		\end{equation*}
		This proves \eqref{rho_L_1_estimate_lemma_Qiuduichen}. \eqref{omega_to_0_lemma_Qiuduichen} is a straightforward application of L'Hospital's rule. In fact,
		\begin{equation*}
			\lim_{z \to 0} w(z)
			= \lim_{z \to 0} \frac{-\frac{nM}{z^2} H'\left(\frac{nM}{z}\right)}{-\frac{n}{z^2}}
			= \lim_{z \to 0} M H'\left(\frac{nM}{z}\right)
			=0,
		\end{equation*}
		which proves \eqref{omega_to_0_lemma_Qiuduichen}.
		%
		%
		%
		%
	\end{proof}

	Hereafter, we fix $\omega$ as the function that results from Lemma~\ref{Lemma5_2_intrho_Qiuduichen} upon choosing $M = C_0$ and $P(\rho) = A\rho^\ga$. We may now extract a limiting solution $(\rho,u, F,g)$ from the sequence $\{(\rho^a,u^a, F^a, g^a)\}$. Since the curves $r_\mu(t)$ and $\underline{r}(t)$ satisfying \eqref{runderline_t_def_lemma_Qiuduichen}-\eqref{r_mu_0_rho_0_lemma_Qiuduichen} and \eqref{a_r_mu_t_a_Qiuduichen}-\eqref{r_mu_t_onetoone_Qiuduichen} have already been constructed, the set $V$ in Proposition~\ref{theorem5_1_Qiuduichen} is now fixed. We define
	\begin{equation*}
		W = [0,\infty)^2 - V,
	\end{equation*}
	and extend $\rho^a,u^a, F^a$ and $g^a$ to the region $0 \le r \le a$ by taking them to be zero there. Here, using condition \eqref{P_rho_gamma_def_Qiuduichen}, we obtain
	\begin{align*}
		G(\rho)= \frac{A}{\gamma-1}\left(\rho^{\gamma-1} - \tilde{\rho}^{\gamma-1}\right) + A\tilde{\rho}^\gamma\left( \frac{1}{\rho} - \frac{1}{\tilde{\rho}} \right).
	\end{align*}
	\begin{Lemma}\label{Lemma5_3_Cconverge_Qiuduichen}
		We can extract a further subsequence from the sequence in Lemma~\ref{Lemma5_1_rmut_Qiouduichen}, together with limiting functions $\rho, u, F$ and $g$, such that as $a \to 0$,
		\begin{align}
			&\rho^a \to \rho \text{ uniformly on compact subsets of } \Int(W) \setminus \bigcup_{i=1}^N \bigl\{(r_i(t),t) : t \ge 0\bigr\};
			\label{rhoa_C_to_rho_lemma_Qiuduichen}\\
			&P(\rho^a) \to P(\rho) \text{ uniformly on compact subsets of } \Int(W) \setminus \bigcup_{i=1}^N \{(r_i(t),t): t \ge 0\};
			\label{Prhoa_C_to_Prho_lemma_Qiuduichen}\\
			&F^a \to F \text{ uniformly on compact subsets of } \Int(W) \setminus \bigcup_{i=1}^N \bigl\{(r_i(t),t) : t \ge 0\bigr\};
			\label{Fa_C_to_F_lemma_Qiuduichen}\\
			&g^a \to g \text{ uniformly on compact sets in } \Int(W);
			\label{ga_C_to_g_lemma_Qiuduichen}\\
			& u^a \to u \text{ and }
			\varepsilon u_r^a - P(\rho^a) +\rho^a (F^a)^2 \to \varepsilon u_r - P(\rho)+\rho F^2 \text{ uniformly on compact sets in } \Int(W);
			\label{ua_uade_C_to_u_ude_lemma_Qiuduichen}\\
			&u_r^a \to u_r \text{ and } \frac{u^a}{r} \to \frac{u}{r} \text{ weakly in } L^2(\mathbb{R}^n \times [0,\infty));
			\label{ua_uade_weakL2_to_u_ude_lemma_Qiuduichen}\\
			&\int_0^{\infty} \left[ \frac{1}{2}\rho u^2 + \rho G(\rho)
			+\frac12 \rho (F-1)^2 +\frac{m}{2}\rho (g-1)^2 \right](r,t)r^m\,dr\nonumber\\
			&\qquad	+\int_0^t \int_0^{\infty}\vep\left( u_r^2 +\frac{mu^2}{r^2}\right)(r,t) \,drdt\le C_0,\ t\ge0;
			\label{basic_energy_estimate_t_t_lemma_Qiuduichen}\\
			&\rho^a(\cdot,t) \to \rho(\cdot,t) \text{ and } (\rho^a u^a)(\cdot,t) \to (\rho u)(\cdot,t) \text{ in } L^1(\{r \le R\}) \text{ for all } t \ge 0 \text{ and } R > 0;
			\label{rhoa_rhoaua_strongL1_loc_1_lemma_Qiuduichen}\\
			&\rho^a \to \rho \text{ and } (\rho^a u^a) \to \rho u \text{ in } L^1([0,R] \times [0,T]) \text{ for all } R \ge 0\ and\ T > 0;
			\label{rhoa_rhoaua_strongL1_loc_2_lemma_Qiuduichen}\\
			&(\rho^aF^a)(\cdot,t) \to (\rho F)(\cdot,t) \text{ and } (\rho^a g^a)(\cdot,t) \to (\rho g)(\cdot,t) \text{ in } L^1(\{r \le R\}) \text{ for all } t \ge 0 \text{ and } R > 0;
			\label{rhoaFa_rhoaga_strongL1_loc_1_lemma_Qiuduichen}\\
			&\rho^aF^a \to \rho F \text{ and } (\rho^a g^a) \to \rho g \text{ in } L^1([0,R] \times [0,T]) \text{ for all } R \ge 0\ and\ T > 0;
			\label{rhoaFa_rhoaga_strongL1_loc_2_lemma_Qiuduichen}\\
			&\int_{0}^{r_\mu(t)} \rho(r,t) r^m \,dr = \mu, \quad t \ge 0, \mu \ge 0;
			\label{r_mu_t_def_lemma_Qiuduichen}\\
			&V=\varnothing;
			\label{V_emptyset_lemma_Qiuduichen}\\
			&r_\mu(t) = r_\mu(0) + \int_{0}^{t} u(r_\mu(s),s) \,ds, \quad \mu > 0, t \ge 0.
			\label{r_mu_t_r_mu_0_intt_u_lemma_Qiuduichen}
		\end{align}	
	\end{Lemma}

	\begin{proof}
		For any compact set contained in $\Int(W)$, there exists $\mu > 0$ such that the set lies to the right of the curve $r_\mu(t)$. Lemma~\ref{Lemma5_1_rmut_Qiouduichen} then implies that for all $a$ sufficiently small, the same compact set lies to the right of $r_{\frac{\mu}{2}}^a(t)$ as well. A simple argument shows that \eqref{rhoa_C_to_rho_lemma_Qiuduichen} can be proved from \eqref{rho_L_infty_qiuduichen} and \eqref{rho_holder_estimate_qiuduichen}.
		
		To prove \eqref{Prhoa_C_to_Prho_lemma_Qiuduichen}, we have that
		\begin{equation*}
			|P(\rho^a(r_1,t_1))-P(\rho^a(r_2,t_2))|=|P'(\bar{\rho})||\rho^a(r_1,t_1)-\rho^a(r_2,t_2)|\le C_2\left[|r_1-r_2|^{\frac{1}{2}}+{\beta}^{-\frac{1}{2}}|t_1-t_2|^{\frac{1}{4}}\right],
		\end{equation*}
		which gets that $\{P(\rho^a)\}$ converges uniformly on compact subsets of  $\Int(W) \setminus \bigcup\limits_{i=1}^N \bigl\{(r_i(t),t) : t \ge 0\bigr\}$, say to $P$. \eqref{rhoa_C_to_rho_lemma_Qiuduichen} implies the pointwise almost everywhere convergence of the density $\rho$, and hence the pressure term enjoys the same convergence property. Then we have
		\begin{equation*}
			|P(r,t)-P(\rho(r,t))|
			\le |P(r,t)-P(\rho^a(r,t))| + |P(\rho^a(r,t))-P(\rho(r,t))|
			\to 0 \quad (a \to 0).
		\end{equation*}
		It then follows that $P(r,t)=P(\rho(r,t))\ a.e.$, which proves \eqref{Prhoa_C_to_Prho_lemma_Qiuduichen}.

		Now we prove \eqref{ga_C_to_g_lemma_Qiuduichen}. For all $r \ge r_\mu(t)$, we have $r \ge r_{\frac{\mu}{2}}^a(t)$. Thus, we have from \eqref{g_L_infty_qiuduichen} that
		\begin{equation*}
			C_2^{-1} \le g^a(r,t) \le C_2 \quad
			\text{for } r  \ge r_{\frac{\mu}{2}}^a(t).
		\end{equation*}
		And from \eqref{g_holder_estimate_qiuduichen}, it follows that
		\begin{equation*}
			\left| g^a(r,t) -g^a(s,\tau)\right| \le C_2\left[ \left| r-s\right| +\left| t-\tau\right|^{\frac13} \right],
			\quad 0\le t_1,\,t_2\le T;\; r\ge r_\mu(t),\,s\ge r_\mu(\tau).
		\end{equation*}
		By the Arzelà--Ascoli theorem, the above two properties imply that the family $\{g^a\}_a$ is sequentially compact. Consequently, there is a subsequence $a = a_k$ such that $g^a \to g$ uniformly on compact subsets. This completes the proof of \eqref{ga_C_to_g_lemma_Qiuduichen}

		Analogously, \eqref{Fa_C_to_F_lemma_Qiuduichen}
		and \eqref{ua_uade_C_to_u_ude_lemma_Qiuduichen} follow from \eqref{F_L_infty_qiuduichen}, \eqref{F_holder_estimate_qiuduichen},
		\eqref{u_decay_qiuduichen}, \eqref{u_holder_estimate_qiuduichen}, \eqref{u_de_decay_qiuduichen} and \eqref{u_de_holder_estimate_qiuduichen}. \eqref{ua_uade_weakL2_to_u_ude_lemma_Qiuduichen} can be derived from \eqref{basic_energy_estimate_t_t_qiuduichen}. Then, by virtue of the weak convergence property of \eqref{ua_uade_weakL2_to_u_ude_lemma_Qiuduichen}, we obtain the double integral term in \eqref{basic_energy_estimate_t_t_lemma_Qiuduichen}. On the other hand, with $t>0,\, R>0,\, h>0$ fixed, the following holds:
		\begin{equation*}
			\int_{\underline{r}(t)+h}^{R} \left[ \frac{1}{2}\rho u^2 + \rho G(\rho)
			+\frac12 \rho (F-1)^2 +\frac{m}{2}\rho (g-1)^2 \right](r,t)r^m\,dr
			\le C_0.
		\end{equation*}
		We take $R\to\infty,\, h\to0$ to obtain \eqref{basic_energy_estimate_t_t_lemma_Qiuduichen}, if we define $\rho$ to vanish on $V$.
		
		The sequence along which $a \to 0$ is now determined and will be kept fixed from now on. We establish \eqref{rhoa_rhoaua_strongL1_loc_1_lemma_Qiuduichen}-\eqref{rhoaFa_rhoaga_strongL1_loc_2_lemma_Qiuduichen} for $\rho F$; the same argument applies to $\rho$, $\rho u$, and $\rho g$. The case $t = 0$ is obvious; we therefore focus on the case $t > 0$. When $t > 0$, we choose $R > \underline{r}(t)$. Omitting the $t$ and the measure $r^m\,dr$ for brevity, we have, for any $h > 0$,
		\begin{equation}\label{rhoaFa_rhoaga_strongL1_loc_1_pf1_lemma_Qiuduichen}
			\int_0^R |(\rho^a F^a)-(\rho F)| r^m\,dr
			\le \int_0^{\underline{r}} \rho^a F^a
			+\int_{\underline{r}}^{\underline{r}+h} (|\rho^a F^a|+|\rho F|)
			+\int_{\underline{r}+h}^R |\rho^a F^a-\rho F|.
		\end{equation}
		Now fix $\eta > 0$ and define $\delta = \min\left\{1, \frac{\eta^2}{9(1+2C_0)}\right\} > 0$. The inequalities $\underline{r} < r_\delta$ and $r_\delta^a \to r_\delta$ imply that there exists $a_0$ such that $\underline{r} < r_\delta^a$ whenever $a \le a_0$. The first term appearing in \eqref{rhoaFa_rhoaga_strongL1_loc_1_pf1_lemma_Qiuduichen} may then be bounded by
		\begin{align*}
			\int_0^{r_\de^a} |\rho^a F^a |
			\le \int_0^{r_\de^a} \rho^a
			+\left( \int_0^{r_\de^a} \rho^a (F^a-1)^2\right)^{\frac12}
			\left( \int_0^{r_\de^a} \rho^a \right)^{\frac12}
			\le (1+2C_0)^\frac12 \de^\frac12
			\le \frac{\eta}{3}.
		\end{align*}
		Next, we get from \eqref{basic_energy_estimate_t_t_lemma_Qiuduichen} and Lemma~\ref{Lemma5_2_intrho_Qiuduichen} that
		\begin{align*}
			\int_{\underline{r}}^{\underline{r}+h} |\rho^a F^a|
			&\le \int_{\underline{r}}^{\underline{r}+h} \rho^a
			+\left( \int_{\underline{r}}^{\underline{r}+h} \rho^a (F^a-1)^2 r^m\,dr \right)^{\frac{1}{2}}
			\left( \int_{\underline{r}}^{\underline{r}+h} \rho^a r^m \,dr \right)^{\frac{1}{2}} \\
			&\le \omega \left( (\underline{r}+h)^n - \underline{r}^n \right)
			+C_0 \cdot \omega \left( (\underline{r}+h)^n - \underline{r}^n \right)^{\frac{1}{2}},
		\end{align*}
		and similarly for the term 	$\int_{\underline{r}}^{\underline{r}+h} |\rho F|$ in \eqref{rhoaFa_rhoaga_strongL1_loc_1_pf1_lemma_Qiuduichen}. We select $h$ small enough that the middle term on the right-hand side of \eqref{rhoaFa_rhoaga_strongL1_loc_1_pf1_lemma_Qiuduichen} is bounded by $\frac{\eta}{3}$. The third term is estimated by $\frac{\eta}{3}$, thanks to the uniform convergence  \eqref{rhoa_C_to_rho_lemma_Qiuduichen} and \eqref{Fa_C_to_F_lemma_Qiuduichen}. For such $a$, it holds that
		\begin{equation*}
			\int_0^R |\rho^a F^a- \rho F| r^m \,dr < \eta.
		\end{equation*}
		By dominated convergence theorem, \eqref{rhoaFa_rhoaga_strongL1_loc_2_lemma_Qiuduichen} then follows from \eqref{rhoaFa_rhoaga_strongL1_loc_1_lemma_Qiuduichen}.

		To prove \eqref{r_mu_t_def_lemma_Qiuduichen}, we write by \eqref{r_mu_t_def_qiuduichen} that
		\begin{equation*}
			\mu=\int_0^{r_\mu(t)} \rho +\int_0^{r_\mu(t)} (\rho^a-\rho)
			+\int_{r_\mu(t)}^{r_\mu^a(t)} \rho^a.
		\end{equation*}
		The middle term on the right-hand side converges to zero as $a \to 0$ thanks to \eqref{rhoa_rhoaua_strongL1_loc_1_lemma_Qiuduichen}, while the last term is estimated by $\omega\left(|(r_\mu^a)^n - (r_\mu)^n|\right)$ and hence also goes to zero due to Lemma~\ref{Lemma5_2_intrho_Qiuduichen}.

				%
		
		In order to establish \eqref{r_mu_t_r_mu_0_intt_u_lemma_Qiuduichen}, we observe from \eqref{r_mu_t_intt_u_qiuduichen} that for $\mu,\tau > 0$,
		\begin{align*}
			r_\mu^a(t)= r_\mu^a(\tau) + \int_{\tau}^{t} u^a(r_\mu(s),s) \,ds
			+ \int_{\tau}^{t} u^a(\cdot,s)\bigg|_{r_\mu(s)}^{r_\mu^a(s)} \,ds.
		\end{align*}
		The first two terms on the right-hand side approach
		\begin{equation*}
			r_\mu(\tau) + \int_{\tau}^{t} u(r_\mu(s),s) \,ds
		\end{equation*}
		in the limit $a \to 0$, thanks to Lemma~\ref{Lemma5_1_rmut_Qiouduichen} and \eqref{ua_uade_C_to_u_ude_lemma_Qiuduichen}. The third term is then estimated by the following bound:
		\begin{equation*}
			|u^a(r_\mu^a(s),s)-u^a(r_\mu(s),s)|
			\le C(\tau, T,\mu)|r_\mu^a(s)-r_\mu(s)|\to0\quad(a\to0).
		\end{equation*}
		Thus, we complete the proof of Lemma~\ref{Lemma5_3_Cconverge_Qiuduichen}.
	\end{proof}


	Now we prove that the pointwise and energy estimates \eqref{rho_L_infty_Qiuduichen}-\eqref{u_de_C_L_2_estimate_Qiuduichen} follow  from the corresponding properties \eqref{rho_L_infty_qiuduichen}-\eqref{u_de_C_L_2_estimate_qiuduichen} for the solution $(\rho^a, u^a, F^a, g^a)$ of the exterior sphere problem, and from the convergence results of Lemmas~\ref{Lemma5_1_rmut_Qiouduichen}, \ref{Lemma5_2_intrho_Qiuduichen} and \ref{Lemma5_3_Cconverge_Qiuduichen}. For example, to prove \eqref{F_L_infty_Qiuduichen}, we choose $a$ small enough such that $r_\mu(t)\ge r_{\frac{\mu}{2}}^a(t)$. By \eqref{F_L_infty_qiuduichen},
	\begin{equation*}
		C_2^{-1}\le F^a(r,t)\le C_2,\quad
		r\ge r_\mu(t)\ge r_{\frac{\mu}{2}}^a(t),\quad 0\le t\le T.
	\end{equation*}
	Take $a\to0$ to prove \eqref{F_L_infty_Qiuduichen}.

	The proof of \eqref{F_de_L_2_Qiuduichen} begins with the observation that, by Lemma~\ref{Lemma5_1_rmut_Qiouduichen}, for all $a > 0$ sufficiently small, we have
	\begin{equation*}
		[r_i + \eta,\, r_{i+1} - \eta] \subset [r_i^a,\, r_{i+1}^a].
	\end{equation*}
	Thus, from the uniform bound \eqref{F_de_L_2_qiuduichen}, it follows that
	\begin{equation}\label{F_de_L_2_pf1_Qiuduichen}
		\sum_{i=1}^N \int_{r_i+\eta}^{r_{i+1}-\eta} \chi^a(F_r^a)^2 r^m \, dr \le C_2.
	\end{equation}
	Moreover, by \eqref{Fa_C_to_F_lemma_Qiuduichen}, we have
	\begin{equation*}
		(\chi^a)^\frac12 F_r^a \rightharpoonup \chi^\frac12 F_r \quad \text{in } L^2_{\text{loc}}((r_i, r_{i+1}))
	\end{equation*}
	By the weak lower semicontinuity of the $L^2$-norm, we deduce from \eqref{F_de_L_2_pf1_Qiuduichen} that
	\begin{equation*}
		\sum_{i=1}^N 	\int_{r_i+\eta}^{r_{i+1}-\eta} \chi F_r^2 r^m \, dr
		\le
		\liminf_{a \to 0} \int_{r_i+\eta}^{r_{i+1}-\eta}\chi^a (F_r^a)^2 r^m \, dr
		\le C_2.
	\end{equation*}
	Finally, since the above expression holds for every sufficiently small $\eta > 0$, we may pass to the limit $\eta \to 0$. By the monotone convergence theorem, we complete the proof of \eqref{F_de_L_2_Qiuduichen}.

	We now turn to the proof of \eqref{shijiannengliangguji1_Qiuduichen}. By virtue of \eqref{ua_uade_weakL2_to_u_ude_lemma_Qiuduichen} and \eqref{shijiannengliangguji1_qiuduichen}, one can extract a subsequence $a = a_k$ such that, thanks to weak lower semicontinuity,
	\begin{align*}
		t \int_{r_\mu(t)}^\infty u_r^2 r^m \,dr
		&\le \liminf_{a \to 0} t \int_{r_\mu(t)}^\infty (u_r^a)^2 r^m\,dr \\
		&\le \liminf_{a \to 0} t \int_{r_{\frac{\mu}{2}}^a(t)}^{\infty} (u_r^a)^2 r^m \,dr
		\le C_2,
	\end{align*}
	which proves \eqref{shijiannengliangguji1_Qiuduichen}.%
	
	For an additional example, we examine the proof of \eqref{F_C_L_2_estimate_Qiuduichen}. We begin by observing that
	\begin{equation*}
		F^a(\cdot, t_2)-F^a(\cdot,t_1)\rightharpoonup
		F(\cdot, t_2)-F(\cdot,t_1)
		\text{ weakly in } L^2[b,\infty).
	\end{equation*}
	By virtue of weak lower semicontinuity, we have 
	\begin{equation*}
		\| F(\cdot, t_2)-F(\cdot,t_1) \|_{L^2[b,\infty)}
		\le \lim_{a_k\to0} \| F^a(\cdot, t_2)-F^a(\cdot,t_1) \|_{L^2[b,\infty)}
		\le C(C_2,N,r_N(0)) \left| t_2 -t_1 \right|^{\frac38},
	\end{equation*}
	which yields \eqref{F_C_L_2_estimate_Qiuduichen}. The proof of \eqref{F_C_L_1_estimate_Qiuduichen} can be treated as follows:
	\begin{align*}
		\| F(\cdot, t_2)-F(\cdot,t_1) \|_{L^1[b,R]}
		&\le \sum_{i=1}^{2}\| F(\cdot, t_i)-F^a(\cdot,t_i) \|_{L^1[b,R]}
		+\| F^a(\cdot, t_2)-F^a(\cdot,t_1) \|_{L^1[b,R]}.
	\end{align*}
	By the dominated convergence theorem, the first term on the right-hand side of the above inequality tends to zero. For the second term, by \eqref{Fa_C_to_F_lemma_Qiuduichen}, it is controlled by $C(C_2,R)|t_2-t_1|^{\frac12}$. Taking $a \to 0$ completes the proof of \eqref{F_C_L_1_estimate_Qiuduichen}.

	The remaining estimates follow by analogous arguments. We shall therefore regard them as established. To verify \eqref{rho_weak_Qiuduichen}, we take an appropriate test function $\varphi$ and observe that $\rho^a$ and $u^a$ vanish for $0 \le r \le a$. Using \eqref{rho_weak_qiuduichen}, we obtain, for all $t_2 \ge t_1 \ge 0$,
	\begin{equation*}
		\int_0^\infty \rho^a\varphi r^m \,dr \bigg|_{t_1}^{t_2}
		=\int_{t_1}^{t_2} \int_0^\infty \left( \rho^a\varphi_t + \rho^a u^a\varphi_r \right) r^m\,drdt.
	\end{equation*}
	It suffices to pass to the limit $a \to 0$ and employ the $L^1_{\mathrm{loc}}$ convergence from \eqref{rhoa_rhoaua_strongL1_loc_1_lemma_Qiuduichen} and \eqref{rhoa_rhoaua_strongL1_loc_2_lemma_Qiuduichen}; this yields \eqref{rho_weak_Qiuduichen} and, as a consequence, \eqref{rho_distributionsense_Qiuduichen}.

	To show that the weak form \eqref{u_weak_Qiuduichen} holds, we choose an appropriate test function $\varphi$ but with $\vfi(r,t)=0$ for $0\le r\le a_0$ for some $a_0>0$. Recalling that $\rho^a = u^a =F^a =g^a= 0$ for $0 \le r \le a$, we use \eqref{u_weak_qiuduichen} to obtain that, for $t_2 \ge t_1 \ge 0$,
	\begin{align*}
		&\int_0^\infty \rho^a u^a\varphi r^m \,dr \bigg|_{t_1}^{t_2}
		-\int_{t_1}^{t_2} \int_0^\infty \left[\rho^a u^a\varphi_t +\rho^a (u^a)^2\vfi_r +P(\rho^a)\Big(\vfi_r+ \frac{m\vfi}{r}\Big) \right] r^m\,drdt \\
		&\quad=	-\vep\int_{t_1}^{t_2} \int_0^\infty \Big(u_r^a\vfi_r + \frac{m u^a \vfi}{r^2}\Big) r^m \,drdt
		-\int_{t_1}^{t_2} \int_0^\infty \Big(\rho^a (F^a)^2\vfi_r
		+\frac{m\rho^a (g^a)^2\vfi}{r}\Big) r^m\,drdt.
	\end{align*}
	\eqref{ua_uade_weakL2_to_u_ude_lemma_Qiuduichen}, \eqref{rhoa_rhoaua_strongL1_loc_1_lemma_Qiuduichen}, and
	\eqref{rhoa_rhoaua_strongL1_loc_2_lemma_Qiuduichen} establish the convergence of each term to the corresponding term in \eqref{u_weak_Qiuduichen} as $a \to 0$, apart from $\iint \rho^a (u^a)^2 \varphi_r$, $\iint \rho^a (F^a)^2 \varphi_r$, and $\iint m\rho^a (g^a)^2 \varphi r^{-1}$. The proofs for these three terms are analogous; therefore, we present only the argument for the most difficult case, namely $\iint m\rho^a (g^a)^2 \varphi r^{-1}$.
	%
	%
	%
	%
	We have $\underline{r}(t)\equiv 0$. Then for $b>0$, there exists $\mu$ small enough such that $r_\mu(t)\Big|_{t_1}^{t_2}<b$. Then we have
	\begin{equation*}
		\rho^a(r,t)\le C(C_2,b),\quad g^a(r,t)\le C(C_2,b).
	\end{equation*}
	By dominated convergence theorem and $\rho^a (g^a)^2  \to\rho g^2\ a.e.$, it holds that
	\begin{equation*}
		\lim_{a\to0} \int_{t_1}^{t_2} \int_0^\infty \frac{m\rho^a (g^a)^2\vfi}{r} r^m\,drdt
		= \int_{t_1}^{t_2} 	\int_0^\infty \lim_{a\to0} \frac{m\rho^a (g^a)^2\vfi}{r}r^m\,drdt
		=\int_{t_1}^{t_2} \int_0^\infty \frac{m\rho g^2\vfi}{r} r^m\,drdt.
	\end{equation*}
	This establishes the convergence $\rho^a (g^a)^2 \to \rho g^2$ in $L^1([b,R]\times [0,T])$, thereby finishing the proof of \eqref{u_weak_Qiuduichen} in the case where $\varphi$ is supported away from the line $r=0$.
	
	Let $\varphi$ be as in \eqref{u_weak_Qiuduichen} and define $\chi^h$ to be a smooth, increasing cutoff function with $\chi^h(r) = 0$ for $0 \le r \le h$ and $\chi^h(r) = 1$ for $r \ge 2h$. Then $\chi^h \varphi$ is an admissible test function in \eqref{u_weak_Qiuduichen}, yielding:
	\begin{align*}
		& \left.\int_0^\infty \rho u \chi^h \varphi r^m \,dr\right|_{t_1}^{t_2}
		- \int_{t_1}^{t_2} \int_0^\infty \chi^h \left[ \rho u \varphi_t + \rho u^2 \varphi_r + P(\rho) \left( \varphi_r + \frac{m\varphi}{r} \right) \right] r^m \,drdt \\	
		&\quad=\int_{t_1}^{t_2} \int_0^\infty \chi_r^h \big(\rho u^2 + P(\rho)\big) \varphi r^m \,drdt
		-\varepsilon \int_{t_1}^{t_2}\int_0^\infty  \left[ \chi^h \left( u_r \varphi_r + \frac{m u\varphi}{r^2} \right) + \chi_r^h u_r \varphi \right] r^m \,drdt\\
		&\qquad -\int_{t_1}^{t_2} \int_0^\infty \left[ \chi^h \left( \rho F^2 \vfi_r+\frac{m\rho g^2\vfi}{r}\right) +\chi^h_r\rho F^2\vfi \right]r^m\,drdt.
	\end{align*}
	
	Letting $h \to 0$, we apply the dominated convergence theorem to all terms that include the factor $\chi^h$. For example, we have
	\begin{equation*}
		\int_0^\infty \left| \rho u \chi^h \varphi r^m(\cdot,t)\right| \,dr
		\le \left( \int_0^\infty \rho u^2r^m \,dr\right) ^{\frac12}
		\left( \int_0^R \rho r^m \,dr\right) ^{\frac12}
		\| \vfi \|_{L^\infty}
		< \infty,
	\end{equation*}
	which is integrable. Then by the dominated convergence theorem, we have
	\begin{equation*}
		\lim_{h\to0}
		\left.\int_0^\infty \rho u \chi^h \varphi r^m \,dr\right|_{t_1}^{t_2}
		=\left.\int_0^\infty \rho u  \varphi r^m \,dr\right|_{t_1}^{t_2} .
	\end{equation*}
	In the same manner, we obtain
	\begin{align*}
		&\int_{t_1}^{t_2}\int_0^\infty  \left| \chi^h \rho F^2 \varphi_r \right| r^m\,dr\,dt\\
		&\quad \le \| \vfi_r \|_{L^\infty}
		\int_{t_1}^{t_2}\int_0^R \left(\rho (F-1)^2 +2\rho|F-1|+\rho \right)r^m\,dr\,dt \\
		&\quad \le \| \vfi_r \|_{L^\infty}
		\left[ \left( \iint \rho(F-1)^2 r^m\right)
		+2\left( \iint \rho(F-1)^2 r^m\right) ^\frac12
		\left( \iint \rho r^m\right) ^\frac12
		+\left( \iint \rho r^m\right) \right]
		< \infty,
	\end{align*}
	which combined with the dominated convergence theorem gives
	\begin{equation*}
		\lim_{h\to0}
		\int_{t_1}^{t_2} \int_0^\infty \chi^h  \rho F^2 \varphi_r r^m\,dr\,dt	=\int_{t_1}^{t_2} \int_0^\infty  \rho u^2 \varphi_r r^m\,dr\,dt.
	\end{equation*}
	It follows from \eqref{G_rho_int_def_qiuduichen},
	\eqref{P_rho_gamma_def_Qiuduichen}, and  \eqref{basic_energy_estimate_t_t_Qiuduichen} that
	\begin{align*}
		\int_0^R \rho^\ga r^m\,dr
		&\le \frac{C_0(\ga-1)}{A}+\int_0^R (\ga \rho+1-\ga)r^m\,dr,
	\end{align*}
	which implies $P(\rho)\in L^1_{\loc}[0,\infty)^2$. Then we have
	\begin{equation*}
		\int_{t_1}^{t_2} \int_0^\infty \chi^h  P(\rho) \left( \varphi_r + \frac{m\varphi}{r} \right) r^m\,drdt	
		\to \int_{t_1}^{t_2} \int_0^\infty  P(\rho) \left( \varphi_r + \frac{m\varphi}{r} \right) r^m\,drdt
		\quad as\ h\to0.
	\end{equation*}
	The following estimate
	\begin{equation*}
		|\chi^h_r(r) \varphi(r,t)| \le C
	\end{equation*}
	is valid uniformly in $h$, $r$, and $t$, thanks to the smoothness of $\varphi$ and the condition $\varphi(0,t) = 0$. Consequently, the remaining terms involving $\chi^h_r$ converge to the corresponding terms as well, by an application of the dominated convergence theorem, thereby completing the proof of \eqref{u_weak_Qiuduichen}. \eqref{u_distributionsense_Qiuduichen} is a straightforward consequence of \eqref{u_weak_Qiuduichen}.

	The proof of \eqref{F_weak_Qiuduichen} follows the same lines as the proof of \eqref{u_weak_Qiuduichen}. We choose an appropriate test function $\varphi$ but with $\vfi(r,t)=0$ for $0\le r\le a_0$ for some $a_0>0$ and utilize \eqref{F_weak_qiuduichen} to obtain that, for $t_2 \ge t_1 \ge 0$,
	\begin{align*}
		\int_0^\infty \rho^a F^a\varphi r^m\,dr \bigg|_{t_1}^{t_2}
		+\int_{t_1}^{t_2} \int_0^\infty \left( -\rho^a F^a\varphi_t + \frac{m\rho^a u^a g^a \vfi}{r}\right) r^m\,drdt= 0.
	\end{align*}
	Using \eqref{rhoaFa_rhoaga_strongL1_loc_1_lemma_Qiuduichen} and \eqref{rhoaFa_rhoaga_strongL1_loc_2_lemma_Qiuduichen}, one finds that the first two terms tend to the corresponding terms in the limit $a \to 0$. The last term can be dealt with by proving the following: for any $T > 0$ and $R > b > 0$,
	\begin{equation}\label{u_weak_pf1_Qiuduichen}
		\int_0^T \int_b^R |\rho^a u^a g^a-\rho u g| r^m\,drdt\to0
		\quad as\ a\to0.
	\end{equation}
	With this in mind, we fix $\mu > 0$ and estimate the above integral by
	\begin{align}\label{u_weak_pf2_Qiuduichen}
		\int_0^T \int_b^{R\wedge (b\vee r_\mu(t))}
		\rho^a |u^a||g^a-1| +\rho |u||g-1| +|\rho^a u^a -\rho u|
		+\int_0^T \int_{{R\wedge (b\vee r_\mu(t))}}^R |\rho^a u^a g^a -\rho ug|.
	\end{align}
	It holds that
	\begin{align}\label{u_weak_pf3_Qiuduichen}
		\int_0^T \int_b^{R\wedge (b\vee r_\mu(t))}
		\rho |u||g-1|
		&\le \int_0^T \left( \int_b^{b\vee r_\mu(t)} \rho \right)^\frac12 \| u(\cdot,t)\|_{L^\infty[b,\infty)}
		\left( \int_b^{b\vee r_\mu(t)} \rho (g-1)^2 \right)^\frac12\nonumber\\
		&\le C(C_0,T,b)\mu^\frac12
		\int_0^T \| u(\cdot,t)\|_{L^\infty[b,\infty)}\,dt
	\end{align}
	by virtue of \eqref{basic_energy_estimate_t_t_Qiuduichen} and \eqref{r_mu_t_def_Qiuduichen}. Observe that \eqref{u_decay_Qiuduichen} fails to provide a bound for $ \| u(\cdot,t)\|_{L^\infty} $, as there may be no particle path lying to the left of $b$. Instead, we make use of a basic Sobolev inequality:
	\begin{align*}
		u^2(r,t)=-2\int_r^\infty uu_r\,dr
		\le C(b) \int \left(u_r^2 +\frac{u^2}{r^2} \right)r^m\,dr.
	\end{align*}
	Applying this estimate and \eqref{basic_energy_estimate_t_t_Qiuduichen} in \eqref{u_weak_pf3_Qiuduichen} yields
	\begin{align*}
		\int_0^T \int_b^{R\wedge (b\vee r_\mu(t))}
		\rho |u||g-1|
		\le C(C_0,b)\mu^\frac12
		\int_0^T \left(\int u_r^2 +\frac{u^2}{r^2} \right) ^\frac12
		\le C(C_0,T,b)\mu^\frac12.
	\end{align*}
	We handle the term $\iint \rho^a |u^a||g^a-1|$ in \eqref{u_weak_pf2_Qiuduichen} similarly. It then follows from Lemma~\ref{Lemma5_2_intrho_Qiuduichen} and \eqref{basic_energy_estimate_t_t_Qiuduichen} that
	\begin{align*}
		\int_0^T \int_b^R |\rho^a u^a g^a-\rho ug|
		&\le C\left[ \mu^\frac12 +\sup_{t\in[0,T]}  + \omega(|r_\mu^n -(r_\mu^a)^n|)^\frac12\right]\\
		&\quad +\int_0^T \int_b^{R\wedge (b\vee r_\mu(t))} |\rho^a u^a-\rho u|
		+\int_0^T \int_{R\wedge (b\vee r_\mu(t))}^R |\rho^a u^a g^a-\rho ug|.
	\end{align*}
	The first two terms on the right-hand side above can be rendered arbitrarily small by selecting sufficiently small $\mu$ and $a$. The third term is estimated via \eqref{rhoa_rhoaua_strongL1_loc_2_lemma_Qiuduichen}, and the last term converges by the dominated convergence theorem. Thus, we have proved $\rho^a u^a g^a\to \rho ug$ in $L^1([b,R]\times[0,T])$, and finish the proof of \eqref{u_weak_Qiuduichen} when $\varphi$ is supported away from the line $r = 0$. To remove this restriction, we follow the argument used in the proof of \eqref{u_weak_Qiuduichen}: we substitute $\chi^h \varphi$ into \eqref{u_weak_Qiuduichen} and let $h \to 0$, which completes the proof of \eqref{u_weak_Qiuduichen} by the dominated convergence theorem.

	Following the same argument as in the proof of \eqref{u_weak_Qiuduichen}, we prove \eqref{F_weak_Qiuduichen} by choosing an approximate test function $\varphi$, which yields
	\begin{align*}
		\int_0^\infty \rho^a F^a\varphi r^m\,dr \bigg|_{t_1}^{t_2}
		+\int_{t_1}^{t_2} \int_0^\infty \left( -\rho^a F^a\varphi_t + \frac{m\rho^a u^a g^a \vfi}{r}\right) r^m\,drdt= 0.
	\end{align*}
	By virtue of \eqref{rhoaFa_rhoaga_strongL1_loc_1_lemma_Qiuduichen}, \eqref{rhoaFa_rhoaga_strongL1_loc_2_lemma_Qiuduichen}, and \eqref{u_weak_pf1_Qiuduichen}, we obtain the required convergence. Substituting $\chi^h \varphi$ into \eqref{F_weak_Qiuduichen} and sending $h \to 0$ again finishes the proof of \eqref{F_weak_Qiuduichen}.
	In addition, we have from \eqref{neiyun1_Qiuduichen} that
	\begin{equation*}
		u(\rho F)_r +\frac{m\rho F u}{r}
		=\frac{u}{r^m}\left[ (\rho F)_r r^m +m\rho F r^{m-1}\right]
		=\frac{u}{r^m}(\rho F r^m)_r
		=\frac{u}{r^m}m\rho gr^{m-1}=\frac{m\rho gu}{r}.
	\end{equation*}
	Then \eqref{F_distributionsense_2_Qiuduichen} is an immediate consequence of \eqref{F_weak_Qiuduichen}.

	The proof of \eqref{g_weak_Qiuduichen} follows the same lines as the proof of \eqref{F_weak_Qiuduichen}. We choose an approximate test function $\vfi$ to obtain
	\begin{align*}
		\int_0^\infty \rho^a g^a\varphi r^m \,dr \bigg|_{t_1}^{t_2}
		+\int_{t_1}^{t_2} \int_0^\infty  \left[ -\rho^a g^a\varphi_t -\rho^a g^a u^a\vfi_r -\frac{\rho^a g^a u^a\vfi}{r}\right] r^m \,drdt =0.
	\end{align*}
	The convergence follows directly from \eqref{rhoaFa_rhoaga_strongL1_loc_1_lemma_Qiuduichen}, \eqref{rhoaFa_rhoaga_strongL1_loc_2_lemma_Qiuduichen}, and \eqref{u_weak_pf1_Qiuduichen}. We substitute $\chi^h \varphi$ into \eqref{g_weak_Qiuduichen} and let $h \to 0$ again, which completes the proof of \eqref{g_weak_Qiuduichen}. \eqref{g_distributionsense_Qiuduichen} is an easy consequence of \eqref{g_weak_Qiuduichen}.
	
	%

	It remains to establish the regularity claims \eqref{rho_C_L_1_loc_Sobolev_Qiuduichen}-\eqref{P_rho_rhoF2_rhog2_rhogu_L_1_loc_Sobolev_Qiuduichen}. We begin with the first assertion. Fix $t_0 \ge 0$ and $R > 0$. Then, for $\mu > 0$, it follows from \eqref{r_mu_t_def_Qiuduichen} and \eqref{rho_L_1_estimate_lemma_Qiuduichen} that
	\begin{align*}
		\int_0^R |\rho(r,t)-\rho(r,t_0)| r^m\,dr
		\le 2\mu
		+\om\left( \left| r_\mu(t_0)^n- r_\mu(t)^n \right| \right)
		+\int_{r_\mu(t_0)}^R |\rho(r,t)-\rho(r,t_0)| r^m\,dr.
	\end{align*}
	For a given $\eta > 0$, we select $\mu = \frac{\eta}{4}$. Then, by virtue of \eqref{rho_C_L_1_estimate_Qiuduichen} and \eqref{omega_to_0_lemma_Qiuduichen}, one can choose $h > 0$ such that the two rightmost terms above are each less than or equal to $\frac{\eta}{4}$ provided $|t - t_0| < h$. Consequently, the left integral above is estimated by $\eta$, completing the proof of \eqref{rho_C_L_1_loc_Sobolev_Qiuduichen}.

	The arguments for \eqref{rho_F_C_L_1_loc_Sobolev_Qiuduichen} and \eqref{rho_g_C_L_1_loc_Sobolev_Qiuduichen} are essentially the same; thus we only provide the proof of \eqref{rho_F_C_L_1_loc_Sobolev_Qiuduichen}.
	We fix $t_0 \ge 0$ and $R > 0$; then for $\mu > 0$,
	\begin{align*}
		&\int_0^R |\rho F(r,t)-\rho F(r,t_0)| r^m\,dr\\
		&\quad\le \int_0^{r_\mu(t_0)} |\rho(F-1)(\cdot,t_0)|
		+\left|\int_{r_\mu(t_0)}^{r_\mu(t)} \rho(F-1)(\cdot,t) r^m\,dr\right|
		+\int_0^{r_\mu(t)} |\rho(F-1)(\cdot,t)|\\
		&\qquad	+\int_{0}^R |\rho(r,t)-\rho(r,t_0)|
		+\int_{r_\mu(t_0)}^R |\rho(r,t)-\rho(r,t_0)| |(F-1)(\cdot,t)|
		+\int_{r_\mu(t_0)}^R \rho(\cdot,t_0)|F(\cdot,t)-F(\cdot,t_0)|\\
		&\quad\le \left( \int_0^{r_\mu(t_0)} \rho(\cdot,t_0) \right)^{\frac12}	
		\left( \int_0^{r_\mu(t_0)} \rho(F-1)^2(\cdot,t_0) \right)^{\frac12}	
		+\left|\int_{r_\mu(t_0)}^{r_\mu(t)} \rho(\cdot,t) r^m\,dr\right| \|(F-1)(\cdot,t)\|_{L^\infty}\\
		&\qquad +\left( \int_0^{r_\mu(t)} \rho(\cdot,t) \right)^{\frac12}		
		\left( \int_0^{r_\mu(t)} \rho(F-1)^2(\cdot,t) \right)^{\frac12}
		+\int_{0}^R |\rho(r,t)-\rho(r,t_0)| \\
		&\qquad +\|(F-1)(\cdot,t)\|_{L^\infty}
		\int_{r_\mu(t_0)}^R |\rho(r,t)-\rho(r,t_0)|
		+\|\rho(\cdot,t_0)\|_{L^\infty}
		\int_{r_\mu(t_0)}^R |F(\cdot,t)-F(\cdot,t_0)|\\
		&\quad\le 2(2C_0)^{\frac12}\mu^{\frac12}
		+C_2\om\left( \left| r_\mu(t_0) ^n- r_\mu(t)^n\right| \right)
		+2C_2\int_0^R| \rho(\cdot,t)-\rho(\cdot,t_0)|
		+C_2 \int_{r_\mu(t_0)}^R| F(\cdot,t)-F(\cdot,t_0)|.
	\end{align*}
	Given $\eta > 0$, we choose $\mu = \frac{\eta^2}{128C_0}$. Applying \eqref{rho_C_L_1_loc_Sobolev_Qiuduichen}, \eqref{F_C_L_1_estimate_Qiuduichen} and \eqref{omega_to_0_lemma_Qiuduichen}, we can select $h > 0$ so that, for all $|t - t_0| < h$, the three rightmost terms above are bounded by $\frac{\eta}{4}$. This proves \eqref{rho_F_C_L_1_loc_Sobolev_Qiuduichen}.

	By replacing \eqref{F_C_L_1_estimate_Qiuduichen} with \eqref{u_C_L_2_estimate_Qiuduichen}, a similar argument yields $(\rho u)(\cdot,t)\to (\rho u)(\cdot,t_0)$ in $L^1[0,R]$ whenever $t_0>0$ is satisfied. Next, we treat the case $t_0 = 0$ individually to establish the convergence.
	Note that $\rho(\cdot, t)$, $u(\cdot, t)$, $F(\cdot, t)$, and $g(\cdot, t)$ are spherically symmetric function.
	Therefore, in establishing $L^2$ weak convergence or convergence in the distributional sense, it suffices to take test functions that are also spherically symmetric.
	
	We now proceed to establish
	\begin{equation}\label{rho_u_C_L_1_loc_Sobolev_pf1_Qiuduichen}
		\rho^\frac12 u \rightharpoonup \rho_0^\frac12 u_0
		\quad weakly\, in\, L^2(\R^n)
	\end{equation}
	as $t\to0$. We begin by noting that \eqref{u_weak_Qiuduichen} implies that $\rho u\to \rho_0 u_0 $ in $\mathcal{D}'(\R^n)$ as $t\to0$. It follows from \eqref{basic_energy_estimate_t_t_Qiuduichen} that $\rho^{\frac12} u$ is uniformly bounded in $L^2$. Consequently, one can extract a subsequence for which $\rho^{\frac12} u$ converges weakly in $L^2$; we denote the weak limit by $w$. For this subsequence and any test function $\varphi \in \mathcal{D}$, we have
	\begin{equation*}
		\int \rho u \varphi r^m \,dr
		= \int \rho^{\frac12}u\left[\rho_0^{\frac12}\varphi
		+ \left(\rho^{\frac12} - \rho_0^{\frac12}\right)\varphi\right] r^m \,dr.
	\end{equation*}
	We have convergence of the first term on the right-hand side to $\int w \rho_0^{1/2} \varphi$, since $\rho_0^{1/2} \varphi$ belongs to $L^2$.
	The second term on the right-hand side can be estimated as follows,
	\begin{align*}
		\left( \int_0^\infty \rho u^2 r^m\,dr \right)^\frac12
		\left( \int_0^\infty \left(\rho^{\frac12} - \rho_0^{\frac12}\right)^2 \vfi^2 r^m\,dr \right)^\frac12
		\le (2C_0)^\frac12 \| \vfi \|_{L^\infty}
		\left( \int_{\text{supp}\,\vfi} |\rho-\rho_0| r^m\,dr \right)^\frac12,
	\end{align*}
	which vanishes by virtue of \eqref{rho_C_L_1_loc_Sobolev_Qiuduichen}. Hence, $\int \rho_0 u_0 \vfi =\int w \rho_0^\frac12 \vfi$ holds for every $\varphi$, which implies $w=\rho_0^\frac12 u_0$. This proves \eqref{rho_u_C_L_1_loc_Sobolev_pf1_Qiuduichen}.
	
	As $t$ approaches $0$, we fix a constant $b$ such that $\underline{r}(t) < b$. We shall show that
	\begin{equation}\label{rho_u_C_L_1_loc_Sobolev_pf2_Qiuduichen}
		u(\cdot,t) \rightharpoonup u_0\quad weakly\,in\, L^2(\{r\ge b\})
	\end{equation}
	as  $t\to0$. Observe that
	\begin{equation*}
		\int_b^\infty u \varphi r^m \,dr
		= \int \rho^{\frac12}u \, \rho_0^{-\frac12} \varphi \, r^m \,dr
		+ \int \rho^{\frac12}u \left( \rho^{-\frac12} - \rho_0^{-\frac12} \right) \varphi \, r^m \,dr,
	\end{equation*}
	where $\varphi \in L^2$ satisfies $\varphi(r) = 0$ for $0 \le r \le b$. As $t \to 0$, the first term on the right-hand side converges to $\int u_0 \varphi$ by \eqref{rho_u_C_L_1_loc_Sobolev_pf1_Qiuduichen}, since $\rho_0^{-\frac12} \varphi$ belongs to $L^2$. We estimate the second term by
	\begin{align*}
		\left( \int_b^\infty \rho u^2 r^m\,dr \right)^\frac12
		\left( \int_b^\infty \left(\rho^{-\frac12} - \rho_0^{-\frac12}\right)^2 \vfi^2 r^m\,dr \right)^\frac12
		\le C(C_2,b) \left( \int_b^\infty {|\rho-\rho_0|} \vfi^2 r^m \,dr\right)^\frac12,
	\end{align*}
	which vanishes by the dominated convergence theorem. Thus $\int u\vfi \to \int u_0 \vfi$, and \eqref{rho_u_C_L_1_loc_Sobolev_pf2_Qiuduichen} is proved. An analogous argument yields
	\begin{equation}\label{rho_u_C_L_1_loc_Sobolev_pf3_Qiuduichen}
		\rho u  \rightharpoonup \rho_0 u_0\quad weakly\,in\, L^2(\{r\ge b\}).
	\end{equation}
	
	Our next goal is to establish \eqref{rhofrac12_u_strong_converg_Qiuduichen}. For this purpose, we take a smooth, increasing function $\chi$ with $\chi(r) = 0$ for $r \le \frac{b}{2}$ and $\chi(r) = 1$ for $r \ge b$. Fix $t_1 > 0$ and take $\varphi$ approximating $\chi u(\cdot, t_1)$ in \eqref{u_weak_Qiuduichen}:
	\begin{align}\label{rho_u_C_L_1_loc_Sobolev_pf4_Qiuduichen}
		&\int_0^\infty \chi \rho u^2 (\cdot,t_1) r^m\,dr
		-\int_0^\infty \chi \rho_0 u_0 u(\cdot,t_1)r^m\,dr\\
		&\quad =\int_0^{t_1}\int_0^\infty \chi\left[
		\rho u^2 u_r(\cdot,t_1) +(P(\rho)-P(\tilde{\rho})) \left( u_r(\cdot,t_1) +\frac{m u(\cdot,t_1)}{r}\right) \right] r^m\,drdt\nonumber\\
		&\qquad +\int_0^{t_1}\int_0^\infty \chi_r\left[ \rho u^2 + (P(\rho)-P(\tilde{\rho}))\right] u(\cdot,t_1) r^m\,drdt\nonumber\\
		&\qquad -\vep \int_0^{t_1}\int_0^\infty \chi \left[ u_r u_r(\cdot,t_1) +\frac{m u u(\cdot,t_1)}{r^2}\right] r^m
		+\chi_r u_r u(\cdot,t_1) r^m\,drdt\nonumber\\
		&\qquad - \int_0^{t_1}\int_0^\infty \chi\left[ \rho F^2 u_r(\cdot,t_1) + \frac{m \rho g^2}{r} u (\cdot,t_1)\right] r^m
		+\chi_r \rho F^2 u(\cdot,t_1) r^m\,drdt.\nonumber
	\end{align}
	Applying \eqref{rho_u_C_L_1_loc_Sobolev_pf2_Qiuduichen} to the second term on the left yields
	\begin{equation*}
		\int_0^\infty \rho_0 u_0 u(\cdot,t_1)\chi r^m\,dr
		\to \int_0^\infty \rho_0 u_0^2 \chi r^m\,dr
		\quad as\, t_1\to0.
	\end{equation*}
	We now demonstrate that, in the limit $t_1 \to 0$, every double integral on the right-hand side tends to zero. For example, by Lemma~\ref{LemmaA2_L_2L_infty_chafen}, \eqref{shijiannengliangguji1_Qiuduichen} and \eqref{basic_energy_estimate_t_t_Qiuduichen}, we derive
	%
	%
	\begin{align*}
		&\left|\int_0^{t_1}\int_0^\infty \chi\left[ \rho F^2 u_r(\cdot,t_1) + \frac{m \rho g^2}{r} u (\cdot,t_1)\right] r^m \,drdt\right| \\
		&\quad=\left|\int_0^{t_1} \int_{\frac{b}{2}}^\infty (\rho F^2-1) u_r(\cdot,t_1) r^m
		+\frac{m(\rho g^2-1)}{r}u(\cdot,t_1) r^m
		+(r^m u(\cdot,t_1))_r \,drdt\right|\\
		&\quad\le \left( \iint (\rho F^2-1)^2 \right)^\frac12
		\left( \iint u_r(\cdot,t_1)^2 \right)^\frac12
		+C(C_2,b)\left( \iint (\rho g^2-1)^2 \right)^\frac12
		\left( \iint \rho u^2(\cdot,t_1) \right)^\frac12\\
		&\quad\le C(C_2,b)\left(\int_0^{t_1}\,dt \right)^\frac12
		\left(\int_0^{t_1} t_1^{-1} \,dt \right)^\frac12
		+C(C_2,b)\left(\int_0^{t_1}\,dt \right)^1
		+C(C_2,b)\int_0^{t_1} t_1^{-\frac14}\,dt,
	\end{align*}
	which vanishes as $t_1 \to 0$. Also, by \eqref{rho_L_infty_Qiuduichen}, \eqref{F_L_infty_Qiuduichen} and \eqref{u_decay_Qiuduichen},
	\begin{equation*}
		\left| \iint \chi_r \rho F^2 u(\cdot,t_1) r^m \right|
		\le C(C_2,b)\int_0^{t_1}  t_1^{-\frac14}\,dt,
	\end{equation*}
	which vanishes as $t_1 \to 0$. The remaining terms in \eqref{rho_u_C_L_1_loc_Sobolev_pf4_Qiuduichen} are handled analogously. We thus obtain that
	\begin{equation}\label{rho_u_C_L_1_loc_Sobolev_pf5_Qiuduichen}
		\int_0^\infty\chi(\rho u^2)(\cdot,t_1) r^m\,dr
		\to \int_0^\infty \chi \rho_0 u_0^2 r^m\,dr
		\quad as \,t_1\to0.
	\end{equation}
	Moreover,
	\begin{align*}
		\int_b^\infty \left[ \rho^{\frac12}u - \rho_0^{\frac12}u_0 \right]^2 r^m \,dr
		&\le  \int \chi \rho u^2 + \int \chi \rho_0 u_0^2 - 2 \int \left( \rho^{\frac12}u \right) \left( \chi \rho_0^{\frac12}u_0 \right)
	\end{align*}
	vanishes by \eqref{rho_u_C_L_1_loc_Sobolev_pf1_Qiuduichen} and \eqref{rho_u_C_L_1_loc_Sobolev_pf5_Qiuduichen}. This proves \eqref{rhofrac12_u_strong_converg_Qiuduichen} for $t_0=0$. The same argument works for any other $t_0$.
	
	In order to establish the continuity \eqref{rho_u_C_L_1_loc_Sobolev_Qiuduichen} at $t = 0$, we choose $R > 0$ and $\mu > 0$, and then compute
	\begin{align*}
		&\int_0^R |\rho u(\cdot,t) - \rho_0 u_0| r^m \,dr \\
		&\quad\le \int_0^{r_\mu(t)} |\rho u| r^m \,dr
		+\left| \int_{r_\mu(0)}^{r_\mu(t)} |\rho u| r^m \,dr
		\right|
		+ \int_0^{r_\mu(0)} |\rho_0 u_0| r^m \,dr
		+ \int_{r_\mu(t)}^R |\rho u - \rho_0 u_0| r^m \,dr\\
		&\quad\le 2(2C_0)^{\frac{1}{2}} \mu^{\frac{1}{2}}
		+ (2C_0)^{\frac{1}{2}} \om \left( |r_\mu(t)^n - r_\mu(0)^n| \right)^{\frac{1}{2}}
		+ \int_{r_\mu(0)}^R |\rho u - \rho_0 u_0| r^m \,dr.
	\end{align*}
	We bound the last term by
	\begin{align*}
		& \int_{r_\mu(0)}^R \left| \rho^{\frac{1}{2}} \left( \rho^{\frac{1}{2}} u - \rho_0^{\frac{1}{2}} u_0 \right)
		+ \left( \rho^{\frac{1}{2}} - \rho_0^{\frac{1}{2}} \right) \rho_0^{\frac{1}{2}} u_0 \right| r^m \,dr\\
		&\quad\le \left( \int_{r_\mu(0)}^R \rho r^m \,dr \right)^{\frac{1}{2}} \left( \int_{r_\mu(0)}^R \left| \rho^{\frac{1}{2}} u - \rho_0^{\frac{1}{2}} u_0 \right|^2 r^m \,dr \right)^{\frac{1}{2}} + \left( \int_{r_\mu(0)}^R \rho_0 u_0^2 r^m \,dr \right)^{\frac{1}{2}} \left( \int_{r_\mu(0)}^R \left( \rho^{\frac{1}{2}} - \rho_0^{\frac{1}{2}} \right)^2 r^m \,dr \right)^{\frac{1}{2}}\\
		&\quad\le C_2 R^{\frac{1}{2}} \left( \int_{r_\mu(0)}^R \left| \rho^{\frac{1}{2}} u - \rho_0^{\frac{1}{2}} u_0 \right|^2 r^m \,dr \right)^{\frac{1}{2}} + (2C_0)^{\frac{1}{2}} \left( \int_{r_\mu(0)}^R |\rho - \rho_0| r^m \,dr \right)^{\frac{1}{2}}.
	\end{align*}
	From these estimates we consequently obtain
	\begin{align*}
		\int_0^R |\rho u-\rho_0 u_0|
		\le C(R)\left[ \mu^\frac12 +\om \left( |r_\mu(t)^n - r_\mu(0)^n| \right)^{\frac{1}{2}}
		+C_2\left( \int_{r_\mu(0)}^R \left| \rho^{\frac{1}{2}} u - \rho_0^{\frac{1}{2}} u_0 \right|^2 \right)^\frac12
		+\left( \int_{r_\mu(0)}^R |\rho - \rho_0|  \right)^{\frac{1}{2}} \right].
	\end{align*}
	By first taking $\mu > 0$ small enough, and then letting $t$ be sufficiently near zero and invoking \eqref{r_mu_t2t1_le_De_t_Qiuduichen},  \eqref{rhofrac12_u_strong_converg_Qiuduichen}, and \eqref{rho_C_L_1_loc_Sobolev_Qiuduichen}, the right-hand side above can be rendered arbitrarily small. This completes the proof of \eqref{rho_u_C_L_1_loc_Sobolev_Qiuduichen}.

	\eqref{u_r_fracru_L_2_L_2_Sobolev_Qiuduichen} is a simple consequence of \eqref{basic_energy_estimate_t_t_Qiuduichen}.
	To prove \eqref{P_rho_rhoF2_rhog2_rhogu_L_1_loc_Sobolev_Qiuduichen}, we substitute \eqref{P_rho_gamma_def_Qiuduichen} into \eqref{G_rho_int_def_qiuduichen} to obtain that
	\begin{equation*}
		G(\rho)
		=\frac{A}{\ga-1}(\rho^{\ga-1}-\tilde{\rho}^{\ga-1})+A\ga \left(\frac{1}{\rho}-\frac{1}{\tilde{\rho}} \right).
	\end{equation*}
	Then $\int \rho G(\rho) r^m\,dr\le C_0$ implies that
	\begin{align*}
		\int_0^R \rho^\ga r^m\,dr
		\le \frac{C_0(\ga-1)}{A}+\int_0^R (\ga \rho+1-\ga)r^m\,dr <\infty,
	\end{align*}
	which shows that $P(\rho)\in L^1_{\loc}[0,\infty)^2$. Next, we estimate
	\begin{align*}
		\int_0^R \rho F^2 r^m\,dr
		&=\int_0^R \rho (F-1)^2r^m\,dr
		+\int_0^R \rho  r^m\,dr +2\int_0^R \rho (F-1) r^m\,dr\\
		&\le C_0 +C
		+2\left( \int_0^R \rho (F-1)^2r^m\,dr\right) ^\frac12
		\left( \int_0^R \rho r^m\,dr\right) ^\frac12
		<\infty,
	\end{align*}
	which proves that $\rho F^2\in L^1_{{\loc}}[0,\infty)^2$. By a similar method, we also have $\rho g^2\in L^1_{{\loc}}[0,\infty)^2$. Finally, it holds that
	\begin{align*}
		\int_0^R \rho gu r^m\,dr
		&=\int_0^R \rho (g-1) u r^m\,dr +\int_0^R \rho ur^m\,dr\\
		&\le \left( \int_0^R \rho (g-1)^2r^m\,dr\right) ^\frac12
		\left( \int_0^R \rho u^2r^m\,dr\right) ^\frac12
		+\|\rho u (\cdot,t)\|_{L^1_{\text{loc}}}
		<\infty,
	\end{align*}
	which implies that $\rho g u\in L^1_{\text{loc}}[0,\infty)^2$. Therefore we obtain \eqref{P_rho_rhoF2_rhog2_rhogu_L_1_loc_Sobolev_Qiuduichen}.
	%
	%
	%
\end{proof}

%
%
{\color{blue}{

}}

To extend our existence theory to the case $\rho_0 - \tilde{\rho} \in L^2 \cap BV$, we need the following approximation lemma:
\begin{Lemma}\label{Lemma5_4_appeoximate_Qiuduichen}
	Suppose that $\rho_0 = \rho_0(r)$ fulfills
	\begin{equation*}
		0<\underline{\rho}\le \rho_0 \le \bar{\rho}\, a.e.,\quad
		\int_0^\infty (\rho_0-\tilde{\rho})^2 r^m\,dr<\infty, \quad
		\Var \rho_0\le C_1,\quad
		0<\underline{g}\le g_0\le \bar{g}\,a.e..
	\end{equation*}
	For any $h > 0$, one can find a partition $0 = r_0 < r_1 < \cdots < r_N < r_{N+1} = \infty$ and a piecewise constant function $\rho_0^h$ on $(r_j, r_{j+1})$ for $j = 0, \dots, N$, satisfying
	\begin{gather}
		\int_0^\infty (\rho_0^h-\rho_0)^2 r^m\,dr\le h;
		\label{Lemma5_5_1_Qiuduichen}\\
		\underline{\rho}\le \rho_0^h \le \bar{\rho},\quad r>0;
		\label{Lemma5_5_2_Qiuduichen}\\
		\int_0^\infty (\rho_0^h-\tilde{\rho})^2 r^m\,dr\le \int_0^\infty (\rho_0(r)-\tilde{\rho})^2 r^m\,dr;
		\label{Lemma5_5_3_Qiuduichen}\\
		\Var \rho_0^h\le 2C_1;
		\label{Lemma5_5_4_Qiuduichen}\\
		\int_0^\infty \rho_0^h G(\rho_0^h) r^m\,dr
		\le \int_0^\infty \rho_0 G(\rho_0) r^m\,dr.
		\label{Lemma5_5_5_Qiuduichen}
	\end{gather}
	In addition, we can define $F_0^h(r)$ and $g_0^h(r)$ by \eqref{neiyun2_qiuduichen}, which satisfy
	\begin{gather}
		\rho_0^h F_0^h (g_0^h)^m=1,\quad
		(\rho_0^h F_0^h r^m)_r = m\rho_0^h g_0^h r^{m-1};
		\label{Lemma5_5_6_Qiuduichen}\\
		0<C^{-1}\le g_0^h\le C,\quad r>0;
		\label{Lemma5_5_7_Qiuduichen}\\
		\int_0^\infty (g_0^h -g_0)^2r^m\,dr<Ch,
		\label{Lemma5_5_8_Qiuduichen}
	\end{gather}
	where $C=C(\underline{\rho},\, \bar{\rho},\,\underline{g},\, \bar{g})$.
\end{Lemma}

\begin{proof}
	Since $\rho - \tilde{\rho}$ is measurable and bounded, there is a sequence of simple functions $\{\phi^h(r)\}_{h}$ with $|\phi^h(r)| \le |\rho_0(r) - \tilde{\rho}|$ such that $\rho_0(r) - \tilde{\rho} = \lim_{h \to 0} \phi^h(r)$ for all $r \in [0, \infty)$, the convergence being uniform.	Set $\rho_0^h(r) = \phi^h(r) + \tilde{\rho}$ with $h$ sufficiently small. Then $\rho_0^h(r)$ is a simple function, and we obtain
	\begin{equation*}
		(\rho_0^h -{\rho_0})^2
		= \left( \phi^h(r) + \tilde{\rho} - \rho_0(r) \right)^2 \le 2 \left( \phi_k^2 + (\rho_0 - \tilde{\rho})^2 \right) \le 4 (\rho_0 - \tilde{\rho})^2\in L^1[0,\infty).
	\end{equation*}
	Then the dominated convergence theorem implies \eqref{Lemma5_5_1_Qiuduichen}. We also have that
	\begin{align*}
		&|\rho_0^h - \tilde{\rho}| = |\phi_k(r)| \le |\rho_0(r) - \tilde{\rho}|.
	\end{align*}
	Take the $ L^2$  norm to obtain \eqref{Lemma5_5_3_Qiuduichen}. The remaining terms in \eqref{Lemma5_5_1_Qiuduichen}-\eqref{Lemma5_5_5_Qiuduichen} are obtained by the same argument.
	
	Suppressing the $h$ index, we obtain from \eqref{neiyun2_qiuduichen} that
	\begin{align*}
		g_0(r)=r\left( n \int_0^r \rho_0(r) r^m\,dr \right)^{-\frac{1}{n}}.
	\end{align*}
	Thus, once $\rho_0^h$ is defined via $\rho_0$ as in Lemma~\ref{Lemma5_4_appeoximate_Qiuduichen}, we can define $g_0^h$ analogously by
	\begin{equation*}
		g_0^h(r)
		=r\left( n \int_0^r \rho_0^h(r) r^m\,dr \right)^{-\frac{1}{n}}.
	\end{equation*}
	It holds that
	\begin{equation*}
		\bar{\rho}^{-\frac{1}{n}}r^{-1}
		\le \left( \int_0^r n\rho_0^h r^m\,dr \right)^{-\frac{1}{n}} \le \underline{\rho}^{-\frac{1}{n}}r^{-1},
	\end{equation*}
	which proves \eqref{Lemma5_5_7_Qiuduichen}. Finally, we have
	\begin{align*}
		|g_0^h -g_0|
		=\frac{(g_0^h)^n g_0^n}{r^n \sum_{i=0}^{m} (g_0^h)^{m-i} g_0^i } \left|\frac{r^n}{g_0^n}-\frac{r^n}{(g_0^h)^n}\right|
		=\frac{(g_0^h)^n g_0^n}{r^n \sum_{i=0}^{m} (g_0^h)^{m-i} g_0^i }
		\left| n\int_0^r (\rho_0^h -\rho_0 ) r^m\,dr \right|
		&\le C|\rho_0^h -\rho_0|,
	\end{align*}
	which together with \eqref{Lemma5_5_1_Qiuduichen} proves \eqref{Lemma5_5_8_Qiuduichen}.
\end{proof}

The following proposition provides the most general formulation of our existence result:

\begin{Proposition}\label{theorem5_2_Qiuduichen}
	Suppose $P(\rho) = A \rho^\gamma$ with constants $A > 0$ and $\gamma \ge 1$. Let the Cauchy data $(\rho_0, u_0, F_0, g_0)$ for \eqref{equa2_qiuduichen}-\eqref{data2_qiuduichen} satisfy \eqref{basic_energy_estimate_t_0_Qiuduichen}, \eqref{rho_0_L_infty_Qiuduichen}, 
	and
	\begin{equation}\label{Varrho0_Qiuduichen}
		\Var \rho_0 \le C_1.
	\end{equation}
	(Here, the total variation is taken with respect to the one-dimensional variable $r$.) Then there exists a global solution $(\rho, u, F, g)$ of the system \eqref{equa2_qiuduichen}-\eqref{data2_qiuduichen} corresponding to the initial data $(\rho_0, u_0, F_0, g_0)$, which satisfies all the conclusions \eqref{rho_C_L_1_loc_Sobolev_Qiuduichen}-\eqref{rhofrac12_u_strong_converg_Qiuduichen} of Proposition~\ref{theorem5_1_Qiuduichen} except for \eqref{rho_de_L_2_Qiuduichen}, \eqref{F_de_L_2_Qiuduichen}, \eqref{rho_jump_Qiuduichen}, \eqref{F_jump_Qiuduichen}, \eqref{rho_holder_estimate_Qiuduichen}, \eqref{F_holder_estimate_Qiuduichen}, \eqref{rho_C_L_2_estimate_Qiuduichen}, and \eqref{F_C_L_2_estimate_Qiuduichen}. The following regularity in space holds for $\rho$ and $F$: given $T > 0$ and $\mu > 0$, there is a constant $C_2 = C_2(\mu, T, C_0, C_1)$ such that for all $0 \le t \le T$ and $R > r_\mu(t)$,
	\begin{align*}
		&\Var \rho(\cdot,t)\Big|_{[r_\mu(t),\infty)}\le C_2,\,
		\quad\quad\ 	\Var F(\cdot,t)\Big|_{[r_\mu(t),\infty)}\le C_2,\, \quad &n\ge3,\\
		&\Var \rho(\cdot,t)\Big|_{[r_\mu(t),R)}\le C(C_2,R),\
		\Var F(\cdot,t)\Big|_{[r_\mu(t),R)}\le C(C_2,R),\ \quad &n=2.
	\end{align*}
\end{Proposition}
%
%
%

\begin{proof}[	Proof of Proposition~\ref{theorem5_2_Qiuduichen}]
	As in Lemma~\ref{Lemma5_4_appeoximate_Qiuduichen}, we take approximations $\rho_0^h$, $F_0^h$, and $g_0^h$ of $\rho_0$, $F_0$, and $g_0$. After verifying that $\rho_0^h$, $u_0$, $F_0^h$, and $g_0^h$ satisfy the conditions of Proposition~\ref{theorem5_1_Qiuduichen}, we utilize the proposition to obtain global solutions $(\rho^h, u^h, F^h, g^h)$ of \eqref{equa2_qiuduichen}-\eqref{data2_qiuduichen} with initial data $(\rho_0^h, u_0, F_0^h, g_0^h)$. Consequently, the estimates \eqref{rho_C_L_1_loc_Sobolev_Qiuduichen}-\eqref{rhofrac12_u_strong_converg_Qiuduichen} from Proposition~\ref{theorem5_1_Qiuduichen} are valid uniformly with respect to $h$, apart from the eight specified exceptions. Proceeding as in Lemma~\ref{Lemma5_1_rmut_Qiouduichen}, we first pass to a subsequence $h = h_k$ satisfying $r_\mu^h(t) \to r_\mu(t)$, from which we derive the limiting particle trajectories of the solutions. Next, by an argument analogous to that of Lemma~\ref{Lemma5_3_Cconverge_Qiuduichen}, we pass to a subsequence of $h_k$ and derive that $\rho^h(\cdot, t) \to \rho(\cdot, t)$, $F^h(\cdot, t) \to F(\cdot, t)$ and $g^h\to g$ in the limit.

	We can then prove the estimate for Proposition~\ref{theorem5_2_Qiuduichen} in the same manner as we did for Proposition~\ref{theorem5_1_Qiuduichen}, with the only difference being that we need to adjust for the inequality $r_\mu(t)\ge r_{\frac{\mu}{2}}^h(t)$. It remains to show the regularity of $(\rho,F)$. We fix $T>0$ and $\mu>0$; then for $h$ small, $r_\mu(t)\ge r_{\frac{\mu}{2}}^h(t)$ for $0\le t\le T$, so that
	\begin{equation*}
		\Var F^h(\cdot,t)\Big|_{[r_\mu(t),R]}
		=\fint_{r_\mu(t)}^R |F^h_r(\cdot,t)|\,dr
		+\sum_{r_\mu\le r_j^h\le R} |[F^h(r_j^h,t)]|,
	\end{equation*}
	where $r_j^h(t)$ stands for the position at time $t$ of the $j$-th jump discontinuity of $F^h(\cdot, t)$. It follows from \eqref{neiyun1_qiuduichen}, \eqref{g_holder_estimate_Qiuduichen}, \eqref{rho_jump_Qiuduichen}, and \eqref{Lemma5_5_4_Qiuduichen} that
	\begin{align*}
		[F^h]\le C_2[\rho^h]+C_2[g^h]
		=C_2[\rho^h],
	\end{align*}
	and
	\begin{equation*}
		\sum_{r_\mu\le r_j^h\le R} |[\rho^h(r_j^h,t)]|
		\le C_2\sum [\ln \rho_{0}^h(r_i^h(0))]
		\le C_2\Var \rho_0^h
		\le C_2 .
	\end{equation*}
	Thus
	\begin{equation*}
		\sum_{r_\mu\le r_j^h\le R} |[F^h(r_j^h,t)]|
		\le C_2 \sum_{r_\mu\le r_j^h\le R} |[\rho^h(r_j^h,t)]|
		\le C_2.
	\end{equation*}
	Using \eqref{F_de_L_2_Qiuduichen} and \eqref{F_jump_Qiuduichen}, it holds that
	\begin{align*}
		\Var F^h(\cdot,t)\Big|_{[r_\mu(t),R]}
		&\le \left(\fint_{r_\mu(t)}^R (F_r^h)^2 r^m\,dr \right)^\frac12
		\left(\int_{r_\mu(t)}^R  r^{-m}\,dr \right)^\frac12 +C_2\\
		&\le \begin{cases}
			C_2 \left( 1 + \left[ r_\mu(t)^{1-m} - R^{1-m} \right]^{\frac12} \right), & n \ge 3 \\
			C_2 \left( 1 + \left[ \ln R \right]^{\frac12} \right), & n = 2
		\end{cases}
	\end{align*}
	independently of $h$. Take $R\to \infty$ and $h\to\infty$ to obtain the required properties of $F$. The estimate of $\rho$ can be derived by the same argument as above.
	This completes the proof of Proposition~\ref{theorem5_2_Qiuduichen}.
\end{proof}

Finally, we show that weak solutions of \eqref{equa2_qiuduichen}-\eqref{data2_qiuduichen} as defined in Propositions~\ref{theorem5_1_Qiuduichen} and \ref{theorem5_2_Qiuduichen} are in fact weak solutions of the compressible viscoelastic system \eqref{equa1_oula}-\eqref{data1_oula} in the sense of \eqref{rho_rhoU_rhoF_C_L_1_loc_estimate_oula}-\eqref{Fmathbb_weak_oula}:

		%
		%

\begin{Proposition}\label{theorem5_3_Qiuduichen}
	Suppose that $(\rho, u, F, g)$ is a solution of the system \eqref{equa2_qiuduichen}--\eqref{data2_qiuduichen} in the sense of Proposition~\ref{theorem5_2_Qiuduichen}. We define $F(x,t)=(f+g)(|x|,t)$, $\rho(x,t)=\rho(|x|,t)$,
	\begin{equation*}
		\U(x,t)=u(|x|,t)\frac{x}{|x|}\quad and\quad
		\F(x,t)=\frac{xx^{\top}}{|x|^2} f(|x|,t) +\I_n g(|x|,t)
	\end{equation*}
	for $x\in \R^n$. Then
	\begin{equation}
		\rho,\,\rho\U^i,\,\rho\F^{ij}\in C\big([0,\infty);L^1(K)\big)
		\label{rho_rhoU_rhoF_C_L_1_loc_estimate_Prop_oula}
	\end{equation}
	for any compact set $K \subset \R^n$. Here $\U^i$ denotes the $i$-th component of $\U$, $\F_j$ is the $j$-th column of $\F$, and $\F^{ij} = \F_j^i$ represents the $(i,j)$-th entry of $\F$. And
	\begin{equation}
		\rho,\, \rho \U^i,\, \rho \U^i \U^j,\, P(\rho),\,
		(\rho\F\F^{\top})^{ij},\, \U_{x_j}^i,\,\rho \F^{ij},\,
		\rho \F_j^i \U^k
		\in L_{\loc}^1((0,\infty) \times \mathbb{R}^n).
		\label{rhoUU_Prho_rhoFF_Ude_rhoFU_L_1_loc_Prop_oula}
	\end{equation}
	If, in addition, $\vep = (\mu+\la) + \mu$, then $(\rho, \U, \F)$ is a weak solution of the compressible viscoelastic spherical symmetry system \eqref{equa1_oula}-\eqref{data1_oula} with initial data $(\rho(\cdot, 0), \U(\cdot, 0), \F(\cdot, 0))$ in the sense of \eqref{rho_rhoU_rhoF_C_L_1_loc_estimate_oula}-\eqref{Fmathbb_weak_oula}.
\end{Proposition}

\begin{proof}[	Proof of Proposition~\ref{theorem5_3_Qiuduichen}]
	First, \eqref{rho_rhoU_rhoF_C_L_1_loc_estimate_Prop_oula} is implied by \eqref{rho_C_L_1_loc_Sobolev_Qiuduichen}-\eqref{rho_u_C_L_1_loc_Sobolev_Qiuduichen}. We focus on the last term of \eqref{rho_rhoU_rhoF_C_L_1_loc_estimate_Prop_oula} as a representative case. It holds that
	\begin{equation*}
		\F^{ij}=\frac{x_i x_j}{r^2} F +\left( \de_{ij}-\frac{x_i x_j}{r^2} \right) g.
	\end{equation*}
	Fix any compact set $K\subset\R^n$, there exists $R>0$ such that $K\subseteq \overline{B(0,R)}\subseteq \R^n$. It then follows that
	\begin{align*}
		&\int_K |\rho\F^{ij}(\cdot,t)-\rho\F^{ij}(\cdot,t_0)|\,dx\\
		&\quad\le \int_{B(0,R)} \left| \frac{x_i x_j}{r^2}\right|  |\rho F(\cdot,t)-\rho F(\cdot,t_0)|\,dx
		+\int_{B(0,R)} \left| \de_{ij}-\frac{x_i x_j}{r^2}\right|  |\rho g(\cdot,t)-\rho g(\cdot,t_0)|\,dx\\
		&\quad\le\int_0^R |\rho F(\cdot,t)-\rho F(\cdot,t_0)|r^m\,dr+
		2\int_0^R |\rho g(\cdot,t)-\rho g(\cdot,t_0)|r^m\,dr,
	\end{align*}
	which converges to zero by virtue of \eqref{rho_F_C_L_1_loc_Sobolev_Qiuduichen} and \eqref{rho_g_C_L_1_loc_Sobolev_Qiuduichen}, thereby completing the proof of \eqref{rho_rhoU_rhoF_C_L_1_loc_estimate_Prop_oula}.	
	Next, a direct calculation gives
	\begin{equation*}
		\rho\F\F^{\top} =\frac{xx^\top}{r^2}(\rho F^2-\rho g^2)+\I_n \rho g^2,\quad
		(\rho\F\F^{\top})^{ij}=\frac{x_i x_j}{r^2} (\rho F^2-\rho g^2) +\de_{ij} \rho g^2,
	\end{equation*}
	One finds that $\iint (\rho \F\F^{\top})^{ij}$ can be bounded by
	\begin{align*}
		& \int_0^T\int_0^R  \rho |F^2-g^2| r^m\,dr\,dt
		+\int_0^T\int_0^R \rho g^2 r^m\,dr\,dt\\
		&\quad \le C\int_0^T\int_0^R \left( \rho(F-1)^2 +\rho|F-1|+\rho(g-1)^2 +\rho|g-1|+\rho \right) r^m\,dr\,dt
	\end{align*}
	which shows that $(\rho\F\F^{\top})^{ij} \in L^1_{\loc} \big((0,\infty)\times\R^n\big)$ by \eqref{basic_energy_estimate_t_t_Qiuduichen} and \eqref{rho_C_L_1_loc_Sobolev_Qiuduichen}.
	Similarly, $\iint \rho \F_j^i \U^k$ can be bounded by
	\begin{align*}
		&\int_0^T\int_0^R \rho |u|( |F-g|+g) r^m\,dr\,dt\\
		&\quad\le \left( \iint \rho u^2 \right)^\frac12
		\left[ \left( \iint \rho (F-g)^2 \right)^\frac12 +\left( \iint \rho g^2 \right)^\frac12\right] \\
		&\quad\le  \left( \iint \rho u^2 \right)^\frac12
		\left[ \left( \iint \rho(F-1)^2 \right)^\frac12+
		\left( \iint \rho(g-1)^2 \right)^\frac12
		+C_0 \| \rho \|_{L^1_{\loc}}
		\right],
	\end{align*}
	which shows that $ \rho \F_j^i \U^k \in L^1_{\text{loc}} \big((0,\infty)\times\R^n\big)$ by \eqref{basic_energy_estimate_t_t_Qiuduichen} and \eqref{rho_C_L_1_loc_Sobolev_Qiuduichen}. The rest of the terms of \eqref{rhoUU_Prho_rhoFF_Ude_rhoFU_L_1_loc_Prop_oula} follow by analogous arguments.
	
	Let $\varphi = \varphi(x,t)$ be a $C^1$ function with the property that $\operatorname{supp} \varphi(\cdot,t)$ lies in a fixed compact set in $\mathbb{R}^n$ whenever $0 \le t_1 \le t \le t_2$. We define
	\begin{equation*}
		\zeta(r,t) = \int_{|y|=1} \varphi(ry,t) \,dS_y,
	\end{equation*}
	with $dS_y$ denoting surface measure on the unit sphere in $\mathbb{R}^n$. We thus get
	\begin{align*}
		\ze_t(r,t)	=\int_{|y|=1}  \vfi_t(ry,t)\,dS_y,\quad
		\ze_r(r,t)	=\int_{|y|=1} y \cdot \na \vfi(ry,t)\,dS_y.
	\end{align*}
	It follows from \eqref{rho_weak_Qiuduichen} that
	\begin{equation}\label{rho_weak_Prop_oula}
		\int_0^\infty \rho\ze r^m \,dr \bigg|_{t_1}^{t_2}
		=\int_{t_1}^{t_2} \int_0^\infty \left( \rho\ze_t + \rho u\ze_r \right) r^m\,drdt,
	\end{equation}
	which yields \eqref{rho_weak_oula}.

	In order to establish \eqref{U_weak_oula}, we take $\varphi$ as above and define
	\begin{equation*}
		\zeta(r,t) = \int_{|y|=1} y_i \varphi(ry,t) \,dS_y,
	\end{equation*}
	for $i$ fixed. Since $\zeta(0,t) = 0$, we deduce from \eqref{u_weak_Qiuduichen}
	\begin{align}\label{U_weak_Prop_oula}
		&\int_0^\infty \rho u\ze r^m \,dr \bigg|_{t_1}^{t_2}
		-\int_{t_1}^{t_2} \int_0^\infty \left[\rho u\ze_t +\rho u^2\ze_r +P(\rho)\Big(\ze_r+ \frac{m\ze}{r}\Big) \right] r^m\,drdt \\
		&\quad=	-\vep\int_{t_1}^{t_2} \int_0^\infty \Big(u_r\ze_r + \frac{mu\ze}{r^2}\Big) r^m \,drdt
		-\int_{t_1}^{t_2} \int_0^\infty \Big(\rho F^2\ze_r
		+\frac{m\rho g^2\ze}{r}\Big) r^m\,drdt.\nonumber
	\end{align}
	Note that
	\begin{align*}
		\ze_t(r,t)=\int_{|y|=1}  y_i \vfi_t(ry,t)\,dS_y,\quad
		\ze_r(r,t)=\int_{|y|=1} y_i y \cdot \na \vfi(ry,t)\,dS_y.
	\end{align*}
	And it follows that
	\begin{align*}
		(r^m\ze)_r	=\frac{\pa}{\pa r} \int_{|x|\le r}\vfi_{x_i}(x,t)\,dS_x
		=r^m \int_{|y|=1} \vfi_{x_i}(ry,t)\,dS_y.
	\end{align*}
	The simple transformations are omitted; we shall only detail the most challenging term, namely the elastic contribution. For fixed $t$, we first obtain that
	\begin{equation*}
		\left( \rho F^2\ze_r +\frac{m\rho g^2\ze}{r}\right) r^m
		=\rho (F^2-g^2)\ze_r r^m +\rho g^2 (r^m\ze)_r.
	\end{equation*}
	It then follows that
	\begin{align*}
		&\int_{t_1}^{t_2}\int_0^\infty \left( \rho F^2\ze_r +\frac{m\rho g^2\ze}{r}\right) r^m\,drdt\\
		&\quad=\int_{t_1}^{t_2}\int_0^\infty\int_{|y|=1} \rho (F^2-g^2) y_i (y\cdot\na) \vfi(ry,t)r^m
		+\rho g^2 \vfi_{x_i}(x,t)r^m\,dS_y\,drdt\\
		&\quad=\int_{t_1}^{t_2}\int_0^\infty\int_{|x|=r} \rho (F^2-g^2) \frac{x_i}{r} \Big(\frac{x}{r}\cdot \na \Big) \vfi(x,t) +\rho g^2 \vfi_{x_i}(x,t)\,dS_x\,drdt\\
		&\quad=\int_{t_1}^{t_2}\int_{\R^n} \rho (F^2-g^2) \frac{x_i}{r} \Big(\frac{x}{r}\cdot \na \Big) \vfi +\rho g^2 \vfi_{x_i}\,dxdt.
	\end{align*}
	Substituting these into \eqref{U_weak_Prop_oula}, we thus obtain
	\begin{align}\label{U_weak_Prop_component_oula}
		&\int_{\R^n}\rho\U^i\vfi(\cdot,t)\,dx\bigg|_{t_1}^{t_2}
		-\int_{t_1}^{t_2}\int_{\R^n} \left( \rho\U^i\vfi_t +\rho \U^i\U\cdot\na\vfi +P(\rho) \vfi_{x_i}\right)\,dxdt\\
		&\quad= -\mu \int_{t_1}^{t_2}\int_{\R^n} \na \U^i \cdot \na\vfi \,dxdt
		-(\mu+\la) \int_{t_1}^{t_2}\int_{\R^n}\U_{x_i}\cdot\na\vfi\,dxdt\nonumber\\
		&\qquad-\int_{t_1}^{t_2}\int_{\R^n} \rho (F^2-g^2) \frac{x_i}{r} \Big(\frac{x}{r}\cdot \na \Big) \vfi +\rho g^2 \vfi_{x_i}\,dxdt.\nonumber
	\end{align}
	Take $\vfi=\vfi^i$ for $i=1,2,\cdots, n$ and take the sum $\sum_{i=1}^n$ over $i$. We denote $\psi=(\vfi^1,\vfi^2,\cdots, \vfi^n)^{\top}$ to obtain
	\begin{align*}
		\sum_{i=1}^n \rho (F^2-g^2) \frac{x_i}{r} \Big(\frac{x}{r}\cdot \na \Big) \vfi^i +\rho g^2 \vfi_{x_i}^i
		&=\frac{\rho(F^2-g^2)}{r^2} xx^\top :\na \psi +\rho g^2\I_n:\na \psi\\
		&=\left( \frac{xx^\top}{r^2} (\rho f^2 +2\rho f g ) +\I_n \rho g^2\right) :\na\psi\\
		&=(\rho\F\F^\top):\na\psi,
	\end{align*}
	which shows that
	\begin{equation*}
		\iint \sum_{i=1}^n \rho (F^2-g^2) \frac{x_i}{r} \Big(\frac{x}{r}\cdot \na \Big) \vfi^i +\rho g^2 \vfi_{x_i}^i
		=\iint (\rho\F\F^\top):\na\psi.
	\end{equation*}
	The other terms are handled similarly. Putting these into \eqref{U_weak_Prop_component_oula}, we thus obtain \eqref{U_weak_oula}.

	To prove \eqref{Fmathbb_weak_oula}, we let $\vfi$ be as above and define
	\begin{equation*}
		\ze(r,t)=\int_{|y|=1} y_i y_j \vfi(ry,t)\,dS_y,
	\end{equation*}
	for $i,j$ fixed.
	Observing that $\ze(0,t)=0$, we subtract \eqref{g_weak_Qiuduichen} from \eqref{F_weak_Qiuduichen} to give
	\begin{equation}\label{f_weak_Qiuduichen}
		\int_0^\infty \rho f \ze r^m\,dr\bigg|_{t_1}^{t_2}
		+\int_{t_1}^{t_2}\int_0^\infty\left[ -\rho f\ze_t +\rho g u (r^m \ze)_r r^{-m} +\frac{\rho gu \ze}{r}\right]r^m\,drdt=0,
	\end{equation}
	where $f=F-g$. For fixed $t$,
	\begin{align*}
		\int_0^\infty \rho f \ze r^m \,dr
		&=\int_0^\infty \int_{|x|=r} \rho f \frac{x_i x_j}{r^2}\vfi(x,t)\,dS_xdr\\
		&=\int_{\R^n} \frac{x_i x_j}{r^2} \rho f\vfi\,dx,
	\end{align*}
	and similarly
	\begin{align*}
		\int_{t_1}^{t_2}\int_0^\infty -\rho f\ze_t r^m \,dr\,dt
		&=\int_{t_1}^{t_2}\int_0^\infty \int_{|y|=1} -y_i y_j\rho f \vfi_t (ry,t)r^m\,dS_y\,drdt\\
		&=\int_{t_1}^{t_2}\int_{\R^n} -\frac{x_i x_j}{r^2}\rho f\vfi_t\,dxdt.
	\end{align*}
	Note that
	\begin{align*}
		\ze_t(r,t)=\int_{|y|=1}  y_iy_j  \vfi_t(ry,t)\,dS_y
	\end{align*}
	and
	\begin{align*}
		(r^m\ze)_r
		&=\frac{\pa}{\pa r} \int_{|x|=r} \frac{x_i x_j}{r^2}\vfi(x,t)\,dS_x\\
		&=\frac{\pa}{\pa r} \int_{|x|\le r}
		\left( \frac{x_i}{r}\vfi(x,t)\right)_{x_j}\,dx\\
		&=\frac{\pa}{\pa r} \int_0^r \int_{|x|=r}
		\left( \de_{ij}\frac{\vfi}{r} +\frac{x_i}{r}\vfi_{x_j} -\frac{x_i x_j}{r^3}\vfi \right) \,dS_x\,dr\\
		&=\int_{|y|=1} \left( \frac{\de_{ij}-y_i y_j}{r}\vfi +y_i\vfi_{x_j}  \right) r^m\,dS_y.
	\end{align*}
	Thus,
	\begin{align*}
		\int_{t_1}^{t_2}\int_0^\infty \rho gu(r^m\ze)_r\,dr\,dt
		&=\int_{t_1}^{t_2}\int_0^\infty \int_{|y|=1}
		\rho gu \left( \frac{\de_{ij}-y_i y_j}{r}\vfi +y_i\vfi_{x_j}  \right) r^m\,dS_y \,drdt\\
		&=\int_{t_1}^{t_2}\int_0^\infty \int_{|x|=r}
		\frac{\rho gu }{r}\left[ \left(\de_{ij}-\frac{x_i x_j}{r^2} \right) \vfi +x_i\vfi_{x_j} \right]\,dS_x\,drdt\\
		&= \int_{t_1}^{t_2}\int_{\R^n} \frac{\rho gu }{r}\left[ \left(\de_{ij}-\frac{x_i x_j}{r^2} \right) \vfi +x_i\vfi_{x_j} \right]\,dxdt.
	\end{align*}
	Likewise,
	\begin{align*}
		\int_{t_1}^{t_2}\int_0^\infty \frac{\rho gu \ze}{r} r^m\,drdt
		&=\int_{t_1}^{t_2}\int_0^\infty \int_{|y|=1} \frac{\rho gu}{r} y_i y_j\vfi(ry,t)r^m\,dS_y \,drdt\\
		&=\int_{t_1}^{t_2}\int_{\R^n}
		\frac{x_i x_j}{r^2} \frac{\rho gu }{r}\vfi \,dxdt.
	\end{align*}
	We thus have that
	\begin{equation*}
		\int_{\R^n} \frac{x_i x_j}{r^2}\rho f\vfi\,dx\bigg|_{t_1}^{t_2}
		=\int_{t_1}^{t_2}\int_{\R^n} \left(\frac{x_i x_j}{r^2}\rho f\vfi_t -\frac{\rho gu}{r}\de_{ij}\vfi-\frac{\rho gu}{r}x_i\vfi_{x_j} \right) \,dxdt.
	\end{equation*}
	Letting $\vfi=\vfi^i$, taking the sum $\sum_{i=1}^n$ over $i$, and reminding $\de_{ij}$ here, we obtain the first required equation:
	\begin{equation}\label{Fmathbb_weak_need1_oula}
		\int_{\R^n} \sum_{i\neq j}^n \frac{x_i x_j}{r^2} \rho f\vfi^i\,dx\bigg|_{t_1}^{t_2}
		=\int_{t_1}^{t_2}\int_{\R^n} \sum_{i=1}^n \left( \frac{x_i x_j}{r^2}\rho f\vfi_t +\frac{\rho gu}{r}x_i(-\vfi^i_{x_j}) \right) -\frac{\rho g u}{r}\vfi^j\,dxdt.
	\end{equation}
	
	We let $\varphi$ be as above and define agian
	\begin{equation*}
		\zeta(r,t) = \int_{|y|=1}  \varphi(ry,t) \,dS_y,
	\end{equation*}
	for $i$ fixed.
	
	
	Then \eqref{g_weak_Qiuduichen} implies
	\begin{align}\label{g_weak_Prop_oula}
		\int_0^\infty \rho g\ze r^m \,dr \bigg|_{t_1}^{t_2}
		+\int_{t_1}^{t_2} \int_0^\infty  \left( -\rho g\ze_t -\rho gu\ze_r -\frac{\rho g u\ze}{r}\right) r^m \,drdt =0.
	\end{align}
	For fixed $t$,
	\begin{align*}
		\int_0^\infty \rho g \ze r^m \,dr
		&=\int_0^\infty \int_{|y|=1} \rho g \vfi (ry,t)r^m\,dS_y\,dr\\
		&=\int_{\R^n} \rho g \vfi\,dx.
	\end{align*}
	Likewise,
	\begin{align*}
		\int_{t_1}^{t_2}\int_0^\infty \rho g \ze_t  r^m \,dr\,dt
		&= \int_{t_1}^{t_2}\int_0^\infty \int_{|y|=1} \rho g  \vfi_t(ry,t) r^m \,dS_y\,drdt \\
		&= \int_{t_1}^{t_2}\int_{\mathbb{R}^n} \rho g \vfi_t \,dxdt.
	\end{align*}
	Indeed,
	\begin{align*}
		\ze_t(r,t)	=\int_{|y|=1}   \vfi_t(ry,t)\,dS_y,\quad
		\ze_r(r,t)	=\int_{|y|=1} y \cdot \na \vfi(ry,t)\,dS_y.
	\end{align*}
	It then follows that
	\begin{align*}
		\int_{t_1}^{t_2}\int_0^\infty \rho g u \ze_r r^m\,dr\,dt
		&=\int_{t_1}^{t_2}\int_0^\infty \int_{|y|=1} \rho g u y\cdot\na \vfi(ry,t) r^m\,dS_y\,drdt\\
		&=\int_{t_1}^{t_2}\int_0^\infty \int_{|x|=r}  \rho g u \Big(\frac{x}{r}\cdot \na \Big) \vfi(x,t)\,dS_x\,drdt\\
		&=\int_{t_1}^{t_2}\int_{\R^n}  \rho g u \Big(\frac{x}{r}\cdot \na \Big) \vfi \,dxdt.
	\end{align*}
	Similarly,
	\begin{align*}
		\int_{t_1}^{t_2}\int_0^\infty \frac{\rho g u \ze}{r} r^m\,drdt
		&=\int_{t_1}^{t_2}\int_0^\infty\int_{|y|=1} \frac{\rho gu}{r}\vfi(ry,t)r^m\,dS_y\,drdt\\
		&=\int_{t_1}^{t_2}\int_{\R^n} \frac{\rho gu}{r}\vfi \,dxdt.
	\end{align*}
	We thus have that
	\begin{equation*}
		\int_{\R^n}\rho g\vfi\,dx\bigg|_{t_1}^{t_2}
		=\int_{t_1}^{t_2}\int_{\R^n} \rho g\vfi_t +\frac{\rho g u}{r}(x\cdot\na)\vfi +\frac{\rho gu}{r}\vfi\,dx\,dt.
	\end{equation*}
	Taking $\vfi=\vfi^j$, we obtain the second required equation
	\begin{equation}\label{Fmathbb_weak_need2_oula}
		\int_{\R^n}\sum_{i=1}^n \de_{ij} \rho g\vfi^i\,dx\bigg|_{t_1}^{t_2}
		=\int_{t_1}^{t_2} \int_{\R^n} \sum_{i=1}^n \left( \de_{ij}\rho g \vfi^i_t +\frac{\rho gu}{r} x_i \vfi^j_{x_i}\right)+\frac{\rho gu}{r}\vfi^j\,dxdt.
	\end{equation}
	Adding \eqref{Fmathbb_weak_need1_oula} and \eqref{Fmathbb_weak_need2_oula} yields
	\begin{align}\label{Fmathbb_weak_need3_oula}
		&\int_{\R^n}\sum_{i=1}^n \left( \frac{x_i x_j}{r^2} \rho f\vfi^i +\de_{ij} \rho g\vfi^i \right)\,dx\bigg|_{t_1}^{t_2}\\
		&\quad=\int_{t_1}^{t_2}\int_{\R^n} \sum_{i=1}^n \left( \frac{x_i x_j}{r^2} \rho f\vfi^i_t +\de_{ij} \rho g\vfi^i_t \right)\,dxdt
		+\int_{t_1}^{t_2}\int_{\R^n} \sum_{i=1}^n \frac{\rho gu}{r}x_i(\vfi_{x_i}^j-\vfi^i_{x_j})\,dxdt.\nonumber
	\end{align}
	Here, we remind that
	\begin{equation*}
		\F=(\F_1,\F_2,\cdots,\F_n),\quad \F=\frac{xx^\top}{r^2}f+\I_n g
		,\quad \F_j=f\frac{x_j}{r}\frac{x}{r} +ge_j,
	\end{equation*}
	where $e_j\in \R^n$ denote the standard unit column vector whose $j$-th component is $1$ and all other components are $0$. Now we take $\psi=(\vfi^1,\vfi^2,\cdots,\vfi^n)^\top$ and compute
	\begin{align*}
		\int_{\R^n}\sum_{i=1}^n \left( \frac{x_i x_j}{r^2} \rho f\vfi^i +\de_{ij} \rho g\vfi^i \right)\,dx\bigg|_{t_1}^{t_2}
		&=\int_{\R^n}\frac{x_j}{r^2} \rho f x\cdot\psi +\rho g e_j\cdot\psi\,dx\bigg|_{t_1}^{t_2}\\
		&=\int_{\R^n} \rho \F_j\cdot \psi\,dx\bigg|_{t_1}^{t_2},
	\end{align*}
	and similarly
	\begin{align*}
		\int_{t_1}^{t_2}\int_{\R^n} \sum_{i=1}^n \left( \frac{x_i x_j}{r^2} \rho f\vfi^i_t +\de_{ij} \rho g\vfi^i_t \right)\,dx\,dt
		&=\int_{t_1}^{t_2}\int_{\R^n} \frac{\rho f}{r^2}x_j x\cdot \psi_t +\rho g e_j\cdot \psi_t\,dxdt\\
		&=\int_{t_1}^{t_2}\int_{\R^n} \rho \F_j\cdot \psi_t\,dxdt.
	\end{align*}
	The last term can be estimated as follows,
	\begin{align*}
		&\int_{t_1}^{t_2}\int_{\R^n} \sum_{i=1}^n \frac{\rho gu}{r}x_i(\vfi_{x_i}^j-\vfi^i_{x_j})\,dxdt\\
		&\quad=\int_{t_1}^{t_2}\int_{\R^n} \frac{\rho gu}{r}
		(e_jx^\top-x e_j^\top):\na\psi\,dxdt\\
		&\quad=\int_{t_1}^{t_2}\int_{\R^n}
		\left[ \left( \frac{\rho f u}{r^3}x_j xx^\top +\frac{\rho gu}{r} e_jx^\top\right)
		-\left( \frac{\rho f u}{r^3}x_j xx^\top +\frac{\rho gu}{r} e_j^\top x\right) \right] :\na\psi\,dxdt\\
		&\quad=\int_{t_1}^{t_2}\int_{\R^n}
		\left[ \left( \frac{\rho f}{r^2}x_j x+\rho g e_j\right)\left( \frac{u}{r}x^\top\right)
		-\left( \frac{u}{r} x \right) \left( \frac{\rho f}{r^2}x_j x^\top+\rho g e_j^\top\right)  \right] :\na\psi\,dxdt\\
		&\quad=\int_{t_1}^{t_2}\int_{\R^n} \left(\rho \F_j\U^\top-\U(\rho \F_j)^\top \right):\na\psi\,dxdt\\
		&\quad= \int_{t_1}^{t_2}\int_{\R^n}\left( \rho \F_j\otimes \U-\U\otimes \rho\F_j\right) :\na\psi\,dxdt.
	\end{align*}
	Therefore, we obtain
	\begin{align*}
		\int_{\mathbb{R}^n} \rho \F_j \cdot \psi  \,dx \bigg|_{t_1}^{t_2}
		=\int_{t_1}^{t_2} \int_{\mathbb{R}^n} \left[ \rho \F_j \cdot \psi_t + (\rho \F_j \otimes \U - \U \otimes \rho \F_j) : \nabla \psi \right] \,dxdt,
	\end{align*}
	which proves \eqref{Fmathbb_weak_oula}.
\end{proof}

\appendix
\renewcommand{\appendixname}{Appendix~\Alph{section}}

\section{Preliminary lemmas}\label{appendix1}

\begin{Lemma}\label{LemmaA1_chafen}
	Let $f(x)$ be nonnegative and non-increasing on $[\mu,\infty)$, and $0<h<1$. For $\mu>0$ or $\mu=0$, there exists $K_0\in\N$ such that $\mu-h<K_0 h\le \mu$. Then the series $\sum_{kh\ge \mu}^{\infty} f(kh) h$ and the integral $\int_{\mu}^{\infty} f(x)\,dx$ converge or diverge simultaneously.
\end{Lemma}
\begin{proof}
	If the integral $\int_{\mu}^{\infty} f(x)\,dx$ converges, we denote its finite value by $A=\int_{\mu}^{\infty} f(x)\,dx$. Then for any $\bar{k}\in\N^{+}$, it holds that
	\begin{align*}
		\sum_{kh\ge \mu}^{\bar{k}} f(kh)\,h
		\le \int_{\mu}^{\bar{k}h} f(x)\,dx + f(k_0 h)(\mu - k_0 h)
		\le A + f(k_0 h)(\mu - k_0 h) < \infty.
	\end{align*}
	By the definition of convergent series, $\sum_{kh\ge \mu}^{\infty} f(kh)\,h$ converges. Conversely, if the integral $\int_{\mu}^{\infty} f(x)\,dx$ diverges, then using $f\ge 0$ we have $\int_{\mu}^{\infty} f(x)\,dx=+\infty$, and
	\begin{align*}
		\sum_{kh\ge \mu}^{\bar{k}} f(kh)\,h
		\ge \int_{\mu}^{\bar{k}h} f(x)\,dx - f(\mu) h
		\to +\infty \quad (\bar{k}\to +\infty).
	\end{align*}
	Thus $\sum_{kh\ge \mu}^{\infty} f(kh) h$ diverges by definition. Therefore, the series $\sum_{kh\ge \mu}^{\infty} f(kh)h$ and the integral $\int_{\mu}^{\infty} f(x)\,dx$ have the same convergence behavior.
\end{proof}

\begin{Lemma}\label{LemmaA2_L_2L_infty_chafen}
	Set $\xi - 1, \zeta - 1 \in L^2 \cap L^\infty$. Then for any $p, q \in \mathbb{N}$, we have
	\begin{align*}
		& \xi^p \zeta^q - 1 \in L^2 \cap L^\infty,
	\end{align*}
	and
	\begin{align*}
		& \| \xi^p \zeta^q - 1 \|_{L^2 \cap L^\infty} \le C\big( \|\xi\|_{L^\infty}, \|\zeta\|_{L^\infty}, \|\xi-1\|_{L^2}, \|\zeta-1\|_{L^2}, p, q \big).
	\end{align*}
\end{Lemma}
\begin{proof}
	It is clear that
	\begin{align*}
		& \xi^p \zeta^q - 1 \in L^\infty.
	\end{align*}
	For the $L^2$ estimate of $ \xi^p \zeta^q - 1 $, we proceed by induction on $p$. When $p = 0$, we have
	\begin{align*}
		\xi^p \ze ^q -1 =\sum\limits_{i=1}^{q} C_q^i (g-1)^i.
	\end{align*}
	Then we have
	\begin{align*}
		\|	\xi^p \ze ^q -1\|_{L^2}
		\le C(\|g\|_{L^\infty},q)\|g-1\|_{L^2}
		\le C(\|g\|_{L^\infty},\|g-1\|_{L^2},q).
	\end{align*}
	Suppose then
	\begin{align*}
		\|\xi^p\ze^q-1\|_{L^2}\le C(\|\xi\|_{L^{\infty}},\|\ze\|_{L^{\infty}},\|\xi-1\|_{L^{2}},\|\ze-1\|_{L^{2}},p,q).
	\end{align*}
	Then we get
	\begin{align*}
		\|\xi^{p+1}\ze^q-1\|_{L^2}
		\le\|\xi\|_{L^\infty} \|\xi^p\ze^q-1\|_{L^2}
		+\|\xi-1\|_{L^2}.
	\end{align*}
	By the induction hypothesis, we have
	\begin{align*}
		\|\xi^{p+1}\ze^q-1\|_{L^2}\le C(\|\xi\|_{L^{\infty}},\|\ze\|_{L^{\infty}},\|\xi-1\|_{L^{2}},\|\ze-1\|_{L^{2}},p,q),
	\end{align*}
	which proves Lemma~\ref{LemmaA2_L_2L_infty_chafen}.
\end{proof}

\begin{Lemma}\label{Lemma_for2_1_chafen}
	Let $f(x)$ be a monotone function such that $ f(x) \to +\infty $ as $ x \to 0^+ $. It holds that a necessary condition for the convergence of the improper integral $ \int_0^1 f(x) \,dx $ is $\lim_{x \to 0^+} x f(x) = 0$.
\end{Lemma}

\begin{Lemma}\label{Lemma_weakcon_low_lagelangri}
	If the sequence of functions $\{f_n(x)\}$ is uniformly bounded in $L^2$ and converges to $f$ in the sense of distributions, then there exists a subsequence $n=n_k$ such that $\{f_{n_k}(x)\}$ converges weakly to $f$ in $L^2$, and
	\begin{equation*}
		\|f\|_{L^2(\Om)}\le \liminf_{n_k\to \infty} \|f_{n_k}\|.
	\end{equation*}
\end{Lemma}
%

\begin{Lemma}\label{Lemma3_8_pfweak_lagelangri}
	If $f'(x)$ is continuous on $[a,b]$, then
	\begin{equation*}
		\max_{x \in [a,b]} f(x) \le \frac{1}{b-a}\int_a^b f(x)\,dx + \int_a^b |f'(x)| \,dx.
	\end{equation*}
\end{Lemma}
\begin{proof}
	Let
	\begin{equation*}
		f(\xi)=\max f(x),\quad f(\eta)=\min f(x),\quad f(\ze)=\frac{1}{b-a}\int_a^b f(x)\,dx.
	\end{equation*}
	Then we have
	\begin{align*}
		&\max f(x)-\min f(x)=f(\xi)-f(\eta)
		\le \left|\int_{\eta}^{\xi} f'(x)\,dx\right|
		\le \int_a^b |f'(x)|\,dx,\\
		&\min f(x) \le f(\ze) =\max f(x);\ f(\ze)=\frac{1}{b-a}\int_a^b f(x)\,dx.
	\end{align*}
	Summing, we obtain the desired result.
\end{proof}

\begin{Lemma}\label{Lemma4_2_a_b_qiuduichen}
	It  holds that
	\begin{align*}
		&a^\al-b^\al \le (a-b)^\al, \quad \al\in (-\infty,1],\\
		&a^\al+b^\al \le (a+b)^\al ,\quad \al\in [1,\infty),\\
		&a^\al+b^\al \le 2^{1-\al}(a+b)^\al, \quad \al\in [0,1),
	\end{align*}
	for $a>b>0$. In addition, if $\al>1$ and $\al=\frac{q}{p} \in \mathbb{Q}$, there exists a constant $C=C(a,b,p,q)$ such that
	\begin{equation*}
		a^\al -b^\al \le C(a-b)^\frac{1}{p}.
	\end{equation*}
\end{Lemma}
\begin{proof}
	Let $\varphi(t) = (t-1)^\alpha - t^\alpha + 1$ for $t \ge 1$, where $\varphi(1) = 0$. We aim to show $\varphi(t) \ge 0$ when $t \ge 1$. For the first inequality, we prove only the case $\alpha \in (0,1)$; the remaining cases follow similarly. Differentiating $\varphi(t)$ yields
	\begin{align*}
		\varphi'(t)
		= \frac{\alpha}{(t-1)^{1-\alpha} t^{1-\alpha}} \left( t^{1-\alpha} - (t-1)^{1-\alpha} \right)\ge0,
	\end{align*}
	which shows that $\varphi(t) \ge 0$ for $t \ge 1$. Then, substituting $t = \frac{a}{b} > 1$ into $\varphi(t)$ yields the first inequality.
	
	For the second inequality, it suffices to replace $\varphi(t)$ by $\vfi(t) =(t+1)^\al -t^\al -1$. For the third inequality, we replace it by $\vfi(t) =2^{1-\al }(t+1)^\al -t^\al -1$. The last inequality follows from the first inequality and the following estimate:
	\begin{equation*}
		a^\al-b^\al
		=(a^\frac{1}{p}-b^\frac{1}{p})\sum_{i=0}^{q-1}(a^{\frac{1}{p}})^i (b^{\frac{1}{p}})^{q-i-1}
		\le C(a^\frac{1}{p}-b^\frac{1}{p})\le C(a-b)^{\frac{1}{p}}.
	\end{equation*}
	This completes the proof.
\end{proof}

\section{Calculus for difference schemes}\label{appendix2}
We let $h$ be an increment in $x$, and set $x_k=kh$ for $k=0,1,2,\cdots$ and $x_j=jh$ for $j=\frac12,\frac32,\cdots$. Define the difference operator $\de$ by
\begin{equation*}
	\de z_l=\dfrac{z_{l+\frac12}-z_{l-\frac12}}{h},\quad
	\de z_{l\pm i}=\de (z_{\pm i})_l=\dfrac{z_{l+\frac12 \pm i}-z_{l-\frac12 \pm i}}{h}
\end{equation*}
for $i,l=k$ or $j$ in Section 2.
\begin{Lemma}
	It holds that
	\begin{align*}
		&\sum_{k=1}^{\infty} (\de a_k) b_k h=-a_{\frac12}b_0 -\sum_{j=\frac12}^\infty a_j (\de b_j) h ;\\
		&\sum_{k_1\le k\le k_2}\de a_k b_k h=-a_{k_1-\frac12} b_{k_1}-\sum_{j=k_1+\frac12}^{k_2-\frac12} a_j\de b_j h
		+a_{k_2+\frac12}b_{k_2};\\
		&\sum_{j_1\le j\le j_2}\de a_j b_j h =-a_{j_1-\frac12}b_{j_1} -\sum_{k=j_1+\frac12}^{j_2-\frac12} a_k \de b_k h
		+a_{j_2+\frac12} b_{j_2}.
	\end{align*}
\end{Lemma}
\begin{proof}
	We have that
	\begin{align*}
		\sum_{k=1}^\infty (\de a_k)b_k h
		&=\sum_{k=1}^\infty (a_{k+\frac12}-a_{k-\frac12})b_k\\
		&=-a_{\frac12} b_0 -a_{\frac12}(b_1-b_0)
		-a_{\frac32}(b_2-b_1)-\cdots\\
		&=-a_{\frac12}b_0 -\sum_{j=\frac12}^\infty a_j (\de b_j)h.
	\end{align*}
	The other term is treated analogously.
\end{proof}

\begin{Lemma}
	It holds that
	\begin{align*}
		&\de(pa_k+qb_k)=p\de a_k +q\de b_k,\quad \forall p,q\in\R;\\
		&\frac{d}{dt}(\de a_k)=\de \left( \frac{d}{dt} a_k\right);\\
		&\de (ab)_k= a_{k+\frac12}\de b_k +b_{k-\frac12} \de a_k
		=\frac{a_{k+\frac12}+a_{k-\frac12}}{2}\de b_k
		+\frac{b_{k+\frac12}+b_{k-\frac12}}{2}\de a_k; \\
		&a_k \de b_k
		=\de(a_{+\frac12} b)_k -\de a_{k+\frac12}b_{k+\frac12};\\
		&\de \left( \frac{b}{a}\right)_k=\frac{\de b_k a_{k+\frac12} -\de a_k b_{k+\frac12} }{a_{k+\frac12} a_{k-\frac12}}
		= \frac{\de b_k a_{k-\frac12} -\de a_k b_{k-\frac12} }{a_{k+\frac12} a_{k-\frac12}}
		=\frac{1}{a_{k+\frac12} a_{k-\frac12}}\left(
		\de b_k \frac{a_{k+\frac12}+a_{k-\frac12}}{2}
		-\de a_k \frac{b_{k+\frac12}+b_{k-\frac12}}{2}
		\right) .
	\end{align*}
\end{Lemma}
\begin{proof}
	We have that
	\begin{align*}
		\de  \left( \frac{b}{a}\right)_k
		&=\frac12 \left( \frac{1}{a_{k+\frac12}} +\frac{1}{a_{k-\frac12}} \right) \de b_k
		+\de \left( \frac{1}{a} \right) _k  \frac{b_{k+\frac12}+b_{k-\frac12}}{2}\\
		&=\frac{a_{k+\frac12}+a_{k-\frac12}}{2} \frac{\de b_k}{a_{k+\frac12} a_{k-\frac12}}
		-\frac{\de a_k}{a_{k+\frac12} a_{k-\frac12}} \frac{b_{k+\frac12}+b_{k-\frac12}}{2},
	\end{align*}
	which proves the last term. The remaining term is handled analogously.
\end{proof}

\begin{Lemma}
	If $f$ is continuously differentiable, then
	\begin{align*}
		&\de f(a_k)=f'(\xi)\de a_k,
	\end{align*}
	where $\xi$ lies between $a_{k+\frac12}$ and $a_{k-\frac12}$. Suppose $p$ is a positive integer; then
	\begin{align*}
		&\de (a^p)_j=\de a_j \sum_{i=0}^{p-1} a_{j+\frac12}^{p-1-i} a_{j-\frac12}^i .
	\end{align*}
\end{Lemma}

\section{Spherically symmetric formulation of $ \F$}\label{appendix3}

Set $X=(X_1,X_2,\cdots,X_n),x=(x_1,x_2,\cdots,x_n),
r_0=|X|=\big(\sum\limits_{i=1}^n X_i^2\big)^{\frac12},
r=|x|=(\sum\limits_{i=1}^n x_i^2)^{\frac12}$. For spherically symmetric flows, we take $x = S(X,t) X$, where $S(X,t)$ is the scalar displacement. Moreover, $S(X,t)=S(|X|,t)=S(r_0,t)$. Then
\begin{align*}
	\frac{\pa x_i}{\pa X_j}
	=\frac{\pa}{\pa X_j}(S(r_0,t)X_i)=\frac{\pa}{\pa r_0}S(r_0,t)\frac{X_j}{r_0}X_i+S(r_0,t)\de_{ij}
	=S_{r_0}(r_0,t)\frac{X_iX_j}{r_0}+S(r_0,t)\de_{ij}.
\end{align*}
It then follows that
\begin{align*}
	F(X,t)&=S_{r_0}(r_0,t)\frac{XX^T}{r_0}+S(r_0,t)\I_n\nonumber\\
	&=S_{r_0}(r_0,t)\frac{xx^T}{S(r_0,t)^2r_0}+S(r_0,t)\I_n\nonumber\\
	&=r_0 S_{r_0}\frac{xx^T}{r^2}+S(r_0,t)\I_n\nonumber,
\end{align*}
which implies
\begin{align}\label{Fmathbb_def_oula}
	\F(x,t)&\triangleq f(r,t)\frac{xx^T}{|x|^2}+g(r,t)\I_n
\end{align}

\section{Simplification of the equations}\label{appendix4}
We present only the derivation for the $\F$-dependent equations. To recast the system \eqref{equa1_oula} into the form \eqref{equa2_qiuduichen}, we proceed with the following computation. It then follows from \eqref{Fmathbb_def_oula} that
\begin{equation*}
	\rho\F\F^\top
	= \rho\left( \frac{xx^\top}{r^2} f+\I_n g\right) \left( \frac{xx^\top}{r^2} f+\I_n g\right)
	=\frac{xx^\top}{r^2}(\rho f^2 +2\rho fg)+\I_n \rho g^2.
\end{equation*}
Then
\begin{align*}
	\diver (\rho\F\F^\top )
	&=\frac{\rho f^2 +2\rho fg}{r^2}\diver (xx^\top)
	+ xx^\top \na \frac{\rho f^2 +2\rho fg}{r^2}
	+ \na \rho g^2 \\
	&=\frac{x}{r}\left[
	(n+1)\frac{\rho f^2 +2\rho fg}{r}
	+\frac{r(\rho f^2 +2\rho fg)_r -2(\rho f^2 +2\rho fg )}{r}
	+(\rho g^2)_r
	\right] \\
	&=\frac{x}{r} \left[
	\frac{[(\rho f^2 +2\rho fg)r^m]_r}{r^m}
	+(\rho g^2)_r \right] \\
	&=\frac{x}{r} \left[
	\frac{[(\rho (f+g)^2)r^m]_r}{r^m}
	- \frac{m\rho g^2}{r}
	\right] .
\end{align*}
Next, in order to transform the third equation in \eqref{equa1_oula}, we note that
\begin{equation*}
	\F_t=\frac{xx^\top}{r^2} f_t +\I_n g_t,\quad
	(\U \cdot \na)\F=(\U \cdot \na)\frac{xx^\top}{r^2} f
	+(\U \cdot \na)\I_n g.
\end{equation*}
We have that
\begin{equation*}
	\frac{\pa}{\pa x_k} \frac{x}{r} =\frac{e_k}{r}-\frac{x_k x}{r^3},
\end{equation*}
where $e_k$ is the unit vector in the $k$-th direction.

Then
\begin{align*}
	\U\cdot \na \left(\frac{xx^\top}{r^2} f\right)
	&=\sum_{k=1}^n   \frac{u x_k}{r}\left[
	\frac{\pa}{\pa x_k} \left(\frac{x}{r} \right)\frac{x^\top}{r}f
	+ \frac{x}{r} \frac{\pa}{\pa x_k} \left( \frac{x^\top}{r} \right)
	+\frac{xx^\top}{r^2} \frac{\pa}{\pa x_k} f
	\right] \\
	&=\sum_{k=1}^n   \frac{u x_k}{r}\left[
	\left(\frac{e_k}{r}-\frac{x_k x}{r^3} \right) \frac{x^\top}{r} f
	+\frac{x}{r} \left(\frac{e_k^\top}{r}-\frac{x_k x^\top}{r^3} \right) f
	+ \frac{xx^\top}{r^2} f_r \frac{x_k}{r}
	\right] \\
	&=\frac{u}{r^2} xx^\top f(r,t)_r.
\end{align*}
On the other hand, we first have
\begin{equation*}
	\U\cdot \na =u\frac{\pa}{\pa r},\quad
	\U\cdot \na \I_n g=\I_n ug_r(r,t).
\end{equation*}
Thus
\begin{equation*}
	(\U\cdot \na)\F=\frac{xx^\top}{r^2} uf_r +\I_n ug_r
\end{equation*}
Finally, we have
\begin{equation*}
	\na \U=\frac{1}{r} \left(\frac{u}{r} \right) _r xx^\top
	+\frac{u}{r}\I_n.
\end{equation*}
We also have
\begin{align*}
	\na\U\F&=\left(\frac{1}{r} \left(\frac{u}{r} \right) _r xx^\top
	+\frac{u}{r}\I_n \right)
	\left(\frac{xx^\top}{r^2}  f+\I_n g \right) \\
	&=\frac{1}{r} \left(\frac{u}{r} \right) _r xx^\top \frac{xx^\top}{r^2}  f
	+\frac{1}{r} \left(\frac{u}{r} \right) _r xx^\top \I_n g
	+\frac{u}{r}\I_n \frac{xx^\top}{r^2}  f
	+\frac{u}{r}\I_n \I_n g\\
	&=\frac{xx^\top}{ r^2 } \left[u_r f +r(\frac{u}{r})_r g
	\right] +\I_n \frac{u}{r}g.
\end{align*}
Then \eqref{equa1_oula} becomes
\begin{align*}
	\left\{
	\begin{array}{lll}
		\rho_t+(\rho u)_r +\dfrac{m\rho u}{r}=0,\\
		(\rho u)_t+\big( \rho u^2 +P(\rho)\big)_r+\dfrac{m\rho u^2}{r}
		-\vep \big(u_{rr}+m(\dfrac{u}{r})_r\big)
		=\big(\rho (f+g)^2\big)_r+\dfrac{m\rho (f+g)^2}{r}-\dfrac{m\rho g^2}{r},\\
		\dfrac{xx^{\top}}{r^2}\big[f_t+uf_r-u_rf-(\dfrac{u}{r})_r rg\big]
		+I_n\big[g_t+ug_r-\dfrac{u}{r}g\big]=0,\\
	\end{array}
	\right.
\end{align*}
which is precisely \eqref{equa2_qiuduichen}. Here, we have
\begin{align*}
	f_t+uf_r-u_rf-(\dfrac{u}{r})_r rg+g_t+ug_r-\dfrac{u}{r}g
	&=(f+g)_t+u(f+g)_r-u_r f-u_r g\\
	&=(f+g)_t+u(f+g)_r-u_r (f+g) .
\end{align*}
The proof of the reduction from \eqref{neiyun1_oula} to \eqref{neiyun2_qiuduichen} is as follows.
\begin{align*}
	1=	\det \F
	=g^n \det (xx^{\top}\dfrac{f}{r^2 g}+\I_n)
	=g^n \det (\I_1+\dfrac{f}{r^2 g} x^{\top} x )
	=(f+g)g^m.
\end{align*}
which implies $\rho F g^m=1$. On the other hand, we have that
\begin{align*}
	0=\diver (\rho \F^{\top})
	&=\dfrac{\rho f}{r^2}\diver (xx^{\top})+xx^{\top}\na\Big(\frac{\rho f}{r^2}\Big) +\diver(\I_n\rho g)\\
	&=\dfrac{x}{r}\big[(n+1)\dfrac{\rho f}{r} +\dfrac{r(\rho f)_r-2\rho f}{r}+(\rho g)_r\big]\\
	&=\dfrac{x}{r}\big[(\rho f)_r + \dfrac{m\rho f}{r}+(\rho g)_r\big]\\
	&=\dfrac{x}{r^n}\big[[\rho (f+g) r^m ]_r - m\rho g r^{m-1}\big].
\end{align*}
Thus, $(\rho F r^m)_r=m \rho g r^{m-1}$.

To derive \eqref{equa3_lagelangri}, we recall the Jacobian and have
\begin{align*}
	(\rho F^2)_r+\dfrac{m\rho F^2}{r}-\dfrac{m\rho g^2}{r}
	&=r^{-m}\left[\rho F^2 r^m \right]_r-\frac{m\rho g^2}{r}\\
	&=r^{-m}\left(\frac{F^2 r^m}{v} \right)_x \frac{r^m}{v}
	-\frac{r^m}{v}\frac{mg^2}{r^{m+1}}.
\end{align*}
Similarly, it holds that
\begin{align*}
	F_t+uF_r-u_rF
	&=F_x \frac{\pa x}{\pa t}+F_s\frac{\pa s}{\pa t}
	+u\left( F_x\frac{\pa x}{\pa r} +F_x \frac{\pa s}{\pa r}\right)
	-\left( u_x \frac{\pa x}{\pa r}+u_x\frac{\pa s}{\pa r}\right) F\\
	&= F_x\left( -\frac{u r^m}{v}\right) +F_s
	+u\left( F_x\frac{r^m}{v} \right)
	-\left( u_x \frac{ r^m}{v} \right) F\\
	&=F_s -u_x \frac{r^m}{v}F.
\end{align*}
Moreover,
\begin{align*}
	g_t+ug_r-\dfrac{u}{r}g
	&= g_x\left( -\frac{u r^m}{v}\right)+g_s
	+u g_x \frac{r^m}{v}-\frac{u}{r}g
	=g_s-\frac{u}{r}g.
\end{align*}
Then we obtain \eqref{equa3_lagelangri}. It then follows from \eqref{neiyun2_qiuduichen} that
\begin{align*}
	\frac{F g^m}{v}=1,\quad
	\left( \frac{F r^m}{v}\right)_x=\frac{m g}{r}.
\end{align*}

In fact, we have that
\begin{equation*}
	1=\rho F g^m =\frac{F g^m}{v},
\end{equation*}
and that
\begin{align*}
	(\rho F r^m)_r - m \rho g r^{m-1}
	&= \left(\frac{F r^m}{v} \right)_x \frac{\pa x}{\pa r}
	-\frac{m g r^{m-1}}{v}\\
	&= \left(\frac{F r^m}{v} \right)_x \frac{r^m}{v}
	- \frac{m g r^{m-1}}{v}\\
	&=\frac{r^m}{v}\left[  \left(\frac{F r^m}{v} \right)_x -\frac{m g}{r}\right].
\end{align*}

\section*{Acknowledgements}

Y. Dai was partially supported by the National Key R\&D Program of China (No. 2021YFA1002900), the National Natural Science Foundation of China (No. 12401294), the Natural Science Foundation of Fujian Province (No. 2024J08067), and the Distinguished Young Scholar (Chengyi Scholar) of Jimei University, China.

Y. Wang was partially supported by National Key R\&D Program of China (No. 2021YFA1002900) and Guangdong Provincial Key Laboratory of Applied Mathematics and Artificial Intelligence (No. 2026B1212020015).

\section*{AI Disclosure Statement}

The authors declare that no artificial intelligence (AI) tools were used in developing or writing the substantive content of this manuscript. Any use of AI tools was limited to auxiliary tasks, such as grammar checking or reference formatting, and did not affect the scientific content or conclusions.

\bigskip

{\bf Data Availability:} No data was used for the research described in the article.

\bigskip

{\bf Conflict of Interest:} The authors declare that they have no conflict of interest.

\bibliographystyle{plain}
\bibliography{bib}

@article {L_L_Z_2005_icv,
	AUTHOR = {Lin, F. H. and Liu, C. and Zhang, P.},
	TITLE = {On hydrodynamics of viscoelastic fluids},
	JOURNAL = {Comm. Pure Appl. Math.},
	FJOURNAL = {Communications on Pure and Applied Mathematics},
	VOLUME = {58},
	YEAR = {2005},
	NUMBER = {11},
	PAGES = {1437--1471},
	ISSN = {0010-3640,1097-0312},
	MRCLASS = {76A10 (35Q35 76D03)},
	MRNUMBER = {2165379},
	MRREVIEWER = {Marco\ A.\ Fontelos},
	DOI = {10.1002/cpa.20074},
	URL = {https://doi.org/10.1002/cpa.20074},
}

@article {C_Z_2006_icv,
	AUTHOR = {Chen, Y. and Zhang, P.},
	TITLE = {The global existence of small solutions to the incompressible
	viscoelastic fluid system in 2 and 3 space dimensions},
	JOURNAL = {Comm. Partial Differential Equations},
	FJOURNAL = {Communications in Partial Differential Equations},
	VOLUME = {31},
	YEAR = {2006},
	NUMBER = {10-12},
	PAGES = {1793--1810},
	ISSN = {0360-5302,1532-4133},
	MRCLASS = {76A10 (35Q35 76D03)},
	MRNUMBER = {2273974},
	MRREVIEWER = {Michael\ Renardy},
	DOI = {10.1080/03605300600858960},
	URL = {https://doi.org/10.1080/03605300600858960},
}

@article {L_L_Z_2008_icv,
	AUTHOR = {Lei, Z. and Liu, C. and Zhou, Y.},
	TITLE = {Global solutions for incompressible viscoelastic fluids},
	JOURNAL = {Arch. Ration. Mech. Anal.},
	FJOURNAL = {Archive for Rational Mechanics and Analysis},
	VOLUME = {188},
	YEAR = {2008},
	NUMBER = {3},
	PAGES = {371--398},
	ISSN = {0003-9527,1432-0673},
	MRCLASS = {35Q35 (35B10 74D10 76A10 76D03)},
	MRNUMBER = {2393434},
	MRREVIEWER = {Dmitry\ A.\ Vorotnikov},
	DOI = {10.1007/s00205-007-0089-x},
	URL = {https://doi.org/10.1007/s00205-007-0089-x},
}

@article {H_1992_nnvw,
	AUTHOR = {Hoff, D.},
	TITLE = {Spherically symmetric solutions of the {N}avier-{S}tokes
	equations for compressible, isothermal flow with large,
	discontinuous initial data},
	JOURNAL = {Indiana Univ. Math. J.},
	FJOURNAL = {Indiana University Mathematics Journal},
	VOLUME = {41},
	YEAR = {1992},
	NUMBER = {4},
	PAGES = {1225--1302},
	ISSN = {0022-2518,1943-5258},
	MRCLASS = {35Q30 (76N10)},
	MRNUMBER = {1206346},
	MRREVIEWER = {B.\ Szafirski},
	DOI = {10.1512/iumj.1992.41.41060},
	URL = {https://doi.org/10.1512/iumj.1992.41.41060},
}

@article {J_Z_2001_nnvw,
	AUTHOR = {Jiang, S. and Zhang, P.},
	TITLE = {On spherically symmetric solutions of the compressible
	isentropic {N}avier-{S}tokes equations},
	JOURNAL = {Comm. Math. Phys.},
	FJOURNAL = {Communications in Mathematical Physics},
	VOLUME = {215},
	YEAR = {2001},
	NUMBER = {3},
	PAGES = {559--581},
	ISSN = {0010-3616,1432-0916},
	MRCLASS = {35Q30 (35Q35 76N10)},
	MRNUMBER = {1810944},
	MRREVIEWER = {Piotr\ Bogus\l aw\ Mucha},
	DOI = {10.1007/PL00005543},
	URL = {https://doi.org/10.1007/PL00005543},
}

@article {J_Z_2002_nnvw,
	AUTHOR = {Jiang, S. and Zhang, P.},
	TITLE = {Remarks on weak solutions to the {N}avier-{S}tokes equations
	for 2-{D} compressible isothermal fluids with spherically
	symmetric initial data},
	JOURNAL = {Indiana Univ. Math. J.},
	FJOURNAL = {Indiana University Mathematics Journal},
	VOLUME = {51},
	YEAR = {2002},
	NUMBER = {2},
	PAGES = {345--355},
	ISSN = {0022-2518,1943-5258},
	MRCLASS = {35Q35 (35D05 76N10)},
	MRNUMBER = {1909293},
	MRREVIEWER = {Grzegorz\ Karch},
	DOI = {10.1512/iumj.2002.51.2264},
	URL = {https://doi.org/10.1512/iumj.2002.51.2264},
}

@article {X_Y_2006_nnvw,
	AUTHOR = {Xin, Z. P. and Yuan, H. J.},
	TITLE = {Vacuum state for spherically symmetric solutions of the
	compressible {N}avier-{S}tokes equations},
	JOURNAL = {J. Hyperbolic Differ. Equ.},
	FJOURNAL = {Journal of Hyperbolic Differential Equations},
	VOLUME = {3},
	YEAR = {2006},
	NUMBER = {3},
	PAGES = {403--442},
	ISSN = {0219-8916,1793-6993},
	MRCLASS = {35Q35 (76N10)},
	MRNUMBER = {2238736},
	MRREVIEWER = {Beno\^{i}t\ P.\ Desjardins},
	DOI = {10.1142/S0219891606000847},
	URL = {https://doi.org/10.1142/S0219891606000847},
}

@article {C_H_Z_2024_nnvw,
	AUTHOR = {Chen, G.-Q. G. and Huang, Y. C. and Zhu, S. G.},
	TITLE = {Global spherically symmetric solutions of the multidimensional
	full compressible {N}avier-{S}tokes equations with large data},
	JOURNAL = {Arch. Ration. Mech. Anal.},
	FJOURNAL = {Archive for Rational Mechanics and Analysis},
	VOLUME = {248},
	YEAR = {2024},
	NUMBER = {6},
	PAGES = {Paper No. 101, 122},
	ISSN = {0003-9527,1432-0673},
	MRCLASS = {35Q30 (35A01 35D30 76N10)},
	MRNUMBER = {4813232},
	MRREVIEWER = {Ond\v{r}ej\ Kreml},
	DOI = {10.1007/s00205-024-02018-3},
	URL = {https://doi.org/10.1007/s00205-024-02018-3},
}

@article {H_1987_ns,
	AUTHOR = {Hoff, David},
	TITLE = {Global existence for {$1$}{D}, compressible, isentropic
	{N}avier-{S}tokes equations with large initial data},
	JOURNAL = {Trans. Amer. Math. Soc.},
	FJOURNAL = {Transactions of the American Mathematical Society},
	VOLUME = {303},
	YEAR = {1987},
	NUMBER = {1},
	PAGES = {169--181},
	ISSN = {0002-9947,1088-6850},
	MRCLASS = {35Q10 (76D05)},
	MRNUMBER = {896014},
	MRREVIEWER = {Howard\ Swann},
	DOI = {10.2307/2000785},
	URL = {https://doi.org/10.2307/2000785},
}

@article{L_1998_book,
	title={Mathematical Topics in Fluid Mechanics - Volume 2: Compressible Models},
	author={Lions, P. L.},
	journal={Oxford University Press},
	year={1998},
}

@article {H_S_1985,
	AUTHOR = {Hoff, David and Smoller, Joel},
	TITLE = {Solutions in the large for certain nonlinear parabolic
	systems},
	JOURNAL = {Ann. Inst. H. Poincar\'{e} Anal. Non Lin\'{e}aire},
	FJOURNAL = {Annales de l'Institut Henri Poincar\'{e}. Analyse Non
	Lin\'{e}aire},
	VOLUME = {2},
	YEAR = {1985},
	NUMBER = {3},
	PAGES = {213--235},
	ISSN = {0294-1449},
	MRCLASS = {35K55 (35Q10)},
	MRNUMBER = {797271},
	MRREVIEWER = {Mario\ Primicerio},
	URL = {http://www.numdam.org/item?id=AIHPC_1985__2_3_213_0},
}

@article {K_S_1977_ns,
	AUTHOR = {Kazhikhov, A. V. and Shelukhin, V. V.},
	TITLE = {Unique global solution with respect to time of
	initial-boundary value problems for one-dimensional equations of a
	viscous gas},
	JOURNAL = {J. Appl. Math. Mech.},
	FJOURNAL = {Journal of Applied Mathematics and Mechanics},
	VOLUME = {41},
	YEAR = {1977},
	NUMBER = {2},
	PAGES = {273--282},
	ISSN = {0021-8928},
	DOI = {10.1016/0021-8928(77)90011-9},
	URL = {https://doi.org/10.1016/0021-8928(77)90011-9},
}

@article {K_N_1981_ns,
	AUTHOR = {Kawashima, S. and Nishida, T.},
	TITLE = {Global solutions to the initial value problem for the
	equations of one-dimensional motion of viscous polytropic gases},
	JOURNAL = {J. Math. Kyoto Univ.},
	FJOURNAL = {Journal of Mathematics of Kyoto University},
	VOLUME = {21},
	YEAR = {1981},
	NUMBER = {4},
	PAGES = {825--837},
	ISSN = {2156-2261,2154-3321},
	DOI = {10.1215/kjm/1250521915},
	URL = {https://doi.org/10.1215/kjm/1250521915},
}

@article {Z_A_1997_ns,
	AUTHOR = {Zlotnik, A. A. and Amosov, A. A.},
	TITLE = {On stability of generalized solutions to the equations of
	one-dimensional motion of a viscous heat conducting gas},
	JOURNAL = {Siberian Math. J.},
	FJOURNAL = {Siberian Mathematical Journal},
	VOLUME = {38},
	YEAR = {1997},
	NUMBER = {4},
	PAGES = {663--684},
	ISSN = {0037-4466,1573-9260},
	DOI = {10.1007/bf02674573},
	URL = {https://doi.org/10.1007/bf02674573},
}

@article {Z_A_1998_ns,
	AUTHOR = {Zlotnik, A. A. and Amosov, A. A.},
	TITLE = {Stability of generalized solutions to equations of
	one-dimensional motion of viscous heat-conducting gases},
	JOURNAL = {Math. Notes},
	FJOURNAL = {Mathematical Notes},
	VOLUME = {63},
	YEAR = {1998},
	NUMBER = {6},
	PAGES = {736--746},
	ISSN = {0001-4346,1573-8876},
	DOI = {10.1007/bf02312766},
	URL = {https://doi.org/10.1007/bf02312766},
}

@article {C_H_T_2000_ns,
	AUTHOR = {Chen, G.-Q. G. and Hoff, D. and Trivisa, K.},
	TITLE = {Global solutions of the compressible {N}avier-{S}tokes
	equations with large discontinuous initial data},
	JOURNAL = {Comm. Partial Differential Equations},
	FJOURNAL = {Communications in Partial Differential Equations},
	VOLUME = {25},
	YEAR = {2000},
	NUMBER = {11-12},
	PAGES = {2233--2257},
	ISSN = {0360-5302,1532-4133},
	DOI = {10.1080/03605300008821583},
	URL = {https://doi.org/10.1080/03605300008821583},
}

@article {H_S_2001_ns,
	AUTHOR = {Hoff, D. and Smoller, J.},
	TITLE = {Non-formation of vacuum states for compressible
	{N}avier-{S}tokes equations},
	JOURNAL = {Comm. Math. Phys.},
	FJOURNAL = {Communications in Mathematical Physics},
	VOLUME = {216},
	YEAR = {2001},
	NUMBER = {2},
	PAGES = {255--276},
	ISSN = {0010-3616,1432-0916},
	DOI = {10.1007/s002200000322},
	URL = {https://doi.org/10.1007/s002200000322},
}

@article {J_Z_2004_ns,
	AUTHOR = {Jiang, S. and Zlotnik, A.},
	TITLE = {Global well-posedness of the {C}auchy problem for the
	equations of a one-dimensional viscous heat-conducting gas with
	{L}ebesgue initial data},
	JOURNAL = {Proc. Roy. Soc. Edinburgh Sect. A},
	FJOURNAL = {Proceedings of the Royal Society of Edinburgh. Section A.
	Mathematics},
	VOLUME = {134},
	YEAR = {2004},
	NUMBER = {5},
	PAGES = {939--960},
	ISSN = {0308-2105,1473-7124},
	DOI = {10.1017/s0308210500003565},
	URL = {https://doi.org/10.1017/s0308210500003565},
}

@article {L_2019_ns,
	AUTHOR = {Li, J. K.},
	TITLE = {Global well-posedness of the one-dimensional compressible
	{N}avier-{S}tokes equations with constant heat conductivity and
	nonnegative density},
	JOURNAL = {SIAM J. Math. Anal.},
	FJOURNAL = {SIAM Journal on Mathematical Analysis},
	VOLUME = {51},
	YEAR = {2019},
	NUMBER = {5},
	PAGES = {3666--3693},
	ISSN = {0036-1410,1095-7154},
	DOI = {10.1137/18M1167905},
	URL = {https://doi.org/10.1137/18M1167905},
}

@article {M_N_1980_ns,
	AUTHOR = {Matsumura, A. and Nishida, T.},
	TITLE = {The initial value problem for the equations of motion of
	viscous and heat-conductive gases},
	JOURNAL = {J. Math. Kyoto Univ.},
	FJOURNAL = {Journal of Mathematics of Kyoto University},
	VOLUME = {20},
	YEAR = {1980},
	NUMBER = {1},
	PAGES = {67--104},
	ISSN = {2156-2261,2154-3321},
	DOI = {10.1215/kjm/1250522322},
	URL = {https://doi.org/10.1215/kjm/1250522322},
}

@article {D_2000_ns,
	AUTHOR = {Danchin, R.},
	TITLE = {Global existence in critical spaces for compressible
	{N}avier-{S}tokes equations},
	JOURNAL = {Invent. Math.},
	FJOURNAL = {Inventiones Mathematicae},
	VOLUME = {141},
	YEAR = {2000},
	NUMBER = {3},
	PAGES = {579--614},
	ISSN = {0020-9910,1432-1297},
	DOI = {10.1007/s002220000078},
	URL = {https://doi.org/10.1007/s002220000078},
}

@article {D_2001_ns,
	AUTHOR = {Danchin, R.},
	TITLE = {Global existence in critical spaces for flows of
	compressible viscous and heat-conductive gases},
	JOURNAL = {Arch. Ration. Mech. Anal.},
	FJOURNAL = {Archive for Rational Mechanics and Analysis},
	VOLUME = {160},
	YEAR = {2001},
	NUMBER = {1},
	PAGES = {1--39},
	ISSN = {0003-9527,1432-0673},
	DOI = {10.1007/s002050100155},
	URL = {https://doi.org/10.1007/s002050100155},
}

@article {H_1995_ns,
	AUTHOR = {Hoff, D.},
	TITLE = {Global solutions of the {N}avier-{S}tokes equations for
	multidimensional compressible flow with discontinuous initial data},
	JOURNAL = {J. Differential Equations},
	FJOURNAL = {Journal of Differential Equations},
	VOLUME = {120},
	YEAR = {1995},
	NUMBER = {1},
	PAGES = {215--254},
	ISSN = {0022-0396,1090-2732},
	DOI = {10.1006/jdeq.1995.1111},
	URL = {https://doi.org/10.1006/jdeq.1995.1111},
}

@article {H_1997_ns,
	AUTHOR = {Hoff, D.},
	TITLE = {Discontinuous solutions of the {N}avier-{S}tokes equations
	for multi-dimensional flows of heat-conducting fluids},
	JOURNAL = {Arch. Ration. Mech. Anal.},
	FJOURNAL = {Archive for Rational Mechanics and Analysis},
	VOLUME = {139},
	YEAR = {1997},
	NUMBER = {4},
	PAGES = {303--354},
	ISSN = {0003-9527,1432-0673},
	DOI = {10.1007/s002050050055},
	URL = {https://doi.org/10.1007/s002050050055},
}

@article {C_K_2006_ns,
	AUTHOR = {Cho, Y. G. and Kim, H. S.},
	TITLE = {Existence results for viscous polytropic fluids with vacuum},
	JOURNAL = {J. Differential Equations},
	FJOURNAL = {Journal of Differential Equations},
	VOLUME = {228},
	YEAR = {2006},
	NUMBER = {2},
	PAGES = {377--411},
	ISSN = {0022-0396,1090-2732},
	DOI = {10.1016/j.jde.2006.05.001},
	URL = {https://doi.org/10.1016/j.jde.2006.05.001},
}

@article {H_L_2018_ns,
	AUTHOR = {Huang, X. D. and Li, J.},
	TITLE = {Global classical and weak solutions to the
	three-dimensional full compressible {N}avier-{S}tokes system with
	vacuum and large oscillations},
	JOURNAL = {Arch. Ration. Mech. Anal.},
	FJOURNAL = {Archive for Rational Mechanics and Analysis},
	VOLUME = {227},
	YEAR = {2018},
	NUMBER = {3},
	PAGES = {995--1059},
	ISSN = {0003-9527,1432-0673},
	DOI = {10.1007/s00205-017-1188-y},
	URL = {https://doi.org/10.1007/s00205-017-1188-y},
}

@article {W_Z_2017_ns,
	AUTHOR = {Wen, H. Y. and Zhu, C. J.},
	TITLE = {Global solutions to the three-dimensional full compressible
	{N}avier-{S}tokes equations with vacuum at infinity in some classes
	of large data},
	JOURNAL = {SIAM J. Math. Anal.},
	FJOURNAL = {SIAM Journal on Mathematical Analysis},
	VOLUME = {49},
	YEAR = {2017},
	NUMBER = {1},
	PAGES = {162--221},
	ISSN = {0036-1410,1095-7154},
	DOI = {10.1137/16M1055414},
	URL = {https://doi.org/10.1137/16M1055414},
}

@article {L_1993_ns,
	AUTHOR = {Lions, P.-L.},
	TITLE = {Existence globale de solutions pour les \'equations de
	{N}avier-{S}tokes compressibles isentropiques},
	JOURNAL = {C. R. Acad. Sci. Paris S\'er. I Math.},
	FJOURNAL = {Comptes Rendus des S\'eries I--VI. Comptes Rendus de
	l'Acad\'emie des Sciences. S\'erie I},
	VOLUME = {316},
	YEAR = {1993},
	NUMBER = {12},
	PAGES = {1335--1340},
	ISSN = {0249-6291},
	DOI = {10.3406/cras.1993.57250},
	URL = {https://doi.org/10.3406/cras.1993.57250},
}

@article {F_N_P_2001_ns,
	AUTHOR = {Feireisl, E. and Novotn\'{y}, A. and Petzeltov\'{a}, H.},
	TITLE = {On the existence of globally defined weak solutions to the
	{N}avier-{S}tokes equations},
	JOURNAL = {J. Math. Fluid Mech.},
	FJOURNAL = {Journal of Mathematical Fluid Mechanics},
	VOLUME = {3},
	YEAR = {2001},
	NUMBER = {4},
	PAGES = {358--392},
	ISSN = {1422-6928,1422-6952},
	DOI = {10.1007/PL00000976},
	URL = {https://doi.org/10.1007/PL00000976},
}

@article {F_2004_ns,
	AUTHOR = {Feireisl, E.},
	TITLE = {On the motion of a viscous, compressible, and heat
	conducting fluid},
	JOURNAL = {Indiana Univ. Math. J.},
	FJOURNAL = {Indiana University Mathematics Journal},
	VOLUME = {53},
	YEAR = {2004},
	NUMBER = {6},
	PAGES = {1707--1740},
	ISSN = {0022-2518,1943-5258},
	DOI = {10.1512/iumj.2004.53.2510},
	URL = {https://doi.org/10.1512/iumj.2004.53.2510},
}

@article {J_Z_2003_ns,
	AUTHOR = {Jiang, S. and Zhang, P.},
	TITLE = {Axisymmetric solutions of the {3}{D} {N}avier-{S}tokes
	equations for compressible isentropic fluids},
	JOURNAL = {J. Math. Pures Appl. (9)},
	FJOURNAL = {Journal de Math\'ematiques Pures et Appliqu\'ees.
	Neuvi\`eme S\'erie},
	VOLUME = {82},
	YEAR = {2003},
	NUMBER = {8},
	PAGES = {949--973},
	ISSN = {0021-7824,1777-5315},
	DOI = {10.1016/S0021-7824(03)00015-1},
	URL = {https://doi.org/10.1016/S0021-7824(03)00015-1},
}

@book {F_2004_book,
	AUTHOR = {Feireisl, E.},
	TITLE = {Dynamics of viscous compressible fluids},
	SERIES = {Oxford Lecture Series in Mathematics and its
	Applications},
	VOLUME = {26},
	PUBLISHER = {Oxford University Press},
	ADDRESS = {Oxford},
	YEAR = {2004},
}

@article {V_Y_2016_ns,
	AUTHOR = {Vasseur, A. F. and Yu, C.},
	TITLE = {Existence of global weak solutions for {3}{D} degenerate
	compressible {N}avier-{S}tokes equations},
	JOURNAL = {Invent. Math.},
	FJOURNAL = {Inventiones Mathematicae},
	VOLUME = {206},
	YEAR = {2016},
	NUMBER = {3},
	PAGES = {935--974},
	ISSN = {0020-9910,1432-1297},
	DOI = {10.1007/s00222-016-0666-4},
	URL = {https://doi.org/10.1007/s00222-016-0666-4},
}

@article {B_J_2018_ns,
	AUTHOR = {Bresch, D. and Jabin, P.-E.},
	TITLE = {Global existence of weak solutions for compressible
	{N}avier-{S}tokes equations: thermodynamically unstable pressure
	and anisotropic viscous stress tensor},
	JOURNAL = {Ann. of Math. (2)},
	FJOURNAL = {Annals of Mathematics. Second Series},
	VOLUME = {188},
	YEAR = {2018},
	NUMBER = {2},
	PAGES = {577--684},
	ISSN = {0003-486X,1939-8980},
	DOI = {10.4007/annals.2018.188.2.4},
	URL = {https://doi.org/10.4007/annals.2018.188.2.4},
}

@article {B_V_Y_2022_ns,
	AUTHOR = {Bresch, D. and Vasseur, A. F. and Yu, C.},
	TITLE = {Global existence of entropy-weak solutions to the
	compressible {N}avier-{S}tokes equations with non-linear density
	dependent viscosities},
	JOURNAL = {J. Eur. Math. Soc. (JEMS)},
	FJOURNAL = {Journal of the European Mathematical Society (JEMS)},
	VOLUME = {24},
	YEAR = {2022},
	NUMBER = {5},
	PAGES = {1791--1837},
	ISSN = {1435-9855,1435-9863},
	DOI = {10.4171/JEMS/1143},
	URL = {https://doi.org/10.4171/JEMS/1143},
}

@article {M_R_R_S_2022_1_ns,
	AUTHOR = {Merle, F. and Rapha\"{e}l, P. and Rodnianski, I. and Szeftel, J.},
	TITLE = {On the implosion of a compressible fluid {I}: smooth
	self-similar inviscid profiles},
	JOURNAL = {Ann. of Math. (2)},
	FJOURNAL = {Annals of Mathematics. Second Series},
	VOLUME = {196},
	YEAR = {2022},
	NUMBER = {2},
	PAGES = {567--778},
	ISSN = {0003-486X,1939-8980},
	DOI = {10.4007/annals.2022.196.2.3},
	URL = {https://doi.org/10.4007/annals.2022.196.2.3},
}

@article {M_R_R_S_2022_2_ns,
	AUTHOR = {Merle, F. and Rapha\"{e}l, P. and Rodnianski, I. and Szeftel, J.},
	TITLE = {On the implosion of a compressible fluid {II}: singularity
	formation},
	JOURNAL = {Ann. of Math. (2)},
	FJOURNAL = {Annals of Mathematics. Second Series},
	VOLUME = {196},
	YEAR = {2022},
	NUMBER = {2},
	PAGES = {779--889},
	ISSN = {0003-486X,1939-8980},
	DOI = {10.4007/annals.2022.196.2.4},
	URL = {https://doi.org/10.4007/annals.2022.196.2.4},
}

@misc {G_H_2026_ns,
	AUTHOR = {Gu, Y. T. and Huang, X. D.},
	TITLE = {Implosion for the three-dimensional full compressible
	{N}avier-{S}tokes equations},
	HOWPUBLISHED = {ArXiv e-prints},
	EPRINT = {2612.07259},
	YEAR = {2026},
	URL = {https://arxiv.org/abs/2612.07259},
}

@article {J_1996_nnvc,
	AUTHOR = {Jiang, S.},
	TITLE = {Global spherically symmetric solutions to the equations of
	a viscous polytropic ideal gas in an exterior domain},
	JOURNAL = {Comm. Math. Phys.},
	FJOURNAL = {Communications in Mathematical Physics},
	VOLUME = {178},
	YEAR = {1996},
	NUMBER = {2},
	PAGES = {339--374},
	ISSN = {0010-3616,1432-0916},
	DOI = {10.1007/BF02099452},
	URL = {https://doi.org/10.1007/BF02099452},
}

@article {H_J_2004_nnvw,
	AUTHOR = {Hoff, D. and Jenssen, H. K.},
	TITLE = {Symmetric nonbarotropic flows with large data and forces},
	JOURNAL = {Arch. Ration. Mech. Anal.},
	FJOURNAL = {Archive for Rational Mechanics and Analysis},
	VOLUME = {173},
	YEAR = {2004},
	NUMBER = {3},
	PAGES = {297--343},
	ISSN = {0003-9527,1432-0673},
	DOI = {10.1007/s00205-004-0318-5},
	URL = {https://doi.org/10.1007/s00205-004-0318-5},
}

@misc {H_2019_ns,
	AUTHOR = {Haspot, B.},
	TITLE = {Global {$bmo^{-1}(\mathbb{R}^{N})$} radially symmetric
	solution for compressible {N}avier-{S}tokes equations with initial
	density in {$L^{\infty}(\mathbb{R}^{N})$}},
	HOWPUBLISHED = {ArXiv e-prints},
	EPRINT = {1901.03143},
	YEAR = {2019},
	URL = {https://arxiv.org/abs/1901.03143},
}

@article {H_S_Y_Y_2024_nnvs,
	AUTHOR = {Huang, X. D. and Su, M. L. and Yan, W. and Yu, R. F.},
	TITLE = {Global large strong solutions to the radially symmetric
	compressible {N}avier-{S}tokes equations in {2}{D} solid balls},
	JOURNAL = {J. Differential Equations},
	FJOURNAL = {Journal of Differential Equations},
	VOLUME = {396},
	YEAR = {2024},
	PAGES = {393--429},
	ISSN = {0022-0396,1090-2732},
	DOI = {10.1016/j.jde.2024.04.007},
	URL = {https://doi.org/10.1016/j.jde.2024.04.007},
}

@misc {H_M_Z_2025_nnvc,
	AUTHOR = {Huang, X. D. and Meng, W. L. and Zhang, X. Y.},
	TITLE = {On global classical and weak solutions with arbitrary large
	initial data to the multi-dimensional viscous {S}aint-{V}enant
	system and compressible {N}avier-{S}tokes equations subject to the
	{BD} entropy condition under spherical symmetry},
	HOWPUBLISHED = {ArXiv e-prints},
	EPRINT = {2512.15029},
	YEAR = {2025},
	URL = {https://arxiv.org/abs/2512.15029},
}

@misc {L_2026_nnvc,
	AUTHOR = {Lei, Q. H.},
	TITLE = {Global well-posedness of classical solutions to the
	multi-dimensional degenerate compressible {N}avier-{S}tokes
	equations with large spherically symmetric initial data},
	HOWPUBLISHED = {ArXiv e-prints},
	EPRINT = {2604.18306},
	YEAR = {2026},
	URL = {https://arxiv.org/abs/2604.18306},
}

@misc {L_T_W_Y_2026_cv,
	AUTHOR = {Liu, C. and Tan, Z. and Wang, Y. and Yang, J. Q.},
	TITLE = {Global existence of classical solutions to the compressible
	viscoelastic system with large initial data of spherical symmetry},
	HOWPUBLISHED = {ArXiv e-prints},
	EPRINT = {2612.27701},
	YEAR = {2026},
	URL = {https://arxiv.org/abs/2612.27701},
}

@article {X_1998_ns,
	AUTHOR = {Xin, Z. P.},
	TITLE = {Blowup of smooth solutions to the compressible {N}avier-{S}tokes
	equation with compact density},
	JOURNAL = {Comm. Pure Appl. Math.},
	FJOURNAL = {Communications on Pure and Applied Mathematics},
	VOLUME = {51},
	YEAR = {1998},
	NUMBER = {3},
	PAGES = {229--240},
	ISSN = {0010-3640,1097-0312},
}

@article {R_2008_ns,
	AUTHOR = {Rozanova, O.},
	TITLE = {Blow-up of smooth highly decreasing at infinity solutions to the
	compressible {N}avier-{S}tokes equations},
	JOURNAL = {J. Differential Equations},
	FJOURNAL = {Journal of Differential Equations},
	VOLUME = {245},
	YEAR = {2008},
	NUMBER = {7},
	PAGES = {1762--1774},
	ISSN = {0022-0396,1090-2732},
	DOI = {10.1016/j.jde.2008.07.007},
	URL = {https://doi.org/10.1016/j.jde.2008.07.007},
}

@article {C_K_2003_ns,
	AUTHOR = {Choe, H. J. and Kim, H.},
	TITLE = {Strong solutions of the {N}avier-{S}tokes equations for isentropic
	compressible fluids},
	JOURNAL = {J. Differential Equations},
	FJOURNAL = {Journal of Differential Equations},
	VOLUME = {190},
	YEAR = {2003},
	NUMBER = {2},
	PAGES = {504--523},
	ISSN = {0022-0396,1090-2732},
	DOI = {10.1016/S0022-0396(03)00015-9},
	URL = {https://doi.org/10.1016/S0022-0396(03)00015-9},
}

@article {C_1990_ns,
	AUTHOR = {Chemin, J.-Y.},
	TITLE = {Dynamique des gaz \`a masse totale finie},
	JOURNAL = {Asymptotic Anal.},
	FJOURNAL = {Asymptotic Analysis},
	VOLUME = {3},
	YEAR = {1990},
	NUMBER = {3},
	PAGES = {215--220},
	ISSN = {0921-6537},
	DOI = {10.3233/ASY-1990-3302},
	URL = {https://doi.org/10.3233/ASY-1990-3302},
}

@article {N_1962_ns,
	AUTHOR = {Nash, J.},
	TITLE = {Le probl\`eme de Cauchy pour les \'equations diff\'erentielles
	d'un fluide g\'en\'eral},
	JOURNAL = {Bull. Soc. Math. France},
	FJOURNAL = {Bulletin de la Soci\'et\'e Math\'ematique de France},
	VOLUME = {90},
	YEAR = {1962},
	PAGES = {487--497},
	ISSN = {0037-9484,2102-622X},
	DOI = {10.24033/bsmf.1586},
	URL = {https://doi.org/10.24033/bsmf.1586},
}

@article {S_1985_ce,
	AUTHOR = {Sideris, T. C.},
	TITLE = {Formation of singularities in three-dimensional compressible
	fluids},
	JOURNAL = {Comm. Math. Phys.},
	FJOURNAL = {Communications in Mathematical Physics},
	VOLUME = {101},
	YEAR = {1985},
	NUMBER = {4},
	PAGES = {475--485},
	ISSN = {0010-3616,1432-0916},
	DOI = {10.1007/BF01210741},
	URL = {https://doi.org/10.1007/BF01210741},
}
%
%
%
%

\end{document}